\documentclass[12pt,amstex]{amsart}

\usepackage[shortlabels]{enumitem}
\usepackage[english]{babel}
\usepackage{amscd, amsfonts, amsmath, amssymb, amsthm, epsfig, float, geometry, graphicx, pstricks, pst-node, txfonts, enumitem,microtype}

\usepackage[all]{xy}
\usepackage{tikz}
\usepackage{multicol}

\usepackage[hidelinks]{hyperref}
\usepackage[capitalize]{cleveref}

\usepackage{hyperref}
\hypersetup{
	colorlinks,
	citecolor=black,
	filecolor=black,
	linkcolor=black,
	urlcolor=black
}

\numberwithin{equation}{section}

\theoremstyle{definition}
\newtheorem{thm}{Theorem}[section]
\newtheorem{lem}[thm]{Lemma}
\newtheorem{defn}[thm]{Definition}
\newtheorem{rem}[thm]{Remark}
\newtheorem{prop}[thm]{Proposition}

\newtheorem{coro}[thm]{Corollary}
\newtheorem{ex}[thm]{Example}

\newtheorem{conv}[thm]{Convention}

\def \A {\bold{a}}

\def \C {\mathbb{C}}
\def \E {\mathbb{E}}
\def \F {\mathbb{F}}
\def \mF {\mathcal{F}}
\def \G {\mathcal{G}}

\def \L {\bold{L}}

\def \N {\mathbb{N}}

\def \Q {\mathbb{Q}}
\def \R {\mathbb{R}}
\def \mS {\mathcal{S}}
\def \T {\mathbb{T}}

\def \X {\mathcal{X}}
\def \Z {\mathbb{Z}}

\def \+ {\hat{+}}
\def \- {\hat{-}}

\def \d {\delta}
\def \e {\epsilon}

\def \h {\bold{h}}

\def \l {\lambda}

\def \n {\bold{n}}

\def \w {\bold{w}}
\def \x {\bold{x}}
\def \y {\bold{y}}

\def \diag {\text{diag}}

\def \eps {\epsilon}
\def \err {\text{err}}

\def \HH {\mathcal{H}}

\def \la {\lambda}
\def \lin {\text{lin}}
\def \loc {\text{loc}}
\def \Lip {\text{Lip}}

\def \nlin {\text{nlin}}
\def \om {\omega}

\def \poly {\text{poly}}

\def \rank {\text{rank}}
\def \reg {\text{reg}}

\def \sp {\text{span}}
\def \str {\text{str}}
\def \supp {\text{supp}}

\def \uni {\text{uni}}

 \newcommand{\abs}[1]{\lvert#1\rvert}
\newcommand{\norm}[1]{\lVert#1\rVert}

\title[]{Spherical point configurations\\ in sets of positive density}

\author{\'Akos Magyar}
\address[Akos Magyar]{Department of Mathematics, The University of Georgia, Athens, GA, 30602, USA}
\email{magyar@math.uga.edu}

\author{Wenbo Sun}
\address[Wenbo Sun]{Department of Mathematics, Virginia Tech, 225 Stanger Street, Blacksburg, VA, 24061, USA}
\email{swenbo@vt.edu}

\subjclass[2020]{}

\begin{document}

\maketitle

\begin{abstract} We establish a density analogue of Graham’s conjecture in geometric Ramsey theory for spherical configurations. For each spherical configuration, we show that every measurable set of positive upper density in a sufficiently high-dimensional Euclidean space contains congruent copies of all sufficiently large dilates of the configuration.
\end{abstract}

\tableofcontents

\newpage

\section{Introduction}

A basic problem in geometric Ramsey theory is to determine which geometric point configurations occur necessarily in sufficiently large subsets of the Euclidean space. In this paper we study this problem in the context of Lebesgue measurable sets of positive upper Banach density; namely whether such sets contain a congruent (a translated and rotated) copy of all sufficiently large dilates of a given finite point configuration $X$. Recall that the upper Banach density of a measurable set $E\subseteq\R^d$, 
\[
\delta^\ast (E) := \limsup_{R\to\infty}\sup_{x\in \R^d} \frac{|E\cap x+[0,R]^d|}{R^d},
\]
where $|E|$ denotes the Lebesgue measure of the set $E$. For simplicity of terminology we will refer to  measurable sets $E\subseteq\R^d$ with $\delta^\ast(E)>0$ as sets of positive density. 

\subsection{Configurations in sets of positive density}

The first result in this direction is due to Katznelson-Weiss~\cite{FKW90} where they show for if $\delta^\ast(E)>0$ then for all sufficiently large $\la\geq \la(E)$, there are points $x,y\in E$ such that $|x-y|=\la$. In other words such sets $E$ determine all sufficiently large distances. Subsequent proofs were obtained by Bourgain~\cite{Bourgain86} and by Falconer and Marstrand~\cite{FM86}. Bourgain's Fourier analytic argument also established the corresponding conclusion for simplices. More precisely, he proved that if $\Delta$ is a fixed nondegenerate $k$-simplex and
$d\geq k+1$, then every measurable $E\subseteq\R^d$ with
$\delta^*(E)>0$ contains a congruent copy of $\lambda\Delta$ for every
sufficiently large $\lambda$. 

The nature of the problem changes when there are affine dependencies between the points of configuration. In this direction the first results were obtained by Lyall and the first author~\cite{LM18,LM23} where it was shown that Bourgain's simplex theorem extends to high dimensional cubes, rectangles and more generally for arbitrary finite Cartesian products of simplices. The approach is utilizing local Gowers' box norms adapted to Euclidean spaces and some underlying facts from hypergraph regularity theory. Another proof was provided by Durcik and Kova\v{c}~\cite{DK21} via a different, analytic approach.

For general finite configurations $X$ there is a geometric restriction for such a conclusion to hold, namely that the configuration $X$ must be contained in a sphere. We will refer to such configurations as \emph{spherical}. For three collinear points in an arithmetic progression this was demonstrated by Bourgain~\cite{Bourgain86}, his construction was extended by Graham~\cite{Graham94} to all non-spherical configurations. It was shown that if $X$ is a fixed non-spherical configuration then there exists a set $E\subseteq\R^d$ of positive upper density which does not contain a congruent copy $\la X$, at arbitrary large exceptional scales $\la$, in all ambient dimensions $d$. It is therefore natural to ask whether sphericity is sufficient in sufficiently large dimensions. We refer to this question as the natural density analogue of Graham's original coloring conjecture \cite{Graham94}. 

In this paper we provide an affirmative answer for all spherical configurations. 

Let
$k=\dim \sp_\R(X-X)$. 
Our main result is as follows.

\begin{thm}
\label{intro:main}
Let $X=\{x_0,\ldots,x_{k+s-1}\}$ be a finite spherical configuration of dimension $k$.\footnote{Throughout this paper, all the points  $x_0,\ldots,x_{k+s-1}$ of a configuration are assumed to be distinct.} There is
a dimension $d_0=d_0(k,s)$ such that the following holds. For every $d\geq d_0$ and every measurable set $E\subseteq\R^d$ with $\delta^*(E)>0$, there exists $\lambda_0=\lambda_0(E,X)>0$ such that $E$ contains a congruent copy of $\lambda X$ for every $\lambda\geq\lambda_0$.
\end{thm}

Theorem \ref{intro:main} will be derived from its quantitative form Theorem \ref{main2s}.
We remark that the corresponding density statement cannot hold at a fixed scale. For example, the  set $E=\mathbb Z^d+B_{d}(1/10)$ does not contain two points of distance $1/2$.  Measurability is also essential in our context. Indeed, there exist sets $A\subseteq\R^d$ having full outer measure on every bounded cube, yet containing no non-degenerate parallelograms hence neither any rectangles at any scale. 

\subsection{Results in literature}  Erd\H{o}s, Graham, Montgomery, Rothschild, Spencer, and Straus~\cite{EGMRSS73} initiated the study of finite configurations $X$ such that every $r$-coloring of a sufficiently large dimensional Euclidean space contains a monochromatic congruent copy of $X$. Such a configuration is called \emph{Ramsey}. They proved that Ramsey configurations must be spherical and Graham conjectured that the converse also holds~\cite{Graham94}. 

Recently, P\'alv\"olgyi~\cite{Pal26} constructed a spherical configuration which is not Ramsey, disproving Graham's coloring conjecture. The subsequent OpenAI manuscript \cite{OpenAI26} claimed to have provided an algebraic characterization of finite Ramsey configurations. Its construction uses an algebraic functional without any measurability requirement, while its positive conclusion guarantees a congruent copy in some class of an arbitrary finite partition. Those results, however, are not directly relevant to the density problem for measurable sets, as neither do they concern congruent copies at every sufficiently large scale, nor do the counter examples and characterizations apply to measurable colorings.


Another research direction related to Theorem \ref{intro:main} is the geometric Ramsey theory in the finite filed setting, whose developments greatly influenced the proof of the main results of this paper. 
In joint work with Lyall and Parshall~\cite{LMP19}, the first author has proved that every subset of $\F_p^d$ of density $\delta>0$ contains an isometric copy of every spherical $(k+2)$-point configuration spanning $k$ dimensions, provided $d\geq2k+6$ and $p$ is sufficiently large in terms of the density $\delta$ and $k$. In particular the result holds for all cyclic quadrilaterals.
An essential feature of the approach in~\cite{LMP19} is the use of the two step spherical Gowers norm and a correspondence structure theorem, which allows the authors to reduce study of the desired multiple recurrence problem to a counting lemma for Bohr sets.


In a series of papers~\cite{SunA,SunB,SunC,SunD},
the second author has subsequently extended the result of ~\cite{LMP19} to every spherical $(k+s)$-point configuration spanning $k$ dimensions for any $s\geq 3$ provided that $d$ and $p$ are sufficiently large in terms of $\delta$ and the ``size" of the configuration. This answers affirmatively the geometric Ramsey conjecture in the finite filed setting. The major innovation of the series is that it developed a complete theory of spherical higher-order Fourier analysis to replace
 the conventional Fourier analysis approach, allowing the author to develop structure theorems for $3$ or more step spherical Gowers norms and a new equidistribution theorem for nilsequences to tackle the problem.

\subsection{Outline of the proof and organization of the paper} Our Euclidean argument follows the broad strategy of the finite-field theory described above, which can be summarized as follows.

\textbf{Step 1: controlling multiple ergodic average by Gowers norms.} By some elementary algebraic argument, Theorem \ref{intro:main} as well as its quantitative form Theorem \ref{main2s} can be converted to the study of the  multiple ergodic average (\ref{goaleq}), or more generality, and average of the form
\begin{equation}\label{eeqq00}
   \fint_{\mathcal{S}_{\lambda X}\cap [0,1]^{d(k+s)}} f_{0}(y_{0})\dots f_{k+s-1}(y_{k+s-1})\,d\omega_{\lambda X}(y_{0},\dots,y_{k+s-1}).    
   \end{equation}
   Our first step is to show that (\ref{eeqq00}) can be controlled by the localized Gowers norm of any of $f_{0},\dots,f_{k+s-1}$, which is done by Proposition \ref{ssd12}.

\textbf{Step 2: deriving a structure theorem.} Our next step is to find a decomposition for any measurable set $E$ (or any measurable function) in the form $\bold{1}_{E}\approx f_{\str}+f_{\uni}$, where $f_{\uni}$, referred to as the \emph{uniform part} of $\bold{1}_{E}$, is a function whose localized Gowers norm is small, and $f_{\str}$,  referred to as the \emph{structured part} of $\bold{1}_{E}$, is some type of piecewise nilsequence (see Section \ref{s:5} for definitions). If such a decomposition is possible, then combining the estimate obtained in Step 1, we may reduce the proof of the main results to a multiple recurrence problem for nilsequences,\footnote{or, to a counting lemma, in the language of \cite{LMP19}.} i.e. show the positivity of (\ref{eeqq00}) with all the $f_{i}$ replaced by a positive nilsequence $f_{\str}$. The structure theorem needed in this paper is stated in Theorem \ref{46}.

\textbf{Step 3: obtaining a joint equidistribution theorem.} The key to the study of the multiple recurrence problem mentioned in the previous step is to understand the orbit closures of polynomial sequences on  products of nilmanifolds. This is achieved in Proposition \ref{4:orbitdesc2}. Roughly speaking, Proposition \ref{4:orbitdesc2} allows us to reduce the multiple recurrence problem to the study of the positivity of the integral of the self-products of $f_{\str}$ over some specific sub nilmanifold of the product nilmanifold. Combining all the ingredients from the three steps with a by now classical argument in \cite{GT14} allows us to deduce Theorems \ref{intro:main}  and \ref{main2s}.

 \

While this seems to be a routine framework in higher-order Fourier analysis,  two substantial new ideas are needed in order to carry of this strategy, which are also the central innovations of the paper. The first is that in order to obtain the desired control Proposition \ref{ssd12} in Step 1, instead of using the spherical Gowers norm as in \cite{LMP19,SunD}, we use the \emph{geometric Gowers constant} defined after Proposition \ref{ssd12g} instead. 
The idea of using the geometric Gowers constant to study the geometric Ramsey conjecture can be traced back to Parshall's thesis~\cite[Chapter~4]{Parshall17}.
While the geometric Gowers constant is less flexible in studying configurations on more restrictive sets (such as subsets of a sphere with positive relative density), it is good enough for our purposes. In fact, we prove in Proposition \ref{prop:unit-comparison} that the geometric Gowers constant can be controlled by a higher step localized Gowers norm, which is closely related to the classical  Gowers norm and allows us to easily obtain a structure theorem.

The second major innovation of the paper lies in finding (and proving) the correct statement of the structure theorem described in Step 2.  
Given the estimate from Proposition \ref{ssd12} in Step 1, a naive way to formula the structure theorem is to require the structure part $f_{\str}$ of the decomposition   to be a general piecewise nilsequence. However, just by knowing that a sequence comes from a nilmanifold does not guarantee the existence of the recurrence property, as it neither rules out Graham's counter example to Theorem \ref{intro:main}  for non-spherical configurations ~\cite{Graham94}, nor makes use of the necessary condition $\lambda\geq \lambda_{0}$ in Theorem \ref{intro:main} (see Examples \ref{epp} and \ref{epp2} for details). In fact, without further assumptions, one cannot expect a joint equidistribution theorem along the line of Proposition \ref{4:orbitdesc2} to hold. 
To overcome this difficulty, we invented a new concept for polynomial sequences called \emph{partial geometric irrationality along subspaces} (see Definition \ref{def:pvv}), which is not only strong enough so that the joint equidistribution theorem Proposition \ref{4:orbitdesc2} holds under this assumption, but also weak enough so that this requirement can be added to the structure theorem Theorem \ref{46} with the help of a factorization theorem for polynomial sequences Proposition \ref{1b:facf3r2bws4}. We refer the readers to Section \ref{s:62} for the motivation of this method.

\

In Section \ref{s:2} we describe the multiple ergodic average that counts congruent copies of a configuration in terms of its affine relations and the basis of the configuration. This parametrization expresses the configuration count as an integral over a space defined by quadratic constraints, equipped with its Leray measure (see Section \ref{meai}). The underlying properties of Leray measures are provided in Appendix \ref{S:A}, including the change of variable formula, the homogeneity property, the disintegration formula and a useful criteria for the validity of the disintegration formula for quadratic families, as well as some  computations 
on some basic examples.

Step 1 of the previously mentioned outline is carried out in Sections \ref{s:3} and \ref{s:bbb}. In Section \ref{s:3}, we first bound the average (\ref{eeqq00}) by the geometric Gowers constant combining the Cauchy--Schwarz inequality with a sophisticated change of variable argument in Proposition \ref{ssd12g}, then assuming that  the geometric Gowers constant can be bounded by the conventional Gowers norm (i.e. assuming Proposition \ref{prop:unit-comparison}), we complete the proof of the main estimate Proposition \ref{ssd12} of Step 1.

 Then Section \ref{s:bbb} is devoted to the proof of Proposition \ref{prop:unit-comparison}, which is one of the key innovation of the paper. The main difficulty lies in showing Proposition \ref{prop:unit-comparison} for the 2-step case, which involves with novel applications of the Cauchy--Schwarz inequality and sophisticated estimates involving Leray measures. Once this is achieved, we apply an induction argument to prove the general case.

In Section \ref{s:5}, we recall the background knowledge for polynomial sequences on nilmanifolds. We also provide statements of the main equidistribution theorems for polynomial nilsequences needed in this section. There proofs are given first in Appendix \ref{1a:s:pp9} for the case when the parameter space is a sphere,  and then in Appendix \ref{s:eos} for the case when the  parameter space is the set congruent copies of a simplex or products of such sets. 
In the meantime, we provide the needed irreducibility properties  in Appendix \ref{s:ggg}.
The outline of the proofs in these sections are similar to \cite{SunA}.

Step 2 of the previously mentioned outline is carried out in Sections \ref{s:6} and \ref{s:7}.
In Section \ref{s:6}, we define the key notion of irrationality for polynomial sequences (Definition \ref{def:pvv}). We first prove some useful criteria for polynomial factorizations in Section \ref{s:61}. Then we explain the motivation of the desired notion of irrationality in Section \ref{s:62}, and   provide a factorization theorem Proposition \ref{1b:facf3r2bws4} in Section \ref{s:63}.

In Section \ref{s:7} we combine this factorization theorem with  existing inverse theorems for Euclidean Gowers norms and an energy increment argument to deduce the structure theorem  Theorem \ref{46}.

Step 3 of the previously mentioned outline is carried out in Sections \ref{s:8} and \ref{s:9}.
Section \ref{s:8} proves the joint equidistribution result Proposition \ref{4:orbitdesc2} of Step 3. Its proof is rather involved but its idea is similar to \cite{SunD}. 
Finally, in Section \ref{s:9} we combine all the above mentioned ingredients together to complete the proof of Theorems \ref{intro:main}  and \ref{main2s} by following the argument in \cite{GT14}.

{\bf Future directions.} A natural 
direction is to establish an analogous result for spherical configurations in the integer lattice, with copies occurring at all sufficiently large scales subject to suitable congruence restrictions. Extending the present approach to this setting would require quantitative equidistribution estimates for polynomial nilsequences averaged over the integer points of the relevant Gram varieties, together with control of the associated local arithmetic factors. This introduces an additional layer of arithmetic complexity beyond the Euclidean argument. We plan to address these questions in future work.

{\bf Statement of AI uses and status of the manuscript.} 
Both authors have worked independently on related topics for many years. In July 2026, the authors discovered a potential new approach towards Theorem \ref{intro:main} and began working together on this project, which eventually leads to the composition of this manuscript. 
This manuscript was completed at the beginning December 2026.\footnote{Claim   backed up by the email communications of the authors.} We have completed the first round of proofreading and polishing of the manuscript, and  are now working on a second round. In order to be responsible to the readers and for the paper to better benefit the community of mathematics, our initial plan was to postpone the release of the manuscript until the final version is ready. 
However, recent developments on related topics by AI leave us no better choice but to post the manuscript in its current form.

This project is almost entirely done without using AI tools. AI tools were only used in the following aspects:
\begin{itemize}
    \item We used GPT-5.6 Luna (the free version) to double check solutions to some linear equation systems and some integrals with respect to Leray measures over quadratic polynomial families.
    \item We used GPT-6 Sol to write a preliminary version of the proof of Proposition \ref{prop:unit-comparison}. Previously, without using AI tools, the authors completed the proof  of Proposition \ref{prop:unit-comparison} for the case $s=2$ together with an outline of the induction scheme in $s$. The complete proof of Proposition \ref{prop:unit-comparison} could have been done by hand given enough time, however, in response to the release of the 700+ papers by OpenAI in October 2026, we decided to use AI to complete the details of the proof of Proposition \ref{prop:unit-comparison} in order to accelerate this project. After the mathematical part of this section was ready, we have  simplified and completely rewritten the proof of Proposition \ref{prop:unit-comparison} by hand.
\end{itemize}

{\bf Notations.} We use $\N,\N_{0},\Z,\Q,\R_{\geq 0},\R,\C$ to denote the set of natural numbers, non-negative numbers, integers, rational numbers, non-negative real numbers, real numbers, and complex numbers respectively. 

We write $A\gg_{C} B$ if there exists a constant $C'$ depending only on $C$ such that $\vert A\vert\geq C'\vert B\vert$. Write $O_{C}(A)$ to be constant whose absolute value is at most $C'\vert A\vert$ for some $C'$ depending only on $C$. Write $A\approx_{C}B$ if $A\gg_{C} B$  and $A\ll_{C} B$. 

Throughout the paper, we use $m^{d}$ (or $m$ when there is no confusion) to denote the Lebesgue measure of $\R^{d}$, and $m_{G/\Gamma}$ to denote the Haar measure for a nilmanifold $G/\Gamma$.

For $L>0$, we use $[L]$ to denote the continuous interval $[0,L]$.

We use $B_{d}(R)$ to denote the ball in $\R^{d}$ of radius $R$ centered at the origin.

For a Lebesgue measurable set $A\subseteq\R^{d}$ with finite measure and a Lebesgue measurable function $f\colon\R^{d}\to\C$, denote $\E_{n\in A}f(n):=\frac{\int_{A}f(n)\,dn}{m(A)}$. 

Let $(X,\mathcal{B},\mu)$ be a measure space and $A\in \mathcal{B}$ with $\mu(A)<\infty$. For any $\mu$-measurable function $f\colon X\to\C$, denote $\fint_{A}f\,d\mu:=\frac{\int_{A}f(n)f\,d\mu}{\mu(A)}$.

We write $\mathcal{C}^{n}f:=\overline{f}$ for odd numbers $n$ and $\mathcal{C}^{n}f:=f$ for even numbers $n$.

For $\e=(\e_{1},\dots,\e_{s})\in\{0,1\}^{s}$, we write $\vert\e\vert:=\e_{1}+\dots+\e_{s}$. For $n=(n_{1},\dots,n_{d})\in\R^{d}$ and $i=(i_{1},\dots,i_{d})\in\N_{0}^{d}$, denote $\vert i\vert:=i_{1}+\dots+i_{d}$ and $n^{i}:=n_{1}^{i_{1}}\dots n_{d}^{i_{d}}$.

If $G$ is a connected, simply connected Lie group, then we use  $\log G$ to denote its Lie algebra. Let $\exp\colon \log G\to G$ be the exponential map, and $\log\colon G\to \log G$ be the logarithm map. For $t\in\R$ and $g\in G$, denote $g^{t}:=\exp(t\log g)$.

\section{Quantitative formulation and configuration spaces}\label{s:2}

Let $X=(x_{0},\dots,x_{k+s-1})\in (\R^{d})^{k+s}$ be a finite configuration in $\R^{d}$, where $k:=\dim(X-X)$ is the \emph{dimension} of $X$ and $s:=\vert X\vert-k\geq 1$ is the \emph{order} of $X$. We say that $X$ is \emph{spherical} if $\vert x_{i}-v\vert=r$ for some $v\in\R^{d}$ and $r>0$ for all $0\leq i\leq k+s-1$. We call a configuration $Y=(y_{0},\dots,y_{k+s-1})\in(\R^{d})^{k+s}$  \emph{congruent} to $X$ if $y_{i}=U(x_{i})+z$ for some $U\in SO(d)$ and $z\in\R^{d}$ for all $0\leq i\leq k+s-1$. 

An \emph{affine basis} of a $k$-dimensional configuration $X$ is a set of $k$ vertices of $X$ in general position.



\subsection{The quantitative form of the main result}
Our goal in the rest of this paper is to prove the following.

\begin{thm}[Quantitative form]\label{main2s}
Let $X\subseteq (\R^{d})^{k+s}$ be 
a 
spherical configuration
and $d\gg_{k,s} 1$.
For any $0<\e\leq 1$, there exist $J:=J(X,\e)$ and $\e'':=\e''(X,\e)$ such that for any sequence $1=\lambda_{0}\geq \lambda_{1}\geq\dots\geq \lambda_{J}>0$ with $\lambda_{j}/\lambda_{j+1}\in\N$, $\lambda_{j+1}\leq \e''\lambda_{j}$,
      and $E\subseteq [0,1]^{d}$ with $\vert E\vert\geq \e$, there exists $1\leq j\leq J$ such that $E$ contains a congruent copy of $\lambda X$ for all $\lambda\in [\lambda_{j+1},\lambda_{j}]$.
\end{thm}


Theorem \ref{main2s} implies our main result via a short scaling argument, we provide the details for the sake of completeness. Assume that Theorem \ref{intro:main} does not hold. Then there is an infinite sequence of exceptional scales $\lambda'_j$ such that $\lambda'_{j+1}\leq \epsilon''\la_j/2$ and that $A$ does not contain a congruent copy of $\lambda_j' X$, for all $j\in\N$. Let $J=J(X,\epsilon/2)$ and choose a large cube $Q_N$ of side-length $N\gg \la_J$ such that $|A\cap Q_N|\geq \eps|Q_N|/2$. Let's translate and shrink the cube $Q_N$ to $[0,1]^d$ and denote by $E$ the image of the set $A\cap Q_N$ and image of the scales $\lambda_j'$ but $\la_j''$. Finally define the sequence $\la_1:=\la''_1$ and $\la_{j+1}:=\la_j/n_j$ with $n_j\in \N$ being the smallest natural number so that $\la_j/n_j<\la''_j$. Then $\la_{j+1}\geq \la''_j/2>\la''_{j+1}$ also holds for all $1\leq j\leq J$. Thus by Theorem \ref{main2s} the set $E$ must contain a congruent copy of $\la''_j X$ for some $j$ and hence $A$ contains a congruent copy of $\la'_j X$, contradicting our indirect assumption.\\

In the rest of this section we provide some basic properties for various algebraic structures that will be relevant in our arguments.    

\subsection{Criteria for sphericity and congruency}

 Let
 $X=\{x_{j}\in\R^{d}\colon j\in J\}\subseteq\R^{d}$  be a configuration in $\R^{d}$ with $J$ being a finite ordered index set. Throughout this paper we denote $V_{X}:=\sp_{\R}(X-X)$. 
 Let $I$ be a  subset of $J$. We say that $I$  is a \emph{generating set} of $X$ if the vectors $x_{i}-x_{i_{0}}, i\in I\backslash\{i_{0}\}$ is a basis of $V_{X}$ for some  $i_{0}\in I$. 
 The following lemma is straightforward and we omit its proof.
 \begin{lem}\label{4:lemgg}
 	$X=\{x_{j}\in\R^{d}\colon j\in J\}\subseteq\R^{d}$  be a configuration in $\R^{d}$ with $J$ being a finite ordered index set with $\vert J\vert\geq 2$. 
 	\begin{enumerate}[(i)]
 		\item A subset $I\subseteq J$ is a generating set of $X$  if and only if the vectors $x_{i}-x_{i_{0}}, i\in I\backslash\{i_{0}\}$ is a basis of $\sp_{\R}(X-X)$ for every $i_{0}\in I$. In particular, the cardinalities of generating sets of $X$ are the same.
 		\item For every $j,j'\in J$, there exists a generating set $I\subseteq J$ of $X$ containing $j$ and $j'$.
 	\end{enumerate}	
 \end{lem}

 If $I$ is a generating set of $X$, then it is clear that  there exist unique $b_{I,i,j}\in\R, i\in I, j\in J$ such that $\sum_{i\in I}b_{I,i,j}=1$ and $x_{j}=\sum_{i\in I}b_{I,i,j}x_{i}$ for all $j\in J$. 
 We remark that $b_{I,i,j}, i\in I, j\in J$ satisfy the following \emph{normalization property:}
 $$\text{$b_{I,i,j}=\d_{i,j}$ for all $i,j\in I$ and $\sum_{i\in I}b_{I,i,j}=1$ for all $j\in J$.}$$
 Let $L_{I,j}\colon(\R^{d})^{\vert I\vert}\to\R^{d}$ denote the linear transformation given by
 $$L_{I,j}(\x):=\sum_{i\in I} b_{I,i,j}x_{i},$$
 and let $\L_{I}\colon(\R^{d})^{\vert I\vert}\to(\R^{d})^{\vert J\vert}$ denote the linear transformation given by
 $$\L_{I}(\x):=(L_{I,j}(\x))_{j\in J}.$$
 We say that $L_{I,j}, j\in J$ (or simply $\L_{I}$) are the  \emph{generating maps} for $X$ with respect to $I$, and $b_{I,i,j}, i\in I, j\in J$ (or $b_{I,i}, i\in I$) are the  \emph{generating constants} for $X$ with respect to $I$.
  We remark that the normalization property of $b_{I,i,j}$ implies the following \emph{normalization property} for $L_{I,j}$:
 $$\text{$L_{I,j}((x_{i})_{i\in I})=x_{j}$ for all $j\in I$ and $L_{I,j}(x,\dots,x)=x$ for all $j\in I$.}$$

Next we provide a change of variable property for generating maps. Its proof is almost identical to Proposition 2.3 of \cite{SunD} and so we omit it.

\begin{prop}[Change of variable]\label{4:kk4k}
Let $d\in\N$, $X$ be a configuration in $\R^{d}$ with $J$ being a finite ordered index set, and $I,I'\subseteq J$ be two generating sets of $X$ with generating maps $\L_{I}\colon (\R^{d})^{\vert I\vert}\to (\R^{d})^{\vert J\vert}$ and $\L_{I'}\colon (\R^{d})^{\vert I'\vert}\to (\R^{d})^{\vert J\vert}$ respectively. Let $\pi_{I}\colon (\R^{d})^{\vert J\vert}\to (\R^{d})^{\vert I\vert}$ be the projection onto the coordinates with $I$-indices. 
  Then we have that 
$\L_{I}\circ\pi_{I}\circ\L_{I'}=\L_{I'}$. In particular, we have $\L_{I}((\R^{d})^{k+1})=\L_{I'}((\R^{d})^{k+1})$.
\end{prop}

For example, if $X=\{x_{0},\dots,x_{3}\}=\{(0,0),(0,1),(1,0),(1,1)\}$. Then $I=\{0,1,2\}$ and $I'=\{1,2,3\}$ are generating sets of $X$ with
$$\L_{I}(x_{0},x_{1},x_{2})=(L_{I,0},L_{I,1},L_{I,2},L_{I,3})(x_{0},x_{1},x_{2})=(x_{0},x_{1},x_{2},x_{1}+x_{2}-x_{3})$$
and  
$$\L_{I'}(x_{1},x_{2},x_{3})=(L_{I',0},L_{I',1},L_{I',2},L_{I',3})(x_{1},x_{2},x_{3})=(x_{1}+x_{2}-x_{3},x_{1},x_{2},x_{3}).$$
Then
$$\L_{I}\circ\pi_{I}\circ\L_{I'}(x_{1},x_{2},x_{3})=\L_{I}(x_{1}+x_{2}-x_{3},x_{1},x_{2})=(x_{1}+x_{2}-x_{3},x_{1},x_{2},x_{3})=\L_{I'}(x_{1},x_{2},x_{3})$$
and 
$$\L_{I}((\R^{d})^{3})=\L_{I'}((\R^{d})^{3})=\{(x_{0},x_{1},x_{2},x_{3})\in\R^{4d}\colon x_{0}+x_{3}=x_{1}+x_{2}\}.$$

The following is a convenient criterion for quadratic spherical  sets. We omit its proof since it is almost identical to Lemma 2.5 of \cite{SunD}. 

\begin{lem}\label{4:lmp}
A configuration	$X=\{x_{j}\colon j\in J\}$ in $\R^{d}$ is spherical if and only if for any $c_{j}\in\R, j\in J$, if $\sum_{j\in J}c_{j}=0,$ $\sum_{j\in J}c_{j}x_{j}=\bold{0}$, then $\sum_{j\in J}c_{j}\vert x_{j}\vert^{2}=0$.	
\end{lem}

As a  corollary of Lemma \ref{4:lmp}, we have the following generalization of  Lemma 5 of \cite{LMP19}:
\begin{coro}\label{4:lmp2}
	Let $X=\{x_{j}\colon j\in J\}$ be a spherical configuration in $\R^{d}$. Let $I$ be a generating set of $X$ with $L_{I,j},j\in J$ be its generating maps. If $\vert y_{i}-z\vert=r$ for some $z, y_{i}\in\R^{d}$ and $r>0$ for all $i\in I$, then $\vert L_{I,j}((y_{i})_{i\in I})-z\vert=r$ for all $j\in J$.
	
	In particular, if  $\vert x_{i}-z\vert=r$ for some $z\in\R^{d}$ and $r>0$ for all $i\in I$, then $\vert x_{j}-z\vert=r$ for all $j\in J$.
\end{coro}
\begin{proof}
	For convenience denote $y_{j}:=L_{I,j}((y_{i})_{i\in I})$ for all $j\in J\backslash I$. Recall that we also have $L_{I,j}((y_{i})_{i\in I})=y_{j}$ for all $j\in I$. 
		Let $b_{I,i,j}, i\in I, j\in J$ be the generating constants for $X$ with respect to $I$. Then for all $j\in J\backslash I$, $\sum_{i\in I}b_{I,i,j}-1=0$ and $\sum_{i\in I}b_{I,i,j}y_{i}-y_{j}=0$. 
	Since $X$ is spherical, 
	it follows from Lemma \ref{4:lmp} that $\sum_{i\in I}b_{I,i,j}\vert y_{i}\vert^{2}-\vert y_{j}\vert^{2}=0$. Thus
	\begin{equation}\nonumber
	\begin{split}
	&\quad 
	r^{2}-\vert y_{j} -z\vert^{2}=\sum_{i\in I}b_{I,i,j}(\vert y_{i} -z\vert^{2}-r^{2})-(\vert y_{j} -z\vert^{2}-r^{2})
	\\&=(\sum_{i\in I}b_{I,i,j}-1)(\vert z\vert^{2}-r^{2})-2(\sum_{i\in I}b_{I,i,j}y_{i}-y_{j})\cdot z+(\sum_{i\in I}b_{I,i,j}\vert y_{i}\vert^{2}-\vert y_{j}\vert^{2})=0.
	\end{split}
	\end{equation}

	The ``in particular" part follows from the previous part and the fact that $x_{j}=L_{I,j}((x_{i})_{i\in I})$ for all $j\in J$.
\end{proof}	

\begin{defn}[Almost congruency]\label{acc}
			Let 
			$X=\{x_{j}\colon j\in J\}$ and $Y=\{y_{j}\colon j\in J\}$ be two configurations in $\R^{d}$.
	Let $I\subseteq J$ be a generating set of $X$ with generating constants $b_{I,i,j}, i\in I, j\in J$.
	We say that $Y$ is \emph{almost congruent} to $X$ with respect to $I$ if 
\begin{equation}\label{xxyy}
    \text{ $\vert x_{i}-x_{i'}\vert^{2}=\vert y_{i}-y_{i'}\vert^{2}$ for any $i,i'\in I$, and
		 $y_{j}=\sum_{i\in I}b_{I,i,j}y_{i}$ for any $i\in J\backslash I$.\footnote{We also have $y_{j}=\sum_{i\in I}b_{I,i,j}y_{i}$ for $i\in I$ for free, since $b_{I,i,j}=\d_{i,j}$ for all $i,j\in I$.}}
\end{equation}
\end{defn}

\begin{prop}\label{4:cdd2}
	Let   $X=\{x_{j}\colon j\in J\}$  be a spherical configuration, and $I\subseteq J$ be a generating set $I$ of $X$.
	Let $Y=\{y_{j}\colon j\in J\}$ be a configuration which is almost congruent to $X$ with respect to $I$. 
	  Then $Y$ is spherical and is congruent to $X$. 
\end{prop}	
\begin{proof}
	Let $X'=\{x_{j}\colon j\in I\}$ and $Y'=\{y_{j}\colon j\in I\}$.
	By linearity, to show that $Y$ is congruent to $X$, it suffices to show that $X'$ is congruent to $Y'$. For convenience assume without loss of generality that $I=\{0,\dots,k\}$ for some $k\in\N_{+},$ that $i_{0}=0$ and that $x_{0}=y_{0}=\bold{0}$. 
	 Let $U=\sp_{\R}\{x_{1},\dots,x_{k}\}$ and  $V=\sp_{\R}\{y_{1},\dots,y_{k}\}$. Then $x_{1},\dots,x_{k}$ are linearly independent and $x_{i}\mapsto y_{i}, 1\leq i\leq k$ induces a linear transformation $\phi\colon U\to V$. 	Since $Y$ is almost congruent to $X$, we have  that
	$\vert y_{i}-y_{j}\vert=\vert x_{i}-x_{j}\vert$ for all $1\leq i, j\leq k$ and that $\vert y_{i}\vert=\vert x_{i}\vert$ for all $1\leq i\leq k$ (since $x_{0}=y_{0}=\bold{0}$). From this it is not hard to see that 	$$\vert a_{1}x_{1}+\dots+a_{k}x_{k}\vert=\vert a_{1}y_{1}+\dots+a_{k}y_{k}\vert$$
	for all $a_{1},\dots,a_{k}\in \R$. In other words, $\phi$ is a bijection and maps an orthonormal basis of $U$ to an orthonormal basis of $V$. It is then clear that there exists $\Phi\in SO(d)$ such that $\Phi\vert_{U}=\phi$. So $X'$ is congruent to $Y'$.

Since $Y'$ is a simplex, it is spherical. So by Corollary \ref{4:lmp2}, $Y$ is spherical.
\end{proof}

\subsection{Parametrization}\label{s:ppp}

Let $X=(x_{0},\dots,x_{k+s-1})\in (\R^{d})^{k+s}$ be a spherical configuration. 
Let $I$ be a generating set of $X$ with generating maps $L_{I,j}$  and  generating constants $b_{I,i,j}$. Let
$\mathcal{S}_{X}$ denote the set of $(y_{0},\dots,y_{k+s-1})\in (\R^{d})^{k+s}$ which is almost congruent to $X$ with respect to $I$. By Proposition \ref{4:cdd2}, such a configuration is congruent to $X$, and thus is almost congruent to $X$ with respect to any generating set of $X$. So the set $\mathcal{S}_{X}$ is independent of the choice of $I$.
Note that the restrictions in (\ref{xxyy}) can be viewed as a polynomial family $\mathcal{F}$ in the variables $(y_{0},\dots,y_{k+s-1})$, which is regular. So we may endow  $\mathcal{S}_{X}$ with a Leray measure $\omega_{X}$ associated to $\mathcal{F}$.
Our strategy to prove Theorem \ref{main2s} is to show the positivity of
\begin{equation}\label{meai}
\fint_{\mathcal{S}_{\lambda X}\cap [0,1]^{d(k+s)}} \bold{1}_{E}(y_{0})\dots \bold{1}_{E}(y_{k+s-1})\,d\omega_{\lambda X}(y_{0},\dots,y_{k+s-1}).
\end{equation}

Fix $i_{0}\in I$. Let $\Delta_{I,i_{0}}(X)$ denote the simplex $(x_{i}-x_{i_{0}})_{i\in I}\in (\R^{d})^{\vert I\vert}$ and let
$\mathcal{S}_{\Delta_{I,i_{0}}(X)}$ denote the set of $(z_{i})_{i\in I\backslash\{i_{0}\}}\in (\R^{d})^{\vert I\vert-1}$ such that $(z_{i_{0}},(z_{i}+z_{i_{0}})_{i\in I\backslash\{i_{0}\}})$ is congruent to $\Delta_{I,i_{0}}(X)$  for all/some $z_{i_{0}}\in\R^{d}$. 
Clearly $\mathcal{S}_{\Delta_{I,i_{0}}(X)}$ can be viewed as the set of zeros of the polynomial family $\mathcal{F}_{\Delta_{I,i_{0}}(X)}:=\{|z_{i}|^{2}-|x_{i}-x_{i_{0}}|^{2}, z_{i}\cdot z_{i'}-(x_{i}-x_{i_{0}})\cdot (x_{i'}-x_{i_{0}})\colon i,i'\in I\backslash\{i_{0}\}, i'\neq i\}$, 
which can be endowed with a Leray measure $\omega_{\Delta_{I,i_{0}}(X)}$. 

   Let $A_{I,i_{0}}\colon (\R^{d})^{\vert I\vert}\to (\R^{d})^{\vert I\vert}$ be the bijective linear map given by
 $$A_{I,i_{0}}(z_{i_{0}},(z_{i})_{i\in I\backslash\{i_{0}\}}):=(z_{i_{0}},(z_{i}+z_{i_{0}})_{i\in I\backslash\{i_{0}\}}).$$
 For convenience denote $\bold{z}'=(z_{i})_{i\in I\backslash\{i_{0}\}}$.
Define
\begin{equation}\nonumber
\begin{split}
&\quad L'_{I,i_{0},j}(z_{i_{0}},\bold{z}'):=z_{i_{0}}+\sum_{i\in I\backslash\{i_{0}\}}b_{I,i_{0},j}z_{i}
=b_{I,i_{0},j}z_{i_{0}}+\sum_{i\in I\backslash\{i_{0}\}}b_{I,i,j}(z_{i_{0}}+z_{i})=L_{I,j}\circ A_{I,i_{0}}(z_{i_{0}},\bold{z}')
\end{split}
\end{equation}
for all $j\in J$ (in particular, $L'_{I,i_{0},i_{0}}(z_{i_{0}},\bold{z}'):=z_{i_{0}}$, $L'_{I,i_{0},i}(z_{i_{0}},\bold{z}'):=z_{i_{0}}+z_{i}$ for all $i\in I\backslash\{i_{0}\}$).
It follows from Proposition \ref{4:cdd2} that 
\begin{equation}\label{sexp}
  \begin{split}
  &\quad \mathcal{S}_{X}:=\{(L'_{I,i_{0},0}(z_{i_{0}},\bold{z}'),\dots,L'_{I,i_{0},k+s-1}(z_{i_{0}},\bold{z}'))\colon z_{i_{0}}\in \R^{d}, \bold{z}'\in \mathcal{S}_{\Delta_{I,i_{0}}(X)}\}
  \\&=\L_{I}\circ A_{I,i_{0}}(\R^{d}\times \mathcal{S}_{\Delta_{I,i_{0}}(X)})
      \end{split}
\end{equation} 
and therefore  by Proposition \ref{eq:ambient-change} 
and (\ref{7.18}),  
\begin{equation}\label{ecov1}
  \begin{split}
   &\quad C_{X,I}\lambda^{-k(d-(k+1))}\int_{\mathcal{S}_{\lambda X}}F\,d\omega_{\lambda X}
   \\&=\lambda^{-k(d-(k+1))}\int_{\R}\int_{\mathcal{S}_{\Delta_{I,i_{0}}(\lambda X)}}F(L'_{I,i_{0},0}(z_{i_{0}},\bold{z}'),\dots,L'_{I,i_{0},k+s-1}(z_{i_{0}},\bold{z}'))\,d\omega_{\Delta_{I,i_{0}}(\lambda X)}(\bold{z}')\,dz_{i_{0}}
   \\&=\int_{\R}\int_{\mathcal{S}_{\Delta_{I,i_{0}}(X)}}F(L'_{I,i_{0},0}(z_{i_{0}},\lambda\bold{z}'),\dots,L'_{I,i_{0},k+s-1}(z_{i_{0}},\lambda\bold{z}'))\,d\omega_{\Delta_{I,i_{0}}(X)}(\bold{z}')\,dz_{i_{0}}
    \end{split}
\end{equation}
for all bounded and compactly supported $\omega_{\lambda X}$-measurable function $F$ for some $C_{X,I}>0$ depending only on $X$ and $I$.  
Restricting to the unit box on both sides, we have that
\begin{equation}\label{ecov30}
\begin{split}
   &\quad C_{X,I}\lambda^{-k(d-(k+1))} \int_{\mathcal{S}_{\lambda X}\cap [0,1]^{d(k+s)}}F\,d\omega_{\lambda X}
   \\&=\lambda^{-k(d-(k+1))} \E_{z_{i_{0}}\in [0,1]^{d}}\int_{\mathcal{S}_{\Delta_{I,i_{0}}(\lambda X)}}F(L'_{I,i_{0},0}(z_{i_{0}},\bold{z}'),\dots,L'_{I,i_{0},k+s-1}(z_{i_{0}}, \bold{z}'))\,d\omega_{\Delta_{I,i_{0}}(\lambda X)}(\bold{z}')+O_{X}(\lambda)
   \\&=\E_{z_{i_{0}}\in [0,1]^{d}}\int_{\mathcal{S}_{\Delta_{I,i_{0}}(X)}}F(L'_{I,i_{0},0}(z_{i_{0}},\lambda \bold{z}'),\dots,L'_{I,i_{0},k+s-1}(z_{i_{0}},\lambda \bold{z}'))\,d\omega_{\Delta_{I,i_{0}}(X)}(\bold{z}')+O_{X}(\lambda)
   \end{split}
\end{equation}
for all $F$ bounded by 1. In particular, setting $F=1$, we have
\begin{equation}\label{ecov31}
\begin{split}
   C_{X,I}\lambda^{-k(d-(k+1))} \omega_{\lambda X}(\mathcal{S}_{\lambda X}\cap [0,1]^{d(k+s)})
   =\omega_{\Delta_{I,i_{0}}(X)}(\mathcal{S}_{\Delta_{I,i_{0}}(X)})+O_{X}(\lambda).
   \end{split}
\end{equation}
Dividing (\ref{ecov30}) by (\ref{ecov31}) gives that 
\begin{equation}\label{ecov3}
\begin{split}
   &\quad \fint_{\mathcal{S}_{\lambda X}\cap [0,1]^{d(k+s)}}F\,d\omega_{\lambda X}
   \\&=\E_{z_{i_{0}}\in [0,1]^{d}}\fint_{\mathcal{S}_{\Delta_{I,i_{0}}(X)}}F(L'_{I,i_{0},0}(z_{i_{0}},\lambda \bold{z}'),\dots,L'_{I,i_{0},k+s-1}(z_{i_{0}},\lambda \bold{z}'))\,d\omega_{\Delta_{I,i_{0}}(X)}(\bold{z}')+O_{X}(\lambda).
   \end{split}
\end{equation}

For example, if $X=\{x_{0},\dots,x_{3}\}=\{(0,0),(0,1),(1,0),(1,1)\}$, then $I=\{0,1,2\}$ is a generating set of $X$ with 
$$\L_{I}(x_{0},x_{1},x_{2})=(L_{I,0},L_{I,1},L_{I,2},L_{I,3})(x_{0},x_{1},x_{2})=(x_{0},x_{1},x_{2},x_{1}+x_{2}-x_{3}).$$
 In this case $\mathcal{S}_{\Delta_{I,0}(X)}$ is the set of $(z_{1},z_{2})$ with $(0,z_{1},z_{2})$ being congruent to $\{(0,0),(0,1),(1,0)\}$. So
 \begin{equation}\nonumber
\begin{split}
   &\quad \fint_{\mathcal{S}_{\lambda X}\cap [0,1]^{4d}}F\,d\omega_{\lambda X}
   \\&=\E_{z_{0}\in [0,1]^{d}}\fint_{\mathcal{S}_{\Delta_{I,0}}(X)}F(z_{0},z_{0}+\lambda z_{1},z_{0}+\lambda z_{2},z_{0}+\lambda(z_{1}+z_{2}))\,d\omega_{\Delta_{I,0}(X)}(z_{1},z_{2})+O_{X}(\lambda).
   \end{split}
\end{equation}

We remark that in contrast to (\ref{ecov1}), the following is another change of variable formula which also rescales the $z_{i_{0}}$ factor:
 \begin{equation}\label{ecov2}
  \begin{split}
    \lambda^{-(k+1)(d-k)}\int_{\mathcal{S}_{\lambda X}\cap [\lambda']^{d}}F\,d\omega_{\lambda X}
   =\int_{\mathcal{S}_{X}\cap [\lambda^{-1}\lambda']^{d}}F(\lambda\cdot)\,d\omega_{X}.
    \end{split}
\end{equation}

Next we need to study a variation of $\mathcal{S}_{X}$. Let $\mathcal{S}_{X\times_{i_{0}} X}$ denote the set of 
$$(z,z_{0},\dots,\hat{z}_{i_{0}},\dots,z_{k+s-1},w_{0},\dots,\hat{w}_{i_{0}},\dots,w_{k+s-1})\in (\R^{d})^{2k+2s-1}$$ such that
$(z_{0},\dots,z_{k+s-1}),(w_{0},\dots,w_{k+s-1})\in \mathcal{S}_{X}$ if we write $z_{i_{0}}=w_{i_{0}}=z$. 
It follows from Proposition \ref{4:cdd2} that 
\begin{equation}\nonumber
  \begin{split}
 &  \mathcal{S}_{X\times_{i_{0}} X}:=\{(z_{i_{0}},L'_{I,i_{0},0}(z_{i_{0}},\bold{z}'),\dots,\hat{L'}_{I,i_{0},i_{0}}(z_{i_{0}},\bold{z}'),\dots,L'_{I,i_{0},k+s-1}(z_{i_{0}},\bold{z}'),
 \\& L'_{I,i_{0},0}(z_{i_{0}},\bold{w}'),\dots,\hat{L'}_{I,i_{0},i_{0}}(z_{i_{0}},\bold{w}'),\dots,L'_{I,i_{0},k+s-1}(z_{i_{0}},\bold{w}'))\colon z_{i_{0}}\in \R^{d}, \bold{z}',\bold{w}'\in \mathcal{S}_{\Delta_{I,i_{0}}(X)}\}
    \end{split}
\end{equation}
and therefore by  Proposition \ref{eq:ambient-change}
and (\ref{7.18}),
\begin{equation}\nonumber
  \begin{split}
   &\quad C_{X,I,0}\lambda^{-2k(d-(k+1))}\int_{\mathcal{S}_{\lambda X\times_{i_{0}}\lambda X}}F\,d\omega_{\lambda X\times_{i_{0}}\lambda X}
   \\&=\lambda^{-2k(d-(k+1))}\int_{\R}\int_{\mathcal{S}_{\Delta_{I,i_{0}}(\lambda X)}}\int_{\mathcal{S}_{\Delta_{I,i_{0}}(\lambda X)}}F(z_{i_{0}},L'_{I,i_{0},0}(z_{i_{0}},\bold{z}'),\dots,\hat{L'}_{I,i_{0},i_{0}}(z_{i_{0}},\bold{z}'),\dots,L'_{I,i_{0},k+s-1}(z_{i_{0}},\bold{z}'),
 \\&\qquad L'_{I,i_{0},0}(z_{i_{0}},\bold{w}'),\dots,\hat{L'}_{I,i_{0},i_{0}}(z_{i_{0}},\bold{w}'),\dots,L'_{I,i_{0},k+s-1}(z_{i_{0}},\bold{w}'))\,d\omega_{\Delta_{I,i_{0}}(\lambda X)}(\bold{z'})\,d\omega_{\Delta_{I,i_{0}}(\lambda X)}(\bold{w'})\,dz_{i_{0}}
   \\&=\int_{\R}\int_{\mathcal{S}_{\Delta_{I,i_{0}}(X)}}\int_{\mathcal{S}_{\Delta_{I,i_{0}}(X)}}F(z_{i_{0}},L'_{I,i_{0},0}(z_{i_{0}},\lambda\bold{z}'),\dots,\hat{L'}_{I,i_{0},i_{0}}(z_{i_{0}},\lambda\bold{z}'),\dots,L'_{I,i_{0},k+s-1}(z_{i_{0}},\lambda\bold{z}'),
 \\&\qquad L'_{I,i_{0},0}(z_{i_{0}},\lambda\bold{w}'),\dots,\hat{L'}_{I,i_{0},i_{0}}(z_{i_{0}},\lambda\bold{w}'),\dots,L'_{I,i_{0},k+s-1}(z_{i_{0}},\lambda\bold{w}'))\,d\omega_{\Delta_{I,i_{0}}(X)}(\bold{z'})\,d\omega_{\Delta_{I,i_{0}}(X)}(\bold{w'})\,dz_{i_{0}}
    \end{split}
\end{equation}
for all bounded and compactly supported $\omega_{\lambda X\times_{i_{0}} \lambda X}$-measurable function $F$ for some $C_{X,I,0}>0$ depending only on $X$ and $I$, where $\omega_{\lambda X\times_{i_{0}} \lambda X}$ is the Leray measure of the polynomial family $\{f(z_{i_{0}},\bold{z}'),f(z_{i_{0}},\w')\colon f\in \mathcal{F}_{\Delta_{I,i_{0}}}(X)\}$ (which is  regular). 
Similar to the previous argument, we have that 
\begin{equation}\label{ecov4}
\begin{split}
   &\quad \fint_{\mathcal{S}_{\lambda X\times_{i_{0}}\lambda X}\cap [0,1]^{2d(k+s)-1}}F\,d\omega_{\lambda X\times_{i_{0}}\lambda X}
     \\&=\E_{z_{i_{0}}\in [0,1]^{d}}\fint_{\mathcal{S}_{\Delta_{I,i_{0}}(X)}}\fint_{\mathcal{S}_{\Delta_{I,i_{0}}(X)}}F(z_{i_{0}},L'_{I,i_{0},0}(z_{i_{0}},\lambda\bold{z}'),\dots,\hat{L'}_{I,i_{0},i_{0}}(z_{i_{0}},\lambda\bold{z}'),\dots,L'_{I,i_{0},k+s-1}(z_{i_{0}},\lambda\bold{z}'),
 \\&\qquad L'_{I,i_{0},0}(z_{i_{0}},\lambda\bold{w}'),\dots,\hat{L'}_{I,i_{0},i_{0}}(z_{i_{0}},\lambda\bold{w}'),\dots,L'_{I,i_{0},k+s-1}(z_{i_{0}},\lambda\bold{w}'))\,d\omega_{\Delta_{I,i_{0}}(X)}(\bold{z'})\,d\omega_{\Delta_{I,i_{0}}(X)}(\bold{w'})+O_{X}(\lambda)
   \end{split}
\end{equation}
for all $F$ bounded by 1.

We end this section with a consequence of (\ref{sexp}), which is in analogous to Corollary 3.5 of \cite{SunD}.

\begin{coro}\label{4:3.5}
   Let $I$ and $I'$ be two generating sets for a spherical configuration $X$ and let $i_{0}\in I, i'_{0}\in I'$. Then we have that 
   $$(\pi_{I}\circ \L_{I'})^{-1}(A_{I,i_{0}}(\R^{d}\times \mathcal{S}_{\Delta_{I,i_{0}}(X)}))=A_{I',i'_{0}}(\R^{d}\times \mathcal{S}_{\Delta_{I',i'_{0}}(X)}).$$
\end{coro}
\begin{proof}
By (\ref{sexp}), we have that
\begin{equation}\label{sexp2}
  \begin{split}
  \L_{I}\circ A_{I,i_{0}}(\R^{d}\times \mathcal{S}_{\Delta_{I,i_{0}}(X)})=\mathcal{S}_{X}=\L_{I'}\circ A_{I',i'_{0}}(\R^{d}\times \mathcal{S}_{\Delta_{I',i'_{0}}(X)}).
      \end{split}
\end{equation}

    Since $b_{I,i,j}=\delta_{i,j}$ for $i,j\in I$, we have that $\pi_{I}\circ L_{I}$ is the identity map. Similarly, $\pi_{I'}\circ L_{I'}$ is the identity map. For all $x\in (\R^{d})^{k+1}$ with $\pi_{I}\circ \L_{I'}(x)\in A_{I,i_{0}}(\R^{d}\times \mathcal{S}_{\Delta_{I,i_{0}}(X)})$, we may write $\pi_{I}\circ \L_{I'}(x)=A_{I,i_{0}}(y)$ for some $y\in \R^{d}\times \mathcal{S}_{\Delta_{I,i_{0}}(X)}$. By Proposition \ref{4:kk4k} and (\ref{sexp2}),
    \begin{equation}\nonumber
  \begin{split}
    x=\pi_{I'}\circ \L_{I'}(x)=\pi_{I'}\circ (\L_{I}\circ \pi_{I}\circ \L_{I'})(x)
  =\pi_{I'}\circ \L_{I}\circ A_{I,i_{0}}(y)=\pi_{I'}\circ \L_{I'}\circ A_{I',i'_{0}}(y')=A_{I',i'_{0}}(y') 
      \end{split}
\end{equation}
    for some $y'\in \R^{d}\times \mathcal{S}_{\Delta_{I',i'_{0}}(X)}$.
     
   Conversely, for $x\in A_{I',i'_{0}}(\R^{d}\times \mathcal{S}_{\Delta_{I',i'_{0}}(X)})$, we may write $x=A_{I',i'_{0}}(y')$ for some $y'\in \R^{d}\times \mathcal{S}_{\Delta_{I',i'_{0}}(X)}$. By Proposition \ref{4:kk4k} and (\ref{sexp2}),
     \begin{equation}\nonumber
  \begin{split}
  &\quad  \pi_{I}\circ\L_{I'}(x)=\pi_{I}\circ\L_{I'}\circ A_{I',i'_{0}}(y')
  =\pi_{I}\circ\L_{I}\circ A_{I,i_{0}}(y)=A_{I,i_{0}}(y)
      \end{split}
\end{equation}
for some $y\in \R^{d}\times \mathcal{S}_{\Delta_{I,i_{0}}(X)}$.
We are done.
\end{proof}

\section{Controlling the configuration count via local Gowers norms}\label{s:3} 
In this section we introduce local Gowers norms adapted to Euclidean spaces, as well as weighted local averages over geometric rectangles that are closely related to the geometric uniformity norms developed in the finite field setting~\cite{Parshall17,SunA}. We refer to these weighted averages as \emph{geometric Gowers constants}. We summarize the main steps to achieve control of the configuration count via local Gowers norms and prove the first step which is the control by geometric Gowers constant. In Section 4 we provide their subsequent majorization via standard local higher-order Gowers norms.

\subsection{Localized Gowers norms}

To prove Theorem \ref{main2s}, it suffices to show the positively of the following average:
\begin{equation}\label{goaleq}
    \lambda^{-k(d-(k+1))}\int_{\mathcal{S}_{\lambda X}\cap [0,1]^{d(k+s)}} \bold{1}_{E}(y_{0})\dots \bold{1}_{E}(y_{k+s-1})\,d\omega_{\lambda X}(y_{0},\dots,y_{k+s-1}).
\end{equation}
The first step is to bound the above average by  the Gowers norm of $\bold{1}_{E}$.

 Let $s\in\N$.
For any bounded and compactly supported Lebesgue measurable function $f\colon \R^{d}\to\C$, the \emph{$s$-th Gowers norm} of $f$ is defined to be
$$\Vert f\Vert_{U^{s}(\R^{d})}^{2^{s}}:=
\int_{\R^{(s+1)d}}\prod_{\e=(\e_{1},\dots,\e_{s})\in\{0,1\}^{s}}\mathcal{C}^{\vert\e\vert}f(x+\e_{1}h_{1}+\dots+\e_{s}h_{s})\,d(x,h_{1},\dots,h_{s}).$$ 

Let   $B$ be a compact subset of $\R^{d}$. For any bounded Lebesgue measurable function $f\colon \R^{d}\to\C$, define  
$$\Vert f\Vert_{U^{s}(B)}:=\frac{\Vert f\cdot \bold{1}_{B}\Vert_{U^{s}(\R^{d})}}{\Vert \bold{1}_{B}\Vert_{U^{s}(\R^{d})}}.$$
 For any Lebesgue measurable function $f\colon [0,1]^{d}\to\C$,
we define the \emph{$s$-th $\lambda$-local Gowers norm} of $f$ to be 
$$\Vert f\Vert_{U^{s}_{\loc}(\lambda)}^{2^{s}}:=\E_{x\in [0,1]^{d}}\Vert f(x+\cdot)\Vert_{U^{s}([\lambda]^{d})}^{2^{s}},$$
where we set $f(x)=0$ if $x\notin [0,1]^{d}$.

It is not hard to see that the Gower-Cauchy-Schwartz inequality applies to the norm $\Vert \cdot\Vert_{U^{s}(\R^{d})}$. Therefore, $\Vert \cdot\Vert_{U^{s}(\R^{d})}$ and thus $\Vert \cdot\Vert_{U^{s}_{\loc}(\lambda)}$ is a norm.

Note that 
$\Vert f\Vert_{U^{s}(\R^{d})}^{2^{s}}=\lambda^{-(s+1)d}\Vert f(\lambda\cdot)\Vert_{U^{s}(\R^{d})}^{2^{s}}$ for any $\lambda>0$ and compactly supported $f\colon\R^{d}\to\C$. So for any function $f\colon\R^{d}\to\C$, we have the rescaling property
\begin{equation}\label{homo}
\Vert f(\lambda\cdot)\Vert_{U^{s}([\lambda^{-1}L]^{d})}=\frac{\Vert f(\lambda\cdot)\cdot \bold{1}_{[\lambda^{-1}L]^{d}}\Vert_{U^{s}(\R^{d})}}{\Vert \bold{1}_{[\lambda^{-1}L]^{d}}\Vert_{U^{s}(\R^{d})}}=\frac{\Vert f\cdot \bold{1}_{[L]^{d}}\Vert_{U^{s}(\R^{d})}}{\Vert \bold{1}_{[L]^{d}}\Vert_{U^{s}(\R^{d})}}=\Vert f\Vert_{U^{s}([L]^{d})}.
\end{equation}
  So we may also write
$$\Vert f\Vert_{U^{s}_{\loc}(\lambda)}^{2^{s}}=\E_{x\in [0,1]^{d}}\Vert f(x+\lambda\cdot)\Vert_{U^{s}([0,1]^{d})}^{2^{s}}.$$
 
For $\lambda^{-1}\in\N$, $\mathcal{G}_{\lambda}$ be the partition of $[0,1]^{d}$ into boxes of size $\lambda$, and $\Lambda_{\lambda}$ be the lower-left vertices of these boxes.
For any Lebesgue measurable function $f\colon [0,1]^{d}\to\C$,
we define the \emph{unshifted $s$-th $\lambda$-local Gowers norm} of $f$ to be 
$$\Vert f\Vert_{U^{s}_{\loc,0}(\lambda)}^{2^{s}}:=\E_{x\in \Lambda_{\lambda}}\Vert f(x+\cdot)\Vert_{U^{s}([\lambda]^{d})}^{2^{s}}=\E_{x\in \Lambda_{\lambda}}\Vert f(x+\lambda\cdot)\Vert_{U^{s}([0,1]^{d})}^{2^{s}}.$$

 It is not hard to see that 
 \begin{equation}\label{lleeq}
 \Vert f\Vert_{U^{s}_{\loc}(\lambda)}\leq \Vert f\Vert_{U^{s}_{\loc,0}(\lambda')}+(\lambda'/\lambda)^{O_{d,s}(1)}.
 \end{equation}

 The main Gowers norm estimate we need in this paper is the following, that will be shown by combining Propositions \ref{ssd12g} and  \ref{fwpndff} below. We have:

\begin{prop}\label{ssd12}
   Let $X$ be a spherical configuration in $\R^{d}$ of dimension $k$ and order $s$, and $\e>0$. Let $\lambda_{1}^{-1}\in\N$. There exist  $s'=s'(s)\in\N$ and $c=c(d,k,s)>0$
    such that for any Lebesgue measurable $f_{0},\dots,f_{k+s-1}\colon [0,1]^{d}\to\C$ bounded by 1, any $\e^{-1}\lambda_{1}<\lambda<\e$ and any $0\leq i\leq k+s-1$, we have that 
    \begin{equation}\nonumber
    \Bigl\vert\fint_{\mathcal{S}_{\lambda X}\cap [0,1]^{d(k+s)}} f_{0}(y_{0})\dots f_{k+s-1}(y_{k+s-1})\,d\omega_{\lambda X,d}(y_{0},\dots,y_{k+s-1})\Bigr\vert\ll_{X,d} \Vert f_{i}\Vert_{U^{s'}_{\loc,0}(\lambda_{1})}^{c}+\e^{c}.
    \end{equation}
\end{prop}

 \begin{rem}
      In \cite{LMP19} and the series \cite{SunA,SunB,SunC,SunD}, a more restrictive multiple ergodic average  was studied in the finite field setting, where the average is taken over the  intersection of $\mathcal{S}_{\lambda X}$ with a prescribed sphere $S$.  Such averages can be bounded by the so called \emph{spherical Gowers norms}. The advantage of that method is that it implies a stronger combinatorics result. For example, it can be used to show that  any subset $E\subseteq S$ with ``relative positive density" (instead of positive density with respect to the whole space) contains a congruent copy of any spherical set $X$ in the finite field setting. The disadvantage of that method is that obtaining a structure theorem for the  spherical Gowers norm is much more involved than proving a  structure theorem  for the standard localized Gowers norms.
    \end{rem}

  The proof of Proposition \ref{ssd12} is divided into the following steps:\\ 
    
    \noindent
     \textbf{Step 1: bounding multiple ergodic averages by local geometric Gowers constants.}     
     Throughout, we use $\mathcal{S}^{d}_{s,\perp}$ to denote the set of zeros of the polynomial family $\mathcal{F}^{d}_{s,\perp}:=\{h_{i}\cdot h_{j}=0\colon 1\leq i<j\leq s\}$ in the variables $\h=(h_{1},\dots,h_{s})\in\R^{ds}$ and use $\omega^{d}_{s,\perp}$ to denote its Leray measure.  
     When there is no confusion, we write $P_{s,\perp}=P^{d}_{s,\perp}$ for $P=\mathcal{S},\mathcal{F}$ and $\omega$ for short. It is clear that $\mF_{s,\perp}$ is a standard $s$-quadratic family.
     The first step is to prove the following estimate:

     \begin{prop}\label{ssd12g}
   Let $X$ be a spherical configuration in $\R^{d}$ of dimension $k$ and order $s$. There exists $C=C(X,d)>0$,  $c=c(d,k,s)>0$, 
   and a Lebesgue measurable function $a\colon (\R^{d})^{s+k-1}\to \R_{\geq 0}$ supported on $[-C,C]^{ds}$ 
    with $\int a^{2}\,d\omega_{s,\perp}\leq 1$
    such that for any Lebesgue measurable $f_{0},\dots,f_{k+s-1}\colon [0,1]^{d}\to\C$ bounded by 1, and $0\leq i\leq k+s-1$ and any $0<\lambda<1$, we have that 
    \begin{equation}\label{ineqq1}
    \begin{split}
    &\quad
    \Bigl\vert\fint_{\mathcal{S}_{\lambda X}\cap [0,1]^{d(k+s)}} f_{0}(y_{0})\dots f_{k+s-1}(y_{k+s-1})\,d\omega_{\lambda X}(y_{0},\dots,y_{k+s-1})\Bigr\vert
    \\&\ll_{X}\E_{z\in [0,1]^{d}}\int_{\mS_{k+s-1,\perp}}\prod_{\e\in\{0,1\}^{k+s-1}}\mathcal{C}^{\vert \e\vert}f_{i}(z+\lambda \e\cdot \h)a(\h)\,d\omega_{k+s-1,\perp}(\h)+\lambda^{c},
    \end{split}
    \end{equation}
    where $\e\cdot\h:=\e_{1}h_{1}+\dots+\e_{s}h_{s}$.
\end{prop}

Ignoring the weight function $a$ (which can be treated easily in our application),
the right hand side of (\ref{ineqq1}) looks like the $s$-th Gowers norm of $f_{i}$ localized at scale $\lambda$ except that the cubic average is only taken over those $h_{1},\dots,h_{s}$ which a pairwise orthogonal with each other. We informally call such an expression the \emph{localized $s$-th geometric Gowers constant of $f$} (for which we do not assume apriori its non-negativity).\\
   
   \noindent
  \textbf{Step 2: bounding unit-scale geometric Gowers constants by Gowers norms.}
  \noindent
  Our next step is to bound the right hand side of (\ref{ineqq1}) by the conventional Gowers norm of $f_{i}$.
    It is convenient to first consider the case $\lambda=1$.  
     Let $a\colon (\R^{d})^{s}\to \R_{\geq 0}$ be a map. For measurable and bounded $f\colon \R^{d}\to\C$, define the \emph{$s$-th geometric Gowers constant with weight $a$ (of unit scale)} as 
 \begin{equation}\label{esa}
 \mathcal E_{s,a}(f):=\int_{\R^{d}}\int_{\mS_{s,\perp}}\prod_{\e\in\{0,1\}^{s}}\mathcal{C}^{\vert \e\vert}f(x+\e\cdot \h) a(\h)\,d\omega_{s,\perp}(\h)\,dx.
 \end{equation}

 The following is one of the key estimate of the paper.
        
    
     
\begin{prop}[Bounded-amplitude geometric comparison]\label{prop:unit-comparison}
Let $d,s\in\N, R>0$ with $d\gg_{s} 1$ and $s\geq 2$. Let $f\colon\R^{d}\to\C$ be Lebesgue measurable  and bounded by 1, supported on $[0,R]^{d}$, $a\colon \R^{ds}\to\R_{\geq 0}$ be a Lebesgue measurable function supported on $B_{d}(R)^{s}$ with $\int a^{2}\,d\omega_{s,\perp}\leq 1$. Then there exists $s'\geq s$ and $0<c_{s}\leq 1$ depending only on $s$ such that
\begin{equation}\nonumber
 \vert\mathcal E_{s,a}(f)\vert\ll_{d,R,s} \Vert f\Vert_{U^{s'}(\R^{d})}^{c_{s}}.
\end{equation}
\end{prop}

  \

\noindent
\textbf{Step 3: connecting the local and unit-scale geometric Gowers constants.}
To close the gap between the first two steps, it remains to control the local geometric Gowers constants by applying Proposition \ref{prop:unit-comparison} locally. This step is summarized as follows:

\begin{prop}\label{fwpndff}
Let $d,s\in\N, R>0$ with $d\gg_{s} 1$, $a\colon \R^{ds}\to\R_{\geq 0}$ be a Lebesgue measurable function supported on $[-R,R]^{ds}$ with $\int a^{2}\,d\omega_{s,\perp}\leq 1$. Let $f\colon\R^{d}\to\C$ be Lebesgue measurable and bounded by 1 and $0<\lambda<\lambda_{1}$. Then
\begin{equation}\nonumber
\begin{split}
&\quad\Bigl\vert\E_{x\in[0,1]^{d}}\int_{\mathcal{S}_{s,\perp}\cap [-R,R]^{ds}}\Delta_{\lambda h_{s}}\dots\Delta_{\lambda h_{1}}f(x) a(\h)\,d\omega_{s,\perp}(\h)\Bigr\vert
\\&\ll_{X} \Vert f\Vert_{U^{S}_{\loc,0}(\lambda_{1})}^{\alpha}+O_{d,R,s}(\lambda)+\Bigl(\frac{s(R+1)\lambda}{\lambda_{1}}\Bigr)^{c'}
\end{split}
\end{equation}
for some $c'=c'(d,s)>0$ and $\alpha=\alpha(s)>0$, $S=S(s)\in\N$.
\end{prop}

Then Proposition \ref{ssd12} follows from combining Propositions \ref{ssd12g} and \ref{fwpndff}.

We prove Proposition \ref{ssd12g} in Section \ref{ss:bf}. The proof of Proposition \ref{fwpndff} is left to  Section \ref{s:bbb}. 
In Section Section \ref{ss:bf2}, we explain how Proposition \ref{prop:unit-comparison} implies Proposition \ref{fwpndff}.

\subsection{Bounding multiple ergodic averages by localized geometric Gowers constants}\label{ss:bf}

 In this section, we prove Proposition \ref{ssd12g}.
By symmetry we only prove the upper bound for $f_{0}$.
 We need to introduce some notations. Let $I$ be a generating set of $X$ containing  $0$, and let $i_{0}\in I\backslash\{0\}$. For $t\in \N_{0}$,
let $\Omega_{I,i_{0},t}$ denote the set of 
$((z_{i})_{i\in I\backslash\{i_{0}\}},h_{1},\dots,h_{t})\in\R^{d(k+t)}$
such that  for all $\e_{1},\dots,\e_{t}\in\{0,1\}$, we have that
 $(\tilde{z}_{i})_{i\in I\backslash\{i_{0}\}}\in \mathcal{S}_{\Delta_{I,i_{0}}(X)}$, where
  $\tilde{z}_{i}:=z_{i}$ for $i\in I\backslash\{0,i_{0}\}$ and $\tilde{z}_{0}:=z_{0}+\e_{1}h_{1}+\dots+\e_{t}h_{t}$.
Here we allow $t=0$ in which case $\Omega_{I,i_{0},0}$ is just $\mathcal{S}_{\Delta_{I,i_{0}}(X)}$. 
Clearly, $\Omega_{I,i_{0},t}$ is the set of zeros of the polynomial family
$$\{f(z_{0}+\e_{1}h_{1}+\dots+\e_{t}h_{t},(z_{i})_{i\in I\backslash\{0,i_{0}\}})\colon f\in\mathcal{F}_{\Delta_{I,i_{0}}(X)},\e_{1},\dots,\e_{t}\in\{0,1\}\}$$
or of the family 
$\mathcal{F}_{I,i_{0},t}$ consisting of the following polynomials: 
\begin{itemize}
    \item $z_{i}\cdot z_{i'}-(x_{i}-x_{i_{0}})\cdot (x_{i'}-x_{i_{0}})$ for $i,i'\in I\backslash\{i_{0}\}$;
    \item $h_{j}\cdot h_{j'}$ for $1\leq j<j'\leq t$;
    \item $h_{j}\cdot z_{i}$ for $i\in I\backslash\{i_{0}\}$ and $1\leq j\leq t$;
    \item $2z_{0}\cdot h_{j}+h_{j}\cdot h_{j}$ for $1\leq j\leq t$.
\end{itemize}
It is not hard to check that $\mathcal{F}_{I,i_{0},t}$ is an independent $(k+t)$-quadratic family. 
Also let $\mathcal{F}'_{I,i_{0},t}$ be the subset of $\mathcal{F}_{I,i_{0},t}$ obtained by removing all the functions in $\mathcal{F}_{I,i_{0},t}$ which depends on $z_{0}$.
It is not hard to check that 
the partition $(((z_{i})_{i\in I\backslash\{i_{0}\}},h_{1},\dots,h_{t}),(z_{0}))$ is admissible for $\mathcal{F}_{I,i_{0},t}$ with respect to $\mathcal{F}'_{I,i_{0},t}$. Let $\omega_{I,i_{0},t}$ and $\omega'_{I,i_{0},t}$ be the Leray measures of $\mathcal{F}_{I,i_{0},t}$ and $\mathcal{F}'_{I,i_{0},t}$ respectively and let $\Omega'_{I,i_{0},t}$ denote the set of zeros of $\mathcal{F}'_{I,i_{0},t}$.


By (\ref{ecov3}), 
the left hand side of (\ref{ineqq1}) is bounded by $O_{X}(1)$ times 
 \begin{equation}\label{fwepvv}
 \begin{split}
\Bigl\vert\E_{z_{i_{0}}\in [0,1]^{d}}\int_{\mathcal{S}_{\Delta_{I,i_{0}}(X)}}f_{0}(L'_{I,i_{0},0}(z_{i_{0}},\lambda\bold{z}'))\dots f_{k+s-1}(L'_{I,i_{0},k+s-1}(z_{i_{0}},\lambda\bold{z}'))\,d\omega_{\Delta_{I,i_{0}}(X)}(\bold{z}')\Bigr\vert+O_{X}(\lambda)
 \end{split}
 \end{equation}
 for any generating set $I$  of $X$ containing  $0$, and any $i_{0}\in I\backslash\{0\}$.

We need to prove the following inductive estimate:

\begin{prop}\label{4:indvdc}
	Let $1\leq t\leq k+s-1$, $I$ be a generating set of $X$ containing $0$ and $t$. Denote $t=t$. If $d\gg_{k,s} 1$, then for any generating set $I'$ of $X$ containing 0 and any $t'\in I'\backslash\{0\}$, we have that
	\begin{equation}\label{4:Vdc33}
	\begin{split}
	&\quad\Bigl\vert\E_{z_{t}\in [0,1]^{d}}\int_{\Omega_{I,t,k+s-1-t}}\prod_{i=0}^{t}\Delta_{\bold{h}}f_{i}(L'_{I,t,i}(z_{t},\lambda\bold{z}'))\,d\omega_{I,t,k+s-1-t}(\bold{z}',\h)\Bigr\vert^{2}
	\\&\ll_{X} \Bigl\vert\E_{z_{t'}\in [0,1]^{d}}\int_{\Omega_{I',t',k+s-t}}\prod_{i=0}^{t-1}\Delta_{\bold{h}}f_{i}(L'_{I',t',i}(z_{t'},\lambda\bold{z}'))\,d\omega_{I',t',k+s-t}(\bold{z}',\h)\Bigr\vert+\lambda,
	\end{split}
	\end{equation}
	where for $\h=(h_{1},\dots,h_{t})$, $\Delta_{\h}$ is understood as the $t$-th derivative $\Delta_{h_{t}}\dots\Delta_{h_{1}}$ in the variable $z_{0}$.
\end{prop}

\begin{proof}


Denote $\bold{z}''=(z_{i})_{i\in I\backslash\{0,t\}}$. Using Proposition  \ref{prop:fubini1}, we may write
\begin{equation}\nonumber
	\begin{split}
	&\quad  \int_{\Omega_{I,t,k+s-1-t}}F(z_{0},\bold{z}'',\h)\,d\omega_{I,t,k+s-1-t}(z_{0},\bold{z}'',\h)
	\\&=\int_{\Omega'_{I,t,k+s-1-t}}\int_{\Omega'_{I,t,k+s-1-t,(\bold{z}'',\h)}}F(z_{0},\bold{z}'',\h)\,d\omega'_{I,t,k+s-1-t,(\bold{z}'',\h)}(z_{0})\,d\omega'_{I,t,k+s-1-t}(\bold{z}'',\h)
		\end{split}
	\end{equation}
 for all $\omega_{I,t,k+s-1-t}$-measurable function $F$ (where the meanings of $\Omega'_{I,t,k+s-1-t,(\bold{z}'',\h)}$ and $\omega'_{I,t,k+s-1-t,(\bold{z}'',\h)}$ should be clear from the context). Then
\begin{equation}\label{longeq1}
	\begin{split}
	&\quad \Bigl\vert\E_{z_{t}\in [0,1]^{d}}\int_{\Omega_{I,t,k+s-1-t}}\prod_{i=0}^{t}\Delta_{\bold{h}}f_{i}(L'_{I,t,i}(z_{t},\lambda\bold{z}'))\,d\omega_{I,t,k+s-1-t}(\bold{z}',\h)\Bigr\vert^{2}
	\\&=\Bigl\vert\E_{z_{t}\in [0,1]^{d}}\int_{\Omega_{I,t,k+s-1-t}}\Delta_{\bold{h}}f_{t}(z_{t})\prod_{i=0}^{t-1}\Delta_{\bold{h}}f_{i}(L'_{I,t,i}(z_{t},\lambda\bold{z}'))\,d\omega_{I,t,k+s-1-t}(\bold{z}',\h)\Bigr\vert^{2}
	\\&=\Bigl\vert\E_{z_{t}\in [0,1]^{d}}\int_{\Omega'_{I,t,k+s-1-t}}\Delta_{\bold{h}}f_{t}(z_{t})\int_{\Omega'_{I,t,k+s-1-t,(\bold{z}'',\h)}}\prod_{i=0}^{t-1}\Delta_{\bold{h}}f_{i}(L'_{I,t,i}(z_{t},\lambda z_{0},\lambda\bold{z}''))
	\\&\qquad\,d\omega'_{I,t,k+s-1-t,(\bold{z}'',\h)}(z_{0})\,d\omega'_{I,t,k+s-1-t}(\bold{z}'',\h)\Bigr\vert^{2}
	\\&\leq C  \E_{z_{t}\in [0,1]^{d}}\int_{\Omega'_{I,t,k+s-1-t}}\Bigl\vert\int_{\Omega'_{I,t,k+s-1-t,(\bold{z}'',\h)}}\prod_{i=0}^{t-1}\Delta_{\bold{h}}f_{i}(L'_{I,t,i}(z_{t},\lambda z_{0},\lambda\bold{z}''))
	\\&\qquad\,d\omega'_{I,t,k+s-1-t,(\bold{z}'',\h)}(z_{0})\Bigr\vert^{2}\,d\omega'_{I,t,k+s-1-t}(\bold{z}'',\h)
	\\&=C  \E_{z_{t}\in [0,1]^{d}}\int_{\Omega'_{I,t,k+s-1-t}} \int_{\Omega'_{I,t,k+s-1-t,(\bold{z}'',\h)}}\int_{\Omega'_{I,t,k+s-1-t,(\bold{z}'',\h)}}\prod_{i=0}^{t-1}\Delta_{\bold{h}}f_{i}(L'_{I,t,i}(z_{t},\lambda z_{0},\lambda\bold{z}''))
	\\&\qquad\cdot\Delta_{\bold{h}}\overline{f}_{i}(L'_{I,t,i}(z_{t},\lambda w,\lambda\bold{z}''))
	 \,d\omega'_{I,t,k+s-1-t,(\bold{z}'',\h)}(z_{0})\,d\omega'_{I,t,k+s-1-t,(\bold{z}'',\h)}(w) \,d\omega'_{I,t,k+s-1-t}(\bold{z}'',\h)
	 \\&=C\E_{z_{t}\in [0,1]^{d}}\int_{\Omega_{I,t,k+s-t}}\prod_{i=0}^{t-1}\Delta_{\bold{h}'}f_{i}(L'_{I,t,i}(z_{t},\lambda\bold{z}'))\,d\omega_{I,t,k+s-t}(\bold{z}',\h')
		\end{split}
	\end{equation}
	where $C=\omega'_{I,t,k+s-1-t}(\Omega'_{I,t,k+s-1-t})=O_{X,d}(1)$, $\h'=(\h,w-z_{0})$, the inequality follows from Proposition \ref{ind0meas} (i) and Cauchy-Schwartz inequality, and the last equality follows from applying   Propositions \ref{eq:ambient-change} and \ref{prop:fubini}   to the set $\Omega_{I,t,k+s-t}$,
	where the involved partitions of variables can be checked easily to be admissible and thus regular by Proposition \ref{prop:fubini1}. 

Our next step is to replace the integral over $\Omega_{I,t,k+s-t}$ by the integral over some $\Omega_{I',t',k+s-t}$ (so that Proposition \ref{4:indvdc} can be applied inductively). This can be achieved by the change of variables described in Section \ref{s:ppp}. 

 Let $A_{I,t,\lambda}\colon (\R^{d})^{k+1}\to (\R^{d})^{k+1}$ be the map given by
 $$A_{I,t,\lambda}(z_{t},(z_{i})_{i\in I\backslash\{t\}}):=A_{I,t}(z_{t},(\lambda z_{i})_{i\in I\backslash\{t\}})=(z_{t},(z_{t}+\lambda z_{i})_{i\in I\backslash\{t\}}).$$
Write $\y'=(y_{i})_{i\in I'\backslash\{0,t'\}}\in (\R^{d})^{k-1}$.
Let $W$ be the set of $(z_{0},\y',h_{1},\dots,h_{k+s-t})\in(\R^{d})^{2k+1+s-t}$ such that for all $\e_{1},\dots,\e_{k+s-t}\in\{0,1\}$ and $z_{t'}\in\R^{d}$, we have
$$\Bigl(L'_{I',t',i}(z_{t'},\lambda(z_{0}+\sum_{i=1}^{k+s-t}\e_{i}h_{i}),\lambda \y')\Bigr)_{i\in I}\in A_{I,t,\lambda}(\R^{d}\times \mathcal{S}_{\Delta_{I,t}(X)}),$$
 or equivalently,
 \begin{equation}\label{fskopd}
 \pi_{I}\circ \L_{I'}\circ A_{I',t',\lambda}(z_{t'},z_{0}+\sum_{i=1}^{k+s-t}\e_{i}h_{i},\y')\in A_{I,t,\lambda}(\R^{d}\times\mathcal{S}_{\Delta_{I,t}(X)}).
 \end{equation}
  By Corollary \ref{4:3.5}, this is equivalent of saying that 
$$\Bigl(z_{t'},z_{0}+\sum_{i=1}^{k+s-t}\e_{i}h_{i},\y'\Bigr)\in \R^{d}\times\mathcal{S}_{\Delta_{I',t'}}(X).$$
In other words, $W=\Omega_{I',t',k+s-t}(X)$.

Consider the map $\phi\colon (\R^{d})^{k+1}\to (\R^{d})^{k+1}$ given by
$$\phi((z_{i})_{i\in I'}):=A^{-1}_{I,t,\lambda}\circ\pi_{I}\circ\L_{I'}\circ A_{I',t',\lambda}((z_{i})_{i\in I'}).$$
It follows from Proposition \ref{4:kk4k} and the inevitability of the maps $A_{I,t},A_{I',t'}$ that $\phi$ is an invertible linear map with 
$$\phi^{-1}((z_{i})_{i\in I}):=A^{-1}_{I',t',\lambda}\circ\pi_{I'}\circ\L_{I}\circ A_{I,t,\lambda}((z_{i})_{i\in I}).$$
By (\ref{fskopd}) and its converse (which holds by symmetry)
, $\phi$ is also a bijection between $\R^{d}\times \mathcal{S}_{\Delta_{I',t'}(X)}$ and $\R^{d}\times \mathcal{S}_{\Delta_{I,t}(X)}$.  Since $W=\Omega_{I',t',k+s-t}(X)$, the map $\tilde{\phi}\colon (\R^{d})^{2k+s+1-1}\to (\R^{d})^{2k+s+1-1}$ given by
$$\tilde{\phi}(z_{t'},z_{0},\y',h_{1},\dots,h_{k+s-1}):=(\phi(z_{t'},z_{0},\y'),h_{1},\dots,h_{k+s-1})$$
is a linear bijection between $\R^{d}\times\Omega_{I',t',k+s-t}(X)$ and $\R^{d}\times\Omega_{I,t,k+s-t}(X)$. 
Finally, for all 
$(z_{t'},z_{0},\y')\in \R^{d}\times\Omega_{I',t',k+s-t}(X)$, all the coordinates of $A_{I',t',\lambda}(z_{t'},z_{0},\y')$ differ from $z_{t'}$ by at most $O_{X}(\lambda)$. Since $L_{I,j}(x,\dots,x)=x$, all the coordinates of $\L_{I'}\circ A_{I',t',\lambda}(z_{t'},z_{0},\y')$ also differ from $z_{t'}$ by at most $O_{X}(\lambda)$. So the $z_{t}$-th coordinate of $\phi(z_{t'},z_{0},\y')$ differs from $z_{t'}$ by at most $O_{X}(\lambda)$.
In other words, we have that 
$$m_{d}\times \omega_{I,t,k+s-1}(\tilde{\phi}([0,1]^{d}\times \Omega_{I',t',k+s-t})\Delta ([0,1]^{d}\times \Omega_{I,t,k+s-t}))\ll_{X}\lambda.$$
Therefore,
\begin{equation}\label{longeq2}
	\begin{split}
	&\quad  \E_{z_{t}\in [0,1]^{d}}\int_{\Omega_{I,t,k+s-t}}\prod_{i=0}^{t-1}\Delta_{\bold{h}'}f_{i}(L'_{I,t,i}(z_{t},\lambda\bold{z}'))\,d\omega_{I,t,k+s-t}(\bold{z}',\h')
	\\&=\E_{z_{t}\in [0,1]^{d}}\int_{\Omega_{I,t,k+s-t}}\prod_{i=0}^{t-1}\Delta_{\bold{h}'}f_{i}(L_{I,i}\circ A_{I,t,\lambda}(z_{t},\bold{z}'))\,d\omega_{I,t,k+s-t}(\bold{z}',\h')
	\\&\ll_{X} \E_{z_{t'}\in [0,1]^{d}}\int_{\Omega_{I',t',k+s-t}}\prod_{i=0}^{t-1}\Delta_{\bold{h}'}f_{i}(L_{I,i}\circ A_{I,t,\lambda}\circ\phi(z_{t'},\bold{z}'))\,d\omega_{I',t',k+s-t}(\bold{z}',\h')+\lambda.
	\end{split}
	\end{equation}
On the other hand, by Proposition \ref{4:kk4k},
\begin{equation}\label{longeq22}
	\begin{split}
	&\quad   \E_{z_{t'}\in [0,1]^{d}}\int_{\Omega_{I',t',k+s-t}}\prod_{i=0}^{t-1}\Delta_{\bold{h}'}f_{i}(L_{I,i}\circ A_{I,t,\lambda}\circ\phi(z_{t'},\bold{z}'))\,d\omega_{I',t',k+s-t}(\bold{z}',\h')
	\\&= \E_{z_{t'}\in [0,1]^{d}}\int_{\Omega_{I',t',k+s-t}}\prod_{i=0}^{t-1}\Delta_{\bold{h}'}f_{i}(L_{I,i}\circ\pi_{I}\circ\L_{I'}\circ A_{I',t',\lambda}(z_{t'},\bold{z}'))\,d\omega_{I',t',k+s-t}(\bold{z}',\h')
	\\&= \E_{z_{t'}\in [0,1]^{d}}\int_{\Omega_{I',t',k+s-t}}\prod_{i=0}^{t-1}\Delta_{\bold{h}'}f_{i}(L_{I',i}\circ A_{I',t',\lambda}(z_{t'},\bold{z}'))\,d\omega_{I',t',k+s-t}(\bold{z}',\h')
	\\&= \E_{z_{t'}\in [0,1]^{d}}\int_{\Omega_{I',t',k+s-t}}\prod_{i=0}^{t-1}\Delta_{\bold{h}'}f_{i}(L'_{I',t',i}(z_{t'},\lambda\bold{z}'))\,d\omega_{I',t',k+s-t}(\bold{z}',\h').
	\end{split}
	\end{equation}
We are done by combining (\ref{longeq1}), (\ref{longeq2}) and (\ref{longeq22}).
\end{proof}        

\begin{proof}[Proof of Proposition \ref{ssd12g}]
We start with  (\ref{fwepvv}) and apply Proposition \ref{4:indvdc} iteratively in the following way: when $t\geq 2$, we apply Proposition \ref{4:indvdc} for any generating set $I'$ of $X$ containing 0 and $t-1$; when $t=1$, we apply Proposition \ref{4:indvdc} for any generating set $I'$ of $X$ containing 0 and 1 (the existence of such a generating set is guaranteed by Lemma \ref{4:lemgg}). 
We may conclude that  the $2^{k+s-1}$-th power of the left hand side of (\ref{ineqq1}) is bounded by $O_{X}(1)$ times
$$\Bigl\vert\E_{z_{1}\in [0,1]^{d}}\int_{\Omega_{I,1,k+s-1}}\Delta_{\bold{h}}f_{0}(L'_{I,1,0}(z_{1},\lambda\bold{z}'))\,d\omega_{I,1,k+s-1}(\bold{z}',\h)\Bigr\vert+\lambda$$
for some generating set $I$ containing $0$ and $1$. 
Assume without loss of generality that $I=\{0,\dots,k\}$.
Note that 
\begin{equation}\nonumber
\begin{split}
&\quad \E_{z_{1}\in [0,1]^{d}}\int_{\Omega_{I,1,k+s-1}}\Delta_{\bold{h}}f_{0}(L'_{I,1,0}(z_{1},\lambda\bold{z}'))\,d\omega_{I,1,k+s-1}(\bold{z}',\h)
\\&=\E_{z_{1}\in [0,1]^{d}}\int_{\Omega_{I,1,k+s-1}}\prod_{\e\in\{0,1\}^{k+s-1}}\mathcal{C}^{\vert \e\vert}f_{0}(z_{1}+\lambda(z_{0}+\e\cdot \h))\,d\omega_{I,1,k+s-1}(\bold{z}',\h)
\\&=\int_{\Omega_{I,1,k+s-1}}\E_{z_{1}\in [0,1]^{d}}\prod_{\e\in\{0,1\}^{k+s-1}}\mathcal{C}^{\vert \e\vert}f_{0}(z_{1}+\lambda(z_{0}+\e\cdot \h))\,d\omega_{I,1,k+s-1}(\bold{z}',\h)
\\&=\int_{\Omega_{I,1,k+s-1}}\E_{x\in [0,1]^{d}-\lambda z_{0}}\prod_{\e\in\{0,1\}^{k+s-1}}\mathcal{C}^{\vert \e\vert}f_{0}(x+\lambda\e\cdot \h)\,d\omega_{I,1,k+s-1}(\bold{z}',\h)
\\&=\int_{\Omega_{I,1,k+s-1}}\E_{x\in [0,1]^{d}}\prod_{\e\in\{0,1\}^{k+s-1}}\mathcal{C}^{\vert \e\vert}f_{0}(x+\lambda\e\cdot \h)\,d\omega_{I,1,k+s-1}(\bold{z}',\h)+O_{X}(\lambda)
\\&=\E_{x\in [0,1]^{d}}\int_{\mS_{k+s-1,\perp}}\prod_{\e\in\{0,1\}^{k+s-1}}\mathcal{C}^{\vert \e\vert}f_{0}(x+\lambda\e\cdot \h) a(\h)\,d\omega_{k+s-1,\perp}(\h)+O_{X}(\lambda),
\end{split}
\end{equation}
where  
$$a(\h):=\int_{\Omega_{I,1,k+s-1,\h}} 1 \,d\omega_{I,1,k+s-1,\h}(\bold{z}')=\omega_{I,1,k+s-1,\h}(\Omega_{I,1,k+s-1,\h})$$
and the last equality follows from Proposition \ref{prop:fubini1}.


Clearly the function $a$ is Lebesgue measurable. 
Let $\tilde{\Omega}_{I,1,k+s-1}$ be the set of zeros of the polynomial family $\{f(z_{0}+\e_{1}h_{1}+\dots+\e_{k+s-1}h_{k+s-1},z_{2},\dots,z_{k}),f(z'_{0}+\e_{1}h_{1}+\dots+\e_{k+s-1}h_{k+s-1},z'_{2},\dots,z'_{k})\colon$ $\e_{1},\dots,\e_{k+s-1}\in\{0,1\},f\in\mathcal{F}_{\Delta_{I,1}(X)}\}$. Similar to the discussion at the beginning of Section \ref{ss:bf}, $\tilde{\Omega}_{I,1,k+s-1}$ is the set of zeros of the polynomial family $\tilde{F}$ consisting of the following functions:
\begin{itemize}
    \item $z_{i}\cdot z_{i'}-(x_{i}-x_{i_{0}})\cdot (x_{i'}-x_{i_{0}}),z'_{i}\cdot z'_{i'}-(x_{i}-x_{i_{0}})\cdot (x_{i'}-x_{i_{0}})$ for $i,i'\in I\backslash\{i_{0}\}$;
    \item $h_{j}\cdot h_{j'}$ for $1\leq j<j'\leq t$;
    \item $h_{j}\cdot z_{i},h_{j}\cdot z'_{i}$ for $i\in I\backslash\{i_{0}\}$ and $1\leq j\leq t$;
    \item $2z_{0}\cdot h_{j}+h_{j}\cdot h_{j}, 2z'_{0}\cdot h_{j}+h_{j}\cdot h_{j}$ for $1\leq j\leq t$.
\end{itemize}
This is also an independent quadratic family.
 Let $\tilde{\omega}_{I,1,k+s-1}$ denote  the Leray measure associated to $\tilde{F}$. 
It is not hard to see from Proposition \ref{prop:fubini} (where the involved partitions of variables can be checked easily to be admissible and thus regular by Proposition \ref{prop:fubini1}) that 
$$\int a^{2}\,d\omega_{k+s-1,\perp}=\int\omega_{I,1,k+s-1,\h}(\Omega_{I,1,k+s-1,\h})^{2}\,d\omega^{\perp}(\h)=\tilde{\omega}_{I,1,k+s-1}(\tilde{\Omega}_{I,1,k+s-1})$$
is a finite constant depending only on $X$ and $k+s$ by Proposition \ref{ind0meas} (i). 

Finally, if $(z_{0},z_{2},\dots,z_{k})$ belongs to $\Omega_{I,1,k+s-1,\h}$, then we must have that $\vert z_{0}\vert=\vert z_{0}+h_{i}\vert=\vert x_{0}-x_{1}\vert$ for all $1\leq i\leq k+s-1$, which implies that $\vert h_{i}\vert\leq 2 \vert x_{0}-x_{1}\vert$ by the triangle inequality. So $a(\h)$ is supported on $[-2 \vert x_{0}-x_{1}\vert,2 \vert x_{0}-x_{1}\vert]^{d(k+s-1)}$. We are done by dividing $a$ by $\tilde{\omega}_{I,1,k+s-1}(\tilde{\Omega}_{I,1,k+s-1})^{1/2}$. 
\end{proof}

\begin{rem}
    We remark that error term on the right hand side of (\ref{ineqq1})  can be improved to $\lambda^{r^{-1}}$ for some smaller $r$.
    For example, it is not hard to prove (\ref{ineqq1}) with $r=k+s-1$ replaced by $r=s$ (which is consistent with Proposition 6 of \cite{LMP19} and Theorem 4.2 of \cite{SunD}). This is because when we apply Proposition \ref{4:indvdc} for the first time for $t=k+s-1$, in the inequality in (\ref{longeq1}), with an appropriate change of variables, one can eliminate $k$ functions at the same time instead of only eliminating one function $\Delta_{\h}f_{t}(z_{t})$. In this paper, we do not pursuit the optimal choice of $r$.
\end{rem}

 \subsection{Connecting local geometric constant with the unit-scale one}\label{ss:bf2}  
 
      In this rest of this section, we explain how Proposition \ref{prop:unit-comparison} implies the 
desired control in Proposition \ref{ssd12}.

    Denote $\h:=(h_{1},\dots,h_{s})$ .
By Proposition \ref{ssd12g}, Proposition \ref{ssd12} follows from the following: 

\begin{prop}\label{ssd12b}
   Let $d,s\in\N$ with $d\gg_{s} 1$, and $\e,R>0$. Let $\lambda_{1}^{-1}\in\N$. There exist  $s'=s'(s)\in\N$ and $c=c(d,s)>0$
    such that for any Lebesgue measurable $f\colon [0,1]^{d}\to\C$ bounded by 1 supported on $[0,R]^{d}$, any  $a\colon \R^{ds}\to\R_{\geq 0}$ supported on $B_{d}(R)^{s}$ with $\int a^{2}\,d\omega_{s,\perp}\leq 1$, and any $\e^{-1}\lambda_{1}<\lambda<\e$, we have that 
    \begin{equation}\nonumber
    \E_{x\in [0,1]^{d}}\int\prod_{\e\in\{0,1\}^{s}}\mathcal{C}^{\vert \e\vert}f(x+\lambda \e\cdot \h)a(\h)\,d\omega_{s,\perp}(\h)\ll_{d,R,s}\Vert f\Vert_{U^{s'}_{\loc,0}(\lambda_{1})}^{c}+\e^{c} 
    \end{equation}
\end{prop}
 
    \begin{proof}
  First we reduce Proposition \ref{ssd12b} to the case where $a$ is supported on $[0,R]^{ds}$.
  Note that 
  \begin{equation}\nonumber
\begin{split}
 &\quad
 \E_{x\in[0,1]^{d}}\int_{\mathcal{S}_{s,\perp}\cap [-R,R]^{ds}}\prod_{\e\in\{0,1\}^{s}}\mathcal{C}^{\vert \e\vert}f(x+\lambda \e\cdot \h) a(\h)\,d\omega_{s,\perp}(\h)
\\&=\sum_{\e'_{1},\dots,\e'_{ds}\in \{0,1\}}\E_{x\in[0,1]^{d}}\int_{\mathcal{S}_{s,\perp}\cap I_{\e'_{1}}\times\dots\times I_{\e'_{ds}}}\prod_{\e\in\{0,1\}^{s}}\mathcal{C}^{\vert \e\vert}f(x+\lambda \e\cdot \h) a(\h)\,d\omega_{s,\perp}(\h),
 \end{split}
\end{equation}
where $I_{0}=[-R,0]$ and $I_{1}=[0,R]$. We claim that for each $\bold{\e}'=(\e'_{1},\dots,\e'_{ds})\in \{0,1\}^{ds}$, there exists an $R$-smooth function $a_{\e'}$ supported on $[R]^{ds}$ such that 
\begin{equation}\nonumber
\begin{split}
 &\quad \Bigl\vert\E_{x\in[0,1]^{d}}\int_{\mathcal{S}_{s,\perp}\cap I_{\e'_{1}}\times\dots\times I_{\e'_{ds}}} \prod_{\e\in\{0,1\}^{s}}\mathcal{C}^{\vert \e\vert}f(x+\lambda \e\cdot \h) a(\h)\,d\omega_{s,\perp}(\h)\Bigr\vert
 \\&=\Bigl\vert\E_{x\in[0,1]^{d}}\int_{\mathcal{S}_{s,\perp}\cap [R]^{ds}}\prod_{\e\in\{0,1\}^{s}}\mathcal{C}^{\vert \e\vert}f(x+\lambda \e\cdot \h) a_{\e'}(\h)\,d\omega_{s,\perp}(\h)\Bigr\vert+O_{d,R,s}(\lambda).
 \end{split}
\end{equation}
If so, then it suffices to establish the estimate or each $a_{\e'}$. To see the claim, for conciseness, we will only prove it for a special case where $I_{\e'_{1}}\times\dots\times I_{\e'_{ds}}=[-R,0]^{d}\times [R]^{d(s-1)}$ and leave the general case to the interested readers.
Let $a'(h_{1},\dots,h_{s}):=a(-h_{1},h_{2},\dots,h_{s})\cdot \bold{1}_{[R]^{ds}}(h_{1},\dots,h_{s})$.
Clearly $\int {a'}^{2}\,d\omega_{s,\perp}\leq \int {a}^{2}\,d\omega_{s,\perp}\leq 1$.
Then
 \begin{equation}\nonumber
\begin{split}
 &\quad\E_{x\in[0,1]^{d}}\int_{\mathcal{S}_{s,\perp}\cap [-R,0]^{d}\times [R]^{d(s-1)}}\prod_{\e\in\{0,1\}^{s}}\mathcal{C}^{\vert \e\vert}f(x+\lambda \e\cdot \h) a(\h)\,d\omega_{s,\perp}(\h)
 \\&=-\int_{\mathcal{S}_{s,\perp}\cap [R]^{ds}}\E_{y\in \lambda h_{1}+[0,1]^{d}}\prod_{\e\in\{0,1\}^{s}}\mathcal{C}^{\vert \e\vert}\overline{f}(y+\lambda \e\cdot \h) a'(\h)\,d\omega_{s,\perp}(\h)
  \\&=-\int_{\mathcal{S}_{s,\perp}\cap [R]^{ds}}\E_{y\in [0,1]^{d}}\prod_{\e\in\{0,1\}^{s}}\mathcal{C}^{\vert \e\vert}\overline{f}(y+\lambda \e\cdot \h) a'(\h)\,d\omega_{s,\perp}(\h)+O_{d,R,s}(\lambda)
   \\&=\E_{x\in [0,1]^{d}}\int_{\mathcal{S}_{s,\perp}\cap [R]^{ds}}\prod_{\e\in\{0,1\}^{s}}\mathcal{C}^{\vert \e\vert}\overline{f}(x+\lambda \e\cdot \h) a'(\h)\,d\omega_{s,\perp}(\h)+O_{d,R,s}(\lambda),
 \end{split}
\end{equation}
 as desired.
  So from now on we assume that $a$ is supported on $[R]^{ds}$.

 Let $B=s(R+1)$ and define
\begin{equation}\nonumber
 \chi_B(\h)=\int\prod_{\epsilon\in\{0,1\}^s}
                     \bold{1}_B(x+\epsilon\cdot \h)\,dx
       =\prod_{j=1}^d\left(B-\sum_{i=1}^s|h_{i,j}|\right)_+.
\end{equation}
For $|h_i|\leq R$,  $ \chi_B(\h)$ is bounded below by $10^d$.
Set $a_B(\h):=a(\h)/\chi_B(\h)$ for $\h\in [0,R]^{ds}$ and $a_B(\h):=0$ otherwise. Denote $\tilde{f}:=f\cdot \bold{1}_{[0,1]^{d}}$ and 
 $f_{t,\lambda}(z)=\tilde{f}(t+\lambda z)\bold{1}_{[B]^{d}}(z).$
Then
\begin{equation}\nonumber
\begin{split}
   &\quad \E_{t\in[0,1]^{d}}\mathcal{E}_{s,a_{B}}(\tilde{f}_{t,\lambda})
   =\E_{t\in[0,1]^{d}}\int\int\prod_{\e\in\{0,1\}^{s}}\mathcal{C}^{\vert \e\vert}\tilde{f}_{t,\lambda}(x+\e\cdot \h) a_{B}(\h)\,d\omega_{s,\perp}(\h)\,dx
   \\&=\E_{t\in[0,1]^{d}}\int\int\prod_{\e\in\{0,1\}^{s}}\mathcal{C}^{\vert \e\vert}\tilde{f}(t+\lambda x+\lambda \e\cdot \h)\bold{1}_{B}(x+\e\cdot \h) a_{B}(\h)\,d\omega_{s,\perp}(\h)\,dx
\\&=\int\E_{t\in[0,1]^{d}}\int\prod_{\e\in\{0,1\}^{s}}\mathcal{C}^{\vert \e\vert}\tilde{f}(t+\lambda x+\lambda \e\cdot \h)\bold{1}_{B}(x+\e\cdot \h) a_{B}(\h)\,d\omega_{s,\perp}(\h)\,dx
\\&=\int\E_{z\in[0,1]^{d}-\lambda x}\int\prod_{\e\in\{0,1\}^{s}}\mathcal{C}^{\vert \e\vert}\tilde{f}(z+\lambda \e\cdot \h)\bold{1}_{B}(x+\e\cdot \h) a_{B}(\h)\,d\omega_{s,\perp}(\h)\,dx
\\&=\int\E_{z\in[0,1]^{d}}\int\prod_{\e\in\{0,1\}^{s}}\mathcal{C}^{\vert \e\vert}\tilde{f}(z+\lambda \e\cdot \h)\bold{1}_{B}(x+\e\cdot \h) a_{B}(\h)\,d\omega_{s,\perp}(\h)\,dx+O_{d,R}(\lambda\int a_{B}(\h)\,d\omega_{s,\perp}(\h))
\\&=\E_{z\in[0,1]^{d}}\int\int\prod_{\e\in\{0,1\}^{s}}\mathcal{C}^{\vert \e\vert}\tilde{f}(z+\lambda \e\cdot \h)\bold{1}_{B}(x+\e\cdot \h) a_{B}(\h)\,d\omega_{s,\perp}(\h))\,dx+O_{d,R,s}(\lambda)
\\&=\E_{z\in[0,1]^{d}}\int\prod_{\e\in\{0,1\}^{s}}\mathcal{C}^{\vert \e\vert}\tilde{f}(z+\lambda \e\cdot \h)\chi_{B}(\h)a_{B}(\h)\,d\omega_{s,\perp}(\h)+O_{d,R,s}(\lambda)
\\&=\E_{z\in [0,1]^{d}}\int\prod_{\e\in\{0,1\}^{s}}\mathcal{C}^{\vert \e\vert}f(z+\lambda \e\cdot \h)a(\h)\,d\omega_{s,\perp}(\h)+O_{d,R,s}(\lambda),
\end{split}
\end{equation}
where the fifth equality follows because the integrals on both side are on trivial only when $x\in [R]^{d}$ (and thus the shift $\lambda x$ for the domain of $z$ is small), and the last equation follows because for all  $\h\in [0,R]^{ds}$ , the set of $z$ with $$\prod_{\e\in\{0,1\}^{s}}\mathcal{C}^{\vert \e\vert}\tilde{f}(z+\lambda \e\cdot \h)\neq \prod_{\e\in\{0,1\}^{s}}\mathcal{C}^{\vert \e\vert}f(z+\lambda \e\cdot \h)$$
has Lebesgue measure at most $O_{d,R,s}(\lambda)$. 

Since $a_{B}$ is supported on $[0,R]^{ds}$ and $\int a_{B}^{2}\,d\omega_{s,\perp}\leq \int a^{2}\,d\omega_{s,\perp}\leq 1$, by Proposition \ref{prop:unit-comparison}, there exists $s'\geq s$ and $0<c_{s}\leq 1$ depending only on $s$ such that 
\begin{equation}\nonumber
\begin{split}
   &\quad 
   \E_{z\in [0,1]^{d}}\int\prod_{\e\in\{0,1\}^{s}}\mathcal{C}^{\vert \e\vert}f(z+\lambda \e\cdot \h)a(\h)\,d\omega_{s,\perp}(\h)
   \\&=\E_{t\in[0,1]^{d}}\mathcal{E}_{s,a_{B}}(\tilde{f}_{t,\lambda})+O_{d,R,s}(\lambda)
   \ll_{d,R,s} \E_{t\in[0,1]^{d}}\Vert \tilde{f}_{t,\lambda}\Vert^{c_{s}}_{U^{s'}(\R^{d})}+O_{d,R,s}(\lambda) 
   \\&\ll_{d,R,s}\E_{t\in[0,1]^{d}}\Vert \tilde{f}(t+B\lambda\cdot)\cdot\bold{1}_{[0,1]^{d}}\Vert^{c_{s}}_{U^{s'}(\R^{d})}+O_{d,R,s}(\lambda) 
   \\&=\E_{t\in[0,1]^{d}}\Vert f(t+B\lambda\cdot)\cdot\bold{1}_{[0,1]^{d}}\Vert^{c_{s}}_{U^{s'}(\R^{d})}+O_{d,R,s}(\lambda) 
  \ll_{d,R,s}\E_{t\in[0,1]^{d}}\Vert f(t+B\lambda\cdot)\Vert^{c_{s}}_{U^{s'}([0,1]^{d})}+O_{d,R,s}(\lambda) 
  \\&\leq (\E_{t\in[0,1]^{d}}\Vert f(t+B\lambda\cdot)\Vert^{s'}_{U^{s'}([0,1]^{d})})^{c_{s}/s'}+O_{d,R,s}(\lambda) 
  =\Vert f\Vert_{U^{s'}_{\loc}(B\lambda)}^{c_{s}}+O_{d,R,s}(\lambda)
  \\&\leq \Vert f\Vert_{U^{s'}_{\loc,0}(\lambda_{1})}^{c_{s}}+O_{d,R,s}(\lambda)+(\frac{B\lambda}{\lambda_{1}})^{c'}
\end{split}
\end{equation}
for some $c':=c'(d,s)>0$,
 where the second equality follows from the fact that $\tilde{f}(t+B\lambda\cdot)\cdot\bold{1}_{[0,1]^{d}}=f(t+B\lambda\cdot)\cdot\bold{1}_{[0,1]^{d}}$ whenever $t\in [0,1-B\lambda]^{d}$, and the last inequality follows from (\ref{lleeq}).
 \end{proof}

 \section{Comparison property between geometric and conventional cubic iterates}\label{s:bbb}
 

 The purpose of Section \ref{s:bbb} is to prove Proposition \ref{prop:unit-comparison}.  
Let $f\colon\R^{d}\to\R$ be a map, $k\in\N_{0}$ and $h_{1},\dots,h_{k}\in\R^{d}$. Throughout Section \ref{s:bbb}, denote $\Delta_{h_{1},\dots,h_{k}}f:=\Delta_{h_{1}}\dots\Delta_{h_{k}}f$. When $k=0$,  $\Delta_{h_{1},\dots,h_{k}}f$ is understood as $f$.
 
\subsection{Proof of Proposition \ref{prop:unit-comparison} for $s=2$}
\label{sec:subspace-rectangle}

We first consider Proposition \ref{prop:unit-comparison} for the case $s=2$. 
In order to make the induction argument work on $s$, we need a generalized version of Proposition \ref{prop:unit-comparison} for the case $s=2$.

For $\y=(y_{1},\dots,y_{k})\in(\R^{d})^{k}$, recall the definition of $V_{\y}$ and $m_{\y}$ in Section \ref{s:aabc}. Denote $\wedge_{d,k}(\y):=\vert y_{1}\wedge\dots\wedge y_{k}\vert$.
Let $\tilde{F}_{\y}$ denote the  polynomial family $\{h\cdot h',h\cdot y_{i}\colon 1\leq i\leq k\}$ in the variables $(h,h')\in\R^{2d}$. Let $\tilde{S}_{\y}$ denote the set of zeros of $\tilde{F}_{\y}$ and $\tilde{\omega}_{\y}$ denote its Leray measure. We have

\begin{prop}\label{prop:subspace-rectangle}
Let $d\in\N,r\in\N_{0}$ with $d\geq r+4$,  $y_{1},\dots,y_{r}\in\R^{d}$ be linearly independent, $B\subseteq \R^{d}$ be a bounded
cube, and $f\colon \R^{d}\to\C$ be a Lebesgue measurable 1-bounded function supported on $ B$. Let $a\colon\R^{2d}\to\C$ be Lebesgue measurable  supported on $B_{d}(R)\times B_{d}(R)$. Denote  $\y:=(y_{1},\dots,y_{r})$ and
\[
 \mathcal R_{\y,a}(f):=\wedge_{d,r}(\y)
 \int_{\R^d}\int_{\tilde{S}_{\y}}
     a(h,k)\Delta_{h,k}f(x)\,d\tilde{\omega}_{\y}(h,k)\,dx.
\]
Then
\begin{equation}\label{eq:subspace-rectangle}
 |\mathcal R_{\y,a}(f)|^{16}
 \leq C \|a\|_\infty^{16}
 \wedge_{d,r}(\y)\int_{V_{\y}}\int_{(\R^d)^{4}}
       \Delta_{h_{1},h_{2},h_{3},w}f(x)\,d(x,h_{1},h_{2},h_{3})\,dm_{\y}(w)
\end{equation}
for some $C=C(B,d,R)>0$ (which is independent of $\y$).
In particular, the right side of (\ref{eq:subspace-rectangle}) is nonnegative. 
\end{prop}

Taking $r=0$ in Proposition \ref{prop:subspace-rectangle}, we obtain Proposition \ref{prop:unit-comparison} for the case $s=2$. 
 
 We need the following estimate:
 
\begin{lem}\label{lem:compatibility}
Let $d\in\N$ with $d\geq 4$, $R>0$ and $w_{1},w_{2}\in\R^{d}$. Let
 $\mathcal{F}:=\{u_{1}\cdot w_{2}+u_{2}\cdot (w_{1}-u_{1})\}$ denote the polynomial family in the variables $(u_{1},u_{2})\in\R^{2d}$. Let $\mathcal{S}$ be its set of zeros and $\omega$ be its Leray measure.
Then  
\begin{equation}\nonumber
 \int_{\mathcal{S}\cap B_{d}(R)^{2}}\vert u_{1}\wedge u_{2}\vert^{-1}\,d\omega(u_{1},u_{2})=O_{d,R}(1).
\end{equation}
\end{lem}
\begin{proof}
Throughout the proof we use Proposition \ref{prop:fubini} implicitly -- the validity of Proposition \ref{prop:fubini} follows from the easy-to-check fact that all the involved partitions of variables are admissible and thus regular by Proposition \ref{prop:fubini1}. 
Let $\mathcal{F}_{u_{1}}:=\{u_{1}\cdot w_{2}+u_{2}\cdot (w_{1}-u_{1})\}$ denote the polynomial family in the variables $u_{2}\in\R^{d}$, $\mathcal{S}_{u_{1}}$ be its set of zeros and $\omega_{u_{1}}$ be its Leray measure, then

\begin{equation}\label{eq:compatibility2}
\begin{split}
  \int_{\mathcal{S}\cap B_{d}(R)^{2}}\vert u_{1}\wedge u_{2}\vert^{-1}\,d\omega(u_{1},u_{2})
 =\int_{B_{d}(R)}\int_{\mathcal{S}_{u_{1}}\cap B_{d}(R)}\vert u_{1}\wedge u_{2}\vert^{-1}\,d\omega_{u_{1}}(u_{2})\,du_{1}.
 \end{split}
\end{equation}

Assume first that $u_{1}=\vert u_{1}\vert e_{1}$ with $u_{1}\neq \bold{0}$ or $w_{1}$. For $t\in\R$,
let $\mathcal{F}_{u_{1},t}:=\{u_{1}\cdot w_{2}+(t,u'_{2})\cdot (w_{1}-u_{1})\}$ denote the polynomial family in the variables $u'_{2}\in\R^{d-1}$, $\mathcal{S}_{u_{1},t}$ be its set of zeros and $\omega_{u_{1},t}$ be its Leray measure.
Then 
\begin{equation}\label{eq:compatibility}
\begin{split}
&\quad \int_{\mathcal{S}_{u_{1}}\cap B_{d}(R)}\vert u_{1}\wedge u_{2}\vert^{-1}\,d\omega_{u_{1}}(u_{2})
\leq \int_{[-R,R]}\int_{\mathcal{S}_{u_{1},t}\cap B_{d-1}(\sqrt{R^{2}-t^{2}})}\vert u_{1}\wedge (t,u'_{2})\vert^{-1}\,d\omega_{u_{1},t}(u'_{2})\,dt
\\&\ll_{d,R} \vert w_{1}-u_{1}\vert^{-1}\int_{B_{d}(R)}\vert u_{1}\wedge (t,u'_{2})\vert^{-1}\,d(t',u_{2}')
\leq \vert u_{1}\vert^{-1}\cdot\vert w_{1}-u_{1}\vert^{-1} \int_{B_{d}(R)}\vert u'_{2}\vert^{-1}\,d(t',u_{2}')
\\&\ll_{d,R}\vert u_{1}\vert^{-1}\cdot\vert w_{1}-u_{1}\vert^{-1},
 \end{split}
\end{equation}
where the second inequality follows from Lemma \ref{lsubspaceleray}.
Since  $u_{1}\cdot w_{2}+(t,u'_{2})\cdot (w_{1}-u_{1})=U(u_{1})\cdot U(w_{2})+U(t,u'_{2})\cdot (U(w_{1})-U(u_{1}))$ for any rotation $U\colon\R^{d}\to\R^{d}$, and since the estimate  (\ref{eq:compatibility}) is independent of the choice of $w_{1},w_{2}$, we deduce that (\ref{eq:compatibility})   holds not only for $u_{1}=\vert u_{1}\vert e_{1}$, but also for all $u_{1}\in\R^{d}$ with $u_{1}\neq \bold{0}$ or $w_{1}$.
So it follows from (\ref{eq:compatibility}) that the left hand side of (\ref{eq:compatibility2}) is bounded $O_{d,R}(1)$ times
\begin{equation}\nonumber
\begin{split}
\int_{B_{d}(R)}\frac{du_1}{|u_1|\,|w_{1}-u_1|}
 \leq 
 \left(\int_{B_{d}(R)}|u_1|^{-2}\,du_1\right)^{1/2}
 \left(\int_{B_{d}(R)}|w_{1}-u_1|^{-2}\,du_1\right)^{1/2}=O_{d,R}(1).
 \end{split}
\end{equation}
\end{proof}

\begin{proof}[Proof of Proposition \ref{prop:subspace-rectangle}]
By linearity, we may assume without loss of generality that $\|a\|_\infty\leq 1$.
Since both sides of (\ref{eq:subspace-rectangle}) remain invariant if we replace $y_{1},\dots,y_{r}$ by any basis of $\sp_{\R}\{y_{1},\dots,y_{r}\}$. So we may assume without loss of generality that $\wedge_{d,k}(\y)=1$.
Since $\wedge_{d,k}(\y)=1$ and since  both sides of (\ref{eq:subspace-rectangle}) remains invariant if we replace $\y$ and $f$ by $(Uy_{1},\dots,Uy_{r})$ and $F\circ U^{-1}$ for any orthonormal linear transformation $U\colon\R^{d}\to\R^{d}$, we may assume without loss of generality that $y_{i}=e_{i}$ for $1\leq i\leq r$.

Let $\tilde{S}_{\y,(u_{1},v_{1})}$ be the set of zeros of the polynomial family $$\{h\cdot y_{i},h\cdot k, (h+u_{1})\cdot (k+v_{1})\colon 1\leq i\leq r\}$$ in the variables $(h,k)\in\R^{2d}$ and $\tilde{\omega}_{\y,(u_{1},v_{1})}$ be its Leray measure. 
Then by Propositions \ref{eq:ambient-change},
\begin{equation}\label{rraa1}
\begin{split}
&\quad |\mathcal R_{\y,a}(f)|^{2}
=\Bigl\vert \int_{B} f(x)\int_{\tilde{S}_{\y}}
     a(h,k)\overline{f}(x+h)\overline{f}(x+k)f(x+h+k)\,d\tilde{\omega}_{\y}(h,k)\,dx\Bigr\vert^{2}
\\&\ll_{B,d}  \int_{\R^{d}} \Bigl\vert \int_{\tilde{S}_{\y}}
     a(h,k)\overline{f}(x+h)\overline{f}(x+k)f(x+h+k)\,d\tilde{\omega}_{\y}(h,k)\Bigr\vert^{2}\,dx 
     \\&=\int_{\R^{d}} \int_{\tilde{S}_{\y}^{2}}
     \Delta_{(u_{1},v_{1})}a(h,k)\Delta_{u_{1}}\overline{f}(x+h)\Delta_{v_{1}}\overline{f}(x+k)\Delta_{u_{1}+v_{1}}f(x+h+k)\,d\tilde{\omega}_{\y}^{2}(h,k,h+u_{1},k+v_{1})\,dx 
     \\&=\int_{\R^{d}} \int_{\tilde{S}_{\y}^{2}}
     \Delta_{(u_{1},v_{1})}a(h,k)\Delta_{u_{1}}\overline{f}(y)\Delta_{v_{1}}\overline{f}(y+k-h)\Delta_{u_{1}+v_{1}}f(y+k)\,d\tilde{\omega}_{\y}^{2}(h,k,h+u_{1},k+v_{1})\,dy
     \\&=\int_{\R^{2d}}\int_{V_{\y}} \Delta_{u_{1}}\overline{f}(y)\int_{\tilde{\mathcal{S}}_{\y,(u_{1},v_{1})}}
     \Delta_{(u_{1},v_{1})}a(h,k)\Delta_{v_{1}}\overline{f}(y+k-h)\Delta_{u_{1}+v_{1}}f(y+k) \,d\tilde{\omega}_{\y,(u_{1},v_{1})}(h,k)\,dm_{\y}(u_{1})\,d(v_{1},y).
\end{split}
\end{equation}

By Lemma \ref{lsubspaceleray},
$$\int_{B_{d}(C)^{2}}\int_{V_{\y}\cap B_{d}(C)} 1\,dm_{\y}(u_{1})\,d(v_{1},y)\ll_{C,d} \int_{B_{d}(C)^{2}}\vert y\vert^{-1}\,d(v_{1},y)\ll_{C,d}1$$
for all $C>0$. 
By  the boundedness of the supports of $f$ and $a$, the square of right hand side of (\ref{rraa1}) and thus $|\mathcal R_{\y,a}(f)|^{4}$ can be bounded by $O_{B,d,R}(1)$ times
\begin{equation}\label{rraa2}
\begin{split}
&\quad  \int_{\R^{3d}}\int_{V_{\y}} \Bigl\vert\int_{\tilde{\mathcal{S}}_{\y,(u_{1},v_{1})}}
     \Delta_{(u_{1},v_{1})}a(h,k)\Delta_{v_{1}}\overline{f}(y+k-h)\Delta_{u_{1}+v_{1}}f(y+k) \,d\tilde{\omega}_{\y,(u_{1},v_{1})}(h,k)\Bigr\vert^{2}\,dm_{\y}(u_{1})\,d(v_{1},y)
     \\&=\int_{\R^{2d}}\int_{V_{\y}} \int_{\tilde{\mathcal{S}}^{2}_{\y,(u_{1},v_{1})}}
     \Delta_{(u_{1},v_{1}),(u_{2},v_{2})}a(h,k)\Delta_{v_{1},v_{2}-u_{2}}\overline{f}(y+k-h)\Delta_{u_{1}+v_{1},v_{2}}f(y+k) 
     \\&\qquad\,d\tilde{\omega}^{2}_{\y,(u_{1},v_{1})}(h,k,h+u_{2},k+v_{2})\,dm_{\y}(u_{1})\,d(v_{1},y)
  \\&=\int_{\mathcal{S}}\int_{\R^{d}}\Delta_{w_{1}-u_{1},w_{2}-u_{2}}\overline{f}(z)\int_{V_{\y}}
     F(h,u_{1},u_{2})
    \Delta_{w_{1},w_{2}}f(z+h) 
 \,dm_{\y}(h)\,dz\,d\omega(u_{1},w_{1},u_{2},w_{2})
   \\&=\int_{\mathcal{S}\cap B_{d}(C_{0})^{4}}\int_{B_{d}(C_{0})}\Delta_{w_{1}-u_{1},w_{2}-u_{2}}\overline{f}(z)\int_{V_{\y}\cap B_{d}(C_{0})}
     F(h,u_{1},u_{2})
    \Delta_{w_{1},w_{2}}f(z+h) 
 \,dm_{\y}(h)\,dz\,d\omega(u_{1},w_{1},u_{2},w_{2})
\end{split}
\end{equation}
for some $C_{0}>0$ depending only on $B,d,R$,
where
$z:=y+k-h$, $w_{1}:=u_{1}+v_{1}$, $w_{2}:=v_{2}$, 
\begin{equation}\nonumber
\begin{split}
F(h,u_{1},u_{2}):=\int_{\mathcal{S}_{u_{1},w_{1},u_{2},w_{2},h}}\Delta_{(u_{1},w_{1}-u_{1}),(u_{2},w_{2})}a(h,k)\,d\omega_{u_{1},w_{1},u_{2},w_{2},h}(k),
\end{split}
\end{equation}
  $\mathcal{S}$ is the set of zeros of the polynomial family 
$$\{u_{1}\cdot w_{2}+u_{2}\cdot (w_{1}-u_{1}),u_{j}\cdot y_{i}\colon 1\leq j\leq 2, 1\leq i\leq r\}$$
in the variables $(u_{1},w_{1},u_{2},w_{2})\in\R^{4d}$ with  $\omega$ being its Leray measure and
  $\mathcal{S}_{u_{1},w_{1},u_{2},w_{2},h}$ is the set of zeros of the polynomial family 
$$\{k\cdot h, (k+w_{1}-u_{1})\cdot (h+u_{1}),(k+w_{2})\cdot (h+u_{2})\}$$
in the variable $k\in\R^{d}$ with  $\omega_{u_{1},w_{1},u_{2},w_{2},h}$ being its Leray measure.
We remark that the second equality in (\ref{rraa2}) is obtained by first applying a change of variable using Proposition \ref{eq:ambient-change},  and the applying Proposition \ref{prop:fubini}  for the polynomial family
$$\{u_{1}\cdot w_{2}+u_{2}\cdot (w_{1}-u_{1}),h\cdot y_{i},u_{j}\cdot y_{i},k\cdot h, (k+w_{1}-u_{1})\cdot (h+u_{1}),(k+w_{2})\cdot (h+u_{2})\colon 1\leq j\leq 2, 1\leq i\leq r\},$$
where the involved partitions of variables can be checked easily to be admissible and thus regular by Proposition \ref{prop:fubini1}.
  
 Since $d\geq 4$ and $y_{i}=e_{i}$ for $1\leq i\leq r$,  it is not hard to deduce from  Lemma \ref{lem:compatibility} that 
 $$\int_{\mathcal{S}\cap B_{d}(C_{0})^{4}}\vert u_{1}\wedge u_{2}\vert^{-1}\,d\omega(u_{1},w_{1},u_{2},w_{2})=O_{B,d,R}(1).$$
 By Cauchy-Schwartz inequality and Proposition \ref{eq:ambient-change},
  the square of right hand side of (\ref{rraa2}) and thus $|\mathcal R_{\y,a}(f)|^{8}$ can be bounded by $O_{B,d,R}(1)$ times
\begin{equation}\label{rraa3}
\begin{split}
&\quad 
 \int_{\mathcal{S}\cap B_{d}(C_{0})^{4}}\vert u_{1}\wedge u_{2}\vert\int_{B_{d}(C_{0})}\Bigl\vert\int_{V_{\y}\cap B_{d}(C_{0})}
     F(h,u_{1},u_{2})
    \Delta_{w_{1},w_{2}}f(z+h) 
 \,dm_{\y}(h)\Bigr\vert^{2}\,dz\,d\omega(u_{1},w_{1},u_{2},w_{2})
 \\&=\int_{\mathcal{S}\cap B_{d}(C_{0})^{4}}\vert u_{1}\wedge u_{2}\vert\int_{B_{d}(C_{0})}\int_{V^{2}_{\y}\cap B_{d}(C_{0})^{2}}
      F(h+w_{3},u_{1},u_{2})F(h,u_{1},u_{2})
    \\&\qquad\Delta_{w_{1},w_{2},w_{3}}f(z+h) 
 \,dm_{\y}^{2}(h,w_{3})\,dz\,d\omega(u_{1},w_{1},u_{2},w_{2})
 \\&=\int_{\mathcal{S}\cap B_{d}(C_{0})^{4}}\vert u_{1}\wedge u_{2}\vert\int_{B_{d}(C_{0})}\int_{V^{2}_{\y}\cap B_{d}(C_{0})^{2}}
      F(h+w_{3},u_{1},u_{2})F(h,u_{1},u_{2})
   \\&\qquad \Delta_{w_{1},w_{2},w_{3}}f(x) 
 \,dm_{\y}^{2}(h,w_{3})\,dx\,d\omega(u_{1},w_{1},u_{2},w_{2})
 \\&=\int_{V_{\y}\cap B_{d}(C_{0})}\int_{B_{d}(C_{0})^{2}} \tilde{F}(w_{1},w_{2},w_{3}) \Bigl(\int_{\R^{d}} \Delta_{w_{1},w_{2},w_{3}}f(x)\,dx\Bigr)\,d(w_{1},w_{2})\,d m_{\y}(w_{3}),
\end{split}
\end{equation}
where
$$\tilde{F}(w_{1},w_{2},w_{3}):=\int_{\mathcal{S}_{w_{1},w_{2}}\cap B_{d}(C_{0})^{2}}\vert u_{1}\wedge u_{2}\vert\int_{V_{\y}\cap B_{d}(C_{0})} F(h+w_{3},u_{1},u_{2})F(h,u_{1},u_{2})\,dm_{\y}(h)\,d\omega_{w_{1},w_{2}}(u_{1},u_{2}),$$
$\mathcal{S}_{w_{1},w_{2}}$ is the set of zeros of the polynomial family 
$$\{u_{1}\cdot w_{2}+u_{2}\cdot (w_{1}-u_{1}),u_{j}\cdot y_{i}\colon 1\leq j\leq 2, 1\leq i\leq r\}$$
in the variables $(u_{1},u_{2})\in\R^{2d}$ with  $\omega_{w_{1},w_{2}}$ being its Leray measure. We remark that the last equality in (\ref{rraa3}) is obtained by applying Proposition \ref{prop:fubini}  for the polynomial family
$$\{u_{1}\cdot w_{2}+u_{2}\cdot (w_{1}-u_{1}),u_{j}\cdot y_{i}, h\cdot y_{i},w_{3}\cdot y_{i}\colon 1\leq j\leq 2, 1\leq i\leq r\},$$
where the involved partitions of variables can be checked easily to be admissible and thus regular by Proposition \ref{prop:fubini1}.

We claim that $\vert\tilde{F}(w_{1},w_{2},w_{3})\vert=O_{B,d,R}(1)$ for all $w_{1},w_{2}\in B_{d}(C_{0})$ and $w_{3}\in V_{\y}\cap B_{d}(C_{0})$. If so, then 
 \begin{equation}\label{rraa4}
\begin{split}
\int_{V_{\y}\cap B_{d}(C_{0})}\int_{B_{d}(C_{0})^{2}}  \vert  \tilde{F}(w_{1},w_{2},w_{3})\vert^{2}\,d(w_{1},w_{2})\,d m_{\y}(w_{3})=O_{B,d,R}(1).
\end{split}
\end{equation}
By the Cauchy-Schwartz inequality and (\ref{rraa4}),  the square of right hand side of (\ref{rraa3}) and thus $|\mathcal R_{\y,a}(f)|^{16}$ can be bounded by $O_{B,d,R}(1)$ times
\begin{equation}\nonumber
\begin{split}
&\quad  \int_{V_{\y}}\int_{\R^{2d}} \Bigr\vert\int_{\R^{d}} \Delta_{w_{1},w_{2},w_{3}}f(x)\,dx\Bigr\vert^{2}\,d(w_{1},w_{2})\,d m_{\y}(w_{3}),
\end{split}
\end{equation}
which is exactly the right hand side of (\ref{eq:subspace-rectangle}). So it remains to prove the claim.

\

By Cauchy-Schwartz inequality and  Proposition \ref{eq:ambient-change},  
\begin{equation}\label{fwww}
\begin{split}
&\quad  \vert \tilde{F}(w_{1},w_{2},w_{3})\vert
\leq
 \int_{\mathcal{S}_{w_{1},w_{2}}\cap B_{d}(C_{0})^{2}}\vert u_{1}\wedge u_{2}\vert\int_{V_{\y}\cap B_{d}(C_{0})} \vert F(h,u_{1},u_{2})\vert^{2}\,dm_{\y}(h)\,d\omega_{w_{1},w_{2}}(u_{1},u_{2})
\\&\leq \int_{\mathcal{S}_{w_{1},w_{2}}\cap B_{d}(C_{0})^{2}}\vert u_{1}\wedge u_{2}\vert\int_{V_{\y}\cap B_{d}(C_{0})}  \omega_{u_{1},w_{1},u_{2},w_{2},h}(\mathcal{S}_{u_{1},w_{1},u_{2},w_{2},h}\cap B_{d}(C_{0}))^{2}\,dm_{\y}(h)\,d\omega_{w_{1},w_{2}}(u_{1},u_{2})
\\&=\int_{\tilde{\mathcal{S}}_{w_{1},w_{2}}\cap B_{d}(C_{0})^{5}}\vert u_{1}\wedge u_{2}\vert\,d \tilde{\omega}_{w_{1},w_{2}}(u_{1},u_{2},k_{1},k_{2},h),
\end{split}
\end{equation}
where 
$\tilde{\mathcal{F}}_{w_{1},w_{2}}$ is the polynomial family in the variables $(u_{1},u_{2},k_{1},k_{2},h)\in\R^{5d}$ consisting of the following functions:
\begin{itemize}
     \item $u_{1}\cdot w_{2}+u_{2}\cdot (w_{1}-u_{1}),u_{j}\cdot y_{i}$ for $1\leq j\leq 2, 1\leq i\leq r$;
    \item $h\cdot y_{i}, k_{j}\cdot h, (k_{j}+w_{1}-u_{1})\cdot (h+u_{1}),(k_{j}+w_{2})\cdot (h+u_{2})$ for $1\leq i\leq r,1\leq j\leq 2$,
\end{itemize}
$\tilde{\mathcal{S}}_{w_{1},w_{2}}$ is the set of zeros of $\tilde{\mathcal{F}}_{w_{1},w_{2}}$ and $\tilde{\omega}_{w_{1},w_{2}}$ is its Leray measure. We remark that the last equality in (\ref{fwww}) is obtained by applying Proposition \ref{prop:fubini}  for the polynomial family
$\tilde{\mathcal{F}}_{w_{1},w_{2}}$, where the involved partitions of variables can be checked easily to be admissible and thus regular by Proposition \ref{prop:fubini1}.

Since $y_{i}=e_{i}$ for $1\leq i\leq r$, writing $q'$ to the the last $d-r$ coordinates of $q$ for $q\in\{w_{1},w_{2},u_{1},u_{2},k_{1},k_{2},h\}$, we may bounded 
the right hand side of (\ref{fwww}) by $O_{B,d,R}(1)$ times
\begin{equation}\label{fwww2}
\begin{split}
\int_{\tilde{\mathcal{S}}_{w'_{1},w'_{2}}\cap B_{d-r}(C_{0})^{5}}\vert u'_{1}\wedge u'_{2}\vert\,d \tilde{\omega}_{w'_{1},w'_{2}}(u'_{1},u'_{2},k'_{1},k'_{2},h'),
\end{split}
\end{equation}
 where
$\tilde{\mathcal{F}}_{w'_{1},w'_{2}}$ is the polynomial family in the variables $(u'_{1},u'_{2},k'_{1},k'_{2},h')\in\R^{5(d-r)}$ consisting of the following functions:
\begin{itemize}
     \item $u'_{1}\cdot w'_{2}+u'_{2}\cdot (w'_{1}-u'_{1})$;
    \item $k'_{j}\cdot h', (k'_{j}+w'_{1}-u'_{1})\cdot (h'+u'_{1}),(k'_{j}+w'_{2})\cdot (h'+u'_{2})$ for $1\leq j\leq 2$.
\end{itemize}

Fix $w'_{1},w'_{2}\in B_{d-r}(C_{0})$. Let $\mathcal{F}:=\{u'_{1}\cdot w'_{2}+u'_{2}\cdot (w'_{1}-u'_{1})\}$ denote the polynomial family in the variables $(u'_{1},u'_{2})\in\R^{2(d-r)}$. Let $\mathcal{S}$ be its set of zeros and $\omega$ be its Leray measure. For $(u'_{1},u'_{2})\in\mathcal{S}$ and $h'\in\R^{d-r}$, let $$\mathcal{F}_{u'_{1},u'_{2},h'}:=\{k'\cdot h', (k'+w'_{1}-u'_{1})\cdot (h'+u'_{1}),(k'+w'_{2})\cdot (h'+u'_{2})\}$$
be the polynomial family in the variable $k'\in\R^{d-r}$. Let $\mathcal{S}_{u'_{1},u'_{2},h'}$ be its set of zeros and $\omega_{u'_{1},u'_{2},h'}$ be its Leray measure. 
By Lemma \ref{lsubspaceleray},
$$\omega_{u'_{1},u'_{2},h'}(\mathcal{S}_{u'_{1},u'_{2},h'}\cap B_{d-r}(C_{0}))\approx_{d-r}{C'}^{d-r}\vert h'\wedge u'_{1}\wedge u'_{2}\vert^{-1}\ll_{B,d,r}\vert h'\wedge u'_{1}\wedge u'_{2}\vert^{-1}.$$
Then we may bound (\ref{fwww2}) by 
\begin{equation}\nonumber
\begin{split}
&\quad \int_{\mathcal{S}\cap B_{d-r}(C_{0})^{2}}\vert u'_{1}\wedge u'_{2}\vert\int_{B_{d-r}(C_{0})}\omega_{u'_{1},u'_{2},h'}(\mathcal{S}_{u'_{1},u'_{2},h'}\cap B_{d-r}(C_{0}))^{2}\,dh'\,d\omega(u'_{1},u'_{2})
\\&\ll_{B,d,R}\int_{\mathcal{S}\cap B_{d-r}(C_{0})^{2}}\vert u'_{1}\wedge u'_{2}\vert\int_{B_{d-r}(C_{0})}\vert h'\wedge u'_{1}\wedge u'_{2}\vert^{-2}\,dh'\,d\omega(u'_{1},u'_{2})
\\&=\int_{\mathcal{S}\cap B_{d-r}(C_{0})^{2}}\vert u'_{1}\wedge u'_{2}\vert^{-1}\int_{B_{d-r}(C_{0})} \text{dist}(h',\sp_{\R}\{u'_{1},u'_{2}\})^{-2}\,dh'\,d\omega(u'_{1},u'_{2})
\\&\ll_{B,d,R} \int_{\mathcal{S}\cap B_{d-r}(C_{0})^{2}}\vert u'_{1}\wedge u'_{2}\vert^{-1}\,d\omega(u'_{1},u'_{2})=O_{B,d,R}(1),
\end{split}
\end{equation}
where the equality follows from (\ref{winduc}) and the last inequality follows from Lemma \ref{lem:compatibility} since $d-r\geq 4$. We are done.
\end{proof}

\subsection{Proof of Proposition \ref{prop:unit-comparison} for $s>2$}
\label{sec:star-removal}
Let $r,\ell\in\N_{0}$ and $a\colon\R^{d(r+\ell+1)}\to\C, f\colon\R^{d}\to\C$ be Lebesgue measurable maps.
For 
$\y:=(y_1,\ldots,y_r)\in\R^{dr}$ and $\bold{z}:=(z_1,\ldots,z_\ell)\in\R^{d\ell}$, define 
\begin{equation}\nonumber
 \Lambda_{r+1,\ell}^{a}(f):=\int_{\mathcal{S}_{r,\ell+1,\perp}} a(h,\y,\bold{z})\Delta_{h,\y,\bold{z}}f(x)
       \,d\omega_{r,\ell+1,\perp}(h,\y,\bold{z},x)
\end{equation}
whenever the integral on the right hand side is well defined,
where $\mathcal{S}_{r,\ell+1,\perp}$ is the set of zeros of the polynomial family $\mathcal{F}_{r,\ell+1,\perp}:=\{h\cdot y_{i}=0\colon 1\leq i\leq r\}$ in the variables $(h,\y,\bold{z},x)$ and $\omega_{r,\ell+1,\perp}$ is its Leray measure. Clearly $\mathcal{F}_{r,\ell+1,\perp}$ is an independent $(r+\ell+2)$-quadratic family.

If we run an induction argument on $s$ to prove Proposition \ref{prop:unit-comparison}, we will quickly run into integrations of the form $\Lambda_{s,0}^{a}(f)$. To handle such an expression our strategy is to apply  Proposition \ref{prop:subspace-rectangle} repeatedly to remove the restrictions $y_{i}\cdot h_{s}=0, 1\leq i\leq s-1$ one at a time, at the cost of generating extra derivatives in the variable $\bold{z}$. To be more precise, we have

\begin{prop}\label{prop:star-removal}
Let $d,r\in\N,\ell\in\N_{0}$ with $d\geq r+4$, $a\colon\R^{d(r+\ell+1)}\to\C, f\colon\R^{d}\to\C$ be Lebesgue measurable maps with $\vert f\vert$ bounded by 1 and supported on a cube $B\subseteq\R^{d}$. 
Then 
\begin{equation}\nonumber
 |\Lambda_{r+1,\ell}^{a}(f)|^{16}
 \leq C\|a\|_\infty^{16}\Lambda_{r,\ell+3}(f)
\end{equation}
for some $C=C(B,d,r,\ell)$.
\end{prop}

\begin{proof}
If $r=1$ and $\ell=0$, then the conclusion follows from  Proposition \ref{prop:subspace-rectangle}. So from now on we assume that $r+\ell-1\geq 1$.
 Since $f$ is supported on $B$, 
there exists some cube $B'\subseteq\R^{d}$ depending only of $B,d,r,\ell$ such that for all $x,h_{1},\dots,h_{\ell+3}\in\R^{d}$, the map $(x,h_{1},\dots,h_{\ell+3})\mapsto \Delta_{h_{1},\dots,h_{\ell+3}}f(x)$ is supported on ${B'}^{\ell+4}$.
So $\Lambda_{r+1,\ell}^{a}(f)$ is well defined.

By Proposition \ref{prop:fubini}, we may rewrite $\Lambda_{r+1,\ell}^{a}(f)$ as 
\begin{equation}\nonumber
\begin{split}
    &\quad
    \Lambda_{r+1,\ell}^{a}(f)=\int_{\R^{d(r+\ell-1)}}\int_{\R^{d}}\int_{\tilde{\mathcal{S}}_{\y'}} a(h,\y,\bold{z})\Delta_{h,\y,\bold{z}}f(x) \,d\tilde{\omega}_{\y'}(h,y_{1})\,dx\,d(\y',\bold{z})
       \\&=\int_{{B'}^{r+\ell-1}} \int_{\R^{d}}\int_{\tilde{\mathcal{S}}_{\y'}} a(h,\y,\bold{z})\Delta_{h,\y,\bold{z}}f(x) \,d\tilde{\omega}_{\y'}(h,y_{1})\,dx\,d(\y',\bold{z})
       \\&=\int_{{B'}^{r+\ell-1}} \wedge_{d,r-1}(\y)^{-1}\mathcal{R}_{\y',a_{\y',\bold{z}}}(f_{\y',\bold{z}})\,d(\y',\bold{z}),
\end{split}
\end{equation}
where $\y':=(y_2,\ldots,y_r)$, $a_{\y',\bold{z}}(h,y_{1}):=a(h,\y,\bold{z})$ and $f_{\y',\bold{z}}(x):=\Delta_{\y',\bold{z}}f(x)$ (the involved partitions of variables can be checked easily to be admissible and thus regular by Proposition \ref{prop:fubini1}). So we may assume without loss of generality that $a$ is supported on $B'$. Since $d\geq r+2$, using the  relation (\ref{winduc})
repeatedly, it is not hard to show by induction that 
$$\int_{{B'}^{r+\ell-1}} \wedge_{d,r-1}(\y)^{-1}\,d(\y',\bold{z})=O_{B,d,r,\ell}(1).$$
So by Proposition \ref{prop:subspace-rectangle} and by applying Cauchy-Schwartz inequality 4 times, we have
\begin{equation}\nonumber
\begin{split}
    &\quad
    \vert\Lambda_{r+1,\ell}^{a}(f)\vert^{16}
       \ll_{B,d,r,\ell}\int_{{B'}^{r+\ell-1}} \wedge_{d,r-1}(\y)^{-1}\vert\mathcal{R}_{\y',a_{\y',\bold{z}}}(f_{\y',\bold{z}})\vert^{16}\,d(\y',\bold{z})
       \\& \ll_{B,d,r,\ell}\Vert a\Vert_{\infty}^{16}\int_{{B'}^{r+\ell-1}} \int_{V_{\y'}}\int_{\R^{4d}}\Delta_{h_{1},h_{2},h_{3},h}f_{\y',\bold{z}}(x)\, d m_{\y'}(h)\,d(x,h_{1},h_{2},h_{3})\,d(\y',\bold{z})
       \\& =\Vert a\Vert_{\infty}^{16}\int_{{B'}^{r+\ell-1}} \int_{V_{\y'}}\int_{\R^{4d}}\Delta_{\ell+1,\ell+2,\ell+3,h}f_{\y',\bold{z}}(x)\, d m_{\y'}(h)\,d(x,z_{\ell+1},z_{\ell+2},z_{\ell+3})\,d(\y',\bold{z}),
\end{split}
\end{equation}
 the right hand side of which is $\|a\|_\infty^{16}\Lambda_{r,\ell+3}(f)$ by Proposition \ref{prop:fubini} since $\Delta_{\ell+1,\ell+2,\ell+3,h}f_{\y',\bold{z}}(x)\neq 0$ only if $(\y',\bold{z})\in {B'}^{r+\ell-1}$ (again the involved partitions of variables can be checked easily to be admissible and thus regular by Proposition \ref{prop:fubini1}).
\end{proof}

If we apply Proposition \ref{prop:star-removal} repeatedly, we have:

\begin{coro}[Iteration of star removal]\label{cor:star-iteration}
Let the notations be the same as in Proposition \ref{prop:star-removal}.
 if $d\geq r+4$ and $r\geq1$, then
\begin{equation}\label{eq:star-iteration}
 |\Lambda_{r+1,\ell}^{a}(f)|^{16^r}
 \leq C\|a\|_\infty^{16^r}
             \Lambda_{1,\ell+3r}(f).
\end{equation}
\end{coro}

We are now ready to prove Proposition \ref{prop:unit-comparison}.

 \begin{proof}[Proof of Proposition \ref{prop:unit-comparison}]

We first show that 
\begin{equation}\label{eq:unit-comparison}
 |\mathcal E_{s,a}(f)|
 \leq C_{s,d,R}\|a\|_\infty
                   \|f\|_{U^{S_s}(\R^d)}^{\alpha_s}
\end{equation}
for some $S_{s}\geq s$  and $0<c_{s}\leq 1$ depending only on $s$ to be chosen later.

By homogeneity in $a$, we may assume that $\|a\|_\infty\leq1$. The case $s=2$ follows from Proposition \ref{prop:subspace-rectangle} by setting
$r=0$, $S_2=4$, and $\alpha_2=1$.
Assume the (\ref{eq:unit-comparison}) holds for $s-1\geq2$, and set
$q=S_{s-1},\alpha=\alpha_{s-1},
 P=2^q/\alpha.$
 
 For $h\in\R^{d}\backslash\{\bold{0}\}$, denote $e_{h,d}:=h/|h|$ and complete it into an orthogonal basis $e_{h,1},\dots,e_{h,d}$ on $\R^{d}$. 
 Let $L_{h}\colon \R^{d}\to\R^{d}$ be the map given by $L_{h}(n_{1},\dots,n_{d}):=n_{1}e_{h,1}+\dots+n_{d}e_{h,d}$. For $t\in\R$ and $u\in \R^{d-1}$ let 
 $$f_{h,t}(u):=f(L_{h}(u,t))\overline{f(L_{h}(u,t)+h)}.$$
  Since the determinant of $L_{h}$ is 1,  
 by Propositions \ref{eq:ambient-change} and \ref{prop:fubini},  we may rewrite $\mathcal E_{s,a}(f)$ as 
 \begin{equation}\nonumber
 \begin{split}
&\quad  \int_{\R^{2d}}\int_{\mathcal{S}_{s-1,\perp,h}}\prod_{\e\in\{0,1\}^{s-1}}\mathcal{C}^{\vert \e\vert}(f(x+\e\cdot\h)\overline{f}(x+\e\cdot\h+h)) a(\h,h)\,d\omega^{d}_{s-1,\perp,h}(\h)\,d(x,h)
\\&=\int_{\R^{2d}}\int_{\mathcal{S}_{s-1,\perp,h}}\prod_{\e\in\{0,1\}^{s-1}}\mathcal{C}^{\vert \e\vert}(f(L_{h}(u,t)+\e\cdot\h)\overline{f}(L_{h}(u,t)+\e\cdot\h+h)) a(\h,h)\,d\omega^{d}_{s-1,\perp,h}(\h)\,d(u,t,h),
      \end{split}
\end{equation}
where the involved partitions of variables can be checked easily to be admissible and thus regular by Proposition \ref{prop:fubini1}.
 Note that $\h=(h_{1},\dots,h_{s-1})\in \mathcal{S}_{s-1,\perp,h}$ if and only if $h_{i}=L_{h}(m_{i},0)$ for all $1\leq i\leq s-1$ for some $(m_{1},\dots,m_{s-1})\in \mathcal{S}^{d-1}_{s-1,\perp}$. On the other hand, if we use $\mathcal{S}_{h}$ to denote the set of zeros of the polynomial family $F_{h}:=\{n\cdot h\}$ in the variable $n\in\R^{d}$ and use $\omega_{h}$ to denote its Leray measure, then it is not hard to compute that
 \begin{equation}\label{llhh}
     \int_{\mathcal{S}_{h}} g\,d\omega_{h}=\frac{\det({L'}_{h}^{T}L'_{h})^{-1/2}}{\det(DF_{h}\cdot DF_{h}^{T})^{-1/2}}\int_{\R^{d-1}} g\circ L'_{h}\,dm_{d-1}
     =\frac{1}{\vert h\vert}\int_{\R^{d-1}} g\circ L'_{h}\,dm_{d-1}
 \end{equation}
 for any $\omega_{h}$-measurable function $g$, where $L'_{h}(n'):=L_{h}(n,0)$ for $n'\in\R^{d-1}$.
So we may further rewrite $\mathcal E_{s,a}(f)$ as
  \begin{equation}\nonumber
 \begin{split}
&\quad E_{s,a}(f)\approx_{d,s}\int_{B_{d}(C)^{2}}\vert h\vert^{-(s-1)}\int_{\mathcal{S}^{h}_{s-1,\perp}} \Delta_{m_{1},\dots,m_{s-1}}f_{h,t}(u) a_{h}(\h)\,d\omega^{d-1}_{s-1,\perp}(\h)\,d(u,t,h)      
\end{split}
\end{equation}
 for some 1-bounded function $a_{h}\colon\R^{(s-1)d}\to\R_{\geq 0}$ and some $C>0$ depending only on $d,R,s$. Since $\int_{B_{d}(C)}\vert h\vert^{-(s-1)}\,dh\approx_{d,R,s} 1$,
 by H\"older's inequality, the induction hypothesis and Proposition \ref{eq:ambient-change},  we have that 
 \begin{equation}\nonumber
 \begin{split}
&\quad\vert E_{s,a}(f)\vert^{P}\ll_{d,R,s}\int_{\R^{d}}\vert h\vert^{-(s-1)}\int_{\R}\Vert f_{h,t}\Vert_{U^{q}(\R^{d-1})}^{2^{q}}\,dt\,dh
\\&=\int_{\R^{d}}\vert h\vert^{-(s-1)}\int_{\R}\int_{\R^{(d-1)(q+1)}}\Delta_{\h}f_{h,t}(u)\,d(\h,u)\,dt\,dh
\\&=\int_{\R^{d}}\vert h\vert^{-(s-1)}\int_{\R}\int_{\R^{(d-1)(q+1)}}
\Delta_{L_{h}(h_{1},0),\dots,L_{h}(h_{q},0),h}f(L_{h}(u,t))
\,d(\h,u)\,dt\,dh
\\&=\int_{\R^{d}}\vert h\vert^{-(s-1)}\int_{\R^{d}}\int_{\R^{(d-1)q}}
\Delta_{L_{h}(h_{1},0),\dots,L_{h}(h_{q},0),h}f(x)\,d\h\,dx\,dh
\approx_{d,s}\Lambda_{q+1,0}^{b}(f),
      \end{split}
\end{equation}
 where $b(h):=\bold{1}_{B_{d}(C'R)}(h)\vert h\vert^{q-s+1}$ for some $C'>0$ depending only on $d$ and $s$ and we used (\ref{llhh}) in the last step. So $\Vert b\Vert_{\infty}=O_{d,R,s}(1)$.
 Applying Corollary \ref{cor:star-iteration}, now with $r=q$, we obtain
\begin{equation}\label{eq:slice-star-endpoint}
 |\mathcal E_{s,a}(f)|^{P16^q}
 \ll_{d,R,s}\Lambda_{1,3q}(f)
 =\|f\|_{U^{3q+1}(\R^d)}^{2^{3q+1}}.
\end{equation}
This completes the proof of (\ref{eq:unit-comparison}) by setting
 $S_s=3S_{s-1}+1$ and $\alpha_s=\alpha_{s-1}2^{\,1-2S_{s-1}}$,
where we start from $S_2=4$, $\alpha_2=1$. 
 
 \

We now complete the proof of Proposition \ref{prop:unit-comparison} without assuming the boundedness of $a$.
Let $a_M=\min(a,M)$. Then
\[
 |\mathcal E_{s,a}(f)
       -\mathcal E_{s,a_{M}}(f)|
 \leq\int(a-a_M)\,d\omega_{s,\perp}
 \leq M^{-1}\int a^{2}\,d\omega_{s,\perp}\leq M^{-1}.
\]
On the other hand, it follows from (\ref{eq:unit-comparison}) that
$$ |\mathcal E_{s,a_{M}}(f)|
 \leq C_{B,d,R,s}M
                   \|f\|_{U^{S_s}(\R^d)}^{\alpha_s}.$$
Writing $u=\|f\|_{U^{S_s}(\R^d)}$, we get
\begin{equation}\nonumber
 |\mathcal E_{s,a}(f)|
 \leq C_{B,d,R,s} M u^{\alpha_s}+M^{-1}.
\end{equation}
For $0<u\leq1$, take $M=u^{-\alpha_s/2}$. If $u=0$, let
$M\to\infty$. If $u>1$, use the bound by $ |\mathcal E_{s,a}(f)|\leq \int a\,d\omega_{s,\perp}=O_{d,R}(1)$. We are done. 
\end{proof}

        \section{Equidistribution theorems on nilmanifolds}\label{s:5}

\subsection{Background knowledge for nilmanifolds}\label{s:nil}  Let $G$ be a group and $g,h\in G$. Denote $[g,h]:=g^{-1}h^{-1}gh$. For subgroups $H,H'$ of $G$, let $[H,H']$ denote the group generated by $[h,h']$ for all $h\in H$ and $h'\in H'$.

\begin{defn}[Filtered group]
	Let $G$ be a group. A \emph{filtration} on $G$ is a collection $G_{\N}=(G_{i})_{i\in \N}$ of subgroups of $G$ indexed by $\N$ with $G_{0}=G$  such that  the following holds:
	\begin{enumerate}[(i)]
		\item for all $i,j\in \N$ with $i\leq j$, we have that $G_{i}\supseteq G_{j}$;
		\item  for all $i,j\in \N$, we have $[G_{i},G_{j}]\subseteq G_{i+j}$.
	\end{enumerate}	
	For $s\in \N$, we say that $G$ is a \emph{(nilpotent group} of \emph{degree} at most $s$ (or of \emph{degree} $\leq s$) with respect to some filtration  $(G_{i})_{i\in \N}$ if $G_{i}$ is trivial whenever $i>s$.\footnote{Unlike the convention in literature, for our convenience, we do not require $G_{0}=G$ to be the same as $G_{1}$.}
 \end{defn}

\begin{defn}[Nilmanifold]
	Let $\Gamma$ be a discrete and cocompact subgroup of a connected, simply-connected nilpotent Lie group $G$ with filtration $G_{\N}=(G_{i})_{i\in \N}$ such that $\Gamma_{i}:=\Gamma\cap G_{i}$ is a cocompact subgroup of $G_{i}$\footnote{In some papers, such $\Gamma_{i}$ is called a \emph{rational} subgroup of $G$.} for all $i\in \N$.
	Then we say that $G/\Gamma$ is a \emph{nilmanifold}, and we use $(G/\Gamma)_{\N}$ to denote the collection $(G_{i}/\Gamma_{i})_{i\in \N}$ (which is called the \emph{filtration} of $G/\Gamma$). We say that $G/\Gamma$ has degree $\leq s$  with respect to $(G/\Gamma)_{\N}$ if $G$ has degree $\leq s$  with respect to $G_{\N}$.
\end{defn}

\begin{defn}[Sub-nilmanifold]\label{1:id1}
	Let $G/\Gamma$ be a nilmanifold of degree $\leq s$ with filtration $G_{\N}$ and $H$ be a rational subgroup of $G$. Then $H/(H\cap \Gamma)$ is also  a nilmanifold of degree $\leq s$ with the filtration $H_{\N}$ given by $H_{i}:=G_{i}\cap H$ for all $i\in \N$. We say that  $H/(H\cap \Gamma)$ is a \emph{sub-nilmanifold} of $G/\Gamma$, $H_{\N}$ (or $(H/(H\cap \Gamma))_{\N}$) is the filtration \emph{induced by} $G_{\N}$ (or $(G/\Gamma)_{\N}$).
\end{defn}	


\begin{defn}[Product nilmanifold]\label{1:id4}
	Let $G/\Gamma$ and  $G'/\Gamma'$ be   nilmanifolds of degree $\leq s$ with filtration $G_{\N}$ and $G'_{\N}$. Then $G\times G'/\Gamma\times\Gamma'$ is also  a nilmanifold of degree $\leq s$ with the filtration $(G\times G'/\Gamma\times\Gamma')_{\N}$ given by $(G\times G'/\Gamma\times\Gamma')_{i}:=G_{i}\times G'_{i}/\Gamma_{i}\times \Gamma'_{i}$ for all $i\in \N$. We say that  $G\times G'/\Gamma\times\Gamma'$ is the \emph{product nilmanifold} of $G/\Gamma$ and $G'/\Gamma'$ and that $(G\times G'/\Gamma\times\Gamma')_{\N}$ is the filtration \emph{induced by} $G_{\N}$ and $G'_{\N}$.
\end{defn}

Every nilmanifold has an explicit algebraic description by using the Mal'cev basis:

\begin{defn} [Mal'cev basis]\label{1:Mal}
	Let $s\in\N_{+}$, $G/\Gamma$ be a  nilmanifold  of step at most $s$ with the  filtration  $(G_{i})_{i\in\N}$. Let $\dim(G)=m$ and $\dim(G_{i})=m_{i}$ for all $0\leq i\leq s$. A basis $\mathcal{X}:=\{X_{1},\dots,X_{m}\}$ for the Lie algebra $\log G$ of $G$ (over $\mathbb{R}$) is a \emph{Mal'cev basis} for $G/\Gamma$ adapted to the filtration $G_{\N}$ if
	\begin{itemize}
		\item for all $0\leq j\leq m-1$, $\log H_{j}:=\text{Span}_{\mathbb{R}}\{\xi_{j+1},\dots,\xi_{m}\}$ is a Lie algebra ideal of $\log G$ and so $H_{j}:=\exp(\log H_{j})$  is a normal Lie subgroup of $G;$
		\item $G_{i}=H_{m-m_{i}}$ for all $0\leq i\leq s$;
		\item the map $\psi^{-1}\colon \mathbb{R}^{m}\to G$ given by
		\begin{equation}\nonumber
		\psi^{-1}(t_{1},\dots,t_{m})=\exp(t_{1}X_{1})\dots\exp(t_{m}X_{m})
		\end{equation}	
		is a bijection;
		\item $\Gamma=\psi^{-1}(\Z^{m})$.
	\end{itemize}	
	We call $\psi$ the  \emph{Mal'cev coordinate map} with respect to the Mal'cev basis $\mathcal{X}$.
	If $g=\psi^{-1}(t_{1},\dots,t_{m})$, we say that $(t_{1},\dots,t_{m})$ are the \emph{Mal'cev coordinates} of $g$ with respect to $\mathcal{X}$. 
	
	We say that the Mal'cev basis $\mathcal{X}$  is \emph{$C$-rational} (or of \emph{complexity} at most $C$)  if all the structure constants $c_{i,j,k}$ in the relations
	   	$$[X_{i},X_{j}]=\sum_{k}c_{i,j,k}X_{k}$$
	   	are rational with complexity at most $C$.
\end{defn}

It is known that for every filtration $G_{\N}$ which is rational for $\Gamma$, there exists a Mal'cev basis adapted to it. See for example the discussion on pages 11--12 of \cite{GT12}.

For any $g\in G$, there is a unique way to write $g=g_{1}g_{2}$ where $\psi(g_{1})\in[0,1)^{m}$ and $g_{2}\in\Gamma$. We denote $\{g\}:=g_{1}$ and $[g]:=g_{2}$.

We use the following quantities to describe the complexities of the objected defined above.

 \begin{defn}[Notions of complexities for nilmanifolds]
Let $G/\Gamma$ be a nilmanifold with filtration $G_{\N}$ and a Mal'cev basis $\mathcal{X}=\{X_{1},\dots,X_{D}\}$ adapted to it. 
We say that  $G/\Gamma$ is of \emph{complexity} at most $C$ if the  Mal'cev basis $\mathcal{X}$ is $C$-rational and $\dim(G)\leq C$. 

 An element $g\in G$ is of \emph{complexity} at most $C$ (with respect to the Mal'cev coordinate map $\psi\colon G/\Gamma\to\R^{m}$) if $\psi(g)\in [-C,C]^{m}$.


 Let $G'\subseteq G$  be a closed connected subgroup. We say that  $G'$ is  of \emph{complexity} at most $C$ (relative to $\mathcal{X}$) if the Lie algebra $\log G$ has a basis consisting of linear combinations $\sum_{i}a_{i}X_{i}$ such that $a_{i}$ are rational numbers of complexity at most $C$.
\end{defn}

\begin{conv}
 Throughout this paper, all nilmanifolds are assumed to have a fixed filtration, Mal'cev basis and a smooth Riemannian metric induced by the Mal'cev basis. Therefore, we will simply say that a nilmanifold, Lipschitz function, sub-nilmanifold etc. is of complexity $C$ without mentioning the reference filtration and Mal'cev basis.
\end{conv}

\begin{defn}[Polynomial sequences]
	Let $d, k\in\N$ and $G$ be a connected simply-connected nilpotent Lie group. Let    $(G_{i})_{i\in\N}$ be a filtration of $G$. A map $g\colon \R^{d}\to G$ is a \emph{polynomial sequence} if
		$$\Delta_{h_{m}}\dots \Delta_{h_{1}} g(n)\in G_{m}$$
		 for all $m\in\N$ and $n,h_{1},\dots,h_{m}\in \R^{d}$.\footnote{Recall that $\Delta_{h}g(n):=g(n+h)g(n)^{-1}$
 for all $n, h\in \R^{d}$.}	
	
    The set of all polynomial sequences is denoted by $\poly(\R^{d}\to G_{\N})$, or $\poly(\R^{d}\to G)$ if there is no confusion with the filtration.
  \end{defn}

 For $g\in G$ and $t\in \R$, denote $g^{t}:=\exp(t\log(g))$. 
An equivalent way of saying that a function $g\colon \R^{d}\to G$ belongs to $\poly(\R^{d}\to G_{\N})$ is that $g$ admits a Taylor expansion of the form
\begin{equation}\nonumber
g(n_{1},\dots,n_{d})=\prod_{j_{1},\dots,j_{d}\in\N_{0}, j_{1}+\dots+j_{d}\leq s}g_{j_{1},\dots,j_{d}}^{n_{1}^{j_{1}}\dots n_{d}^{j_{d}}}
\end{equation}
for some $g_{j_{1},\dots,j_{d}}\in G_{j_{1}+\dots+j_{d}}$ (with any fixed order in $\N_{0}^{d}$).
Its proof  is similar to that of Lemma 6.7 of \cite{GT12}. We omit the details.

By Corollary B.4 of \cite{GTZ12}, $\poly(\R^{d}\to G_{\N})$ is a  group with respect to the pointwise multiplicative operation.
We refer the readers to Appendix B of \cite{GTZ12} for more properties for   polynomial sequences. 

\subsection{Statements of the main equidistribution theorems}

     In this section, we extend the equidistribution theorems in \cite{GT12,GT14,SunA} to the continuous setting. Analogs of the main results in this section has been done in \cite{SunA} in the finite field settings. Although there are new technical challenges in proving  equidistribution theorems in the continuous setting, the frame of its proof is similar to the finite field case. So we leave the proofs of the main results of this section to Appendices \ref{1a:s:pp9}, \ref{s:ggg} and \ref{s:eos} to prevent the readers from being distracted by technical details.

  Let
 $S_{\mathcal{F}}\subseteq \R^{d}$ be the set of zeros of a family $\mathcal{F}$ of polynomials endowed with the Leray measure $\omega_{\mathcal{F}}$. Let $\Omega\subseteq S_{\mathcal{F}}$ be a set with $0<\omega_{\mathcal{F}}(\Omega)<\infty$,   $G/\Gamma$ be a nilmanifold, and $g\colon\Omega\to G$ be a map.
We say that the sequence $(g(n)\Gamma)_{n\in \Omega}$ is \emph{$\d$-equidistributed} in $G/\Gamma$ with respect to $\omega_{\mathcal{F}}$ if 
$$\Bigl\vert\fint_{\Omega}F(g(n)\Gamma)\,d\omega_{\mathcal{F}}(n)-\int_{G/\Gamma} F\,dm_{G/\Gamma}\Bigr\vert\leq \d\Vert F\Vert_{\Lip}$$
for all $F$. The equidistribution property for polynomial sequences can be characterized by horizontal characters. 

\begin{defn}[Horizontal torus and character]
Let $G/\Gamma$ be a nilmanifold endowed with a Mal'cev basis $\mathcal{X}$.  The \emph{ horizontal torus} of $G/\Gamma$ is $G/[G,G]\Gamma$.
	A \emph{horizontal character} is a continuous homomorphism $\eta\colon G\to \R$ such that $\eta(\Gamma)\subseteq \Z$.
	When written in the coordinates relative to $\mathcal{X}$, we may write $\eta(g)=k\cdot \psi(g)$ for some unique $k=(k_{1},\dots,k_{m})\in\Z^{m}$, where $\psi\colon G\to \R^{m}$ is the coordinate map with respect to the Mal'cev basis  $\mathcal{X}$. We call the quantity $\Vert\eta\Vert:=\vert k\vert=\vert k_{1}\vert+\dots+\vert k_{m}\vert$ the \emph{complexity} of $\eta$ (with respect to $\mathcal{X}$). 
\end{defn}

We start with the Green-Tao's equidistribution theorem in the continuous setting. 

\begin{prop}\label{mainold}
    Let $g\colon\R^{d}\to \C$ be a polynomial sequence on an $s$-step nilmanifold of complexity at most $C$. If $(g(n)\Gamma)_{[N]^{d}}$ is not $\d$-equidistributed with respect to the Lebesgue measure, then there exists a non-trivial horizontal character $\eta\colon G\to\R$ of complexity at most $O_{C,\d,d,s}(1)$ and some $c\in\R$ such that 
    $\vert \eta\circ g(n)-c\vert\leq O_{C,\d,d,s}(1)$ for all $n\in [N]^{d}$.
  %
\end{prop}

 \begin{rem}\label{rema2}
In equidistribution theorems in literature, usually one use the $C^{\infty}$-norm instead of the absolute value to measure the complexity of $\eta\circ g$.
Let $p\colon \R^{d}\to\R$ be a polynomial given by 
$$p(n)=\sum_{i_{1},\dots,i_{d}\in\N_{0}}\alpha_{i_{1},\dots,i_{d}}n_{1}^{i_{1}}\dots n_{d}^{i_{d}}.$$
Recall that $C^{\infty}$-norm of $p$ in the discrete setting is defined to as
$$\Vert p\Vert_{\tilde{C}^{\infty}([N]^{d})}:=\max_{(i_{1},\dots,i_{d})\in\N^{d}_{0}\backslash\{(0,\dots,0)\}}N^{i_{1}+\dots+i_{d}}\Vert\alpha_{i_{1},\dots,i_{d}}\Vert_{\T}.$$
Similarly, one can define the $C^{\infty}$-norm of $p$ in the continuous setting  as
$$\Vert p\Vert_{C^{\infty}([N]^{d})}:=\max_{(i_{1},\dots,i_{d})\in\N^{d}_{0}\backslash\{(0,\dots,0)\}}N^{i_{1}+\dots+i_{d}}\vert\alpha_{i_{1},\dots,i_{d}}\vert.$$
However, by interpolation, it is not hard to see that 
 $\vert p(n)\vert\leq O_{C,\d,d,s}(1)$ for all $n\in [N]^{d}$ if and only if $\Vert p\Vert_{C^{\infty}([N]^{d})}\leq O_{C,\d,d,s}(1)$ (but with possible different constants $O_{C,\d,d,s}(1)$). So there is no need to introduce the $C^{\infty}$-norm  in the continuous setting, especially if we are not pursuing quantitative estimates.
%
%
\end{rem}

 \begin{proof}[Proof of Proposition \ref{mainold}]  
 We derive Proposition \ref{mainold}  from its discrete version in \cite{GT12}.
By rescaling, we may assume without loss of generality that $N=1$. Suppose that $(g(n)\Gamma)_{n\in [0,1]^{d}}$ is not $\d$-equidistributed on $G/\Gamma$. 
Similar to the argument in \cite{GT12,SunA}, we may also assume without loss of generality that $g(0)=e_{G}$.
 Then there exists $F$ of Lipschitz norm 1 with $\int_{G/\Gamma} F\,dm_{G/\Gamma}=0$ such that 
 $$\Bigl\vert\fint_{[0,1]^{d}} F(g(n)\Gamma)\,dn\Bigr\vert>\d.$$
 
 Since $F$ has Lipschitz norm 1, 
 by the continuity of $g$, for all $N\gg_{C,\d,d,s,g} 1$,\footnote{Here $N$ is dependent on $g$, but this will not cause an issue in our proof.} 
  we have that
  $$\Bigl\vert\frac{1}{N^{d}}\sum_{n\in \{1,\dots,N\}^{d}} F(g(\frac{n}{N})\Gamma)\,dn\Bigr\vert>\d/2.$$
  Since $g(\bold{0})=e_{G}$,
 by Theorem 8.6 of \cite{GT12}, there exists a non-trivial horizontal character $\eta_{N}\colon G\to\R$ of complexity $O_{C,\d,d,s}(1)$ such that $\Vert \eta_{N}\circ g(\frac{\cdot}{N})\Vert_{\tilde{C}^{\infty}[N]^{d}}\leq O_{C,\d,d,s}(1)$.
  By the pigeonhole principle, there exists a non-trivial horizontal character  $\eta\colon G\to\R$ of complexity $O_{C,\d,d,s}(1)$ such that $\Vert \eta\circ g(\frac{\cdot}{N})\Vert_{\tilde{C}^{\infty}([N]^{d})}\leq O_{C,\d,d,s}(1)$ for infinitely many $N\in\N$.
  Assuming that 
  $$\eta\circ g(n)=\sum_{i_{1},\dots,i_{d}\in\N_{0}}\alpha_{i_{1},\dots,i_{d}}n_{1}^{i_{1}}\dots n_{d}^{i_{d}},$$
  we have that for all $i_{1},\dots,i_{d}\in\N_{0}$ not all equal to zero,
$\Vert N^{-(i_{1}+\dots+i_{d})}\alpha_{i_{1},\dots,i_{d}}\Vert_{\T}=O_{C,\d,d,s}(N^{-(i_{1}+\dots+i_{d})})$   for infinitely many $N\in\N$, which implies that $\vert\alpha_{i_{1},\dots,i_{d}}\vert=O_{C,\d,d,s}(1)$ and we are done. 
\end{proof}

The following can be viewed as an extension of Theorem 1.1 of \cite{SunA} from the finite field setting to the continuous setting:

 \begin{thm}\label{mained1}
    Let $d,s\in\N$ with $d\gg_{s} 1,$ $K>0$ and $g\in\poly(\R^{d}\to G_{\N})$ be a polynomial sequence on an $s$-step nilmanifold   $G/\Gamma$ of complexity at most $C$.
    Let $\Omega\subseteq \R^{d}$ be a cap of the unit sphere of radius at least $K$ (meaning that $\Omega=S\cap B(x,r)$ for some $x\in S$ and $r\geq K$).
     If $(g(n)\Gamma)_{n\in \Omega}$ is not $\d$-equidistributed with respect the spherical measure $\sigma$, then there exists a non-trivial horizontal character $\eta\colon G\to\R$ of complexity at most $\ll_{C,\d,d,K} 1$ such that $\vert\eta\circ g(n)-c\vert\ll_{C,\d,d,K} 1$ for some $c\in\R$ for all $n\in S$.
\end{thm}

The proof of Theorem \ref{mained1} is left to Appendix \ref{1a:s:pp9}.
We are only interested in the special case of Theorem \ref{mained1} when $\Omega=S$. Even so, we need to prove the general case of  Theorem \ref{mained1} in order to make the induction work. See Remark \ref{capcap} for details.

 For  a $k$-dimensional simplex $\Delta=\{x_{0},\dots,x_{k}\}\subseteq \R^{d}$, let $\mathcal{S}_{\Delta}$ be the set of all $(y_{1},\dots,y_{k})\in\R^{kd}$ such that $(\bold{0},y_{1},\dots,y_{k})$ is congruent to $\Delta$. Let $\omega_{\Delta}$ denote the Leray measure of $\mathcal{S}_{\Delta}$. 
  
 The following is an extension of a special case of Theorem 10.6 of \cite{SunA} from the finite field setting to the continuous setting:

\begin{thm}\label{mained}
    Let $d,s,k_{1},k_{2}\in\N$ with $d\gg_{s,k_{1},k_{2}} 1$, $C,\d>0$, $g\in\poly(\R^{d(k_{1}+k_{2}+1)}\to G_{\N})$ be a polynomial sequence on an $s$-step nilmanifold   $G/\Gamma$ of complexity at most $C$.
    Let $\Delta,\Delta'\subseteq \R^{d}$ be simplexes of dimensions  $k_{1}$ and $k_{2}$ respectively.
    Let $1\leq k\leq k_{1}+k_{2}+1$ and let $\Omega$ and $\omega$ denote the projections of $\mathcal{S}_{\Delta}\times \mathcal{S}_{\Delta'}\times [0,1]^{d}$ and $\omega_{\Delta}\times \omega_{\Delta'}\times m_{d}$ onto the first $kd$ coordinates.
     If $(g(n)\Gamma)_{n\in \Omega}$ is not $\d$-equidistributed with respect to  $\omega$, then there exists a non-trivial horizontal character $\eta\colon G\to\R$ of complexity at most $O_{C,\d,d,s,c_{\Delta},c_{\Delta'}}(1)$  and some $c\in\R$
     such that $\vert \eta\circ g(n)-c\vert\leq O_{C,\d,d,s,\Delta,\Delta'}(1)$ for all $n\in \Omega$.
     
     In particular, this theorem applies to the pairs $(\Omega,\omega)=(\mathcal{S}_{\Delta},\omega_{\Delta}), (\mathcal{S}_{\Delta}\times \mathcal{S}_{\Delta'},\omega_{\Delta}\times\omega_{\Delta'})$ and $(\mathcal{S}_{\Delta}\times \mathcal{S}_{\Delta'}\times [0,1]^{d},\omega_{\Delta}\times\omega_{\Delta'}\times m_{d})$.
\end{thm}
    
The proof of Theorem \ref{mained} is left to Appendix \ref{s:eos}.

\section{Isolation of radical component}\label{s:6}
\subsection{A criterion for polynomial factorization}\label{s:61}

For a polynomial $P\colon\R^{d}\to\R$, we informally say that $P$ contains a \emph{radical component} if it contains a term of the form $(n\cdot n)R(n)$. In this project, it is important to isolate the radical component of a polynomial or polynomial sequence from the non-radical one.

First we need a good way to identify radical components.
  Let $P\colon\R^{d}\to\R$ be a  
       homogeneous polynomial of degree $s$. if $P(n)=(n\cdot n)R(n)$, then it is not hard to see that $\vert\Delta_{h_{s}}\dots\Delta_{h_{1}}P(n)\vert=0$  for any  pairwise orthogonal $h_{1},\dots,h_{s}\in \R^{d}$. 
       The converse of this property will serve as the formal definition for a polynomial to have a radical component. In fact, we have
       
 \begin{prop}\label{pnears0}
       Let $P\colon\R^{d}\to\R$ be a 
       homogeneous polynomial of degree $s$.
       Suppose that  for any  pairwise orthogonal $h_{1},\dots,h_{s}\in [-1,1]^{d}$,
	we have that 	
	$$\vert\Delta_{h_{s}}\dots\Delta_{h_{1}}P(n)\vert\leq C.$$
       Then there exists a  homogeneous polynomial $R\colon\R^{d} \to\R$  of degree $s-2$ such that $\vert P(n)-(n\cdot n)R(n)\vert\leq O_{d,s}(C)$ for all $n\in [0,1]^{d}$.
   \end{prop}

\begin{proof}
Assume without loss of generality that $2\leq s\leq d$.
Let $\mathcal P_s$ denote the space of real homogeneous
polynomials of degree $s$ on $\mathbb R^d$, and let
\[
  \mathcal H_s:=\{H\in\mathcal P_s:\Delta H=0\},
\]
be the space homogeneous degree-$s$ harmonic polynomials.

We use two facts about spherical harmonics:
\[
  \mathcal P_s=\mathcal H_s\oplus |n|^2\mathcal P_{s-2},
\]
and the irreducibility of the natural action of $O(d)$ on
$\mathcal H_s$, proved e.g. in
\cite[Proposition~2.2 and Theorem~2.9]{Koornwinder2008}, which says that the only $O(d)$-invariant subspaces of $H_s$ are $\{0\}$ and $H_s$.

First note that, for any polynomial $F$ of degree at most $s$,
\[
  \Delta_{h_1}\cdots\Delta_{h_s}F(n)
  =D_{h_1}\cdots D_{h_s}F(n),
\]
and this expression is independent of $n$. Indeed, applying
the fundamental theorem of calculus repeatedly gives
\[
  \Delta_{h_1}\cdots\Delta_{h_s}F(n)
  =\int_{[0,1]^s}
  D_{h_1}\cdots D_{h_s}F
  \left(n+\sum_{j=1}^s t_jh_j\right)\,dt,
\]
whose integrand is constant.

By the above decomposition, write
\[
  P(n)=(n\cdot n)R(n)+H(n),
  \qquad R\in\mathcal P_{s-2},\quad H\in\mathcal H_s.
\]
For pairwise orthogonal directions $h_1,\ldots,h_s$,
Leibniz' rule gives
\[
  D_{h_1}\cdots D_{h_s}\bigl((n\cdot n)R(n)\bigr)=0,
\]
hence,
\[
  D_{h_1}\cdots D_{h_s}H
  =\Delta_{h_1}\cdots\Delta_{h_s}P
\]
for every such tuple.

Let
\[
  N(H):=
  \sup_{\substack{h_1,\ldots,h_s\in\mathbb [-1,1]^d\\
                  \text{$h_{1},\dots,h_{s}$ are pairwise orthogonal}}}
  \bigl|D_{h_1}\cdots D_{h_s}H\bigr|.
\]
This is a finite seminorm on $\mathcal H_s$, since the space
of orthonormal $s$-tuples is compact and the expression being
maximized is continuous. We claim that $N$ is a norm.

Let
\[
  L_e(H):=D_{e_1}\cdots D_{e_s}H.
\]
This is a nonzero linear functional on $\mathcal H_s$, indeed 
the polynomial $H_0(n)=n_1\cdots n_d$ is harmonic and satisfies
$L_e(H_0)=1$.

Suppose now that $N(H)=0$. For every $U\in O(d)$,
the vectors $Ue_1,\ldots,Ue_s$ are orthonormal, and the
chain rule gives
\[
  L_e(H\circ U)=D_{Ue_1}\cdots D_{Ue_s}H=0.
\]
Thus
\[
  W_H:=\operatorname{span}\{H\circ U:U\in O(d)\}
  \subseteq\ker L_e.
\]
The space $W_H$ is an $O(d)$-invariant subspace of
$\mathcal H_s$. If $H\neq0$, then $W_H\neq\{0\}$, so
irreducibility implies $W_H=\mathcal H_s$. This contradicts
$L_e(H_0)=1$. Therefore $H=0$, proving the claim.

Since $\mathcal H_s$ is finite dimensional, norm equivalence
gives a constant $A_{d,s}$ such that
\[
  \sup_{|n|\leq1}|H(n)|\leq A_{d,s}N(H).
\]
The hypothesis and the preceding identities give $N(H)\leq C$.
Finally, homogeneity yields
\[
  \sup_{n\in[0,1]^d}|H(n)|
  \leq d^{s/2}\sup_{|n|\leq1}|H(n)|
  \leq d^{s/2}A_{d,s}C.
\]
Since $P(n)-(n\cdot n)R(n)=H(n)$, this proves the proposition.
\end{proof}


For technical reasons, we will also need to characterize for polynomials with $d+1$ variables their radical components with respect to the first $d$ variables.

\begin{defn}
We say that a polynomial  $P\colon\R^{d+1}\to\R$ of degree $s$ is \emph{$C$-almost partially radical} if for any $0\leq t\leq s$, any pairwise orthogonal $h_{1},\dots,h_{s-t}\in [-1,1]^{d+1}$ and any $h_{s-t+1},\dots,h_{s}\in [-1,1]$,
	we have that 	
	$$\vert\Delta_{(0,\dots,0,h_{s})}\dots\Delta_{(0,\dots,0,h_{s-t+1})}\Delta_{(h_{s-t},0)}\dots\Delta_{(h_{1},0)}P(n)\vert\leq C.$$
\end{defn}	

As a consequence of \ref{pnears0}, we have

 \begin{prop}\label{pnears}
Let $P\colon\R^{d+1}\to\R$ be a       homogeneous polynomial of degree $s$. If $P$ is $C$-almost partially radical,
       then there exists a  homogeneous polynomial $R\colon\R^{d+1} \to\R$  of degree $s-2$ such that $\vert P(n,m)-(n\cdot n)R(n,m)\vert\leq O_{d,s}(C)$ for all $n\in [0,1]^{d}$ and $m\in [0,1]$.
   \end{prop}
  \begin{proof}
      Write $P(n,m)=\sum_{t=0}^{s} P_{t}(n)m^{t}$ for some homogeneous polynomial $P_{t}$ of degree $s-t$. Then 
      $$\Delta_{(0,\dots,0,h_{s})}\dots\Delta_{(0,\dots,0,h_{s-t+1})}\Delta_{(h_{s-t},0)}\dots\Delta_{(h_{1},0)}P(n)=(t!h_{s-t+1}\dots h_{s})(\Delta_{h_{s-t}}\dots\Delta_{h_{1}}P_{t}(n)).$$
We are done by applying Proposition \ref{pnears0} for each $P_{t}$.
  \end{proof}

\subsection{Geometrically rational polynomial sequences}\label{s:62}

 In this subsection, we introduce a new definition to describe the rationality of polynomial sequences. In order to motive this definition, we examine a series of relevant notions of rationality. 
 
 Throughout this subsection, $G/\Gamma$  is an $s$-step nilmanifold, $d_{\ast}$ is either $d$ or $d+1$. For $g\in\poly(\R^{d_{\ast}}\to G)$, we write
 $g(n)=\prod_{j\in\N_{0}^{d_{\ast}},\vert j\vert\leq s}h_{j}^{n^{j}}$ for some $h_{j}\in G_{\vert j\vert}$. For $1\leq i\leq s$, we write $g_{i}(n)=\prod_{j\in\N_{0}^{d_{\ast}},\vert j\vert=i}h_{j}^{n^{j}}$.

 To help understanding the definitions, when introducing the notions, we will frequently refer to the following nilmanifold as an example:
 
 \begin{ex}\label{exex}
Let $G/\Gamma=\R/\Z$ with $G_{1}=\dots=G_{s}=\R$ and $G_{s+1}=\{0\}$. In this case a polynomial sequence is of the form $g(n)=\sum_{j\in\N_{0}^{d_{\ast}},\vert j\vert\leq s} h_{j}n^{j}$ for some $h_{j}\in \R$.
 \end{ex}
 
 We start with the notion of rationally from \cite{GT14}:
 
\begin{defn}[Irrationality]\label{ddf1}
  We say that $g\in \poly(\R^{d}\to G)$ is \emph{$C$-irrational on $G$} if there exist $1\leq i\leq s$   and a horizontal character $\eta\colon G\to \R$ which acts trivially on $G_{i+1}$ and non-trivially on $G_{i}$ of complexity at most $C$ such that $\vert\eta(h_{j})\vert\leq C$ for all $j\in\N_{0}^{d}$ with $\vert j\vert=i$.
\end{defn}

Definition \ref{ddf1} is similar to the rationality definition in \cite{GT14} with two small differences. The first difference is that we require the absolute value of $\eta(g_{j})$ to be small instead of its $\Vert\cdot\Vert_{\T}$-norm to be small, since we are in the continuous setting whereas \cite{GT14} deals with the discrete setting. The second difference is that while in \cite{GT14} $\eta$ is required to be an $i$-th horizontal character (which is called a Type-III horizontal character in \cite{SunD}), our definition essentially  insists that  $\eta$ be an $i$-th horizontal character  for the largest possible $i$.

As an example, a polynomial sequence in Example \ref{exex}  is $C$-rational if the leading coefficient is $\ll_{C} 1$. It follows from Proposition \ref{mainold} that irrationality implies equidistribution on $[0,1]^{d}$.
However,
irrationality in the sense Definition \ref{ddf1} is not good enough for our purpose since it does not imply equidistribution over spheres. For example, if $g(n)=t(n\cdot n)$ in Example \ref{exex} with $t\gg_{C} 1$, then $g$ is $C$-irrational. However, $(g(n) \mod 1)_{n\in\mathcal{S}}$ is not equidistributed on $\T$ such $g(n) \mod 1$ is constant on the unit sphere $\mathcal{S}$. In order to address this issue, we need the following definition:
 
\begin{defn}[Geometric irrationality]\label{ddf2}
  We say that $g\in \poly(\R^{d}\to G)$ is \emph{$C$-geometrically irrational on $G$} if there exist $1\leq i\leq s$   and a horizontal character $\eta\colon G\to \R$ which acts trivially on $G_{i+1}$ and non-trivially on $G_{i}$ of complexity at most $C$ such that $\vert\Delta_{u_{i}}\dots\Delta_{u_{1}}(\eta\circ g_{i})\vert\leq C$ for all pairwise orthogonal $u_{1},\dots,u_{i}\in [-1,1]^{d}$.
\end{defn}

As an example, if a polynomial sequence $g$ in Example \ref{exex} is $C$-geometrically rational on $G$, then by Proposition \ref{pnears0}, the highest degree terms of $g$ must be ``almost" divisible by $n\cdot n$. By Proposition \ref{mained1} geometric irrationality implies equidistribution on the unit sphere $\mathcal{S}$.

However, irrationality in the sense of Definition \ref{ddf2} is still not good enough for our purpose. For example, in Example \ref{exex}   geometric irrationality implies that $g(n)\approx (n\cdot n)g'(n)+e(n)$ for some polynomial  $g'$ and some error term $e$. Then $g(n)\approx g'(n)+e(n)$  when restricted to $\mathcal{S}$. Although $g'+e$ is simpler than $g$, this is does not imply that $g$ is equidistributed on $\T$ over $\mathcal{S}$ since there is no information on $g'$. To obtain the desired  equidistribution property, we need to assume that $g'$ is also geometrically irrational and thus $g'(n)\approx (n\cdot n)g''(n)+e'(n)$ for some polynomial  $g''$ and some error term $e'$. Eventually, we end up studying polynomials of the form $g(n)=e_{0}(n)+e_{1}(n)(n\cdot n)+e_{2}(n)(n\cdot n)^{2}+\dots$ with each $e_{i}$ staying away from multiples of $n\cdot n$. 

In order to better describe this phenomena, we lift the $d$-dimensional sequence $g$ to a $(d+1)$-dimensional sequence whose last coordinate is used to capture all the radical components $n\cdot n$. For example, if $g\colon\R^{d}\to \R$ is a map of the form 
$$g(n_{1},\dots,n_{d})=n_{1}n_{2}+(n\cdot n)(n_{3}+n_{4})+(n\cdot n)^{2}(n_{1}^{2}+n_{2}),$$
then we lift $g$ to the polynomial
$$\tilde{g}(n_{1},\dots,n_{d+1})=n_{1}n_{2}+n_{d+1}(n_{3}+n_{4})+n_{d+1}^{2}(n_{1}^{2}+n_{2}).$$
Then $g(n)=\tilde{g}(n,n\cdot n)$. Moreover, all the three components $n_{1}n_{2}$, $n_{3}+n_{4}$  and $n_{1}^{2}+n_{2}$ not multiples of $n\cdot n$. 
This leads to the following definition.

 \begin{defn}[Partial geometric irrationality]\label{ddf3}
  We say that $g\in \poly(\R^{d+1}\to G)$ is \emph{$C$-partially geometrically irrational on $G$} if there exist $1\leq i\leq s$   and a horizontal character $\eta\colon G\to \R$ which acts trivially on $G_{i+1}$ and non-trivially on $G_{i}$ of complexity at most $C$ such that $\eta\circ g_{i}$ is $C$-almost partially radical.
\end{defn}

As an example, if a polynomial sequence $g$ in Example \ref{exex} is $C$-partially geometrically rational on $G$, then by Proposition \ref{pnears}, 
we may write $g(n,n\cdot n)\approx g'(n,n\cdot n)$ for some polynomial $g'$ with lower dimensions.

Our next goal is to use the notions of rationality to study the joint equidistribution for polynomial sequences of the form $(g(L_{1}(n)),\dots,g(L_{k}(n)))_{n}$ where $L_{i}\colon\R^{m}\to\R^{d}$ are linear transformations.
Let $a_{1},\dots,a_{k}\in\Q$. If $g\colon \R^{d}\to\R$ is  irrational and of degree $s$, then an argument similar to Theorem 1.11 of \cite{GT14} implies that $((g(m),g(m+a_{1}n),\dots,g(m+a_{k}n))\mod 1)_{m,n\in [0,1]^{d}}$ is equidistributed on the subnilmanifold $H/(\Z\cap H)$ of $\R^{k+1}/\Z^{k+1}$, where $H_{s+1}:=\{\bold{0}\}$, and for $1\leq i\leq s$,
$H_{i}$ is the set of element of the form $(v_{0}h,\dots,v_{k}h)$ for some $h\in G_{i}$ and $v=(v_{0},\dots,v_{k})$ coming from the set $V_{i}:=\sp_{\R}\{(1,\dots,1), (0,a_{1}^{j},\dots,a_{k}^{j})\colon 1\leq j\leq i\}$. If $g(\lambda\cdot)\colon \R^{d}\to\R$ is geometrically irrational and of degree $s$ for some $\lambda\ll 1$, then an argument similar to Theorem 6.5 \cite{SunD} (or as a special case of Proposition \ref{4:orbitdesc2}) implies that $((g(m),g(m+a_{1}n),\dots,g(m+a_{k}n))\mod 1)_{m,n\in [0,1]^{d}, \vert m-n\vert=\lambda}$ is equidistributed on the same nilmanifold $H/(\Z\cap H)$. 

However, the arguments in  \cite{GT14,SunD} does not work for the case when $a_{1},\dots,a_{k}$ are not all rational. In this case, the subnilmanifold on which the sequence $((g(m),g(m+a_{1}n),\dots,g(m+a_{k}n))\mod 1)_{m,n}$ is equidistributed on depends not only of $a_{1},\dots,a_{k}$, but also on the coefficients of $g$.
For example, let $g\colon\R\to\R^{2}$ be the map given by $g(n)=(tn,\alpha tn)$  for some $\alpha\notin \Q$ and some  sufficiently large $t>0$ (for simplicity we remove the variable $m$). If $a=p/q$ is a rational number , then the sequence $(g(n),g(an))_{n\in [0,1]}$ is sufficiently equidistributed on $\{(x_{1},x_{2},x_{3},x_{4})\in\T^{4}\colon qx_{1}=px_{3}, qx_{2}=px_{4}\}$, which is nilmanifold independent of $\alpha$.
However, if $a=\sqrt{2}$, then when $\alpha,\sqrt{2}\alpha,\sqrt{2}$ and 1 are rationally independent, then the sequence $(g(n),g(an))_{n\in [0,1]}$ is sufficiently equidistributed on $\T^{4}$. On the other hand, when $a=\alpha=\sqrt{2}$, then 
the sequence $(g(n),g(an))_{n\in [0,1]}$ is sufficiently equidistributed on $\{(x_{1},x_{2},x_{3},x_{4})\in\T^{4}\colon x_{2}=x_{3}, 2x_{2}=x_{4}\}$.

To over come this difficulty, instead  of comsidering the irrationality  of a simple polynomial sequence $g$, we keep track its irrationality along the desired sequence $(g(L_{1}(n)),\dots,g(L_{k}(n)))_{n}$.
 
For $i\in\N$ and subspace $V$ of $\R^{k+s}$, define
$$V^{[i]}:=\sp_{\R}\{v_{1}\ast \dots\ast v_{i}\colon v_{1},\dots,v_{i}\in V\},$$
where $v\ast u$ denote the coordinate-wise products of vectors in $\R^{k+s}$.
If $(1,\dots,1)\in V$, then clearly we have the \emph{flag property}: $V=V^{[1]}\subseteq V^{[2]}\subseteq\dots$.
For $h\in G$ and $v=(v_{0},\dots,v_{k+s-1})\in \R^{k+s}$, denote $h^{v}:=(h^{v_{0}},\dots,h^{v_{k+s-1}})\in G^{k+s}$.
Based on the discussion above, we are now ready to state the correct notion of irrationality we need in this paper.

\begin{defn}[Partial geometric irrationality along subspaces]\label{def:pvv}
Let $V$ be a subspace of $\R^{k+s}$ containing $(1,\dots,1)$ and $H/\Gamma_{H}$ be a subnilmanifold of $G^{k+s}/\Gamma^{k+s}$, where we denote $\Gamma_{H}:=\Gamma^{k+s}\cap H$. 
We say that $H$ (or $H/\Gamma_{H}$) is a \emph{$V$-extension of $G$} if $[g_{i-j},g_{j}]^{v}\in H$ for all $i\in\N, 1\leq j\leq i-1$, $g_{i-j}\in G_{i-j}$,  $g_{j}\in G_{j}$ and $v\in V^{[i]}$.
We say that a polynomial sequence $g\in\poly(\R^{d+1}\to G_{\N})$ is \emph{$V$-compatible with $H$} if $h_{i}^{v_{i}}\in H_{\vert i\vert}$ for all $i\in\N_{0}^{d+1}$ and $v_{i}\in V^{[\vert i\vert]}$.

Let $t\in\N$ and $v\in V^{[t]}$.  Let $G_{t,v}$ be the set of $h\in G_{t}$ with $h^{v}\in H$. 
Let $\eta\colon H\to\R$ be a horizontal character. We define  $\eta_{v}(h):=\eta(h^{v})$ for all $h\in G_{t,v}$. 
Then for all $v\in V^{[t]}$, the map $\eta_{v}\circ g_{t}\colon\R^{d+1}\to\R$ is a well defined polynomial.  
Let $\mathcal{B}=\{v_{1},\dots,v_{k}\}$ be a basis of $V$.
Define $\mathcal{B}_{t}:=\{v_{1}^{a_{1}}\ast \dots\ast v_{k}^{a_{k}}\colon a_{i}\in\N_{0},a_{1}+\dots+a_{k}\leq t\}$ (where $\ast$ is the coordinate-wise multiplication).
 For $C>0$, we say that $g$ \emph{$C$-partially geometrically rational on $H$ with respect to $\mathcal{B}$} if there exist $1\leq t\leq s$ and a horizontal character $\eta\colon H\to\R$ of complexity at most  
$C$ acting trivially on $H_{t+1}$ and non-trivially on $H_{t}$ such that for all $v\in \mathcal{B}_{t}$, the map
 $\eta_{v}\circ g_{t}$ is $C$-almost partially radical. We say that $g$ is \emph{$C$-partially geometrically irrational on $H$ with respect to $\mathcal{B}$} if it is not $C$-partially geometrically rational on $H$ with respect to $\mathcal{B}$.
\end{defn}
 
 \begin{rem}
     Given a horizontal character $\eta\colon H\to\R$ and $v\in\R^{d+s}$, clearly $\eta_{v}$ is a group  homomorphism between $G_{t,v}$ and $\R$.\footnote{If $H$ is a $V$-extension of $G$, then  one can deduce from the Baker-Campbell-Hausdorff formula (C.1) of \cite{GT14} that $G_{t,v}$ is a group.} However,  this $\eta_{v}$  differs from the one defined in  \cite{GT14,SunD} in the following ways. The first is that the domain of $\eta_{v}$ is not the entire group $G$. The second is that $\eta_{v}$  it is not a horizontal character of $G/\Gamma$ because $\eta_{v}$ does not necessarily send $\Gamma$ to $\Z$ if $v\notin \Z^{k+s}$.
 \end{rem}

 \subsection{Geometric factorization theorems}\label{s:63}

In this section, we provide a factorization theorem for polynomial sequences in terms of partial geometric irrationality. 
For any $g\in\poly(\R^{d+1}\to G_{\N})$, denote $\hat{g}\colon\R^{d}\to G_{N}$ to be the map given by $\hat{g}(n):=g(n,n\cdot n)$ for all $n\in\R^{d}$. We caution the readers that  $\hat{g}$ is not necessarily a polynomial sequence in $\poly(\R^{d}\to G_{\N})$. However it can be regarded as a polynomial sequence in $\poly(\R^{d}\to G'_{\N})$ with $G'_{\N}$ being the filtration given by $G'_{i}:=G_{[i/2]}$ for all $i\in\N$.

  \begin{defn}[Smooth sequences]
      We say that $\e\colon\R^{d}\to G$ is \emph{$C$-smooth} if $d_{G/\Gamma}(\e(\bold{0}),e_{G})\leq C$ and  $d_{G/\Gamma}(\e(n),\e(n'))\leq C\vert n-n'\vert$ for all $n,n'\in [0,1]^{d}$.
      \end{defn}

\begin{prop}[Weak geometric factorization property I]\label{1b:facf3r2bws}
 Let $d,k,s\in\N$, $C,K>0$, and $\mathcal{F}\colon\R_{+}\to\R_{+}$ be a growth function.\footnote{A \emph{growth function} is a  strictly increasing map $\mathcal{F}\colon\R_{+}\to\R_{+}$ with $\mathcal{F}(n)\geq n$ for all $n\in\R_{+}$.} Let  $G/\Gamma$ be an $s$-step   nilmanifold of complexity at most $C$,
  $V$ be a subspace of $\R^{k+s}$ containing $(1,\dots,1)$ with a basis $\mathcal{B}$, and $H/\Gamma_{H}$ be a $V$-extension of $G$ of complexity at most $C$.
 Let $g\in\poly(\R^{d+1}\to G_{\N})$ be $V$-compatible with $H$.	If $g$ is $K$-partially geometrically rational on $H$ with respect to $\mathcal{B}$, then there exist
 a decomposition $g=\e g' \gamma$ such that
 \begin{itemize}
     \item  $\e\in\poly(\R^{d+1}\to G_{\N})$ is $O_{\mathcal{B},C,d,K,k,s}(1)$-smooth;
     \item $\gamma\in\poly(\R^{d+1}\to G_{\N})$ is such that $\hat{\gamma}(n)=e_{G}$ for all $n\in\R^{d}$;
     \item $H'/\Gamma_{H'}$ is a subnilmanifold of $H/\Gamma_{H}$ of complexity $O_{\mathcal{B},C,d,K,k,s}(1)$ and total dimension\footnote{The \emph{total dimension} of a nilmanifold $H/\Gamma_{H}$ is $\sum_{i=0}^{\infty}\dim(H_{i})$.}  strictly smaller  than that of $H/\Gamma_{H}$ such that $H'$ is a $V$-extension  of $G$;
     \item $g'\in\poly(\R^{d+1}\to G_{\N})$   is $V$-compatible with $H'$.
 \end{itemize}
   \end{prop}

    Essentially, Proposition \ref{1b:facf3r2bws} says that if $g$ has a radical component, then we can replace the $n\cdot n$ term by $n_{d+1}$ and reduce the total number of radical components. 

	 We may  apply Proposition \ref{1b:facf3r2bws} repeatedly to further require the map $g'$ in the decomposition to be $K$-partially geometrically irrational with respect to a subnilmanifold of $H'/\Gamma_{H'}$ of $H/\Gamma_{H}$ for some sufficiently large $K$. But such a result is not needed in this paper. However, the idea of iterating Proposition \ref{1b:facf3r2bws} to get better factorization result will be used in the proof of Proposition \ref{1b:facf3r3}.

  \begin{proof}[Proof of Proposition \ref{1b:facf3r2bws}]
Let $g\in\poly(\R^{d+1}\to G_{\N})$ be $V$-compatible with $H$.	
 We may use the Taylor expansion to write
	$$g(n,m)=\prod_{j\in\N^{d}_{0},j'\in\N_{0}}g_{j,j'}^{n^{j}m^{j'}}$$
	for some $g_{j,j'}\in G_{\vert j\vert+j'}$.
  
	Suppose that  $g$  $K$-partially geometrically rational on $H$ with respect to $\mathcal{B}$.  
	Then
	 there exist $1\leq i\leq s$ and a horizontal character $\eta\colon H\to\R$ of complexity at most $K$  which acts trivially on $H_{i+1}$ and non-trivially on $H_{i}$
	 such that 
	for any $v\in \mathcal{B}_{i}$, the map $\eta_{v}\circ f$ is $K$-almost partially radical, where we denote 
	Denote
	$$\text{$g_{-}(n,m):=\prod_{j\in\N^{d}_{0},j'\in\N_{0}, \vert j\vert+j'<i}g_{j,j'}^{n^{j}m^{j'}}$, $g_{+}(n,m):=\prod_{j\in\N^{d}_{0},j'\in\N_{0}, \vert j\vert+j'>i}g_{j,j'}^{n^{j}m^{j'}}$ and 
	  $f(n,m):=\prod_{j\in\N^{d}_{0},j'\in\N_{0}, \vert j\vert+j'=i}g_{j,j'}^{n^{j}m^{j'}}$.}$$
	
	By Proposition \ref{pnears}, we may write 
	\begin{equation}\label{frre}
	\eta_{v}\circ f(n,m)=(n\cdot n)R_{v}(n,m)+E_{v}(n,m).
	\end{equation}
 	 for some homogeneous polynomial $R_{v}\colon\R^{d} \to\R$ of degree $i-2$ and some $E_{v}\colon\R^{d}\to\R$ of degree  $i$ with 
	 $\vert E_{v}(n,m)\vert\leq O_{d,s}(K)$ for all $n\in [0,1]^{d}m\in [0,1]$.  

Let $W_{i}$ be the set of $h\in G_{i}$ such that $h^{v}\in H_{i}$ for all $v\in V^{[i]}$.

 	\textbf{Claim.} There exist maps of the form
	$$\e(n,m)=\prod_{j\in\N^{d}_{0},j'\in\N_{0}, \vert j\vert+j'=i}\e_{j,j'}^{n^{j}m^{j'}} \text{ and } \gamma(n,m)=\Bigl(\prod_{j\in\N^{d}_{0},j'\in\N_{0}, \vert j\vert+j'=i-2}\gamma_{j,j'}^{n^{j}m^{j'}}\Bigr)^{n\cdot n}$$
 	for some $\e_{j,j'},\gamma_{j,j'}\in W_{i}$ with $d_{G/\Gamma}(\e_{j,j'},e_{G})=O_{\mathcal{B},C,d,K,k,s}(1)$ such that for all $v\in \mathcal{B}_{i}$, we have
	\begin{equation}\label{frre5}
	\eta_{v}\circ f(n,m)=\eta_{v}\circ \gamma(n,m)+\eta_{v}\circ \e(n,m)	
	\end{equation}
	
	\
	
	We first complete the proof of Proposition \ref{1b:facf3r2bws} assuming the claim.
 Denote 
	  $$g'=\e^{-1}f\gamma^{-1}, \text{ and } \gamma'(n,m):=\prod_{j\in\N^{d}_{0},j'\in\N_{0}, \vert j\vert+j'=i-2}\gamma_{j,j'}^{n^{j}m^{j'+1}}.$$
	  Clearly all of $\e,\gamma,g',\gamma'$ belong to $\poly(\R^{d+1}\to G_{\N})$, 
	  Since $\e(\bold{0})=e_{G}$, we have that $\e$   is $O_{\mathcal{B},C,d,K,k,s}(1)$-smooth.
Moreover, it follows from the construction that for all $v\in \mathcal{B}_{i}$ and $n\in\R^{d+1}$, we have that $\eta_{v}\circ g'(n)$ is well defined and equals to 0. 
We may write $g$ as 
$g=g_{-}\e g'\gamma g_{+}$.
	By  the Baker-Campbell-Hausdorff formula, we may further rewrite $g$ as
	$$g=\e g_{-}g'g'_{+}\gamma'{\gamma'}^{-1}\gamma:=\e\tilde{g}{\gamma'}^{-1}\gamma$$
	for some $g'_{+}$ which can be written in the form
	$$g'_{+}(n,m):=\prod_{j\in\N^{d}_{0},j'\in\N_{0}, \vert j\vert+j'>i}h_{j,j'}^{n^{j}m^{j'}}$$
	for some $h_{j,j'}\in G_{\max\{\vert j\vert+j',i+1\}}$, where $\tilde{g}:=g_{-}g'g'_{+}\gamma'$. 
	
	Let $H'/\Gamma_{H'}$ be the sub-nilmanifold of $H/\Gamma_{H}$ given by $\Gamma_{H'}=\Gamma_{H}\cap H'$, $H'_{j}=H_{j}$ for all $j\neq i$ and $H'_{i}=\ker(\eta)\cap H_{i}$. 
	Since $\eta$ acts trivially on $H_{i+1}$, we have $H_{i+1}\subseteq H'_{i}$. 
	Since $[H_{i-j},H_{j}]\subseteq [H,H]\subseteq\ker(\eta)$ for all $1\leq j\leq i-1$,
	we have that
	$H'_{\N}$ is  a filtration  whose Mal'cev basis  is $O_{C,d,K,k,s}(1)$-rational relative to the Mal'cev basis of $H$. Since $\eta$ acts non-trivially on $H_{i}$, the total dimension of $H'/\Gamma_{H'}$ is strictly smaller than that of $H/\Gamma_{H}$. 
	
	Next we show that $H'$ is a $V$-extension of $G$. By linearity, it suffices to show that for all $1\leq j\leq i-1$, $g_{i-j}\in G_{i-j}, g_{i}\in G_{i}$ and $v\in \mathcal{B}_{i}$, we have that $[g_{i-j},g_{i}]^{v}\in \ker(\eta)$. 
We may write $v=u\ast u'$ for some $u\in \mathcal{B}_{i-j}$ and $u'\in \mathcal{B}_{j}$. So
	$[g_{i-j},g_{i}]^{v}\equiv [g_{i-j}^{u},g_{i}^{u'}] \mod H_{i+1}$ by the Baker-Campbell-Hausdorff formula (C.2) of \cite{GT14} and the fact that $H$ is a $V$-extension of $G$. Since $[g_{i-j}^{u},g_{i}^{u'}]\in [H_{i-j},H_{j}]$ and since $\eta$ acts trivially on $H_{i+1}$ and $[H_{i-j},H_{j}]$, we deduce that  $[g_{i-j},g_{i}]^{v}$ belongs to $\ker(\eta)$.
	So $H'$ is a $V$-extension of $G$. 	 
	
	Since $\eta_{v}\circ g'=0$ for all $v\in \mathcal{B}_{i}$, we have that $g'$ is $V$-compatible with $H'$. Since $\gamma',g_{-}$ and $g_{+}$ do not contain degree $i$ terms, they are also $V$-compatible with $H'$ since the only difference between $H_{\N}$ and $H'_{\N}$ is on the $i$-th group. Since $H'$ is a $V$-extension of $G$, one can deduce from the Baker-Campbell-Hausdorff formula (C.1) of \cite{GT14} that the set of polynomial sequences which are $V$-compatible with $H'$ is closed under multiplications.
Then  $\tilde{g}$ is also $V$-compatible with $H'$.	 
	Finally, since $({\gamma'}^{-1}\gamma)(n,n\cdot n)=e_{G}$, we get the desired decomposition.
	
	\

 So it remains to prove the claim. 
 Since $H$ is a $V$-extension of $G$,  one can deduce from the Baker-Campbell-Hausdorff formula (C.1) of \cite{GT14} that $W_{i}$ is a closed subgroup of $G_{i}$. 
 It is also clear that $W_{i+1}$ is a subgroup of $W_{i}$.
 Moreover, note that 
if $h_{1},h_{2}\in W_{i}$, then for all $v\in \mathcal{B}_{i+1}$, we may write $v=v_{1}\ast v_{2}$ for some $v_{1},v_{2}\in \mathcal{B}_{i}$. Then
$[h_{1},h_{2}]^{v}\equiv [h_{1}^{v_{1}},h_{2}^{v_{2}}]\equiv 0 \mod H_{i+1}$ by the Baker-Campbell-Hausdorff formula (C.2) of \cite{GT14} and the fact that $H$ is a $V$-extension of $G$. So $[W_{i},W_{i}]\subseteq W_{i+1}$ and thus $W_{i}/W_{i+1}$ is an abelian group.

 Let $\psi\colon W_{i}/W_{i+1}\to\R^{m}$ denote the group  isomorphism. 
 Since $G$ and $H$ are of complexities at most $C$, we may choose $\psi$ in a way so that for any $n\in\R^{m}$ with $\vert n\vert\leq Q$, there exists $x\in W_{i}$ with $\psi(xW_{i+1})=n$ such that the complexity of $x$ in the Mal'cev basis of $G$ is at most $O_{\mathcal{B},C,d,K,k,s}(Q)$.
  For all $v\in\mathcal{B}_{i}$, by definition the map $\eta_{v}(h)=\eta(h^{v})$ is well defined when $h\in W_{i}$. Also for all $h\in W_{i+1}$, we have $h^{v}\in H_{i+1}$ and so  
   $\eta_{v}(h)=\eta(h^{v})=0$ since $\eta$ acts trivially on $H_{i+1}$. Therefore, $\eta_{v}$ naturally induces a map on $W_{i}/W_{i+1}$ which with a slight abuse of notation is still denoted by $\eta_{v}$.
 Define $\phi_{v}:=\eta_{v}\circ\psi^{-1}\colon \R^{m}\to \R$. 
 Since $\eta$ is a horizontal character, we have that $\phi_{v}$ is a linear map.

 Assume that 
$$R_{v}(n,m)=\sum_{t=0}^{i-2}R_{v,t}(n)m^{i-2-t} \text{ and } E_{v}(n,m)=\sum_{t=0}^{i}E_{v,t}(n)m^{i-t}$$
for some homogeneous polynomials $R_{v,t},E_{v,t}$ of degree $t$.
Since $g$ is $V$-compatible with $H$, we have that $g_{j,i-t}\in W_{i}$ whenever $\vert j\vert+t=i$. So we have that $\eta_{v}(g_{j,i-t})=\phi_{i}(\mathfrak{g}_{j,i-t})$ for all $v\in \mathcal{B}_{i}$ for some $\mathfrak{g}_{j,i-t}\in\R^{m}$. 
Comparing both sides of (\ref{frre}), we have that 
\begin{equation}\label{frre2}
	\sum_{j\in\N_{0}^{d},\vert j\vert=t}\phi_{v}(\mathfrak{g}_{j,i-t})n^{j}=(n\cdot n)R_{v,t-2}(n)+E_{v,t}(n).
	\end{equation}
for all $0\leq t\leq i$, where we denote $R_{v,t}:=0$ for $t<0$.
Our goal is for each $0\leq t\leq i$ to find some $\mathfrak{e}_{j,i-t},\mathfrak{r}_{j,i-t}\in\R^{m}$  with $\mathfrak{e}_{j,i-t}$ being $O_{\mathcal{B},C,d,K,k,s}(1)$-close to $\bold{0}$ such that for all $v\in\mathcal{B}_{i}$, we have 
\begin{equation}\label{frre8}
(n\cdot n)R_{v,t-2}(n)+E_{v,t}(n)=\sum_{j\in\N_{0}^{d},\vert j\vert=t}\phi_{v}(\mathfrak{e}_{j,i-t})n^{j}+(n\cdot n)(\sum_{j\in\N_{0}^{d},\vert j\vert=t-2}\phi_{v}(\mathfrak{r}_{j,i-t})n^{j}).
	\end{equation}
if so, then we may pick some arbitrary $\e_{j,i-t}\in\psi^{-1}(\mathfrak{e}_{j,i-t})W_{i+1}$ and $\gamma_{j,i-t}\in\psi^{-1}(\mathfrak{r}_{j,i-t})W_{i+1}$ which ensures (\ref{frre5}). Moreover, 
by the construction of $\psi$, we may choose $\e_{j,i-t}$ to be $O_{\mathcal{B},C,d,K,k,s}(1)$-close to $e_{G}$. 

This is purely a linear algebra problem.
Fix $0\leq t\leq i$.
Let $f_{1},\dots,f_{\ell}$ be a basis of the space of all homogenous polynomials in $\R^{d}$ of degree $t-2$.  We assume that $t\geq 2$ (the case $t\leq 2$ can be done in a similar way and is left to the interested readers).
Let $g_{w}(n):=(n\cdot n)f_{w}(n)$ for $1\leq w\leq \ell$. Then $g_{1},\dots,g_{\ell}$ is a basis of the space of all homogenous polynomials in $\R^{d}$ of degree $t$ which is divisible by $n\cdot n$. We complete this into a basis $g_{1},\dots,g_{\ell'}$ of the space of all homogenous polynomials in $\R^{d}$ of degree $t$.
Assume that $\mathcal{B}_{i}=\{v_{1},\dots,v_{q}\}$.
For $1\leq q'\leq q$, assume that
$$R_{v_{q'},t-2}=\sum_{w=1}^{\ell}r_{q',w}f_{w} \text{ and } E_{q',t}=\sum_{w=\ell+1}^{\ell'}e_{q',w}g_{w}$$
for some $r_{q',w},e_{q',w}\in\R$ with $\vert e_{q',w}\vert\leq O_{\mathcal{B},C,d,K,k,s}(1)$ (the coefficients for the $f_{1},\dots,f_{\ell}$ terms in $E_{q',t}$ can be set to zero because they can be absorbed by $(n\cdot n)R_{q',t-2}(n)$).
Let $I'$ denote the set of 
$j\in\N_{0}^{d}$ with $\vert j\vert=t$, and assume that 
$n^{j}:=\sum_{w=1}^{\ell'} c'_{j,w}g_{w}(n)$ for some $c'_{j,w}\in\R$ for all $j\in I'$ (clearly $\vert I'\vert=\ell'$).
Let $I$ denote the set of 
$j\in\N_{0}^{d}$ with $\vert j\vert=t-2$, and assume that 
$n^{j}:=\sum_{w=1}^{\ell'} c_{j,w}g_{w}(n)$ for some $c_{j,w}\in\R$ for all $j\in I$ (clearly $\vert I\vert=\ell$).
 Finally, assume that $\phi_{v_{q'}}(u)=k_{q'}\cdot u$ for some $k_{q'}\in\R^{m}$.

Let $R:=(r_{x,y})_{1\leq x\leq q, 1\leq y\leq \ell}$, $E:=(e_{x,y})_{1\leq x\leq q, \ell+1\leq y\leq \ell'}$, $D':=(c'_{x,y})_{x\in I',1\leq y\leq \ell'}$, $D:=(c_{x,y})_{x\in I,1\leq y\leq \ell}$, $U$ be the $m\times \ell'$ matrix whose column vectors are $\mathfrak{g}_{j,i-t}^{T}, j\in I'$, $X$ be the $m\times \ell'$ matrix whose column vectors are $\mathfrak{e}_{j,i-t}, j\in I'$, $Y$ be the $m\times \ell$ matrix whose column vectors are $\mathfrak{r}_{j,i-t}, j\in I$, and $\Omega$ be the $q\times m$ matrix whose row vectors are $k_{1},\dots,k_{q}$. 
Clearly $D$ and $D'$ are invertible matrices. 
Then (\ref{frre2}) can be rewritten as 
$\Omega U D'=[R,E]$. By (\ref{frre8}), our goal is to find $X$ and $Y$ with all the entries of $X$ being at most $O_{\mathcal{B},C,d,K,k,s}(1)$ such that  
$\Omega X D'+\Omega [YD,\mathcal{O}_{m\times (\ell'-\ell)}]=[R,E]$.

 For any matrices $A=(a_{i,j})_{1\leq i\leq m, 1\leq j\leq n}$ and $B$ be of the size $m'\times n'$, let $\text{vec}(A)$ denote the $mn\times 1$ vector given by $$(a_{1,1},\dots,a_{m,1},a_{1,2},\dots,a_{m,2},\dots,a_{1,n},\dots,a_{m,n})^{T}$$
 and let $A\otimes B$ denote the $mm'\times nn'$ matrix such that its $(i,j)$-th $m'\times n'$ block is $a_{i,j}B$. Then for all matrices $A,B,C$ of sizes $m\times n$,  $n\times p$ and $p\times q$ respectively, we have the identity
 \begin{equation}\label{abc}
 \text{vec}(ABC)=(C^{T}\otimes A)\text{vec}(B).
 \end{equation}
 
  Let $D''$ denote the last $\ell''-\ell'$ columns of $D'$. Then $\Omega U D''=E$. By (\ref{abc}), we have
  $({D''}^{T}\otimes \Omega)\text{vec}(U)=\text{vec}(E)$.
    Since all the entries of $E$ are  bounded by $O_{\mathcal{B},C,d,K,k,s}(1)$, by the knowledge of linear algebra, there exists some $m\ell'\times 1$ vector $X'$  with $({D''}^{T}\otimes \Omega)X'=\text{vec}(E)$ whose all the entries are bounded by a constant $C'$ depending only on $O_{\mathcal{B},C,d,K,k,s}(1)$ and the entries of $\Omega$ and $D''$.
   Let $X$ be such that $\text{vec}(X)=X'$. Then 
  all the entires of $X$ are bounded by $C'$ and we have $\Omega X D''=E$ by  (\ref{abc}). The entires of $D''$ are uniquely determined by $d,s$. On the other hand, since $\eta$ is of complexity at most  $C''=O_{\mathcal{B},C,d,K,k,s}(1)$, the entries of $\Omega$ comes from a finite set depending only on $C'',\mathcal{B},d,k,s$. Therefore, $C''$ depends only on $\mathcal{B},C,d,K,k,s$.
  
By the construction, we have $\Omega X D'=[R',E]$ for some $q\times \ell$ matrix $R'$. Then $\Omega (U-X) D'=[R-R',\mathcal{O}_{q\times (\ell'-\ell)}]$. 
Let $J$ be the $m\times \ell$ matrix obtained by taking the first $\ell$ columns from $(U-X)D'$. Then $\Omega J=R-R'$. Setting $Y:=JD^{-1}$, we have that $\Omega YD=R-R'$ and thus $\Omega X D'+\Omega [YD,\mathcal{O}_{m\times (\ell'-\ell)}]=[R,E]$.
 	 \end{proof}

	 	  Let $G^{\diag_{k}}$ denote subgroup of $G^{k}$ consisting of elements of the form $(g,\dots,g), g\in G$.
	 We say that a subgroup $H$ of $G^{k}$ is \emph{diagonally rich over $G$} if  $H_{i}$ contains $G_{i}^{\diag_{k}}$ for all $1\leq i\leq s$, where $s$ is the step of $G$.
In the proof of Proposition \ref {4:orbitdesc2}, we need to further require the $H'$ in Proposition \ref{1b:facf3r2bws} to be diagonally rich over $G$.
	   This can be achieved if we  modify the proof of Proposition \ref{1b:facf3r2bws} by allowing to pass to sub nilmanifolds $G'$ of $G$ and $H'$ of $H$ at the same time. We have:
	 
	 \begin{prop}[Weak geometric factorization property II]\label{1b:facf3r2bws4}  
 Let $d,k,s\in\N$, $C,K>0$, and $\mathcal{F}\colon\R_{+}\to\R_{+}$ be a growth function. Let  $G/\Gamma$ be an $s$-step    nilmanifold of complexity at most $C$,
  $V$ be a subspace of $\R^{k+s}$ containing $(1,\dots,1)$ with a basis $\mathcal{B}$, and $H/\Gamma_{H}$ be a $V$-extension of $G$ of complexity at most $C$ which is diagonally rich over $G$.
 Let $g\in\poly(\R^{d+1}\to G_{\N})$ be $V$-compatible with $H$.	If $g$ is $K$-partially geometrically rational on $H$ with respect to $\mathcal{B}$, then there exist
 a decomposition $g=\e g' \gamma$ such that
  \begin{itemize}
     \item  $\e\in\poly(\R^{d+1}\to G_{\N})$ is $O_{\mathcal{B},C,d,K,k,s}(1)$-smooth;
     \item $\gamma\in\poly(\R^{d+1}\to G_{\N})$ is such that $\hat{\gamma}(n)=e_{G}$ for all $n\in\R^{d}$;
     \item $G'/(\Gamma\cap G')$ is a subnilmanifold of  $G/\Gamma$ of complexity $O_{\mathcal{B},C,d,K,k,s}(1)$ (which could be $G/\Gamma$ itself);
     \item $H'/\Gamma_{H'}$ is a subnilmanifold of both $H/\Gamma_{H}$ and ${G'}^{k+s}/(\Gamma\cap G')^{k+s}$ of complexity $O_{\mathcal{B},C,d,K,k,s}(1)$ and total dimension  strictly smaller  than that of $H/\Gamma_{H}$ such that $H'$ is a $V$-extension  of $G'$  and diagonally rich over $G'$;
     \item $g'\in\poly(\R^{d+1}\to G'_{\N})$   is $V$-compatible with $H'$.
 \end{itemize}
   \end{prop}  
    \begin{proof}
    Let $g\in\poly(\R^{d+1}\to G_{\N})$ be $V$-compatible with $H$ and suppose that $g$ is $K$-partially geometrically rational on $H$ with respect to $\mathcal{B}$. 
    
    Let $B>1$ to be  chosen later depending only on $\mathcal{B}$.
    We first consider the case when $g$ is not $BK$-partially geometrically rational on $G$. 
    Since $g$ is $K$-partially geometrically rational on $H$ with respect to $\mathcal{B}$,
	 there exist $1\leq i\leq s$ and a horizontal character $\eta\colon H\to\R$ of complexity at most $K$  which acts trivially on $H_{i+1}$ and non-trivially on $H_{i}$
	 such that 
	for any $v\in \mathcal{B}_{i}$, the map $\eta_{v}\circ f$ is $K$-almost partially radical, where 
	$$f(n,m):=\prod_{j\in\N^{d}_{0},j'\in\N_{0}, \vert j\vert+j'=i}g_{j,j'}^{n^{j}m^{j'}}.$$

	In this case, we construct $H'$ and the decomposition of $g$ in the same way as in the proof of Proposition \ref{1b:facf3r2bws4}. To complete the proof, it suffices to check that $H'_{i}$ contains $G_{i}^{\diag_{k+s}}$ since the only difference between $H$ and $H'$ are their $i$-th group in the filtrations. This is equivalent of showing that $\eta(g_{j,j'}^{(1,\dots,1)})=\eta_{(1,\dots,1)}(g_{j,j'})=0$ for all $\vert j\vert+j'=i$.

Let $\eta'\colon G\to\R$ denote the map given by $\eta'(h):=\eta_{(1,\dots,1)}(h)$  for all $h\in G$. Since $H$ contains $G^{\diag_{k+s}}$, $\eta'$ is well defined and clearly it is a horizontal character of $G$ of complexity at most $K$ since $\eta'(\Gamma)\subseteq \Z$. If $\eta_{(1,\dots,1)}(g_{j,j'})$ fails to be zero for some $\vert j\vert+j'=i$, then $\eta'$ acts non-trivially on $G_{i}$. Since $\eta$ acts trivially on $H_{i+1}$, we have that $\eta'$ acts trivially on $G_{i+1}$. On the other hand, since $(1,\dots,1)\in V$ and since   $\eta_{v}\circ f$ is $K$-almost partially radical for all $v\in \mathcal{B}_{i}$, we have that $\eta_{(1,\dots,1)}\circ f=\eta'\circ f$ is $O_{\mathcal{B}}(K)$-almost partially radical. This implies that  $g$ is $O_{\mathcal{B}}(K)$-partially geometrically rational on $G$, and we get a contradiction if $B$ is sufficiently large depending only on $\mathcal{B}$. 

\

We now consider the case when $g$ is $BK$-partially geometrically rational on $G$. Then  there exist $1\leq i\leq s$ and a horizontal character $\eta\colon G\to\R$ of complexity at most $O_{\mathcal{B}}(K)$  which acts trivially on $G_{i+1}$ and non-trivially on $G_{i}$
	 such that the map $\eta\circ f$ is $O_{\mathcal{B}}(K)$-almost partially radical.
	 
	 For $0\leq \ell\leq k+s-1$, let $\eta_{\ell}\colon G^{k+s}\to \R$ be the map given by $\eta_{\ell}(g_{0},\dots,g_{k+s-1}):=\eta(g_{\ell})$ for all $g_{0},\dots,g_{k+s-1}\in H$. Clearly $\eta_{\ell}$ is a horizontal character of any subgroup $W$ of $G^{k+s}$ of complexity at most $O_{\mathcal{B},C',K}(1)$, where $C'$ is the complexity of $W$. 
	 Since $\eta$ acts non-trivially on $G_{i}$ and since $H_{i}$ contains $G_{i}^{\diag_{k+s}}$, $\eta_{0}$ also acts non-trivially on $H_{i}$.
	 Since $\eta$ acts trivially on $G_{i+1}$, for any $g_{\ell}\in G_{i+1}$, we have that $\eta_{\ell}(g_{\ell},\dots,g_{\ell})=\eta(g_{\ell})=0$ ($\eta_{\ell}(g_{\ell},\dots,g_{\ell})$ is well defined since $(g_{\ell},\dots,g_{\ell})\in H$). So $\eta_{\ell}$ also acts trivially on $H_{i+1}$.
 Since $\eta\circ f$ is $K$-almost partially radical, 
 the map 
 $(n,m)\mapsto\eta_{\ell}(f(n,m)^{v})=v_{\ell}\eta\circ f(n,m)$
 is $O_{\mathcal{B}}(K)$-almost partially radical  for all $v\in\mathcal{B}_{i}$, where $v_{\ell}$ is the $\ell$-th coordinate of $v$.
	 
	   In this case, we apply the construction of the subgroup of $H$ and the decomposition of $g$ given in the proof of Proposition \ref{1b:facf3r2bws4} for $k+s$ times, with each time applying for to a different   $\eta_{\ell}$.
	   In the first time, we get a decomposition of $g=\e_{1}g_{1}\gamma_{1}$
	   with $\e_{1}$ being $O_{\mathcal{B},C,d,K,k,s}(1)$-smooth, $\hat{\gamma}_{1}$ being trivial, and $g_{1}$ taking value in a subnilmanifold $W_{1}$ of $H$ with $W_{1,i}=H_{i}\cap \ker(\eta_{0})$ and $W_{1,i'}=H_{i'}$ for all $i'\neq i$. We remark that $W_{1}$ has a strictly smaller dimension than $H_{i}$ since $\eta_{0}$ acts non-trivially. In the second time, we  get a decomposition of $g_{1}=\e_{2}g_{2}\gamma_{2}$
	   with $\e_{2}$ being $O_{\mathcal{B},C,d,K,k,s}(1)$-smooth, $\hat{\gamma}_{2}$ being trivial, and $g_{2}$ taking value in a subnilmanifold $W_{2}$ of $W_{1}$ with $W_{2,i}=H_{i}\cap \ker(\eta_{0})\cap \ker(\eta_{1})$ and $W_{2,i'}=H_{i'}$ for all $i'\neq i$. Similarly,  in the last time, we  get a decomposition of $g_{k+s-1}=\e_{k+s}g_{k+s}\gamma_{k+s}$
	   with $\e_{k+s}$ being $O_{\mathcal{B},C,d,K,k,s}(1)$-smooth, $\hat{\gamma}_{k+s}$ being trivial, and $g_{k+s}$ taking value in a subnilmanifold $W_{k+s}$ of $W_{k+s-1}$ with $W_{k+s,i}=H_{i}\cap \cap_{\ell=0}^{k+s-1}\ker(\eta_{\ell})$ and $W_{k+s,i'}=H_{i'}$ for all $i'\neq i$. The desired decomposition is $\e:=\e_{1}\dots\e_{k+s}$, $g':=g_{k+s}$ and $\gamma:=\gamma_{k+s}\dots\gamma_{1}$ with $H':=W_{k+s}$.
	   
	   Let $G'_{i}=G_{i}\cap \ker(\eta)$ and $G'_{i'}=G_{i'}$ for $i'\neq i$. Similar to the argument in the proof of  Proposition \ref{1b:facf3r2bws4}, $G'_{\N}$ is a filtration and $G'/(\Gamma\cap G')$ is a subnilmanifold of $G/\Gamma$. It is also clear that both $H'$ and $G'$ are of complexities at most $O_{\mathcal{B},C,d,K,k,s}(1)$.
	   
	   Since $H$ is a $V$-extension  of $G$, it is not hard to see that  $H'$ is a $V$-extension  of $G'$.
	To complete the proof,  it suffices to check that	
	 $H'_{i}=H_{i}\cap \cap_{\ell=0}^{k+s-1}\ker(\eta_{\ell})$ contains ${G'}_{i}^{\diag_{k+s}}=(G_{i}\cap \ker(\eta))^{\diag_{k+s}}$.	Pick any $h\in G_{i}\cap \ker(\eta)$. By the assumption of $H$, we have $(h,\dots,h)\in H_{i}$. Moreover, for all $0\leq \ell\leq k+s-1$, $\eta_{\ell}(h,\dots,h)=\eta(h)=0$. We are done.   
    \end{proof}

  \section{Inverse and structure theorems for local Gowers norms}\label{s:7}
  
  \subsection{Inverse theorem}
  
  We start with the inverse theorem for the conventional Gowers norm in the continuous setting. Similar to the discrete setting, the obstructions for small Gowers norms are nilsequences.
  
  \begin{defn}[Nilsequences]
We say that a sequence $\phi\colon\R^{d}\to\C$ is an \emph{$s$-step nilsequence of complexity at most $C$} if $\phi(x)=F(g(x)\Gamma)$ for some $s$-step nilmanifold $G/\Gamma$ of complexity at most $C$, some polynomial sequence $g\colon\R^{d}\to G$, and some $F\colon G/\Gamma\to \C$ of Lipschitz norm at most $C$. 
\end{defn}

 We have the Gowers inverse theorem in the continuous setting:

\begin{thm}[Inverse theorem for Gowers norms]\label{5:inv}
		For every $d,s\in\N$ and $\e>0$, there exist $\delta:=\d(d,\e,s)$ and $C:=C(d,\e,s)>0$ such that for any Lebesgue measurable function $f\colon\R^{d}\to\C$ bounded in magnitude by 1 and supported on $[0,1]^{d}$, if $\Vert f\Vert_{U^{s+1}(\R^{d})}>\e$,
		then there exists
		an  $s$-step nilsequence $\phi$ of complexity at most $C$
		such that
		$$\Bigl\vert\E_{x\in [0,1]^{d}}f(x)\cdot \phi(x)\Bigr\vert>\delta.$$
\end{thm}	

Theorem \ref{5:inv} can be derived from the multi-dimensional inverse theorem for discrete Gowers norms (see for example Theorem 8.5 of \cite{Sun23} for an explicit statement) combined with the approach in \cite{Taoblog}. We omit the details.



As a consequence, we have

\begin{coro}\label{c32}
		For every $d,s\in\N$ and $\e>0$, there exist $\delta:=\d(d,\e,s)$ and $C:=C(d,\e,s)>0$ such that for any $0<\lambda<1$ and any Lebesgue measurable function $f\colon\R^{d}\to\C$ bounded in magnitude by 1, if 
		$\Vert f\Vert_{U^{s+1}([\lambda]^{d})}^{2^{s+1}}>\e,$
		then there exists
		an  $s$-step nilsequence $\phi$ of complexity at most $C$		such that
		$$\Bigl\vert\E_{x\in [\lambda]^{d}}f(x)\cdot \phi(x)\Bigr\vert>\delta.$$
\end{coro}
\begin{proof}  
Let $\delta$ and $C$ be given by Theorem \ref{5:inv}. By (\ref{homo}), we have that $$\e<\Vert f\Vert_{U^{s+1}([\lambda]^{d})}^{2^{s+1}}=\Vert f(\lambda \cdot)\Vert_{U^{s+1}([0,1]^{d})}^{2^{s+1}}=O_{d,s}(1)\Vert f(\lambda \cdot)\cdot \bold{1}_{[0,1]^{d}}\Vert_{U^{s+1}(\R^{d})}.$$
Since $f(\lambda \cdot)\cdot \bold{1}_{[0,1]^{d}}$ is supported on $[0,1]^{d}$, by Theorem \ref{5:inv}, there exist
		an  $s$-step nilsequence $\phi(x)=F(g(x)\Gamma)$ of complexity at most $C$
		such that
		$$\delta<\Bigl\vert\E_{x\in [0,1]^{d}}f(\lambda x)\bold{1}_{[0,1]^{d}}(x)\cdot F(g(x)\Gamma)\Bigr\vert=O_{d,s}(1)\cdot\Bigl\vert\E_{x\in [\lambda]^{d}}f(x)\cdot F(g(\lambda^{-1}x)\Gamma)\Bigr\vert.$$
	We are done.
\end{proof}

Next we move to the inverse theorem for the unshifted local Gowers norms. The obstruction for small such norms are piecewise nilsequences.

\begin{defn}[Piecewise nilsequences]\label{1stdefn}
Let $\lambda^{-1}\in\N$.
We say that map $\phi\colon\R^{d}\to\C$ is a  \emph{$\lambda$-piecewise $s$-step nilsequence of complexity at most $C$} if
there exist an $s$-step nilmanifold $G/\Gamma$ of complexity $C$ 
 and an  $s$-step nilsequence $\phi_{t}(n)=F_{t}(g_{t}(n)\Gamma)$ on $G/\Gamma$ for all $t\in \Lambda_{\lambda}$ 
such that $\phi(t+n)=\phi_{t}(n)$ for all $n\in [\lambda)^{d}$. 
\end{defn}

The following is the inverse theorem we need:

\begin{coro}[Inverse theorem for unshifted local Gowers norms]\label{invloc}
		For every $d\in\N_{+},s\in\N$ and $\e>0$, there exist $\delta:=\d(d,\e,s)$ and $C:=C(d,\e,s)>0$ such that for any $\lambda^{-1}\in\N$ and any Lebesgue measurable function $f\colon\R^{d}\to\C$ bounded in magnitude by 1, if 
		$\Vert f\Vert_{U^{s+1}_{\loc,0}(\lambda)}^{2^{s+1}}>\e,$
		then there exist $\lambda$-piecewise $s$-step nilsequence $\phi$ of complexity at most $C$		such that
		$$\Bigl\vert\E_{x\in [0,1]^{d}}f(x)\cdot \phi(x)\Bigr\vert>\delta.$$
\end{coro}
\begin{proof}
If
$\Vert f\Vert_{U^{s+1}_{\loc,0}(\lambda)}^{2^{s+1}}>\e,$ then there exists $W\subseteq\Lambda_{\lambda}$ with $\vert W\vert>\e \lambda^{-d}/2$ such that $\Vert f(x+\cdot)\Vert_{U^{s+1}([\lambda]^{d})}^{2^{s+1}}>\e/2$ for all $x\in W$.
Then for each such $x\in W$, by Corollary \ref{c32}, 
  $\vert\E_{y\in [\lambda]^{d}}f(x+y)\cdot \phi_{x}(y)\vert>\delta$ for some $s$-step nilsequence $\phi_{x}$ of complexity at most $C=C(d,\e,s)$. Passing to a subset of $W$ of measure $\gg_{C} \e \lambda^{-d}$ if necessary, we may assume that all the $\phi_{x}, x\in W$ comes from the same nilmanifold $G/\Gamma$. Multiplying $\phi_{x}$ by a modulus 1 number, we may further require that $\E_{y\in [\lambda]^{d}}f(x+y)\cdot \phi_{x}(y)>\delta$. If we set $\phi(x+n)=\phi_{x}(n)$ and $\phi(x'+n)=0$ for all $x\in W, x'\in \Lambda_{\lambda}\backslash W$ and $n\in [\lambda]^{d}$, then it is not hard to see that
    $\E_{x\in [0,1]^{d}}f(x)\cdot \phi(x)>\delta$.
  We are done since $\phi$ is a $\lambda$-piecewise $s$-step nilsequence   complexity at most $C$.
\end{proof}
 
 \subsection{Structure theorem}
  
  Our next step is to prove the structure theorem for the unshifted local Gowers norm. We wish to find a decomposition   $f\approx f_{\str}+f_{\uni}$ for every Lebesgue measurable functions $f$ with $f_{\uni}$ having a small unshifted local Gowers norm.
  Combining the classical energy increment method (see for example \cite{GT14}) with the inverse theorem Corollary \ref{invloc}, it is not hard 
  to see that one can require $f_{\str}$ to be a piecewise nilsequence. We may therefore reduce the problem to a multiple recurrence problem for nilsequences. 
  However, there are two major issues that this coarse nilpotent structure cannot address. The first issue is that the recurrence may fail at certain scales. The second issue is that the recurrence may fail for radical polynomials.
  
  \begin{ex}\label{epp}
  To illustrate the first issue,
      consider the map $f(n)=f_{\str}(n)=F(\alpha n \mod 1)$ with $\alpha\gg 1$, where $F\colon \R/\Z\to\R$ is a non-negative smooth cut-off function supported on $[0,1/3d]^{d}$ and is equal to 1 on $[0,1/6d]^{d}$. Then $f$ is a nilsequence of step 1 and complexity $O(1)$ with $\E_{n\in [0,1]^{d}}f(n)\gg_{d} 1$. However, for any $1/3<\lambda<2/3$, it is not possible to find $n,n'\in [0,1]^{d}$  with $\vert n-n'\vert=\lambda$ such that $f(n)f(n')\neq 0$. Therefore, just by knowing that $f_{\str}$ is a nilsequence with positive average does not imply the positivity of the average $\E_{n,n'\in [0,1]^{d}, \vert n-n'\vert=\lambda}f(n)f(n')$ (which is a special case of (\ref{goaleq}) for some fixed $\lambda$).  
  \end{ex}  
  
   \begin{ex}\label{epp2}   
  To illustrate the second issue,
      consider Graham's counterexample in \cite{Graham94} for Theorem \ref{intro:main} for non-spherical configurations. The counterexample is essentially a 2-step nilsequence of the form where $f(n)=f_{\str}(n)=\bold{1}_{E}(n\cdot n)$. While this is certainly a 2-step nilsequence, this counterexample shows that for nilsequences with radical components (i.e. geometrically rational), we may not necessarily have the desired recurrence result.
  \end{ex}

   To avoid the first issue, in the structure theorem, in addition of being an $\lambda_{j}$-piecewise nilsequence, we also need $f_{\str}$ be distribute evenly on each smaller scale boxes of size $\lambda_{j+1}$. To avoid the second issue, we remove the radical components by introducing an extreme parameter. 
   Let $M_{\lambda}\colon \R^{d+1}\to\R^{d+1}$ denote the map
   $$M_{\lambda}(n_{1},\dots,n_{d+1}):=(\lambda n_{1},\dots,\lambda n_{d},n_{d+1}).$$

For $\lambda^{-1}\in\N$ and Lebesgue measurable function $f\colon [0,1]^{d}\to\C$,
we define the \emph{maximum unshifted $s$-th $\lambda$-local Gowers norm} of $f$ to be 
$$\Vert f\Vert_{U^{s}_{\loc,\ast}(\lambda)}:=\max_{x\in \Lambda_{\lambda}}\Vert f(x+\cdot)\Vert_{U^{s}([\lambda]^{d})}=\max_{x\in \Lambda_{\lambda}}\Vert f(x+\lambda\cdot)\Vert_{U^{s}([0,1]^{d})}.$$
   
   The correct version of the structure theorem is the following:

   \begin{thm}[Structure theorem for unshifted local Gowers norms]\label{46}
 	Let $d,k,s\in\N$,
 	$\e>0$, $V$ be a subspace of $\R^{k+s}$ containing $(1,\dots,1)$ with a basis $\mathcal{B}$,
	 and  $\mathcal{F}\colon \R_{+}\to\R_{+}$ be a growth function.  There exists $J:=J(\e)\in\N$ such that for any sequence $1=\lambda_{0}> \lambda_{1}>\lambda_{2}>\dots>\lambda_{J}>0$ with $\lambda_{j}/\lambda_{j+1}\in\N$ for all $0\leq j\leq J-1$ and any Lebesgue measurable function $f\colon\R^{d}\to [0,1]$, there exist $1\leq j\leq J-1$, 
	 $1\leq C\leq O_{\mathcal{B},d,\e,\mathcal{F},k,s}(1)$  and a decomposition
	$$f=f_{\str}+f_{\uni}+f_{\err}$$
	 	such that the followings hold:
 	\begin{itemize}
 		\item $f_{\str}$ 
		and $f_{\str}+f_{\err}$ take values in $[0,1]$;
		\item for all $t\in \Lambda_{\lambda_{j}}$ 
and $n\in [0,1)^{d}$, we may write 
	 $$f_{\str}(t+\lambda_{j}n)=F_{j,t}(\hat{g}_{j,t}(n)\Gamma,n)\footnote{In \cite{GT14}, this is called a virtual nilsequence.}$$
 such that 
	 \begin{itemize}
	    \item  $G_{j,t}/\Gamma_{j,t}$ is an $s$-step nilmanifold of complexity $O_{C}(1)$;
	    \item $H_{j,t}/\Gamma_{H_{j,t}}$ is a $V$-extension of $G_{j,t}$ of complexity $O_{C}(1)$ with $H_{j,t}$ being diagonally rich over $G_{j,t}$;
	    \item $F_{j,t}\colon G_{j,t}/\Gamma_{j,t}\times \R^{d}\to\C$  has Lipschitz norm $O_{C}(1)$;
	     \item    $g_{j,t}$ is a map in $\poly(\R^{d+1}\to G_{j,t})$ which is $V$-compatible with $H_{j,t}$ such that $g_{j,t}\circ M_{\lambda_{j+1}\lambda_{j}^{-1}}$ is $\mathcal{F}(C)$-partially geometrically irrational on $H_{j,t}$ with respect to $\mathcal{B}$.
	%
	%
	 \end{itemize}
	 	\item  $\Vert f_{\uni}\Vert_{U^{s+1}_{\loc,\ast}(\lambda_{j+1})}\leq 1/\mathcal{F}(C)$; 
 		\item $\Vert f_{\err}\Vert_{L^{2}([0,1]^{d})}\leq \e$.
 	\end{itemize}	
 \end{thm}

We start with the following:

\begin{prop}[Decomposition of piecewise nilsequences]\label{1b:facf3r3}
 Let $d,k,s\in\N$, $C, \e>0$, $V$ be a subspace of $\R^{k+s}$ containing $(1,\dots,1)$ with a basis $\mathcal{B}$, and $\mathcal{F}$ be a growth function.  
 Let $J:=\lceil \e^{-1}\rceil$.
 For any sequence $1=\lambda_{0}> \lambda_{1}>\lambda_{2}>\dots>\lambda_{J}>0$ with $\lambda_{j}/\lambda_{j+1}\in\N$ for all $0\leq j\leq J-1$, if
 $f\colon [0,1]^{d}\to \C$ is a $\lambda_{1}$-piecewise $s$-step nilsequence of complexity at most $C$, then there exist $1\leq j\leq J-1$, a subset $W\subseteq \Lambda_{\lambda_{j}}$ with $\vert W\vert>(1-\e) \lambda_{j}^{-d}$ and $C\leq C'\leq O_{\mathcal{B},C,d,\e,\mathcal{F},k,s}(1)$ such that for all $t\in W$ 
and $n\in [0,1)^{d}$, we may write 
$$f(t+\lambda_{j}n)=F_{j,t}(\hat{g}_{j,t}(n)\Gamma_{j,t},n)$$
 such that 
	 \begin{itemize}
	    \item $G_{j,t}/\Gamma_{j,t}$ is an $s$-step nilmanifold of complexity $O_{C'}(1)$;
	      \item $H_{j,t}/\Gamma_{H_{j,t}}$ is a $V$-extension of $G_{j,t}$ of complexity $O_{C'}(1)$ with $H_{j,t}$ being diagonally rich over $G_{j,t}$;
	    \item $F_{j,t}\colon G_{j,t}/\Gamma_{j,t}\times \R^{d}\to\C$ has Lipschitz norm $O_{C'}(1)$;
	     \item $g_{j,t}$ is a map in $\poly(\R^{d+1}\to G_{j,t})$ which is $V$-compatible with $H_{j,t}$ such that $g_{j,t}\circ M_{\lambda_{j+1}\lambda_{j}^{-1}}$ is $\mathcal{F}(C')$-partially geometrically irrational on $H_{j,t}$ with respect to $\mathcal{B}$.
	 \end{itemize}
 %
%
  \end{prop}  
  
  In this case we say that $f$ is $(\lambda_{j},\lambda_{j+1},\e,C',\mathcal{F}(C'))$-good.
  
\begin{proof}
Assume that $f$ is
 of the form $f(t+n)=F(g_{t}(n)\Gamma)$ for $t\in \Lambda_{\lambda_{1}}, n\in [\lambda_{1})^{d}$ with $g_{t}$ belonging to $\poly(\R^{d}\to G)$ for some nilmanifold $G/\Gamma$ of complexity at most $C$.
 We may then write 
 $$g_{t}(n)=\e_{1,t}(n)\hat{g}_{1,t}(n)$$
 for all $n\in\R^{d}$,
 where $\e_{1,t}=\gamma_{1,t}:=e_{G}$ and $g_{1,t}\in \poly(\R^{d+1}\to G)$ is given by $g_{1,t}(n,m):=g(n)$. Let $G_{1,t}:=G$ and $H_{1,t}:=G^{k+s}$. Clearly $H_{1,t}$ is a $V$-extension of $G_{j,t}$,  $H_{1,t}$ is diagonally rich over $G_{1,t}$, and $g_{1,t}$ is $V$-compatible with $H_{1,t}$.
 
 Now 
suppose that for some $1\leq j\leq J'-1$, $t\in \Lambda_{\lambda_{j}}$ 
and $n\in [0,1)^{d}$ we may write 
$$f(t+\lambda_{j}n)=F_{j,t}(\e_{j,t}(n)\hat{g}_{j,t}(n)\Gamma)$$
 such that 
	 \begin{itemize}
	   \item $\e_{j,t}\in \poly(\R^{d}\to G)$ is $O_{C_{j,t}}(1)$-smooth;
	    \item  $G_{j,t}/\Gamma_{G_{j,t}}$ is of complexity $O_{C_{j,t}}(1)$;
	     \item  $H_{j,t}/\Gamma_{H_{j,t}}$ is a $V$-extension   of $G_{j,t}$ of complexity $O_{C_{j,t}}(1)$ with $H_{j,t}$ being diagonally rich over $G_{j,t}$;    
	       \item $F_{j,t}\colon G_{j,t}/\Gamma\to\C$ has Lipschitz norm $O_{C_{j,t}}(1)$;
	         \item   $g_{j,t}\in \poly(\R^{d+1}\to G_{j,t})$  is $V$-compatible with $H_{j,t}$.
	 \end{itemize}
 We construct the decomposition in the next level.
 
 For convenience denote $\mu_{j}:=\lambda_{j+1}\lambda_{j}^{-1}$.
 For all $t''\in \Lambda_{\lambda_{j+1}}$, we may write $t''$ uniquely as $t''=t+\lambda_{j+1} t'$ for some $t\in \Lambda_{\lambda_{j}}$ and $t'\in \{0,\dots, \mu_{j}^{-1}-1\}^{d}$.
 For convenience denote $\pi_{j}(t'')=t$.
  Set $L_{j,t''}(n):=\mu_{j}(t'+n).$ 
 Then for all
  $n\in [0,1)^{d}$,  we may write
  \begin{equation}\nonumber
  \begin{split}
  &\quad f(t''+\lambda_{j+1}n)
  =f(t+\lambda_{j}(L_{j,t''}(n)))
  \\&=F_{j,t}(\e_{j,t}(L_{j,t''}(n))\hat{g}_{j,t}(L_{j,t''}(n))\Gamma)
  =F_{j,t}(\e_{j,t}(L_{j,t''}(n))\hat{\tilde{g}}_{j,t''}(n)\Gamma),
  \end{split}
  \end{equation}
  where
  $$\tilde{g}_{j,t''}(n,m):=g_{j,t}(\mu_{j}(n+t'),\mu_{j}^{2}m+2\mu_{j}^{2}t'\cdot n+\mu_{j}^{2}t'\cdot t').$$
  Since $g_{j,t}$ is $V$-compatible with $H_{j,t}$ and since $H_{j,t}$ is a $V$-extension of $G_{j,t}$, by the Baker-Campbell-Hausdorff formula, it is not hard to see that  $g_{j,t}\circ M_{\mu_{j}}$ and $\tilde{g}_{j,t''}$ are also $V$-compatible with $H_{j,t}$. 
  
  \textbf{Claim.} 
  If $g_{j,t}\circ M_{\mu_{j}}$ is $C$-partially geometrically rational $H_{j,t}$ with respect to $\mathcal{B}$, then  $\tilde{g}_{j,t''}$ is $O_{d,s}(C)$-partially geometrically rational on $H_{j,t}$ with respect to $\mathcal{B}$
    for all $\pi(t'')=t$.
      
  Since $g_{j,t}\circ M_{\mu_{j}}$ is $C$-partially geometrically rational on $H_{j,t}$ with respect to $\mathcal{B}$,  there exist $1\leq i\leq s$ and a horizontal character $\eta\colon H_{j,t}\to\R$ of complexity at most  
$C$ acting trivially on $H_{i+1}$ and non-trivially on $H_{i}$ such that for any $v\in\mathcal{B}_{i}$,  any $0\leq t\leq i$, any pairwise orthogonal $h_{1},\dots,h_{i-t}\in [-1,1]^{d+1}$ and any $h_{i-t+1},\dots,h_{i}\in [0,1]$,
	we have that 	
	\begin{equation}\nonumber
	\begin{split}
	&\quad\vert\eta_{v}(\Delta_{(0,\dots,0,h_{i})}\dots\Delta_{(0,\dots,0,h_{i-t+1})}\Delta_{(h_{i-t},0)}\dots\Delta_{(h_{1},0)}g_{j,t}(\mu_{j}n,m))\vert
	\\&=\vert(\Delta_{(0,\dots,0,h_{i})}\dots\Delta_{(0,\dots,0,h_{i-t+1})}\Delta_{(h_{i-t},0)}\dots\Delta_{(h_{1},0)}\eta_{v}\circ g_{j,t,i}(\mu_{j}n,m))\vert\leq C,
	\end{split}
	\end{equation}
where $g_{j,t,i}$ is the degree $i$ term of $g_{j,t}$ and the equality holds because $\eta$ acts trivially on $H_{i+1}$. By Proposition \ref{pnears}, we may write
$$\eta_{v}\circ g_{j,t,i}(\mu_{j}n,m)=(n\cdot n)R_{v}(n,m)+E_{v}(n,m)$$
for some polynomial $R_{v}$ of degree $i-2$ and some polynomial $E_{v}$ of degree $i$ with all of its coefficients at most $O_{d,s}(C)$.
  
  Let $\tilde{g}_{j,t'',i}$ be the degree $i$ term of $\tilde{g}_{j,t''}$. Then since $\eta$ acts trivially on $H_{i+1},$ 
  \begin{equation}\nonumber
	\begin{split}
	&\quad\vert\eta_{v}(\Delta_{(0,\dots,0,h_{i})}\dots\Delta_{(0,\dots,0,h_{i-t+1})}\Delta_{(h_{i-t},0)}\dots\Delta_{(h_{1},0)}\tilde{g}_{j,t''}(n,m))\vert
	\\&=\vert(\Delta_{(0,\dots,0,h_{i})}\dots\Delta_{(0,\dots,0,h_{i-t+1})}\Delta_{(h_{i-t},0)}\dots\Delta_{(h_{1},0)}\eta_{v}\circ \tilde{g}_{j,t'',i}(n,m))\vert
	\\&=\vert(\Delta_{(0,\dots,0,h_{i})}\dots\Delta_{(0,\dots,0,h_{i-t+1})}\Delta_{(h_{i-t},0)}\dots\Delta_{(h_{1},0)}\eta_{v}\circ g_{j,t'',i}(\mu_{j}n,\mu_{j}^{2}m+2\mu_{j}^{2}t'\cdot n))\vert.
	\end{split}
	\end{equation}
  Note that
   \begin{equation}\nonumber
	\begin{split}
	&\quad\eta_{v}\circ g_{j,t'',i}(\mu_{j}n,\mu_{j}^{2}m+2\mu_{j}^{2}t'\cdot n)
	=(n\cdot n)R_{v}(n,\mu_{j}^{2}m+2\mu_{j}^{2}t'\cdot n)+E_{v}(n,\mu_{j}^{2}m+2\mu_{j}^{2}t'\cdot n).
	\end{split}
	\end{equation}
  Since $t'\in [0,\mu_{j}^{-1}]^{d}$, all the coefficients of the polynomial map $(n,m)\mapsto E_{v}(n,\mu_{j}^{2}m+2\mu_{j}^{2}t'\cdot n)$ are at most $O_{d,s}(C)$. So
 \begin{equation}\nonumber
	\begin{split}
	 \vert(\Delta_{(0,\dots,0,h_{i})}\dots\Delta_{(0,\dots,0,h_{i-t+1})}\Delta_{(h_{i-t},0)}\dots\Delta_{(h_{1},0)}E_{v}(n,\mu_{j}^{2}m+2\mu_{j}^{2}t'\cdot n)\vert\leq O_{d,s}(C).
	\end{split}
	\end{equation}
 On the other hand, it is clear that 
   \begin{equation}\nonumber
	\begin{split}
	 \vert(\Delta_{(0,\dots,0,h_{i})}\dots\Delta_{(0,\dots,0,h_{i-t+1})}\Delta_{(h_{i-t},0)}\dots\Delta_{(h_{1},0)}((n\cdot n)R_{v}(n,\mu_{j}^{2}m+2\mu_{j}^{2}t'\cdot n))\vert=0.
	\end{split}
	\end{equation}
	In conclusion, we have that 
  \begin{equation}\nonumber
	\begin{split}
	 \vert\eta_{v}(\Delta_{(0,\dots,0,h_{i})}\dots\Delta_{(0,\dots,0,h_{i-t+1})}\Delta_{(h_{i-t},0)}\dots\Delta_{(h_{1},0)}\tilde{g}_{j,t''}(n,m))\vert
	\leq O_{d,s}(C),
	\end{split}
	\end{equation}
  which implies that $\tilde{g}_{j,t''}$ is $O_{d,s}(C)$-partially geometrically rational on $H_{j,t}$ with respect to $\mathcal{B}$.

  \
  
      We now continue the proof. 
  If  $\tilde{g}_{j,t''}$ is $\mathcal{F}(C_{j,t})$-partially geometrically rational on $H_{j,t}$ with respect to $\mathcal{B}$, then
 by  Proposition \ref{1b:facf3r2bws},  there exists $C_{j,t}\leq C_{j+1,t''}\leq O_{C_{j,t},\mathcal{F}}(1)$ and a decomposition
$\tilde{g}_{j,t''}=\e'_{j+1,t''}g_{j+1,t''}\gamma_{j+1,t''}$ such that
 \begin{itemize}
     \item  $\e'_{j+1,t''}\in\poly(\R^{d+1}\to G_{\N})$ is $O_{C_{j+1,t''}}(1)$-smooth;
     \item $\gamma_{j+1,t''}\in\poly(\R^{d+1}\to G_{\N})$ is such that $\hat{\gamma}(n)=e_{G}$ for all $n\in\R^{d}$;
     \item $G_{j+1,t''}/(\Gamma\cap G_{j+1,t''})$ is a subnilmanifold of  $G/\Gamma$ of complexity $O_{C_{j+1,t''}}(1)$;
     \item $H_{j+1,t''}/\Gamma_{H_{j+1,t''}}$ is a subnilmanifold of both $H_{j,t''}/\Gamma_{H_{j,t''}}$ and $G_{j+1,t''}^{k+s}/(\Gamma\cap G_{j+1,t''})^{k+s}$ of complexity $O_{C_{j+1,t''}}(1)$ and total dimension  strictly smaller  than that of $H_{j,t}/\Gamma_{H_{j,t}}$ such that $H_{j+1,t''}$ is a $V$-extension  of $G_{j+1,t''}$  and diagonally rich over $G_{j+1,t''}$;
     \item $g_{j+1,t''}\in\poly(\R^{d+1}\to G_{j+1,t''})$   is $V$-compatible with $H_{j+1,t''}$.
 \end{itemize}

  If  $\tilde{g}_{j,t''}$ is $\mathcal{F}(C_{j,t})$-partially geometrically irrational on $H_{j,t}$ with respect to $\mathcal{B}$, then by setting $P_{j+1,t''}=P_{j,t}$ for $P\in\{C,\gamma,G,H\}$, $g_{j+1,t''}=\tilde{g}_{j,t''}$ and $\e'_{j+1,t''}=e_{G}$, we obtain a factorization $\tilde{g}_{j,t''}=\e'_{j+1,t''}g_{j+1,t''}\gamma_{j+1,t''}$ satisfying all the properties in the previous case, except that 
  $H_{j+1,t''}=H_{j,t}$ is not of total dimension strictly smaller than $H_{j,t}$. 
 
   Then for all  $t''\in \Lambda_{\lambda_{j+1}}$ and  $n\in [0,1)^{d}$,  we may write
  \begin{equation}\label{efwpecc}
  \begin{split}
  &\quad f(t''+\lambda_{j+1}n)=F_{j,t}(\e_{j+1,t''}(n)\hat{g}_{j+1,t''}(n)\Gamma),
  \end{split}
  \end{equation}
where
  $$\e_{j+1,t''}(n):=\e_{j,t}(L_{j,t''}(n))\e'_{j+1,t''}(n).$$
  Since $\e_{j,t}$ is $O_{C_{j,t}}(1)$-smooth, so is $\e_{j,t}(\mu_{j}\cdot)$, and so is $\e_{j,t}\circ L_{j,t''}$ since $\e_{j,t}(L_{j,t''}(\bold{0}))\in \e_{j,t}([0,1]^{d})$ is of complexity $O_{C_{j,t}}(1)$. Since $\e'_{j+1,t''}$ is $O_{C_{j+1,t''}}(1)$-smooth, so is $\e_{j+1,t''}$.

  
  Denote $a_{j}:=\lambda_{j}^{d}\sum_{t\in \Lambda_{\lambda_{j}}}\dim_{\N}(H_{j,t})$, where $\dim_{\N}(H_{j,t})$ denotes the total dimension of $H_{j,t}$. 
Since $H_{j+1,t''}$ is a subgroup of $H_{j,t}$ for $\pi_{j}(t'')=t$,
it is clear that $a_{j}$ is non-increasing in $j$. 
Since $J=\lceil \e^{-1}\rceil$, then there exists $1\leq j\leq J-1$ such that 
  $a_{j}-a_{j+1}\leq \e.$
  
  Let $W$ be the set of $t\in \Lambda_{\lambda_{j}}$ such that $H_{j,t}=H_{j+1,t''}$ for some $\pi_{j}(t'')=t$.
  Since $a_{j}-a_{j+1}\leq \e'$, we have $\vert W\vert>(1-\e)\lambda_{j}^{-d}$.
  For all $t\in W$,  by our construction, we have that $\tilde{g}_{j,t''}=g_{j+1,t''}$ is $\mathcal{F}(C_{j,t'})$-partially geometrically irrational on $H_{j,t}$ with respect to $\mathcal{B}$. By the claim, we have that $g_{j,t}\circ M_{\mu_{j}}$ is $\gg_{d,s} \mathcal{F}(C_{j,t'})$-partially geometrically irrational on $H_{j,t}$ with respect to $\mathcal{B}$ (which can be upgraded to $\mathcal{F}(C_{j,t'})$-partially geometrical rationality by choosing a larger $\mathcal{F}$).
 Moreover,  for all 
  $n\in [0,1)^{d}$, we may write 
$$f(t+\lambda_{j}n)=F(\e_{j,t}(n)\hat{g}_{j,t}(n)\Gamma)=F_{j,t}(\hat{g}_{j,t}(n)\Gamma_{j,t},n),$$
where
$F_{j,t}\colon G_{j,t}/\Gamma_{j,t}\times \R^{d}\to \C$ is given by
 $$F_{j,t}(h\Gamma_{j,t},n):=F(\e_{j,t}(n)h\Gamma).$$
 Since $\e_{j,t}$ is $O_{C_{j,t}}(1)$-smooth, it is not hard to see that $F_{j,t}$ has Lipschitz norm  $O_{C_{j,t}}(1)$.

  Finally, note that all of $C_{i,t}$ are at most $O_{C,d,\e,\mathcal{F},s}(1)$.
We are done by setting $C':=\max_{t}C_{i,t}$.
\end{proof}

We are now ready to prove Theorem \ref{46}.

\begin{proof}[Proof of Theorem \ref{46}]
We say that a Lebesgue measurable set $E\subseteq [0,1]^{d}$ is \emph{$s$-measurable at scale $\lambda$ of growth function $\mathcal{F}$} if for every $C\geq 1$, there exists a $\lambda$-piecewise nilsequence $\psi\colon\R^{d}\to [0,1]$ of step at most $s$ and complexity at most $\mathcal{F}(C)$ such that $\Vert\psi-\bold{1}_{E}\Vert_{L^{2}([0,1]^{d})}\leq 1/C$.
We say that $\mathcal{B}$ is an \emph{$s$-factor at scale $\lambda$ of complexity at most $C$ and growth function $\mathcal{F}$} if it is a partition of $[0,1]^{d}$ into at most $C$ sets which are $s$-measurable at scale $\lambda$ of growth function $\mathcal{F}$.

Suppose we have found some $j=j_{\ell}$ and some $s$-factor $\mathcal{B}_{j}$ at scale $\lambda_{j}$ such that $$\Vert\E(f\vert \mathcal{B}_{j})-\psi_{j}\Vert_{L^{2}([0,1]^{d})}\leq \e/10$$ for some $\psi_{j}$ which is 
a $(\lambda_{j},\lambda_{j+1},\e/10,C_{j},\mathcal{F}(C_{j}))$-good $\lambda_{j}$-piecewise $s$-step nilsequence of complexity at most $C_{j}$.
By Lemma \ref{invloc}   and an argument similar to Corollary 2.3 of \cite{GT14}, we may arrive at a conclusion in analogous  to Corollary 2.6 of \cite{GT14}, i.e.  there exists a refinement $\mathcal{B}'_{j}$ of $\mathcal{B}_{j}$ which is an  $s$-factor  at scale $\lambda_{j+1}$ of complexity $C'_{j}=O_{10\e^{-1}\mathcal{F}(C_{j}),d,s}(1)$ and some growth function $\mathcal{F}_{j+1}$ depending only on $10\e^{-1}\mathcal{F}(C_{j}),d,s$ such that 
$$\Vert f-\E(f\vert \mathcal{B}'_{j})\Vert_{U^{s+1}_{\loc,0}(\lambda_{j+1})}\leq \frac{\e}{10}\mathcal{F}(C_{j})^{-1}.$$
Assume that
$\Vert\E(f\vert \mathcal{B}'_{j})-\psi_{j'}\Vert_{L^{2}([0,1]^{d})}\leq \e/10$ for some $\psi_{j'}$ which is an $\lambda_{j+1}$-piecewise $s$-step nilsequence of complexity at most $C'_{j}$.
By Proposition \ref{1b:facf3r3}, we may find some $j<j'<j+\lceil \e^{-1}\rceil$ and some $C'_{j}\leq C_{j'}\leq O_{C'_{j},d,\e,\mathcal{F},s}(1)$ such that $\psi_{j'}$ 
 is 
 a $(\lambda_{j'},\lambda_{j'+1},\e/10,C_{j'},\mathcal{F}(C_{j'}))$-good $\lambda_{j'}$-piecewise $s$-step nilsequence of complexity at most $C_{j'}$.
We set $j_{\ell+1}=j'$, $C_{j_{\ell+1}}=C_{j'}$, $\mathcal{B}_{j_{\ell+1}}=\mathcal{B}'_{j}$ and $\psi_{j_{\ell+1}}=\psi_{j'}$.

We may repeat this process to get a sequence $j_{1}<j_{2}<\dots$.
If $J\gg_{\e} 1$, then by the pigeonhole principle, there exists $\ell\in\N$ with $j_{\ell+1}\leq J-1$ such that 
$$\Vert \E(f\vert \mathcal{B}_{j_{\ell+1}})-\E(f\vert \mathcal{B}_{j_{\ell}})\Vert_{L^{2}([0,1]^{d})}^{2}=\Vert \E(f\vert \mathcal{B}_{j_{\ell}})\Vert_{L^{2}([0,1]^{d})}^{2}-\Vert  \E(f\vert \mathcal{B}_{j_{\ell+1}})\Vert_{L^{2}([0,1]^{d})}^{2}<\e^{2}/100.$$
We may then set
 $f_{\str}=\psi_{j_{\ell}}$, $f_{\uni}=f-\E(f\vert \mathcal{B}_{j_{\ell+1}})$ and $f_{\err}=\E(f\vert \mathcal{B}_{j_{\ell+1}})-\psi_{j_{\ell}}$. 
 Then $f_{\str}$ is $(\lambda_{j_{\ell}},\lambda_{j_{\ell}+1},\e/10,C_{j_{\ell}},\mathcal{F}(C_{j_{\ell}}))$-good, and  $\Vert f_{\uni}\Vert_{U^{s+1}_{\loc,0}(\lambda_{j_{\ell}+1})}\leq \frac{\e}{10}\mathcal{F}(C_{j_{\ell}})^{-1}$.
 Moreover, by the triangle inequality, we have that
 $$\Vert f_{\err}\Vert_{L^{2}([0,1]^{d})}\leq \Vert \E(f\vert \mathcal{B}_{j_{\ell+1}})-\E(f\vert \mathcal{B}_{j_{\ell}})\Vert_{L^{2}([0,1]^{d})}+\Vert \E(f\vert \mathcal{B}_{j_{\ell}})-\psi_{j_{\ell}}\Vert_{L^{2}([0,1]^{d})}\leq 2\e/10.$$

Finally, we modify $f_{\str}$ and $f_{\uni}$ to have them have the desired properties. 
First note that we may upgrade $f_{\str}$ to a $(\lambda_{j_{\ell}},\lambda_{j_{\ell}+1},0,C_{j_{\ell}},\mathcal{F}(C_{j_{\ell}}))$-good function by move the $\e/10$-potion of the bad part of $f_{\str}$ (whose $L^{2}$ norm is at most $\e/10$). For $f_{\uni}$, since $\Vert f_{\uni}\Vert_{U^{s+1}_{\loc,0}(\lambda_{j_{\ell}+1})}\leq \frac{\e}{10}\mathcal{F}(C_{j_{\ell}})^{-1}$, there is at most a $\e/10$-potion  $x\in\Lambda_{\lambda_{j_{\ell}+1}}$ for which $\Vert f(x+\lambda_{j_{\ell}+1}\cdot)\Vert_{U^{s}([0,1]^{d})}\geq \mathcal{F}(C_{j_{\ell}})^{-1}$.  If we absorb this part of $f_{\uni}$ by $f_{\err}$, we have that $\Vert f_{\uni}\Vert_{U^{s+1}_{\loc,\ast}(\lambda_{j_{\ell}+1})}\leq  \mathcal{F}(C_{j_{\ell}})^{-1}$ while the $L^{2}$-norm of $f_{\err}$ is still at most $\e$.
\end{proof}

\section{Joint equidistribution result}\label{s:8}

With the help of the structure theorem Theorem \ref{46}, we can reduce the estimate of (\ref{goaleq}) to the case where all of $\bold{1}_{E}$ are replaced by some nilsequence. So the multiple recurrence problem for    $\bold{1}_{E}$ is reduced to study the joint nil orbits on the product system.

For any subnilmanifold $H/\Gamma_{H}$  of $G^{k+s}/\Gamma^{k+s}$, let $H\times_{0}H$ denote the set of $(x,y,y')\in G\times G^{k+s-1}\times G^{k+s-1}$ such that $(x,y),(x,y')\in G^{k+s}$. For $0\leq j\leq k+s-1$, we define    $H\times_{j}H$  similarly to $H\times_{0}H$ but with $x$ replaced by the $j$-th coordinate. Let $\Gamma_{H}\times_{j}\Gamma_{H}:=\Gamma^{2k+2s-1}\cap (H\times_{j}H)$. Then $(H\times_{j}H)/(\Gamma_{H}\times_{j}\Gamma_{H})$ is a sub-nilmanifold of $G^{2k+2s-1}/\Gamma^{2k+2s-1}$ with the filtration given by $(H\times_{j}H)_{i}:=H_{i}\times_{j}H_{i}$.

The following is the main joint equidistribution theorem needed in this paper:
 
\begin{prop}[Joint equidistribution theorem]\label{4:orbitdesc2}
	Let $d,k,s\in\N$ with $d\gg_{k,s} 1$, $C,\d>0, 0<\lambda<1$ and $X\subseteq \R^{d}$ be a spherical configuration of dimension $k$ and order $s$, and $\mathcal{B}$ be a basis of $V_{X}$. Let  $(G/\Gamma)_{\N}$ be a filtered nilmanifold  and $H/\Gamma_{H}$ be a subnilmanifold of  $G^{k+s}/\Gamma^{k+s}$ which is a $V_{X}$-extension of $G$ and is diagonally rich over $G$, both of which are of complexity at most $C$.  There exists $N_{0}:=N_{0}(\mathcal{B},C,\d,X)>0$ such that for all $N\geq N_{0}$ and	 $g\in\poly(\R^{d+1}\to G_{\N})$ which is $V_{X}$-compatible with $H$,  
	 if $g\circ M_{\lambda}$ is $N$-partially geometrically irrational on $H$ with respect to $\mathcal{B}$, \footnote{Clearly $g\circ M_{\lambda}$ is also $V_{X}$-compatible with $H$.} 
	 then: 
	\begin{enumerate}[(i)]
		\item 	
		for all Lipschitz function $F\colon H/\Gamma_{H}\to\C$,
		\begin{equation}\nonumber
		\begin{split}
		&	\Bigl\vert 
		\fint_{\mathcal{S}_{\lambda X}\cap [0,1]^{d(k+s)}}F(\hat{g}(x_{0})\Gamma,\dots,\hat{g}(x_{k+s-1})\Gamma)
		d\omega_{\lambda X}(x_{0},\dots,x_{k+s-1})
		\\&\qquad -\int_{H/\Gamma_{H}} F\,dm_{H/\Gamma_{H}}\Bigr\vert\leq (\d+O_{X}(\lambda))\Vert F\Vert_{\Lip(H/\Gamma_{H})};
			\end{split}
		\end{equation}
		\item for all $0\leq j\leq k+s-1$ and Lipschitz function $F\colon (H\times_{j}H)/(\Gamma_{H}\times_{j}\Gamma_{H})\to\C$,
		\begin{equation}\nonumber
		\begin{split}
		& \Bigl\vert 
		\fint_{\mathcal{S}_{\lambda X}\cap [0,1]^{2(d(k+s)-1)}}F(\hat{g}(x_{0})\Gamma,\dots,\hat{g}(x_{2(k+s)-1})\Gamma)
		  d\omega_{\lambda X}(x_{0},\dots,x_{2(k+s)-1})
		\\&\qquad -\int_{(H\times_{j}H)/(\Gamma_{H}\times_{j}\Gamma_{H})} F\,dm_{(H\times_{j}H)/(\Gamma_{H}\times_{j}\Gamma_{H})}\Bigr\vert\leq (\d+O_{X}(\lambda))\Vert F\Vert_{\Lip((H\times_{j}H)/(\Gamma_{H}\times_{j}\Gamma_{H}))}.
			\end{split}
		\end{equation}
	\end{enumerate}	
\end{prop}	
  
\subsection{Joint equidistribution for a sample sequence}

  Before providing the formal proof of Proposition \ref{4:orbitdesc2}, we demonstrate the idea of the proof by examining a special case. 
  Let $k=2$, $G/\Gamma$ be a 2-step nilmanifold  and $H/\Gamma_{H}$ be a subnilmanifold of  $G^{4}/\Gamma^{4}$ which is a $V_{X}$-extension of $G$ and is diagonally rich over $G$, both of which are of complexity at most $C$.
  Let $g\in\poly(\R^{d}\to G)$ be  $V_{X}$-compatible with $H$ and of the form
           $$g(n_{1},\dots,n_{d+1})=\prod_{i=1}^{d}g_{i}^{n_{i}}\cdot h^{n_{d+1}}\cdot\prod_{1\leq i< j\leq d}g_{i,j}^{2n_{i}n_{j}}\prod_{1\leq i\leq d}g_{i,i}^{n^{2}_{i}}.$$
for some $g_{i},h\in G_{1}$ and $g_{i,j}\in G_{2}$ (to simplify the computations, we assume that $g$ has no quadratic terms involving $n_{d+1}$). 
We assume that $g\circ M_{\lambda}$ is $O_{\mathcal{B},C,\d,X}(1)$-partially geometrically irrational on $H$ and prove statements (i) of Proposition \ref{4:orbitdesc2}.

Let $I$ be a generating set of $X$ containing 0. We may assume without loss of generality that $I=\{0,1,2\}$. Then under the notion of Section \ref{s:ppp}, we have
$L_{I,0,j}(y_{0},y_{1},y_{2})=y_{j}$ for $0\leq j\leq k$ and we may write
$$L_{I,0,j}(y_{0},y_{1},y_{2})=b_{0,j}y_{0}+b_{1,j}y_{1}+b_{2,j}y_{2}$$
for some $b_{i,j}\in\R$. 
Assume that $$L'_{I,0,j}(y_{0},y_{1},y_{2})=b'_{0,j}y_{0}+b'_{1,j}y_{1}+b'_{2,j}y_{2}.$$
and denote 
$v_{i}:=(b'_{i,0},\dots,b'_{i,k+s-1})$
for $0\leq i\leq 2$. 
 Then $L'_{I,0,0}(y_{0},y_{1},y_{2})=y_{0}$, $L'_{I,0,j}(y_{0},y_{1},y_{2})=y_{0}+y_{j}$ for $j=1,2$ and 
 $$L'_{I,0,j}(y_{0},y_{1},y_{2})=y_{0}+b_{1,j}y_{1}+\dots+b_{k,j}y_{k}$$
 for $3\leq j\leq s+1$.
 So $v_{0}=(1,\dots,1)$. Moreover, $V_{X}=\sp_{\R}\{v_{0},v_{1},v_{2}\}$.
 In the rest of the proof, we may assume without loss of generality that $\mathcal{B}=\{v_{0},v_{1},v_{2}\}$.
 
 Assume that the set $\mathcal{S}_{\Delta_{I,0}(X)}$ is determined by the equations $y_{\ell}\cdot y_{\ell'}=\omega_{\ell,\ell'}$ for all $1\leq \ell,\ell'\leq 2$. Since $X$ is spherical, by Lemma \ref{4:lmp}, we have that
\begin{equation}\label{omegaabee}
b_{1,j}\omega_{1,1}+b_{2,j}\omega_{2,2}=b_{1,j}^{2}\omega_{1,1}+b_{2,j}^{2}\omega_{2,2}+2b_{1,j}b_{2,j}\omega_{1,2}
\end{equation}
for all $3\leq j\leq s+1$. 

Denote 
 $$\tilde{g}(y_{0},y_{1},y_{2}):=(\hat{g}(L'_{I,0,0}(y_{0},y_{1},y_{2})),\dots,\hat{g}(L'_{I,0,s+1}(y_{0},y_{1},y_{2}))).$$
        Then we may expand $\tilde{g}(x, \lambda y_{1},\lambda y_{2})$ as 
        \begin{equation}\nonumber
\begin{split}
&\Bigl(\prod_{i=1}^{d}g_{i}^{x_{i}v_{0}}g_{i}^{\lambda y_{1,i}v_{1}} g_{i}^{\lambda y_{2,i}v_{2}}\Bigr)^{\lambda}\prod_{i,j=1}^{d}g_{i,j}^{2x_{i}x_{j}v_{0}}g_{i,j}^{2\lambda x_{i}y_{1,j}v_{1}}g_{i,j}^{2\lambda x_{i}y_{2,j}v_{2}}
g_{i,j}^{2\lambda^{2} y_{1,i}y_{1,j}v_{1}\ast v_{1}}g_{i,j}^{2\lambda^{2} y_{2,i}y_{2,j}v_{2}\ast v_{2}}g_{i,j}^{2\lambda^{2} y_{1,i}y_{1,j}v_{1}\ast v_{2}}
\\&\cdot h^{(x\cdot x)v_{0}}h^{2\lambda (x\cdot y_{1})v_{1}} h^{2\lambda (x\cdot y_{2})v_{2}}h^{\lambda^{2} (y_{1}\cdot y_{1})v_{1}\ast v_{1}}h^{\lambda^{2}(y_{2}\cdot y_{2})v_{2}\ast v_{2}}h^{2\lambda^{2}(y_{1}\cdot y_{2})v_{1}\ast v_{2}}.
\end{split}
\end{equation}   
Since $g$ is   $V_{X}$-compatible with $H$, we have that $h^{v_{\ell}},g_{i}^{v_{\ell}},g_{i,j}^{v_{\ell}\ast v_{\ell'}}\in H$ for all   $1\leq i,j\leq d$ and $0\leq \ell,\ell'\leq 2$. However, this does not imply that $\tilde{g}(x, \lambda y_{1},\lambda y_{2})$  take values in $H$ since $h^{v_{\ell}\ast v_{\ell'}}$ does not necessarily belong to $H$. However, if we restrict to $(y_{1},y_{2})\in S(\Delta)$, then we may simplify $\tilde{g}(x, \lambda y_{1},\lambda y_{2})$ as 
       \begin{equation}\nonumber
\begin{split}
&\Bigl(\prod_{i=1}^{d}g_{i}^{x_{i}v_{0}}g_{i}^{\lambda y_{1,i}v_{1}} g_{i}^{\lambda y_{2,i}v_{2}}\Bigr)^{\lambda}\prod_{i,j=1}^{d}g_{i,j}^{2x_{i}x_{j}v_{0}}g_{i,j}^{2\lambda x_{i}y_{1,j}v_{1}}g_{i,j}^{2\lambda x_{i}y_{2,j}v_{2}}
g_{i,j}^{2\lambda^{2} y_{1,i}y_{1,j}v_{1}\ast v_{1}}g_{i,j}^{2\lambda^{2} y_{2,i}y_{2,j}v_{2}\ast v_{2}}g_{i,j}^{2\lambda^{2} y_{1,i}y_{1,j}v_{1}\ast v_{2}}
\\&\cdot h^{(x\cdot x)v_{0}}h^{2\lambda (x\cdot y_{1})v_{1}} h^{2\lambda (x\cdot y_{2})v_{2}}h^{\lambda^{2}(\omega_{1,1}v_{1}+\omega_{2,2}v_{2})}
\end{split}
\end{equation}   
        as it follows from (\ref{omegaabee}) that
        $$\omega_{1,1}v_{1}+\omega_{2,2}v_{2}=\omega_{1,1}v_{1}\ast v_{1}+2\omega_{1,2}v_{1}\ast v_{2}+\omega_{2,2}v_{2}\ast v_{2}.$$
        So
        for all $(x,y_{1},y_{2})\in [0,1]^{d}\times S(\Delta)$,
        $\tilde{g}(x,\lambda y_{1},\lambda y_{2})$
           take values in $H$.

   if statement (i) fails, then by  (\ref{ecov3}) and Theorem \ref{mained},
    there exists a nontrivial    horizontal character $\eta\colon H\to\R$ of complexity at most $O_{C,\d,X}(1)$  and some $c\in\R$ such that 
	$\vert P(x,y_{1},y_{2})-c\vert\leq O_{C,\d,X}(1)$ for all $(x,y_{1},y_{2})\in [0,1]^{d}\times  \mathcal{S}(\Delta)$, where  for all $(x,y_{1},y_{2})\in [0,1]^{d}\times S(\Delta)$,
    \begin{equation}\nonumber
\begin{split}
&\qquad P(x,y_{1},y_{2}):=\eta\circ\tilde{g}(x,\lambda y_{1},\lambda y_{2})
=\sum_{i=1}^{d}\eta_{v_{0}}(g_{i})x_{i}+\eta_{v_{1}}(g_{i})\lambda y_{1,i}+\eta_{v_{2}}(g_{i})\lambda y_{2,i}
\\&\qquad+\sum_{i,j=1}^{d}\eta_{v_{0}}(g_{i,j})2x_{i}x_{j}+\eta_{v_{1}}(g_{i,j})2\lambda x_{i}y_{1,j}+\eta_{v_{2}}(g_{i,j})2\lambda x_{i}y_{2,j}
\\&\qquad+\eta_{v_{1}\ast v_{1}}(g_{i,j})2\lambda^{2} y_{1,i}y_{1,j}+\eta_{v_{2}\ast v_{2}}(g_{i,j})2\lambda^{2} y_{2,i}y_{2,i}+\eta_{v_{1}\ast v_{2}}(g_{i,j})2\lambda^{2} y_{1,i}y_{2,j}
\\&\qquad+\eta_{v_{0}}(h)(x\cdot x)+\eta_{v_{1}}(h)2\lambda (x\cdot y_{1})+\eta_{v_{2}}(h)2\lambda (x\cdot y_{2}).
\end{split}
\end{equation}
 
Assume first that $\eta$ acts non-trivially on $H_{2}$. We show that $\eta_{v_{\ell}\ast v_{\ell'}}\circ g_{2}\circ M_{\lambda}$ is $O_{\mathcal{B},C,\d,X}(1)$-almost partially radical for all $0\leq \ell,\ell'\leq 2$, where 
   $$g_{2}(n_{1},\dots,n_{d+1})=\prod_{1\leq i< j\leq d}g_{i,j}^{2n_{i}n_{j}}\prod_{1\leq i\leq d}g_{i,i}^{n^{2}_{i}}.$$
 If so, then $g\circ M_{\lambda}$ is $O_{\mathcal{B},C,\d,X}(1)$-partially geometrically rational on $H$, a contradiction.

Since $\vert P(x+h_{1}+h_{2},y_{1},y_{2})-P(x+h_{1},y_{1},y_{2})-P(x+h_{2},y_{1},y_{2})+P(x,y_{1},y_{2})\vert\leq O_{C,\d,d,\Delta}(1)$
for all $(y_{1},y_{2})\in S(\Delta)$ and $x+\e_{1}h_{1}+\e_{2}h_{2}\in [0,1]^{d}$, we have that 
$$\Bigl\vert \sum_{i,j=1}^{d}\eta_{v_{0}}(g_{i,j})h_{1,i}h_{2,j}+\eta_{v_{0}}(h)h_{1}\cdot h_{2}\Bigr\vert\leq O_{\mathcal{B},C,\d,X}(1).$$
Therefore,
\begin{equation}\nonumber
\begin{split}
&\qquad \vert\Delta_{(h_{2},0)}\Delta_{(h_{1},0)}(\eta_{v_{0}}\circ g_{2}\circ M_{\lambda})\vert
\ll\lambda^{2}\Bigl\vert \sum_{i,j=1}^{d}\eta_{v_{0}}(g_{i,j})h_{1,i}h_{2,j}+\eta_{v_{0}}(h)h_{1}\cdot h_{2}\Bigr\vert\leq O_{\mathcal{B},C,\d,X}(1)
\end{split}
\end{equation}
for all  $h_{1},h_{2}\in [-1,1]^{d}$. So $\eta_{v_{0}}\circ g_{2}\circ M_{\lambda}$ is $O_{\mathcal{B},C,\d,X}(1)$-almost partially radical.

Clearly, there exists $\sigma\gg_{X} 1$ such that for all  $h_{1},h_{2}\in [-\sigma,\sigma]^{d}$, we have  $(y_{1}+\e_{1}h_{2},y_{2})\in S(\Delta)$ and $x+\e_{1}h_{1}\in [0,1]^{d}$ for $\e_{1}\in\{0,1\}$ for some $x,y_{1},y_{2}\in\R^{d}$. For such $h_{1},h_{2}$, since $\vert P(x+h_{1},y_{1}+h_{2},y_{2})-P(x+h_{1},y_{1},y_{2})-P(x,y_{1}+h_{2},y_{2})+P(x,y_{1},y_{2})\vert\leq O_{C,\d,d,\Delta}(1)$, we have that 
$$\lambda\Bigl\vert\sum_{i,j=1}^{d}\eta_{v_{1}}(g_{i,j})h_{1,i}h_{2,j}+\eta_{v_{1}}(h)h_{1}\cdot h_{2}\Bigr\vert\leq O_{\mathcal{B},C,\d,X}(1).$$ 
So
\begin{equation}\nonumber
\begin{split}
&\qquad \vert\Delta_{(h_{2},0)}\Delta_{(h_{1},0)}(\eta_{v_{1}}\circ g_{2}\circ M_{\lambda})\vert
\ll\lambda^{2}\Bigl\vert \sum_{i,j=1}^{d}\eta_{v_{1}}(g_{i,j})h_{1,i}h_{2,j}+\eta_{v_{1}}(h)h_{1}\cdot h_{2}\Bigr\vert\leq O_{\mathcal{B},C,\d,X}(1)
\end{split}
\end{equation}
for all  $h_{1},h_{2}\in [-\sigma,\sigma]^{d}$.
By rescaling, we deduce that $\eta_{v_{1}}\circ g_{2}\circ M_{\lambda}$ is $O_{\mathcal{B},C,\d,X}(1)$-almost partially radical.

 Clearly, there exists $\sigma\gg_{X} 1$ such that for all orthogonal  $h_{1},h_{2}\in [-\sigma,\sigma]^{d}$, 
 we have $(y_{1}+\e_{1}h_{1}+\e_{2}h_{2},y_{2})\in S(\Delta)$ and $x\in [0,1]^{d}$ for $\e_{1},\e_{2}\in\{0,1\}$ for some $x,y_{1},y_{2}\in\R^{d}$. For such $h_{1},h_{2}$, since
   $\vert P(x,y_{1}+h_{1}+h_{2},y_{2})-P(x,y_{1}+h_{1},y_{2})-P(x,y_{1}+h_{2},y_{2})+P(x,y_{1},y_{2})\vert\leq O_{\mathcal{B},C,\d,X}(1)$, we have that 
$$\vert\Delta_{(h_{2},0)}\Delta_{(h_{1},0)}(\eta_{v_{1}\ast v_{1}}\circ g_{2}\circ M_{\lambda})\vert
\ll\lambda^{2}\Bigl\vert \sum_{i,j=1}^{d}\eta_{v_{1}\ast v_{1}}(g_{i,j})h_{1,i}h_{2,j}+\eta_{v_{1}\ast v_{1}}(h)h_{1}\cdot h_{2}\Bigr\vert\leq O_{\mathcal{B},C,\d,X}(1)
$$
for all orthogonal  $h_{1},h_{2}\in [-\sigma,\sigma]^{d}$. By rescaling, we deduce that $\eta_{v_{1}\ast v_{1}}\circ g_{2}\circ M_{\lambda}$ is $O_{\mathcal{B},C,\d,X}(1)$-almost partially radical.

For similar reasons, $\eta_{u}\circ g_{2}\circ M_{\lambda}$ is $O_{\mathcal{B},C,\d,X}(1)$-almost partially radical for $u=v_{2},v_{1}\ast v_{2}$ and $v_{2}\ast v_{2}$ and we are done.

We now consider the case when $\eta$ acts trivially on $H_{2}$ but non-trivially on $H_{1}$. We may rewrite $P$ as
 \begin{equation}\nonumber
\begin{split}
\sum_{i=1}^{d}\eta_{v_{0}}(g_{i})x_{i}+\eta_{v_{1}}(g_{i})\lambda y_{1,i}+\eta_{v_{2}}(g_{i})\lambda y_{2,i}
+\eta_{v_{0}}(h)(x\cdot x)+\eta_{v_{1}}(h)2\lambda (x\cdot y_{1})+\eta_{v_{2}}(h)2\lambda (x\cdot y_{2}).
\end{split}
\end{equation}
We leave it as an exercise to show that in this case, the fact that $\vert P(x,y_{1},y_{2})-c\vert\leq O_{C,\d,X}(1)$ for all  $(x,y_{1},y_{2})\in [0,1]^{d}\times S(\Delta)$ implies that $\eta_{v_{\ell}}\circ g_{1}\circ M_{\lambda}$ is $O_{\mathcal{B},C,\d,X}(1)$-almost partially radical for all $0\leq \ell\leq 2$, where 
$$g_{1}(n_{1},\dots,n_{d+1}):=\prod_{i=1}^{d}g_{i}^{n_{i}}\cdot h^{n_{d+1}}.$$
In both cases, $g\circ M_{\lambda}$ is $O_{\mathcal{B},C,\d,X}(1)$-partially geometrically rational on $H$, a contradiction. This completes the proof of the sample case of  Proposition \ref{4:orbitdesc2}.

\subsection{Joint equidistribution for the general case}

We now prove  of Proposition \ref{4:orbitdesc2} for the general case. We assume that $g\circ M_{\lambda}$ is $O_{\mathcal{B},C,\d,X}(1)$-partially geometrically irrational on $H$ and prove statements (i) and (ii). 
We start with part (i).
Let $I$ be a generating set of $X$ containing 0. We may assume without loss of generality that $I=\{0,\dots,k\}$. Then under the notion of Section \ref{s:ppp}, we have
$L_{I,0,j}(y_{0},\dots,y_{k})=y_{j}$ for $0\leq j\leq k$ and we may write
$$L_{I,0,j}(y_{0},\dots,y_{k})=b_{0,j}y_{0}+\dots+b_{k,j}y_{k}$$
for some $b_{i,j}\in\R$ (we write $b_{i,j}$ instead of $b_{I,i,j}$ to simplify notations). 
Assume that $$L'_{I,0,j}(y_{0},\dots,y_{k})=b'_{0,j}y_{0}+\dots+b'_{k,j}y_{k}$$
and denote 
$v_{i}:=(b'_{i,0},\dots,b'_{i,k+s-1})$
for $0\leq i\leq k$. 
 Then $L'_{I,0,0}(y_{0},\dots,y_{k})=y_{0}$, $L'_{I,0,j}(y_{0},\dots,y_{k})=y_{0}+y_{j}$ for $1\leq j\leq k$ and 
 $$L'_{I,0,j}(y_{0},\dots,y_{k})=y_{0}+b_{1,j}y_{1}+\dots+b_{k,j}y_{k}$$
 for $k+1\leq j\leq k+s-1$.
 So $v_{0}=(1,\dots,1)$. Moreover, $V_{X}=\sp_{\R}\{v_{0},\dots,v_{k}\}$.
 In the rest of the proof, we may assume without loss of generality that $\mathcal{B}=\{v_{0},\dots,v_{k}\}$.
 
 Assume that the set $\mathcal{S}_{\Delta_{I,0}(X)}$ is determined by the equations $y_{\ell}\cdot y_{\ell'}=\omega_{\ell,\ell'}$ for all $1\leq \ell,\ell'\leq k$. Since $X$ is spherical, by Lemma \ref{4:lmp}, we have that
\begin{equation}\label{omegaab}
\sum_{\ell=1}^{k}b_{\ell,j}\omega_{\ell,\ell}=\sum_{\ell=1}^{k}b_{\ell,j}^{2}\omega_{\ell,\ell}+2\sum_{1\leq \ell<\ell'\leq k}b_{\ell,j}b_{\ell',j}\omega_{\ell,\ell'}
\end{equation}
for all $k+1\leq j\leq k+s-1$.

  Denote 
 $$\tilde{g}(y_{0},\dots,y_{k}):=(\hat{g}(L'_{I,0,0}(y_{0},\dots,y_{k})),\dots,\hat{g}(L'_{I,0,k+s-1}(y_{0},\dots,y_{k}))).$$
 By (\ref{ecov3}), it suffices to show that
 \begin{equation}\label{fwepofpe}
		\begin{split}
			\Bigl\vert\E_{x\in [0,1]^{d}}\fint_{\mathcal{S}_{\Delta_{I,0}(X)}}F(\tilde{g}(x,\lambda y_{1},\dots,\lambda y_{k})\Gamma^{V_{X}})
		d\omega_{\Delta_{I,0}(X)}(y_{1},\dots,y_{k})
		-\int_{H/\Gamma_{H}} F\,dm_{H/\Gamma_{H}}\Bigr\vert\leq \d
			\end{split}
		\end{equation}
for all $F$ with $\Vert F\Vert_{\Lip(H/\Gamma_{H})}\leq 1$.

In the rest of the proof we write $\mathcal{S}(\Delta):=\mathcal{S}_{\Delta_{I,0}(X)}$ for convenience. 
  First we show that $\tilde{g}(x,\lambda y_{1},\dots,\lambda y_{k})$ takes values in $H$ when $x\in \R^{d}$  and $(y_{1},\dots,y_{k})\in \mathcal{S}(\Delta)$.
  Suppose that 
   $$g(x)=\prod_{j_{1}+\dots+j_{d+1}\leq s}g_{j_{1},\dots,j_{d+1}}^{\frac{1}{j_{1}!\dots j_{d+1}!}x_{1}^{j_{1}}\dots x_{d+1}^{j_{d+1}}}$$
  for some $g_{j_{1},\dots,j_{d+1}}\in G_{j_{1}+\dots+j_{d+1}}$.
  Then writing $x=(x_{1},\dots,x_{d})$ and $y_{\ell}=(y_{\ell,1},\dots,y_{\ell,d})$ for $1\leq \ell\leq k$, we have
    \begin{equation}\nonumber
  \begin{split}
     & \tilde{g}(x,\lambda y_{1},\dots,\lambda y_{k})=\prod_{\sum_{\ell=0}^{k}\sum_{\ell'=1}^{d+1}j_{\ell,\ell'}+\sum_{1\leq \ell\leq\ell'\leq k}j'_{\ell,\ell'}\leq s}(\prod_{\ell=0}^{k}\prod_{\ell'=1}^{d+1}\frac{1}{j_{\ell,\ell'}!})(\prod_{1\leq \ell\leq\ell'\leq k}\frac{1}{j'_{\ell,\ell'}!})
     \\&\cdot \lambda^{\sum_{\ell=1}^{k}\sum_{\ell'=1}^{d+1}j_{\ell,\ell'}+2\sum_{1\leq \ell\leq \ell'\leq k}j'_{\ell,\ell'}} \cdot\exp'\Bigl(\log(g_{j_{0,1}+\dots+j_{k,1},\dots,j_{0,d}+\dots+j_{k,d},j_{0,d+1}+\dots+j_{k,d+1}+\prod_{1\leq \ell\leq\ell'\leq k}j'_{\ell,\ell'}})\\&\cdot (v_{1}^{j_{1,1}+\dots+j_{1,d+1}+2j'_{1,1}+j'_{1,2}+\dots+j'_{1,k}}\ast v_{2}^{j_{2,1}+\dots+j_{2,d+1}+j'_{2,1}+2j'_{2,2}+\dots+j'_{2,k}}\ast\dots\ast v_{k}^{j_{k,1}+\dots+j_{k,d+1}+j'_{k,1}+\dots+j'_{k.k-1}+2j'_{k,k}})
      \\&\cdot (x_{1}^{j_{0,1}}\dots x_{d}^{j_{0,d}})\prod_{\ell=1}^{k}(y_{\ell,1}^{j_{\ell,1}}\dots y_{\ell,d}^{j_{\ell,d}})(x\cdot x)^{j_{0,d+1}} \prod_{\ell=1}^{k}(2x\cdot y_{\ell})^{j_{\ell,d+1}}\prod_{\ell=1}^{k}(y_{\ell}\cdot y_{\ell})^{j'_{\ell,\ell}}\prod_{1\leq \ell<\ell'\leq k}(2y_{\ell}\cdot y_{\ell'})^{j'_{\ell,\ell'}}\Bigr),
  \end{split}
  \end{equation}
  where 
  $$\exp'(\log(h)\cdot (t_{0},\dots,t_{k+s-1})):=(h^{t_{0}},\dots,h^{t_{k+s-1}})$$
  and we write $j'_{\ell,\ell'}=j'_{\ell',\ell}$, and we take the convention that $v_{i}^{0}:=v_{0}=(1,\dots,1)$.

  Since $g$ is $V_{X}$-compatible with $H$ and since $V_{X}$ has the flag property, we have that $\exp'(\log (g_{t})\cdot (v_{1}^{t_{1}}\ast\dots\ast v_{k}^{t_{k}}))\in H_{\vert t\vert}$ as long as $t_{1}+\dots+t_{k}\leq \vert t\vert$. However,  unlike the case in \cite{GT14},   
  because of the radical term $x_{i}\cdot x_{i}$, some of the terms  $\exp'(\log (g_{t})\cdot (v_{1}^{t_{1}}\ast\dots\ast v_{k}^{t_{k}}))$  in the above expression may not lie in $H.$
    In order the prevent this from happening, we need to restrict the choice of $(y_{1},\dots,y_{k})$ to  $\mathcal{S}(\Delta)$ and crucially use the assumption that $X$ is spherical.

  When $(y_{1},\dots,y_{k})\in \mathcal{S}(\Delta)$, we have
  $$\prod_{\ell=1}^{k}(y_{\ell}\cdot y_{\ell})^{j'_{\ell,\ell}}\prod_{1\leq \ell<\ell'\leq k}(2y_{\ell}\cdot y_{\ell'})^{j'_{\ell,\ell'}}=\prod_{\ell=1}^{k}\omega_{\ell,\ell}^{j'_{\ell,\ell}}\prod_{1\leq \ell<\ell'\leq k}(2\omega_{\ell,\ell'})^{j'_{\ell,\ell'}}.$$
   Note that for all $t\in\N_{0}$ and $k+1\leq j\leq k+s-1$, by (\ref{omegaab}), we have
     \begin{equation}\nonumber
  \begin{split}
     & \sum_{\sum_{1\leq \ell\leq\ell'\leq k}j'_{\ell,\ell'}=t}(\prod_{1\leq \ell\leq \ell'\leq k}\frac{1}{j'_{\ell,\ell'}!})b_{1,j}^{2j'_{1,1}+j'_{1,2}+\dots+j'_{1,k}}b_{2,j}^{j'_{1,2}+2j'_{2,2}+\dots+j'_{2,k}}\dots b_{k,j}^{j'_{1,k}+\dots+j'_{k-1,k}+2j'_{k,k}}\cdot \prod_{\ell=1}^{k}\omega_{\ell,\ell}^{j'_{\ell,\ell}}\prod_{1\leq \ell<\ell'\leq k}(2\omega_{\ell,\ell'})^{j'_{\ell,\ell'}} 
     \\&=\frac{1}{t!}\Bigl(\sum_{\ell=1}^{k}b_{\ell,j}^{2}\omega_{\ell,\ell}+2\sum_{1\leq \ell<\ell'\leq k}b_{\ell,j}b_{\ell',j}\omega_{\ell,\ell'}
\Bigr)^{t}
     =\frac{1}{t!}(\sum_{\ell=1}^{k}b_{\ell,j}\omega_{\ell,\ell})^{t}
     =\sum_{t_{1}+\dots+t_{k}=t}\frac{\omega_{1,1}^{t_{1}}\dots\omega_{k,k}^{t_{k}}}{t_{1}!\dots t_{k}!}b_{1,j}^{t_{1}}\dots b_{k,j}^{t_{k}}.
     \end{split}
  \end{equation}
Therefore,
  \begin{equation}\nonumber
  \begin{split}
     & \sum_{\sum_{1\leq \ell\leq\ell'\leq k}j'_{\ell,\ell'}=t}(\prod_{1\leq \ell\leq \ell'\leq k}\frac{1}{j'_{\ell,\ell'}!})u\ast v_{1}^{2j'_{1,1}+j'_{1,2}+\dots+j'_{1,k}}\ast v_{2}^{j'_{1,2}+2j'_{2,2}+\dots+j'_{2,k}}\ast\dots \ast v_{k}^{j'_{1,k}+\dots+j'_{k-1,k}+2j'_{k,k}}
     \\&\cdot \prod_{\ell=1}^{k}\omega_{\ell,\ell}^{j'_{\ell,\ell}}\prod_{1\leq \ell<\ell'\leq k}(2\omega_{\ell,\ell'})^{j'_{\ell,\ell'}} 
     =\sum_{t_{1}+\dots+t_{k}=t}\frac{\omega_{1,1}^{t_{1}}\dots\omega_{k,k}^{t_{k}}}{t_{1}!\dots t_{k}!}u\ast v_{1}^{t_{1}}\ast\dots\ast v_{k}^{t_{k}}
     \end{split}
  \end{equation}
  for all $u\in \R^{k+s-1}$. So we may write 
    \begin{equation}\label{ging}
  \begin{split}
     & \tilde{g}(x,\lambda y_{1},\dots,\lambda y_{k})=\prod_{\sum_{\ell=0}^{k}\sum_{\ell'=1}^{d+1}j_{\ell,\ell'}+\sum_{\ell=1}^{k}t_{\ell}\leq s}(\prod_{\ell=0}^{k}\prod_{\ell'=1}^{d+1}\frac{1}{j_{\ell,\ell'}!})(\frac{\omega_{1,1}^{t_{1}}\dots\omega_{k,k}^{t_{k}}}{t_{1}!\dots t_{k}!})\cdot \lambda^{\sum_{\ell=1}^{k}\sum_{\ell'=1}^{d+1}j_{\ell,\ell'}+2\sum_{\ell=1}^{k}t_{\ell}} 
     \\&\exp'\Bigl( \log(g_{j_{0,1}+\dots+j_{k,1},\dots,j_{0,d}+\dots+j_{k,d},j_{0,d+1}+\dots+j_{k,d+1}+t_{1}+\dots+t_{k}})\cdot (v_{1}^{j_{1,1}+\dots+j_{1,d+1}+t_{1}}\ast\dots\ast v_{k}^{j_{k,1}+\dots+j_{k,d+1}+t_{k}})
      \\&\cdot (x_{1}^{j_{0,1}}\dots x_{d}^{j_{0,d}})\prod_{\ell=1}^{k}(y_{\ell,1}^{j_{\ell,1}}\dots y_{\ell,d}^{j_{\ell,d}})(x\cdot x)^{j_{0,d+1}}\prod_{\ell=1}^{k}(2x\cdot y_{\ell})^{j_{\ell,d+1}}\Bigr)
  \end{split}
  \end{equation}
  when $(y_{1},\dots,y_{k})\in \mathcal{S}(\Delta)$.
   Since
   $$\exp'\Bigl( \log(g_{j_{0,1}+\dots+j_{k,1},\dots,j_{0,d}+\dots+j_{k,d},j_{0,d+1}+\dots+j_{k,d+1}+t_{1}+\dots+t_{k}})\cdot (v_{1}^{j_{1,1}+\dots+j_{1,d+1}+t_{1}}\ast\dots\ast v_{k}^{j_{k,1}+\dots+j_{k,d+1}+t_{k}})\Bigr)$$ 
   belongs to 
   $H_{i}$ for $i=\sum_{\ell=0}^{k}\sum_{\ell'=1}^{d+1}j_{\ell,\ell'}+\sum_{\ell=1}^{k}t_{k}$, we have that $\tilde{g}\vert_{\R^{d}\times \mathcal{S}(\Delta)}$ can be identified as a polynomial sequence in $\poly(\R^{d(k+1)}\to H'_{\N})$, where $H'_{i}:=H_{[i/2]}$.

   
   \begin{rem}
       To show that $\tilde{g}\vert_{\R^{d}\times \mathcal{S}(\Delta)}$  takes values in $H$, we crucially used the assumption that $X$ is spherical. Without this assumption, one can only show that the sequence $\tilde{g}\Gamma^{k+s}$ is equidistributed on a shifted nilmanifold $h\cdot H/\Gamma_{H}$ for some $h\in G^{k+s-1}$, which does not imply the recurrence result Proposition \ref{constructw}.  
        In fact, Graham's counterexample in \cite{Graham94} is essentially a 2-step nilsequence of the form where $g(n)=g''(n\cdot n)=\bold{1}_{E}(n\cdot n)$. For such $g$, if the configuration is not spherical, then $\tilde{g}\vert_{S(\Delta)}$ takes values in $h\cdot H/\Gamma_{H}$
        for some $h\notin H$.
   \end{rem}

   We now prove the desired equidistribution property. 
  Since  $\tilde{g}\vert_{\R^{d}\times \mathcal{S}(\Delta)}$ can be identified as a polynomial sequence in $\poly(\R^{d(k+1)}\to H'_{\N})$,   if (\ref{fwepofpe}) fails for some function $F$, then by Theorem \ref{mained},
    there exists a nontrivial    horizontal character $\eta\colon H\to\R$ of complexity at most $O_{C,\d,X}(1)$  and some $c\in\R$ such that 
	$\vert P(x,y_{1},\dots,y_{k})-c\vert\leq O_{C,\d,X}(1)$ for all $(x,y_{1},\dots,y_{k})\in [0,1]^{d}\times  \mathcal{S}(\Delta)$,   where 
 \begin{equation}\nonumber
  \begin{split}
     & P(x,y_{1},\dots,y_{k}):=\eta\circ \tilde{g}(x,\lambda y_{1},\dots,\lambda y_{k})
     \\&=\sum_{\sum_{\ell=0}^{k}\sum_{\ell'=1}^{d+1}j_{\ell,\ell'}+\sum_{\ell=1}^{k}t_{\ell}\leq s}(\prod_{\ell=0}^{k}\prod_{\ell'=1}^{d+1}\frac{1}{j_{\ell,\ell'}!})(\frac{\omega_{1,1}^{t_{1}}\dots\omega_{k,k}^{t_{k}}}{t_{1}!\dots t_{k}!})\cdot \lambda^{\sum_{\ell=1}^{k}\sum_{\ell'=1}^{d+1}j_{\ell,\ell'}+2\sum_{\ell=1}^{k}t_{\ell}}
     \\& \cdot\eta_{v_{1}^{j_{1,1}+\dots+j_{1,d+1}+t_{1}}\ast\dots\ast v_{k}^{j_{k,1}+\dots+j_{k,d+1}+t_{k}}}(g_{j_{0,1}+\dots+j_{k,1},\dots,j_{0,d}+\dots+j_{k,d},j_{0,d+1}+\dots+j_{k,d+1}+t_{1}+\dots+t_{k}}) 
      \\&\cdot (x_{1}^{j_{0,1}}\dots x_{d}^{j_{0,d}})\prod_{\ell=1}^{k}(y_{\ell,1}^{j_{\ell,1}}\dots y_{\ell,d}^{j_{\ell,d}}) (x\cdot x)^{j_{0,d+1}}\prod_{\ell=1}^{k}(2x\cdot y_{\ell})^{j_{\ell,d+1}}  
  \end{split}
  \end{equation}	
	and we denote 
	$\eta_{v}(h):=\eta(h^{v})$ for all $h\in G$ with $h^{v}\in H$.

 Since $P$ is bounded on $ [0,1]^{d}\times  \mathcal{S}(\Delta)$, so are its discrete derivatives.
Our strategy is the take various discrete derivatives of $P$ to simply its expression.

 For $a_{0}+\dots+a_{k}+b\leq 2s$ with $a_{0},\dots,a_{k},b\in\N_{0}$,
 let $R(a_{0},\dots,a_{k},b)$ be the set of tuples
 $$\vec{h}:=(h_{0,1},\dots,h_{0,a_{0}},\dots,h_{k,1},\dots,h_{k,a_{k}},h'_{1},\dots,h'_{b})\in [-\sigma,\sigma]^{(a_{0}+\dots+a_{k}+b)d}$$
 such that $h_{i,j}\cdot h_{i',j'}=0$ for all $(i,j)\neq (i',j')$.
 By some elementary computations in algebra, it is not hard to see that if $d\gg_{k,s} 1$, there exists $\sigma=\sigma(d)>0$ such that for every
 $\vec{h}\in R(a_{0},\dots,a_{k},b),$
 there exists $(x,y_{1},\dots,y_{k})\in \R^{(k+1)d}$ such that 
 $$\Bigl(x+\sum_{j=1}^{a_{0}}\e_{0,j}h_{0,j}+\sum_{j=1}^{b}\e'_{j}h'_{j},y_{1}+\sum_{j=1}^{a_{1}}\e_{1,j}h_{1,j},\dots,y_{k}+\sum_{j=1}^{a_{k}}\e_{k,j}h_{k,j}\Bigr)\in [0,1]^{d}\times\mathcal{S}(\Delta)$$
 for all $\e_{i,j},\e'_{j}\in \{0,1\}$.

 Denote $$\Delta^{0}_{h}P(x,y_{1},\dots,y_{k})=P(x+h,y_{1},\dots,y_{k})-P(x,y_{1},\dots,y_{k})$$ and define $\Delta^{1}_{h},\dots\Delta^{k}_{h}P$ similarly.
 Denote 
 $$\tilde{\Delta}_{\vec{h}}:=\prod_{j=1}^{a_{0}}\Delta^{0}_{h_{0,j}}\prod_{j=1}^{a_{1}}\Delta^{1}_{h_{1,j}}\dots\prod_{j=1}^{a_{k}}\Delta^{k}_{h_{k,j}}\prod_{j=1}^{b}\Delta^{0}_{h'_{j}}.$$
 We consider $\tilde{\Delta}_{\vec{h}}P(x,y_{1},\dots,y_{k})$.
 
 Note that the $\tilde{\Delta}_{\vec{h}}$ derivative of the polynomial
 $$(x,y_{1},\dots,y_{k})\mapsto (x_{1}^{j_{01}}\dots x_{d}^{j_{0d}})\prod_{\ell=1}^{k}(y_{\ell,1}^{j_{\ell,1}}\dots y_{\ell,d}^{j_{\ell,d}})(x\cdot x)^{j_{0,d+1}}\prod_{\ell=1}^{k}(2x\cdot y_{\ell})^{j_{\ell,d+1}}$$
 is non-zero only if and the followings are true:
\begin{itemize}
\item $j_{0,1}+\dots+j_{0,d}+j_{0,d+1}\geq a_{0}$;
\item $j_{0,1}+\dots+j_{0,d}+2j_{0,d+1}+j_{1,d+1}+\dots+j_{k,d+1}\geq a_{0}+b$;
\item $j_{\ell,1}+\dots+j_{\ell,d}+j_{\ell,d+1}\geq a_{\ell}$ for all $1\leq \ell\leq k$.
\end{itemize}
 (To see this, the last two conditions ensure that the degrees for $x,y_{1},\dots,y_{k}$ are higher than the number of times the derivatives are taken. For the first condition, if it fails, then the derivatives will be a linear combination of monomials each of which is divisible by a term of the form $h_{0,j'}\cdot h_{i,j}$, which is zero by the construction of $\vec{h}$.)
 Therefore,  
  \begin{equation}\label{ssuumm}
  \begin{split}
     & \tilde{\Delta}_{\vec{h}}P(x,y_{1},\dots,y_{k})=\sum^{\ast}_{\sum_{\ell=0}^{k}\sum_{\ell'=1}^{d+1}j_{\ell,\ell'}+\sum_{\ell=1}^{k}t_{\ell}\leq s}(\prod_{\ell=0}^{k}\prod_{\ell'=1}^{d+1}\frac{1}{j_{\ell,\ell'}!})(\frac{\omega_{1,1}^{t_{1}}\dots\omega_{k,k}^{t_{k}}}{t_{1}!\dots t_{k}!})\cdot \lambda^{\sum_{\ell=1}^{k}\sum_{\ell'=1}^{d+1}j_{\ell,\ell'}+2\sum_{\ell=1}^{k}t_{\ell}}
     \\& \cdot\eta_{v_{1}^{j_{1,1}+\dots+j_{1,d+1}+t_{1}}\ast\dots\ast v_{k}^{j_{k,1}+\dots+j_{k,d+1}+t_{k}}}(g_{j_{0,1}+\dots+j_{k,1},\dots,j_{0,d}+\dots+j_{k,d},j_{0,d+1}+\dots+j_{k,d+1}+t_{1}+\dots+t_{k}}) 
      \\&\cdot \tilde{\Delta}_{\vec{h}}\Bigl((x_{1}^{j_{0,1}}\dots x_{d}^{j_{0,d}})\prod_{\ell=1}^{k}(y_{\ell,1}^{j_{\ell,1}}\dots y_{\ell,d}^{j_{\ell,d}})(x\cdot x)^{j_{0,d+1}}\prod_{\ell=1}^{k}(2x\cdot y_{\ell})^{j_{\ell,d+1}}\Bigr),
  \end{split}
  \end{equation}	
 where $\sum^{\ast}$ means that the sum is taken under the above mentioned 3 restrictions.

 Expression (\ref{ssuumm}) is still too complicated to use. To further simplify (\ref{ssuumm}), we will take the highest possible number of steps of derivatives to remove all the non-leading terms. 
 Let $i$ be the largest natural number such that $\eta$ is nontrivial on $H_{i}$. The existence of such $i$ follows from the fact that $\eta$ is non-trivial.  
 %
 %
%
 If $a_{0}+\dots+a_{k}=i$, then the terms $g_{j_{0,1}+\dots+j_{k,1},\dots,j_{0,d}+\dots+j_{k,d},j_{0,d+1}+\dots+j_{k,d+1}+t_{1}+\dots+t_{k}}$ in (\ref{ssuumm}) belongs to $G_{i+1}$ unless $t_{1}=\dots=t_{k}=0$ and $j_{\ell,1}+\dots+j_{\ell,d}+j_{\ell,d+1}=a_{\ell}$ for all $0\leq \ell\leq k$.
  So we may simplify (\ref{ssuumm}) as
  \begin{equation}\nonumber\label{ssuumm2}
  \begin{split}
     & \tilde{\Delta}_{\vec{h}}P(x,y_{1},\dots,y_{k})=\sum_{\substack{\sum_{\ell'=1}^{d+1}j_{\ell,\ell'}=a_{\ell}, \ell=0,\dots,k \\ j_{0,d+1}+\dots+j_{k,d+1}\geq b}}(\prod_{\ell=0}^{k}\prod_{\ell'=1}^{d+1}\frac{1}{j_{\ell,\ell'}!})\cdot \lambda^{a_{1}+\dots+a_{k}}
      \\&\cdot \eta_{v_{1}^{a_{1}}\ast\dots\ast v_{k}^{a_{k}}}(g_{j_{0,1}+\dots+j_{k,1},\dots,j_{0,d}+\dots+j_{k,d},j_{0,d+1}+\dots+j_{k,d+1}}) 
      \\&\cdot \tilde{\Delta}_{\vec{h}}\Bigl((x_{1}^{j_{0,1}}\dots x_{d}^{j_{0,d}})\prod_{\ell=1}^{k}(y_{\ell,1}^{j_{\ell,1}}\dots y_{\ell,d}^{j_{\ell,d}}) (x\cdot x)^{j_{0,d+1}}\prod_{\ell=1}^{k}(2x\cdot y_{\ell})^{j_{\ell,d+1}}\Bigr).
    \end{split}
  \end{equation}	
  By setting $x=\bold{0}$, we may further remove all the terms whose total degree in the last variable is greater than $b$, and get
     \begin{equation}\label{ssuumm2}
  \begin{split}
     & \tilde{\Delta}_{\vec{h}}P(\bold{0},y_{1},\dots,y_{k})=\sum_{\substack{\sum_{\ell'=1}^{d+1}j_{\ell,\ell'}=a_{\ell}, \ell=0,\dots,k \\ j_{0,d+1}+\dots+j_{k,d+1}=b}}(\prod_{\ell=0}^{k}\prod_{\ell'=1}^{d+1}\frac{1}{j_{\ell,\ell'}!})\cdot \lambda^{a_{1}+\dots+a_{k}}
     \\&\cdot \eta_{v_{1}^{a_{1}}\ast\dots\ast v_{k}^{a_{k}}}(g_{j_{0,1}+\dots+j_{k,1},\dots,j_{0,d}+\dots+j_{k,d},b}) 
      \\&\cdot \tilde{\Delta}_{\vec{h}}\Bigl((x_{1}^{j_{0,1}}\dots x_{d}^{j_{0,d}})\prod_{\ell=1}^{k}(y_{\ell,1}^{j_{\ell,1}}\dots y_{\ell,d}^{j_{\ell,d}}) (x\cdot x)^{j_{0,d+1}}\prod_{\ell=1}^{k}(2x\cdot y_{\ell})^{j_{\ell,d+1}}\Bigr).
    \end{split}
  \end{equation}	
  
  Although (\ref{ssuumm2}) still seems formidable, it is in fact very close to the derivatives of $\eta_{v_{1}^{a_{1}}\ast \dots\ast v_{k}^{a_{k}}}\circ g_{i}\circ M_{\lambda}=\eta_{v_{1}^{a_{1}}\ast \dots\ast v_{k}^{a_{k}}}\circ (g\circ M_{\lambda})_{i}$, where 
 $$g_{i}(x)=\prod_{j_{1}+\dots+j_{d+1}=i}g_{j_{1},\dots,j_{d+1}}^{\frac{1}{j_{1}!\dots j_{d+1}!}x_{1}^{j_{1}}\dots x_{d+1}^{j_{d+1}}}$$
 is the degree $i$ terms of $g$ and $(g\circ M_{\lambda})_{i}$ is the degree $i$ terms of $g\circ M_{\lambda}$. 
 For convenience we relabel $h_{0,1},\dots,h_{k,a_{k}}$ as $h_{1},\dots,h_{i}$ and denote 
 $$\Delta_{\vec{h},i-b}:=\sum_{I\subseteq \{1,\dots,i\}, \vert I\vert=i-b}\prod_{j\in I}\Delta_{(h_{j},0)}\prod_{j=1}^{b}\Delta_{(0,\dots,0,1)}.$$
 
We have:

 \begin{prop}\label{finalid}
 Suppose that $a_{0}+\dots+a_{k}=i$, and that for all $0\leq \ell\leq k, 1\leq \ell'\leq a_{\ell}$ , $h_{\ell,\ell'}$ are nonzero and pairwise orthogonal. Also  suppose that
    \begin{equation}\label{allone}
  \begin{split}
     h'_{1}=\dots=h'_{b}=\sum_{\ell=0}^{k}\sum_{\ell'=1}^{a_{\ell}}\frac{h_{i,j}}{\vert h_{i,j}\vert^{2}}.
      \end{split}
  \end{equation}
  Then 
  $$\tilde{\Delta}_{\vec{h}}P(\bold{0},y_{1},\dots,y_{k})=\lambda^{-a_{0}}
  C_{i,k,a_{0},\dots,a_{k},b}\Delta_{\vec{h},i-b}(\eta_{v_{1}^{a_{1}}\ast\dots\ast v_{k}^{a_{k}}}\circ (g\circ M_{\lambda})_{i})$$
  for some $C_{i,k,a_{0},\dots,a_{k},b}>0$ depending only on $i,k,a_{0},\dots,a_{k},b$.
 \end{prop}

 \begin{proof}


 We first compute 
  $$\tilde{\Delta}_{\vec{h}}\Bigl((x_{1}^{j_{0,1}}\dots x_{d}^{j_{0,d}})\prod_{\ell=1}^{k}(y_{\ell,1}^{j_{\ell,1}}\dots y_{\ell,d}^{j_{\ell,d}})(x\cdot x)^{j_{0,d+1}}\prod_{\ell=1}^{k}(2x\cdot y_{\ell})^{j_{\ell,d+1}}\Bigr).$$
  For $1\leq j\leq d$, let $\pi_{j}\colon \R^{d}\to\R$ be the projection onto the $j$-th coordinate.
  It is convenience to temporarily write 
  $$(x_{1}^{j_{0,1}}\dots x_{d}^{j_{0,d}})\prod_{\ell=1}^{k}(y_{\ell,1}^{j_{\ell,1}}\dots y_{\ell,d}^{j_{\ell,d}})$$
  in the form
     \begin{equation}\nonumber
  \begin{split}
     & F_{0,1}(x)\dots F_{0,j_{0,1}+\dots+j_{0,d}}(x)F_{1,1}(y_{1})\dots F_{1,j_{1,1}+\dots+j_{1,d}}(y_{1})\dots F_{k,1}(y_{k})\dots F_{k,j_{k,1}+\dots+j_{k,d}}(y_{k})
    \end{split}
  \end{equation}	
  where each $F_{\ell,\ell'}$ belongs to $\{\pi_{1},\dots,\pi_{d}\}$.
 Then 
   $$\tilde{\Delta}_{\vec{h}}\Bigl((x_{1}^{j_{0,1}}\dots x_{d}^{j_{0,d}})\prod_{\ell=1}^{k}(y_{\ell,1}^{j_{\ell,1}}\dots y_{\ell,d}^{j_{\ell,d}})(x\cdot x)^{j_{0,d+1}}\prod_{\ell=1}^{k}(2x\cdot y_{\ell})^{j_{\ell,d+1}}\Bigr)$$
   is equal to 
    \begin{equation}\nonumber
  \begin{split}
     & \sum_{\sigma_{0}\in S_{a_{0}+b},\sigma_{1}\in S_{a_{1}},\dots,\sigma_{k}\in S_{a_{k}}}\prod_{\ell=0}^{k}F_{\ell,1}(h_{\ell,\sigma_{\ell}(1)})\dots F_{\ell,j_{\ell,1}+\dots+j_{\ell,d}}(h_{\ell,\sigma_{\ell}(j_{\ell,1}+\dots+j_{\ell,d})})
     \\&\cdot (h_{0,\sigma_{0}(j_{0,1}+\dots+j_{0,d}+1)}\cdot h_{0,\sigma_{0}(j_{0,1}+\dots+j_{0,d}+2)})\dots (h_{0,\sigma_{0}(j_{0,1}+\dots+j_{0,d}+2j_{0,d+1}-1)}\cdot h_{0,\sigma_{0}(j_{0,1}+\dots+j_{0,d}+2j_{0,d+1})})
     \\&\cdot (2h_{0,\sigma_{0}(j_{0,1}+\dots+j_{0,d}+2j_{0,d+1})}\cdot h_{1,\sigma_{1}(j_{1,1}+\dots+j_{1,d}+1)})\dots (2h_{0,\sigma_{0}(j_{0,1}+\dots+j_{0,d}+2j_{0,d+1}+j_{1,d+1})}\cdot h_{1,\sigma_{1}(a_{1})})
       \\&\cdot (2h_{0,\sigma_{0}(j_{0,1}+\dots+j_{0,d}+2j_{0,d+1}+j_{1,d+1}+1)}\cdot h_{2,\sigma_{2}(j_{2,1}+\dots+j_{2,d}+1)})\dots (2h_{0,\sigma_{0}(j_{0,1}+\dots+j_{0,d}+2j_{0,d+1}+j_{1,d+1}+j_{2,d+1})}\cdot h_{2,\sigma_{2}(a_{2})})
       \\&\dots
        \\&\cdot (2h_{0,\sigma_{0}(j_{0,1}+\dots+j_{0,d}+2j_{0,d+1}+j_{1,d+1}+\dots+j_{k-1,d+1}+1)}\cdot h_{k,\sigma_{k}(j_{k,1}+\dots+j_{k,d}+1)})\dots (2h_{0,\sigma_{0}(a_{0}+b)}\cdot h_{2,\sigma_{k}(a_{k})}),
    \end{split}
  \end{equation}	
   where $S_{n}$ is the permutation group of $\{1,\dots,n\}$ and we write $h'_{1},\dots,h'_{b}$ as $h_{0,a_{0}+1},\dots,h_{0,a_{0}+b}$.  Since $h_{\ell,\ell'}\cdot h_{\ell'',\ell'''}=0$ for all $(\ell,\ell')\neq (\ell'',\ell''')$ which are not $(0,a_{0}+1),\dots,(0,a_{0}+b)$ (i.e. which are not $h'_{j}$), we may replace the sum by
    \begin{equation}\nonumber
  \begin{split}
     & \sum_{\sigma_{0}\in S_{a_{0}},\sigma'\in S_{b},\sigma_{1}\in S_{a_{1}},\dots,\sigma_{k}\in S_{a_{k}}}\prod_{\ell=0}^{k}F_{\ell,1}(h_{\ell,\sigma_{\ell}(1)})\dots F_{\ell,j_{\ell,1}+\dots+j_{\ell,d}}(h_{\ell,\sigma_{\ell}(j_{\ell,1}+\dots+j_{\ell,d})})
     \\&\cdot (2h_{0,\sigma_{0}(j_{0,1}+\dots+j_{0,d}+1)}\cdot h'_{\sigma'(1)})\dots (2h_{0,\sigma_{0}(a_{0})}\cdot h'_{\sigma'(j_{0,d+1})})
     \\&\cdot (2h'_{\sigma'(j_{0,d+1}+1)}\cdot h_{1,\sigma_{1}(j_{1,1}+\dots+j_{1,d}+1)})\dots (2h'_{\sigma'(j_{0,d+1}+j_{1,d+1})}\cdot h_{1,\sigma_{1}(a_{1})})
       \\&\cdot (2h'_{\sigma'(j_{0,d+1}+j_{1,d+1}+1)}\cdot h_{2,\sigma_{2}(j_{2,1}+\dots+j_{2,d}+1)})\dots (2h'_{\sigma'(j_{0,d+1}+j_{1,d+1}+j_{2,d+1})}\cdot h_{2,\sigma_{2}(a_{2})})
       \\&\dots
        \\&\cdot (2h'_{\sigma'(j_{0,d+1}+\dots+h_{k-1,d+1}+1)}\cdot h_{k,\sigma_{k}(j_{k,1}+\dots+j_{k,d}+1)})\dots (2h'_{\sigma'(b)}\cdot h_{2,\sigma_{k}(a_{k})}).
    \end{split}
  \end{equation}	
     The assumption (\ref{allone}) allows us to further simplify the expression to 
%
  \begin{equation}\nonumber
  \begin{split}
     \sum_{\sigma_{0}\in S_{a_{0}},\sigma_{1}\in S_{a_{1}},\dots,\sigma_{k}\in S_{a_{k}}}\prod_{\ell=0}^{k}F_{\ell,1}(h_{\ell,\sigma_{\ell}(1)})\dots F_{\ell,j_{\ell,1}+\dots+j_{\ell,d}}(h_{\ell,\sigma_{\ell}(j_{\ell,1}+\dots+j_{\ell,d})})\cdot 2^{b}\cdot b!.
    \end{split}
  \end{equation}	
 Then among $F_{\ell,1},\dots,F_{\ell,j_{\ell,1}+\dots+j_{\ell,d}}$, $j_{\ell,\ell'}$ of them are $\pi_{\ell'}$ for all $1\leq \ell'\leq d$. 
  Let $\mathcal{R}_{\ell}$ denote the set of functions  $\phi\colon\{1,\dots,a_{\ell}\}\to\{1,\dots,d+1\}$ such that $\vert\phi^{-1}(\ell')\vert=j_{\ell,\ell'}$ for all $1\leq \ell'\leq d+1$. Then 
  we may rewrite the above expression as
    \begin{equation}\nonumber
  \begin{split}
     2^{b}\cdot b!\cdot\prod_{\ell=0}^{k}\prod_{\ell'=1}^{d+1}j_{\ell,\ell'}!\cdot\sum_{\phi_{\ell}\in\mathcal{R}_{\ell}, 0\leq \ell\leq k} \prod_{\ell=0}^{k}(h_{\ell,1,\phi_{\ell}(1)}\dots h_{\ell,a_{\ell},\phi_{\ell}(a_{\ell})}),
         \end{split}
  \end{equation}	
  where $h_{\ell,\ell',\ell''}$ is the $\ell''$-th entry of $h_{\ell,\ell'}$ for $1\leq \ell'\leq d$ and we use the convention that $h_{\ell,\ell',d+1}:=1$.
  Denote $j_{\ell'}:=j_{0,\ell'}+\dots+j_{k,\ell'}$.
Then for each $\phi\in \mathcal{R}_{\ell}$ and $1\leq \ell'\leq d+1$, we have that $\vert\phi^{-1}(\ell')\vert=j_{\ell'}$.
  If we let $\mathcal{R}(j_{1},\dots,j_{d})$ denote the the set of functions  $\phi\colon\{1,\dots,i\}\to\{1,\dots,d+1\}$ such that $\vert\phi^{-1}(\ell')\vert=j_{\ell'}$ for all $1\leq \ell'\leq d+1$, then relabeling $h_{0,1},\dots,h_{k,a_{k}}$ as $m_{1},\dots,m_{i}$, we may rewrite the above expression as 
     \begin{equation}\nonumber
  \begin{split}
     \frac{2^{b}\cdot (b!)^{2}\prod_{\ell'=1}^{d+1}j_{\ell'}!a_{0}!\dots a_{k}!}{i!}\cdot\sum_{\phi\in\mathcal{R}(j_{1},\dots,j_{d})} m_{1,\phi(1)}\dots m_{i,\phi(i)},
         \end{split}
  \end{equation}	
  where we set $m_{i,d+1}:=1$.
 Since $$\sum_{j_{0,\ell'}+\dots+j_{k,\ell'}=j_{\ell'}}\frac{j_{\ell'}!}{j_{0,\ell'}!\dots j_{k,\ell'}!}=(k+1)^{j_{\ell'}}$$
 for all $1\leq \ell'\leq d+1$, it follows from
 (\ref{ssuumm2})  that
    \begin{equation}\label{ssuumm3}
      \begin{split}
     & \tilde{\Delta}_{\vec{h}}P(\bold{0},y_{1},\dots,y_{k})=\frac{2^{b}\cdot (b!)^{2}\prod_{\ell'=1}^{d+1}j_{\ell'}!a_{0}!\dots a_{k}!}{i!}\cdot
     \sum_{\substack{\sum_{\ell'=1}^{d+1}j_{\ell,\ell'}=a_{\ell}, \ell=0,\dots,k \\ j_{0,d+1}+\dots+j_{k,d+1}=b}}\frac{1}{\prod_{\ell=0}^{k}\prod_{\ell'=1}^{d+1}j_{\ell,\ell'}!} 
      \\&\cdot \lambda^{a_{1}+\dots+a_{k}}\cdot\eta_{v_{1}^{a_{1}}\ast\dots\ast v_{k}^{a_{k}}}(g_{j_{1},\dots,j_{d},b}) \cdot\sum_{\phi\in\mathcal{R}(j_{1},\dots,j_{d})} m_{1,\phi(1)}\dots m_{i,\phi(i)}
      \\&=\frac{2^{b}\cdot (b!)^{2} a_{0}!\dots a_{k}!}{i!}\cdot(k+1)^{i}\lambda^{a_{1}+\dots+a_{k}}\cdot \sum_{j_{1}+\dots+j_{d}=i-b}
      \eta_{v_{1}^{a_{1}}\ast\dots\ast v_{k}^{a_{k}}}(g_{j_{1},\dots,j_{d},b})  
      \cdot \sum_{\phi\in\mathcal{R}(j_{1},\dots,j_{d})} m_{1,\phi(1)}\dots m_{i,\phi(i)}.
     \end{split}
  \end{equation}

 On the other hand, a similar argument shows that
     \begin{equation}\label{ssuumm4}
      \begin{split}
     &\qquad \lambda^{-(a_{0}+\dots+a_{k})}\cdot\Delta_{\vec{h},i-b}(\eta_{v_{1}^{a_{1}}\ast\dots\ast v_{k}^{a_{k}}}\circ (g\circ M_{\lambda})_{i})= \Delta_{\vec{h},i-b} \Bigl(\eta_{v_{1}^{a_{1}}\ast\dots\ast v_{k}^{a_{k}}}(\prod_{j_{1}+\dots+j_{d+1}=i}g_{j_{1},\dots,j_{d+1}}^{\frac{1}{j_{1}!\dots j_{d+1}!}x_{1}^{j_{1}}\dots x_{d+1}^{j_{d+1}}})\Bigr)
     \\&= \Delta_{\vec{h},i-b} \Bigl(\sum_{j_{1}+\dots+j_{d+1}=i}\eta_{v_{1}^{a_{1}}\ast\dots\ast v_{k}^{a_{k}}}(g_{j_{1},\dots,j_{d+1}})\frac{1}{j_{1}!\dots j_{d+1}!}x_{1}^{j_{1}}\dots x_{d+1}^{j_{d+1}}\Bigr)
     \\&=\sum_{I\subseteq\{1,\dots,i\},\vert I\vert=i-b}\prod_{j\in\ I}\Delta_{(h_{j},0)}\Bigl(\sum_{j_{1}+\dots+j_{d}=i-b}\eta_{v_{1}^{a_{1}}\ast\dots\ast v_{k}^{a_{k}}}(g_{j_{1},\dots,j_{d},b})\frac{1}{j_{1}!\dots j_{d}!}x_{1}^{j_{1}}\dots x_{d}^{j_{d}}\Bigr)
     \\&=\sum_{j_{1}+\dots+j_{d}=i-b}\eta_{v_{1}^{a_{1}}\ast\dots\ast v_{k}^{a_{k}}}(g_{j_{1},\dots,j_{d},b})\sum_{I\subseteq\{1,\dots,i\},\vert I\vert=i-b}\sum_{\phi\in\mathcal{R}_{I}(j_{1},\dots,j_{d})} \prod_{j\in I}h_{j,\phi(j)}
      \\&=\sum_{j_{1}+\dots+j_{d}=i-b}\eta_{v_{1}^{a_{1}}\ast\dots\ast v_{k}^{a_{k}}}(g_{j_{1},\dots,j_{d},b})\sum_{\phi\in\mathcal{R}(j_{1},\dots,j_{d})} m_{1,\phi(1)}\dots m_{i,\phi(i)},
     \end{split}
  \end{equation}	
  where $\mathcal{R}_{I}(j_{1},\dots,j_{d})$ is the set of all functions $\phi\colon I\to\{1,\dots,d\}$ such that $\vert\phi^{-1}(\ell')\cap I\vert=j_{\ell'}$ for all $1\leq \ell'\leq d$. 
  We are done by combining (\ref{ssuumm3}) and (\ref{ssuumm4}).
  \end{proof}

We continue to complete the proof of part (i) of Proposition \ref{4:orbitdesc2}.  
 Fix $a_{0}+\dots+a_{k}=i$ and $b\in\N_{0}$.  
 Relabel $h_{\ell,\ell'}, 0\leq \ell\leq k, 1\leq \ell'\leq a_{\ell}$
as  $h_{1},\dots,h_{i}$.
     For any pairwise orthogonal  $h_{1},\dots,h_{i}\in [-1,1]^{d}$ with $\sigma/2<\vert h_{1}\vert,\dots,\vert h_{i}\vert\leq \sigma$, if we set $h'_{1}=\dots=h'_{b}=\frac{\sigma^{2}}{2 i}\sum_{\ell=1}^{i} \frac{h_{i}}{\vert h_{i}\vert^{2}}$, then $(h_{1},\dots,h_{i},h'_{1},\dots,h'_{b})\in R(a_{0},a_{1},\dots,a_{k},b)$. 
     In this case we have $\vert \tilde{\Delta}_{\vec{h}}P(\bold{0},y_{1},\dots,y_{k})\vert\leq O_{\mathcal{B},C,\d,X}(1)$. 
     Since $\vec{h}\mapsto\tilde{\Delta}_{\vec{h}}P(\bold{0},y_{1},\dots,y_{k})$
    is a multi-linear map by (\ref{ssuumm2}), we have that 
    $\vert \tilde{\Delta}_{\vec{h}}P(\bold{0},y_{1},\dots,y_{k})\vert\leq O_{\mathcal{B},C,\d,X}(1)$
   for all pairwise orthogonal    $h_{1},\dots,h_{i}\in [-1,1]^{d}$ with $\sigma/2<\vert h_{1}\vert,\dots,\vert h_{i}\vert\leq \sigma$ and for $h'_{1}=\dots=h'_{b}=\sum_{\ell=1}^{i} \frac{h_{i}}{\vert h_{i}\vert^{2}}$. By Proposition \ref{finalid}, we have that 
   \begin{equation}\label{fkwp}
    \vert\Delta_{\vec{h},i-b}(\eta_{v_{1}^{a_{1}}\ast\dots\ast v_{k}^{a_{k}}}\circ (g\circ M_{\lambda})_{i})\vert\leq O_{\mathcal{B},C,\d}(1)
      \end{equation}
      for all  pairwise orthogonal    $h_{1},\dots,h_{i}\in [-1,1]^{d}$ with $\sigma/2<\vert h_{1}\vert,\dots,\vert h_{i}\vert\leq \sigma$.
      
      Fix pairwise orthogonal  unit vectors $h_{1},\dots,h_{i}$. Then (\ref{fkwp}) implies that for all $\sigma/2<z_{1},\dots,z_{i}\leq \sigma$, we have that 
      $$\Bigl\vert\sum_{I\subseteq \{1,\dots,i\},\vert I\vert=i-b}(\prod_{j\in I}z_{j})\prod_{j\in I}\Delta_{(h_{j},0)}\prod_{j=1}^{b}\Delta_{(0,\dots,0,1)}(\eta_{v_{1}^{a_{1}}\ast\dots\ast v_{k}^{a_{k}}}\circ (g\circ M_{\lambda})_{i})\Bigr\vert\leq O_{\mathcal{B},C,\d,X}(1).$$
      By the knowledge of linear algebra, it is not hard to see that this implies  
      $$\Bigl\vert\prod_{j\in I}\Delta_{(h_{j},0)}\prod_{j=1}^{b}\Delta_{(0,\dots,0,1)}(\eta_{v_{1}^{a_{1}}\ast\dots\ast v_{k}^{a_{k}}}\circ (g\circ M_{\lambda})_{i})\Bigr\vert\leq O_{\mathcal{B},C,\d,X}(1)$$
      for any $I\subseteq \{1,\dots,i\}$. Again by multi-linearity, this implies that  
        $$\Bigl\vert\prod_{j=1}^{i-b}\Delta_{(h_{j},0)}\prod_{j=1}^{b}\Delta_{(0,\dots,0,1)}(\eta_{v_{1}^{a_{1}}\ast\dots\ast v_{k}^{a_{k}}}\circ (g\circ M_{\lambda})_{i})\Bigr\vert\leq O_{\mathcal{B},C,\d,X}(1)$$
        for all pairwise orthogonal   vectors $h_{1},\dots,h_{i}\in [-1,1]^{d}$. 
       In other words, $(\eta_{v_{1}^{a_{1}}\ast\dots\ast v_{k}^{a_{k}}}\circ (g\circ M_{\lambda})_{i})$ is $O_{\mathcal{B},C,\d,X}(1)$-almost partially radical. 
    Since $a_{0},\dots,a_{k}$ and $b$ are arbitrary, 
    this implies that $g\circ M_{\lambda}$ is $O_{\mathcal{B},C,\d,X}(1)$-partially geometrically rational on $H$ with respect to $\mathcal{B}$, a contradiction. This completes the proof of part (i) of Proposition \ref{4:orbitdesc2}.  
  

We now move to part (ii) of Proposition \ref{4:orbitdesc2}. The proof for part (ii) is very similar to part (i), but with heavier notations. Since a formal proof of part (ii) of Proposition \ref{4:orbitdesc2} is not of much help for the readers, we only provide a sketch of the proof.

For convenience we only consider the case $j=0$ as the other cases are similar. 
Let the notations be the same as part (i).
Denote  
 \begin{equation}\nonumber
		\begin{split}
		&	\tilde{g}_{0}(x,y_{1},\dots,y_{k},z_{1},\dots,z_{k})
		:=(\hat{g}(x,L'_{I,0,1}(y_{0},\dots,y_{k})),\dots,\hat{g}(L'_{I,0,k+s-1}(y_{0},\dots,y_{k})),
		\\&\qquad\hat{g}(L'_{I,0,1}(z_{0},\dots,z_{k})),\dots,\hat{g}(L'_{I,0,k+s-1}(z_{0},\dots,z_{k}))).
			\end{split}
		\end{equation}

By (\ref{ecov4}), it suffices to show that
 \begin{equation}\label{fwepofpev2}
		\begin{split}
		&	\Bigl\vert\E_{x\in [0,1]^{d}}\fint_{\mathcal{S}(\Delta)}\fint_{\mathcal{S}(\Delta)}F(\tilde{g}_{0}(x,\lambda y_{1},\dots,\lambda y_{k},\lambda z_{1},\dots,\lambda z_{k})\Gamma^{V_{X}\times_{0}V_{X}})
 	d\omega_{\Delta}(y_{1},\dots,y_{k})d\omega_{\Delta}(z_{1},\dots,z_{k})
			\\&\qquad-\int_{(H\times_{0}H)/(\Gamma_{H}\times_{0}\Gamma_{H})} F\,dm_{(H\times_{0}H)/(\Gamma_{H}\times_{0}\Gamma_{H})}\Bigr\vert
		 \leq \d\Vert F\Vert_{\Lip((H\times_{0}H)/(\Gamma_{H}\times_{0}\Gamma_{H}))}
			\end{split}
		\end{equation}
for all Lipschitz function $F$.

Recall that 
$v_{i}:=(b'_{i,0},\dots,b'_{i,k+s-1})$
for $0\leq i\leq k$. 
Denote $u_{i}:=(b'_{i,0},\dots,b'_{i,k+s-1},0,\dots,0)$ and $w_{i}:=(b'_{i,0},0,\dots,0,\dots,b'_{i,k+s-1})$ as vectors in $\R^{2k+2s-1}$.
Denote $$V_{X}\times_{0}V_{X}=\sp_{\R}\{(1,\dots,1),u_{1},\dots,u_{k},w_{1},\dots,w_{k}\}.$$

Similar to the deduction of (\ref{ging}), we may use the identity (\ref{omegaab}) to get rid of the terms of the from $y_{j}\cdot y_{\ell'}$ and $z_{j}\cdot z_{\ell'}$ to conclude that $\tilde{g}_{0}\vert_{\R^{d}\times \mathcal{S}(\Delta)\times \mathcal{S}(\Delta)}$ can be identified as a polynomial sequence $\tilde{g}'_{0}$ taking values in $H\times_{0} H$. So if (\ref{fwepofpev2}) fails for some function $F$,  then by Theorem \ref{mained},
    there exists a nontrivial    horizontal character $\eta\colon H\times_{0}H\to\R$ of complexity at most $O_{\mathcal{B},C,\d,X}(1)$ and some $c\in\R$ such that 
	$\vert P_{0}(x,y_{1},\dots,y_{k},z_{1},\dots,z_{k})-c\vert\leq O_{\mathcal{B},C,\d,X}(1)$ for all $(x,y_{1},\dots,y_{k},z_{1},\dots,z_{k})\in [0,1]^{d}\times  \mathcal{S}(\Delta)\times  \mathcal{S}(\Delta)$,   where
	$$P_{0}(x,y_{1},\dots,y_{k},z_{1},\dots,z_{k}):=\eta\circ \tilde{g}'_{0}(x,\lambda y_{1},\dots,\lambda y_{k},\lambda z_{1},\dots,\lambda z_{k}).$$

 For $a_{0}+\dots+a_{k}+a'_{0}+\dots+a'_{k}+b\leq 2s$,
 let $R(a_{0},\dots,a'_{k},b)$ denote the set of tuples
 \begin{equation}\nonumber
 \begin{split}
 &\vec{h}:=(h_{0,1},\dots,h_{0,a_{0}},h_{1,1},\dots,h_{1,a_{1}},\dots,h_{k,1},\dots,h_{k,a_{k}},
 \\& \qquad h'_{1,1},\dots,h'_{1,a_{1}},\dots,h'_{k,1},\dots,h'_{k,a_{k}},h'_{1},\dots,h'_{b})\in [0,\sigma]^{(a_{0}+\dots+a'_{k}+b)d}
 \end{split}
 \end{equation}
 such that 
 \begin{equation}\label{hhhh}
 \begin{split}
 \text{ $h_{i,j}\cdot h_{i',j'}=h'_{i,j}\cdot h'_{i',j'}=0$ for all $(i,j)\neq (i',j')$ and $h_{0,j}\cdot h'_{i',j'}=0$.} 
 \end{split}
 \end{equation}
 It is not hard to see that if $d\gg_{k,s} 1$, there exists $\sigma=\sigma(d)>0$ such that for every
 $\vec{h}\in R(a_{0},\dots,a'_{k},b),$
 there exist $(x,y_{1},\dots,y_{k})\in \R^{(k+1)d}$ such that 
 $$\Bigl(x+\sum_{j=1}^{a_{0}}\e_{0,j}h_{0,j}+\sum_{j=1}^{b}\e'_{j}h'_{j},y_{1}+\sum_{j=1}^{a_{1}}\e_{1,j}h_{1,j},\dots,y_{k}+\sum_{j=1}^{a_{k}}\e_{k,j}h_{k,j},z_{1}+\sum_{j=1}^{a'_{1}}\e'_{1,j}h'_{1,j},\dots,z_{k}+\sum_{j=1}^{a'_{k}}\e'_{k,j}h'_{k,j}\Bigr)$$ belongs to $[0,1]^{d}\times\mathcal{S}(\Delta)\times\mathcal{S}(\Delta)$
 for all $\e_{i,j},\e'_{i,j},\e'_{j}\in \{0,1\}$.  
  
 Denote $$\Delta^{0}_{h}P(x,y_{1},\dots,z_{k})=P(x+h,y_{1},\dots,z_{k})-P(x,y_{1},\dots,z_{k})$$ and define $\Delta^{1}_{h},\dots\Delta^{2k}_{h}P$ similarly.
 Denote 
 $$\tilde{\Delta}_{\vec{h}}:=\prod_{j=1}^{a_{0}}\Delta^{0}_{h_{0,j}}\prod_{j=1}^{a_{1}}\Delta^{1}_{h_{1,j}}\dots\prod_{j=1}^{a_{k}}\Delta^{k}_{h_{k,j}}\prod_{j=1}^{a'_{1}}\Delta^{k+1}_{h'_{1,j}}\dots\prod_{j=1}^{a'_{k}}\Delta^{2k}_{h'_{k,j}}\prod_{j=1}^{b}\Delta^{0}_{h'_{j}}.$$

  Let $i$ be the largest natural number such that $\eta$ is nontrivial on $H_{i}\times_{0} H_{i}$. 
 By a similar computation, one can show that if $a_{0}+\dots+a'_{k}=i$,  if $h_{\ell,\ell'},h'_{\ell,\ell'}$ are nonzero vectors satisfying (\ref{hhhh})
  and if
 \begin{equation}\label{allonev}
  \begin{split}
    h'_{1}=\dots=h'_{b}=\sum_{\ell=0}^{k}\sum_{\ell'=1}^{a_{\ell}} \frac{h_{\ell,\ell'}}{\vert h_{\ell,\ell'}\vert^{2}}+\sum_{\ell=1}^{k}\sum_{\ell'=1}^{a'_{\ell}} \frac{h'_{\ell,\ell'}}{\vert h'_{\ell,\ell'}\vert^{2}},
      \end{split}
  \end{equation}
  then
    \begin{equation}\label{fapff}
  \begin{split}
    &\quad \tilde{\Delta}_{\vec{h}}P_{0}(\bold{0},y_{1},\dots,z_{k})
    =
    \lambda^{-a_{0}}C_{i,k,a_{0},\dots,a'_{k},b}\Delta_{\vec{h}}(\eta_{u_{1}^{a_{1}}\ast\dots\ast u_{k}^{a_{k}}\ast w_{1}^{a'_{1}}\ast\dots\ast w_{k}^{a'_{k}}}\circ (g\circ M_{\lambda})_{i})
      \end{split}
  \end{equation}
  for some constant $C_{i,k,a_{0},\dots,a'_{k},b}>0$ depending only on $i,k,a_{0},\dots,a'_{k},b$,
 where $(g\circ M_{\lambda})_{i}$ is the degree-$i$ terms of $g\circ M_{\lambda}$, $\eta_{v}(g):=\eta(g^{v})$,
and
 $$\Delta_{\vec{h}}:=\sum_{I\subseteq \{1,\dots,i\},\vert I\vert=i-b}\prod_{j\in I}\Delta_{(h_{j},0)}\prod_{j=1}^{b}\Delta_{(0,\dots,0,1)}$$
 if we relabel $\vec{h}$ as $(h_{1},\dots,h_{i},h'_{1},\dots,h'_{b})$.

 Since $\vert P_{0}(x,y_{1},\dots,y_{k},z_{1},\dots,z_{k})\vert\leq O_{\mathcal{B},C,\d,D,X}(1)$ for all $(x,y_{1},\dots,y_{k},z_{1},\dots,z_{k})\in [0,1]^{d}\times  \mathcal{S}(\Delta)\times  \mathcal{S}(\Delta)$, similar to the argument at the end of part (i), we may deduce that 
 $(\eta_{u_{1}^{a_{1}}\ast\dots\ast u_{k}^{a_{k}}\ast w_{1}^{a'_{1}}\ast\dots\ast w_{k}^{a'_{k}}}\circ (g\circ M_{\lambda})_{i})$ is $O_{\mathcal{B},C,\d,X}(1)$-almost partially radical whenever $a_{1}+\dots+a'_{k}\leq i$.
 In other words, $g\circ M_{\lambda}$ is $O_{\mathcal{B},C,\d,X}(1)$-partially geometrically rational on $H\times_{0} H$.

  Finally, we need to pass from the partial geometrical rationality on $H\times_{0} H$ of $g\circ M_{\lambda}$  to the partial geometrical rationality on $H$.
  This is the only place in the paper where we rely on the diagonal richness assumption on $H$.
  Let $\eta_{1},\eta_{2},\eta_{3}\colon H\to \R$ be the map given by $\eta_{1}(x_{0},\dots,x_{k+s-1}):=\eta(x_{0},\dots,x_{k+s-1},$ $x_{0},\dots,x_{0})$,
 $\eta_{2}(x_{0},\dots,x_{k+s-1}):=\eta(x_{0},\dots,x_{0},\dots,x_{k+s-1})$
  and $\eta_{3}(x_{0},\dots,x_{k+s-1}):=\eta(x_{0},\dots,x_{0})$. Since $H$ is diagonally rich over $G$, $\eta_{1},\eta_{2},\eta_{3}$ are well defined horizontal characters of $H$ of complexities at most 
$O_{\mathcal{B},C,\d,X}(1)$. Let $\eta_{j,v}(h):=\eta_{j}(h^{v})$ for all $1\leq j\leq 3$, $v=(v_{0},\dots,v_{k+s-1})\in V_{X}^{[i]}$  and $h\in G$. 
  It is not hard to compute that $\eta_{1,v}=\eta_{(v_{0},\dots,v_{k+s-1},v_{0},\dots,v_{0})}$, $\eta_{2,v}=\eta_{(v_{0},\dots,v_{0},\dots,v_{k+s-1})}$ and $\eta_{3,v}=\eta_{(v_{0},\dots,v_{0})}$. In all the cases, $\eta_{j,v}=\eta_{v'_{j}}$ for some 
  $v'_{j}\in\R^{2k+2s-1}$ which is a linear combination of the vectors  $u_{1}^{a_{1}}\ast\dots\ast u_{k}^{a_{k}}\ast w_{1}^{a'_{1}}\ast\dots\ast w_{k}^{a'_{k}}$
  for some $a_{1}+\dots+a'_{k}\leq i$.
   Since $(\eta_{u_{1}^{a_{1}}\ast\dots\ast u_{k}^{a_{k}}\ast w_{1}^{a'_{1}}\ast\dots\ast w_{k}^{a'_{k}}}\circ (g\circ M_{\lambda})_{i})$ is $O_{\mathcal{B},C,\d,X}(1)$-almost partially radical, it follows from the additivity of $\eta$ that  $(\eta_{i,v}\circ (g\circ M_{\lambda})_{i})$ is $O_{v,\mathcal{B},C,\d,X}(1)$-almost partially radical for all $v\in V_{X}^{[i]}$ (the dependence of the constant on $v$ is not an issue for us since we will only apply this properties for certain vectors $v$ depending only on $\mathcal{B}$ and $i$). On the other hand, since 
  $$\eta(x,y,y')=\eta_{1}(x,y)+\eta_{1}(x,y)+\eta_{2}(x,y')-\eta_{3}(x,y)$$
  for all $(x,y,y')\in H_{i}\times_{0} H_{i}$, the assumption that $\eta$ is non-trivial on $H_{i}\times_{0} H_{i}$ implies that at least one of $\eta_{1},\eta_{2},\eta_{3}$ is non-trivial on $H_{i}$. Since $\eta$ acts trivially on $H_{i+1}\times_{0} H_{i+1}$ and since $H$ is diagonally rich over $G$, we have that  $\eta_{1},\eta_{2}$ and $\eta_{3}$ acts trivially on $H_{i+1}$.
  This implies that $g\circ M_{\lambda}$ is $O_{\mathcal{B},C,\d,X}(1)$-partially geometrically rational on $H$  with respect to $\mathcal{B}$, a contradiction.
  This completes the proof of part (ii) of Proposition \ref{4:orbitdesc2}.



   \section{Proof of the main result}\label{s:9}
 \subsection{Proof of Theorem \ref{main2s}}

 We are now ready to complete the proof of Theorem \ref{main2s}. First notice that it suffices to prove a weaker version of Theorem \ref{main2s} where the parameters $J$ and $\e''$ are allowed to be dependent on $d$. Indeed, for the general case, we can pick the minimal dimension $d=d_{0}$ for which the weaker version of Theorem \ref{main2s} holds. Then for $d>d_{0}$, by picking a $d_{0}$-dimensional slice of $E$ of measure at least $\e$, we obtain the conclusion of Theorem \ref{main2s} for some $J$ and $\e''$ depending  on $d_{0}$ instead of $d$.
 So in the rest of the proof, we allow all the parameters  to be dependent on the dimension $d$.

  Our goal is to show that 
 \begin{equation}\label{finaleq}
 \Bigl\vert\fint_{\mathcal{S}_{\lambda X}\cap [0,1]^{d(k+s)}} \bold{1}_{E}(y_{0})\dots \bold{1}_{E}(y_{k+s-1})\,d\omega_{\lambda X}(y_{0},\dots,y_{k+s-1})\Bigr\vert>\d(X,d,\e),
 \end{equation}
   which clearly implies Theorem \ref{main2s}. 
 

In the proof, $\e', \mathcal{F},\e''$ will be chosen later depending only on $X,d,\e$. The order of the choice is: we first choose $\e'$ to be sufficiently small depending on $X,d,\e$, then  $\e''$ to be sufficiently small depending on $X,d,\e,\e'$, and then $\mathcal{F}$ grow sufficiently fast 
depending on $X,d,\e,\e',\e''$.

 We will show that (\ref{finaleq}) holds for all ${\e''}^{-1}\lambda_{j+1}\leq \lambda\leq \e''\lambda_{j}$. 
 If so, then Theorem \ref{main2s} holds by considering the subsequence $(\lambda_{3j})_{j}$ of $(\lambda_{j})_{j}$.

Let $s'=O_{s}(1)$ be given by Proposition \ref{ssd12}. Fix any basis $\mathcal{B}$ of $V_{X}$.
By Theorem \ref{46}, if $J\gg_{\e'} 1$, then there exist $1\leq j\leq J-1$, 
	 $1\leq C\leq O_{d,\e',\mathcal{F},s}(1)$  and a decomposition
	$$\bold{1}_{E}=f_{\str}+f_{\uni}+f_{\err}$$
	\begin{itemize}
 		\item $f_{\str}$ 
		and $f_{\str}+f_{\err}$ take values in $[0,1]$;
\item for all $t\in \Lambda_{\lambda_{j}}$ 
and $n\in [0,1)^{d}$, we may write 
	 $$f_{\str}(t+\lambda_{j}n)=F_{j,t}(\hat{g}_{j,t}(n)\Gamma_{j,t},n)$$
 such that 
	 \begin{itemize}
	    \item  $G_{j,t}/\Gamma_{j,t}$ is an $(s'-1)$-step nilmanifold of complexity $O_{C}(1)$;
	     \item $H_{j,t}/\Gamma_{H_{j,t}}$ is a $V_{X}$-extension of $G_{j,t}$ of complexity $O_{C}(1)$ with $H_{j,t}$ being diagonally rich over $G_{j,t}$;
	    \item $F_{j,t}\colon G_{j,t}/\Gamma_{j,t}\times \R^{d}\to\C$  has Lipschitz norm $O_{C}(1)$;
	      \item $g_{j,t}$ is a map in $\poly(\R^{d+1}\to G_{j,t})$ which is $V_{X}$-compatible with $H_{j,t}$ such that $g_{j,t}\circ M_{\lambda_{j+1}\lambda_{j}^{-1}}$ is $\mathcal{F}(C)$-partially geometrically irrational on $H_{j,t}$ with respect to $\mathcal{B}$.     
	 \end{itemize}
	 	\item  $\Vert f_{\uni}\Vert_{U^{s'}_{\loc,\ast}(\lambda_{j+1})}\leq 1/\mathcal{F}(C)$; 
 		\item $\Vert f_{\err}\Vert_{L^{2}([0,1]^{d})}\leq \e'$.
 	\end{itemize}
	 
We remark that $C$ and $J$ will be dependent only on $X,d,\e$ since we will choose $\mathcal{F}$ and $\e'$ to be dependent only on  $X,d,\e$.

 Suppose first that $\lambda_{j}=1, \lambda_{j+1}=\lambda_{1}$, and $G_{j,t}=G$. Then ${\e''}^{-1}\lambda_{1}\leq \lambda\leq\e''$.
 We may then write 
 $f_{\str}(n)=F(\hat{g}(n)\Gamma,n)$ for some $(s-1)$-step nilmanifold $G/\Gamma$ of complexity at most $O_{C}(1)$, some $V_{X}$-extension $H/\Gamma_{H}$ of $G$  of complexity $O_{C}(1)$ with $H$ being diagonally rich over $G$,
 some $g\in \poly(\R^{d+1}\to G)$ with $g\circ M_{\lambda_{1}}$ being  $\mathcal{F}(C)$-partially geometrically irrational on $H$ with respect to $\mathcal{B}$, and some $F\colon G/\Gamma\times \R^{d}\to\C$ of Lipschitz norm at most $O_{C}(1)$.

We need to make use of the following proposition whose proof is in the next subsection.

\begin{prop}\label{constructw}
 If $\mathcal{F}$ grows sufficiently fast depending only on $X,d,\e'$, and if $\e''$ is sufficiently small depending only on $X,d,\e'$
  (which will be eventually dependent only on $X,d,\e$ since we will choose $\e'$ to be dependent only on these quantities), then there exists  a function $\omega\colon (\R^{d})^{k+s}\to \mathbb{R}$ such that 
the following holds: 
	\begin{enumerate}[(i)]
		\item $0\leq\omega(x_{0},\dots,x_{k+s-1})\leq O_{X,d,\e'}(1)$ for all $(x_{0},\dots,x_{k+s-1})\in \R^{d(k+s)}$;
		\item we have $$\fint_{\mathcal{S}_{\lambda X}\cap [0,1]^{d(k+s)}}\omega\,d\omega_{\lambda X}=1;$$
		\item 
		for all $0\leq i\leq k+s-1$, writing
		$$(\omega\times_{i}\omega)(x,y_{0},\dots,\hat{y}_{i},\dots,y_{k+s-1},z_{0},\dots,\hat{z}_{i},\dots,z_{k+s-1}):=\omega(y_{0},\dots,y_{k+s-1})\omega(z_{0},\dots,z_{k+s-1})$$
		with $y_{i}=z_{i}=x$,
		we have
		$$\Bigl\vert 
		\fint_{\mathcal{S}_{\lambda X\times_{i} \lambda X}\cap [0,1]^{d(2(k+s)-1)}}\omega\times_{i}\omega\,d\omega_{\lambda X\times_{i}\lambda X}-1\Bigr\vert\leq O_{X,d}(\e');$$
		\item $\vert f_{\str}(x_{i})-f_{\str}(x_{i'})\vert\leq \e'$ for all $0\leq i,i'\leq k+s-1$ if $\omega(x_{0},\dots,x_{k+s-1})>0$ and $x_{0},\dots,x_{k+s-1}\in [0,1]^{d}$.
	\end{enumerate}
\end{prop}
	
	\

 First note that 
\begin{equation}\label{40:mm0}
\begin{split}
&\quad\Vert f_{\str}\Vert_{L^{1}([0,1]^{d})}\geq \Vert \bold{1}_{E}\Vert_{L^{1}([0,1]^{d})}-\Vert f_{\uni}\Vert_{L^{1}([0,1]^{d})}-\Vert f_{\err}\Vert_{L^{1}([0,1]^{d})}
\\&\geq \Vert \bold{1}_{E}\Vert_{L^{1}([0,1]^{d})}-\Vert f_{\uni}\Vert_{U_{\loc,0}^{s'}([0,1]^{d})}-\Vert f_{\err}\Vert_{L^{2}([0,1]^{d})}\geq \e-\mathcal{F}(C)^{-1}-\e'.
\end{split}
\end{equation}

Let $f':=f_{\str}+f_{\err}$.
By Proposition \ref{ssd12} and the triangle inequality, 
\begin{equation}\label{40:mm3}
\begin{split}
&\quad 
\Bigl\vert\fint_{\mathcal{S}_{\lambda X}\cap [0,1]^{d(k+s)}} \bold{1}_{E}(y_{0})\dots \bold{1}_{E}(y_{k+s-1})\,d\omega_{\lambda X}(y_{0},\dots,y_{k+s-1})
\\&-\fint_{\mathcal{S}_{\lambda X}\cap [0,1]^{d(k+s)}} f'(y_{0})\dots f'(y_{k+s-1})\,d\omega_{\lambda X}(y_{0},\dots,y_{k+s-1})\Bigr\vert
 \ll_{X}\mathcal{F}(C)^{-c}+{\e''}^{c}
\end{split}
\end{equation} 
for some $c>0$ depending only on $d,k,s$.

  For any functions $f_{0},\dots,f_{k+s-1}$ taking values in $[0,1]$, if $f_{0}=f_{\err}$, then it follows from (\ref{ecov3}) and (\ref{ecov4}) that
  \begin{equation}\label{40:mm5}
\begin{split}
&\quad  
\Bigl\vert
\fint_{\mathcal{S}_{\lambda X}\cap [0,1]^{d(k+s)}} f_{0}(y_{0})\dots f_{k+s-1}(y_{k+s-1})\cdot \omega(y_{0},\dots,y_{k+s-1})\,d\omega_{\lambda X}(y_{0},\dots,y_{k+s-1})\Bigr\vert^{2}
\\&=\Bigl\vert 
\E_{y_{0}\in [0,1]^{d}}f_{0}(y_{0})\fint_{\mathcal{S}_{\Delta_{I,0}(\lambda X)}}\prod_{j=1}^{k+s-1}f_{j}(L'_{I,0,j}(y_{0},\bold{y}'))
\\&\qquad\cdot\omega(L'_{I,0,0}(y_{0},\bold{y}'),\dots,L'_{I,0,k+s-1}(y_{0},\bold{y}'))\,d\omega_{\Delta_{I,0}(\lambda X)}(\bold{y}')\Bigr\vert^{2}+O_{X}(\e'')
\\&\leq  \Vert f_{0}\Vert^{2}_{L^{2}([0,1]^{d})}\cdot 
\E_{y_{0}\in [0,1]^{d}}\Bigl(\fint_{\mathcal{S}_{\Delta_{I,0}(\lambda X)}}\omega(L'_{I,0,0}(y_{0},\bold{y}'),\dots,L'_{I,0,k+s-1}(y_{0},\bold{y}'))\,d\omega_{\Delta_{I,0}(\lambda X)}(\bold{y}')\Bigr)^{2}+O_{X}(\e'')
\\&= \Vert f_{0}\Vert^{2}_{L^{2}([0,1]^{d})}\cdot 
\fint_{\mathcal{S}_{\lambda X\times_{0}\lambda X}\cap [0,1]^{d(2(k+s)-1)}}\omega\times_{0}\omega\,d\omega_{\lambda X\times_{0}\lambda X}+O_{X}(\e'')
\\&\leq {\e'}^{2} (1+O_{X,d}(\e'))+O_{X}(\e'')\leq 2{\e'}^{2},
\end{split}
\end{equation} 
 where $I$ is any generating set of $X$ containing 0 and the first inequality follows from Proposition \ref{ind0meas} (i) (since $\mathcal{F}_{\Delta_{I,0}(\lambda X)}$ is clearly an independent quadratic family) and Cauchy-Schwartz inequality. By symmetry, (\ref{40:mm5}) also holds if any one of $f_{0},\dots,f_{k+s-1}$ is $f_{\err}$. So it follows from the triangle inequality that
  \begin{equation}\label{40:mm58}
\begin{split}
&\quad  
\fint_{\mathcal{S}_{\lambda X}\cap [0,1]^{d(k+s)}} f'(y_{0})\dots f'(y_{k+s-1})\,d\omega_{\lambda X}(y_{0},\dots,y_{k+s-1})
\\& \geq O_{X,d,\e'}(1)^{-1}
\fint_{\mathcal{S}_{\lambda X}\cap [0,1]^{d(k+s)}} f'(y_{0})\dots f'(y_{k+s-1})\cdot \omega(y_{0},\dots,y_{k+s-1})\,d\omega_{\lambda X}(y_{0},\dots,y_{k+s-1})
\\&\geq O_{X,d,\e'}(1)^{-1}\Bigl(
\fint_{\mathcal{S}_{\lambda X}\cap [0,1]^{d(k+s)}} f_{\str}(y_{0})\dots f_{\str}(y_{k+s-1})
\\&\qquad\cdot \omega(y_{0},\dots,y_{k+s-1})\,d\omega_{\lambda X}(y_{0},\dots,y_{k+s-1})-2(k+s)\e'\Bigr).
\end{split}
\end{equation} 
  
Let $I$ be any generating set of $X$ containing 0. It follows from (\ref{ecov3}) and (\ref{ecov4}) that
\begin{equation}\nonumber
\begin{split}
&\quad\E_{y_{0}\in [0,1]^{d}}\Bigl\vert
\fint_{\mathcal{S}_{\Delta_{I,0}(\lambda X)}}\omega(L'_{I,0,0}(y_{0},\bold{y}'),\dots,L'_{I,0,k+s-1}(y_{0},\bold{y}'))\,d\omega_{\Delta_{I,0}(\lambda X)}(\bold{y}')-1\Bigr\vert^{2}
\\&=1+
\fint_{\mathcal{S}_{\lambda X\times_{0}\lambda X}}\omega\times_{0}\omega\,d\omega_{\lambda X\times_{0}\lambda X}-2
\fint_{\mathcal{S}_{\lambda X}}\omega\,d\omega_{\lambda X}+O_{X}(\e'')=O_{X,d}(\e').
\end{split}
\end{equation} 
So by a contrapositive argument, there exists a Lebesgue measurable subset $U$ of $[0,1]^{d}$  with $m(U)=O_{X,d}({\e'}^{1/3})$ such that for all $y_{0}\in [0,1]^{d}\backslash U$, 
\begin{equation}\label{40:mm65s}
\begin{split}
\Bigl\vert 
\fint_{\mathcal{S}_{\Delta_{I,0}(\lambda X)}}\omega(L'_{I,0,0}(y_{0},\bold{y}'),\dots,L'_{I,0,k+s-1}(y_{0},\bold{y}'))\,d\omega_{\Delta_{I,0}(\lambda X)}(\bold{y}')-1\Bigr\vert=O_{X,d}({\e'}^{1/3}).
\end{split}
\end{equation} 
Since $\omega(y_{0},\dots,y_{k+s-1})>0$ implies that $\vert f_{\str}(y_{i})-f_{\str}(y_{i'})\vert\leq \e'$ for all $0\leq i,i'\leq k+s-1$,  we have that 
\begin{equation}\label{40:mm6}
\begin{split}
&\quad
\Bigl\vert\fint_{\mathcal{S}_{\lambda X}\cap [0,1]^{d(k+s)}} f_{\str}(y_{0})\dots f_{\str}(y_{k+s-1})\cdot \omega(y_{0},\dots,y_{k+s-1})\,d\omega_{\lambda X}(y_{0},\dots,y_{k+s-1})\Bigr\vert
\\&\geq 
\fint_{\mathcal{S}_{\lambda X}\cap [0,1]^{d(k+s)}} (f_{\str}(y_{0})^{k+s}-(k+s)\e')\cdot \omega(y_{0},\dots,y_{k+s-1})\,d\omega_{\lambda X}(y_{0},\dots,y_{k+s-1})
\\&=
\fint_{\mathcal{S}_{\lambda X}\cap [0,1]^{d(k+s)}} f_{\str}(y_{0})^{k+s}\cdot \omega(y_{0},\dots,y_{k+s-1})\,d\omega_{\lambda X}(y_{0},\dots,y_{k+s-1})-(k+s)\e'
\\&\geq  
\E_{y_{0}\in [0,1]^{d}}f_{\str}(y_{0})^{k+s}
\fint_{\mathcal{S}_{\Delta_{I,0}(\lambda X)}}\omega(L'_{I,0,0}(y_{0},\bold{y}'),\dots,L'_{I,0,k+s-1}(y_{0},\bold{y}'))\,d\omega_{\Delta_{I,0}(\lambda X)}(\bold{y}')-O_{X}(\e')
\\&\geq  
\E_{y_{0}\in [0,1]^{d}}\bold{1}_{[0,1]^{d}\backslash U}(y_{0})f_{\str}(y_{0})^{k+s}\\&\qquad\fint_{\mathcal{S}_{\Delta_{I,0}(\lambda X)}}\omega(L'_{I,0,0}(y_{0},\bold{y}'),\dots,L'_{I,0,k+s-1}(y_{0},\bold{y}'))\,d\omega_{\Delta_{I,0}(\lambda X)}(\bold{y}')-O_{X}(\e')
\\&\geq\E_{y_{0}\in [0,1]^{d}}\bold{1}_{[0,1]^{d}\backslash U}(y_{0})f_{\str}(y_{0})^{k+s}(1+O_{X,d}({\e'}^{1/3}))-O_{X}(\e')
\\&=\E_{y_{0}\in [0,1]^{d}}f_{\str}(y_{0})^{k+s}(1+O_{X,d}({\e'}^{1/3}))-O_{X}(\e')
\\&\geq (\E_{y_{0}\in [0,1]^{d}}f_{\str}(y_{0}))^{k+s}(1+O_{X,d}({\e'}^{1/3}))-O_{X}(\e')
\\&\geq (\e-\mathcal{F}(C)^{-1}-\e')^{k+s}(1+O_{X,d}({\e'}^{1/3}))-O_{X}(\e'),
\end{split}
\end{equation} 
where the second inequality follows from (\ref{ecov3}), the third inequality follows from (\ref{40:mm65s}), and the last inequality follows from (\ref{40:mm0}).

Combining (\ref{40:mm3}), (\ref{40:mm58}) and (\ref{40:mm6}), we have that 
\begin{equation}\label{40:mmm}
\begin{split}
&\quad 
\Bigl\vert\fint_{\mathcal{S}_{\lambda X}\cap [0,1]^{d(k+s)}} \bold{1}_{E}(y_{0})\dots \bold{1}_{E}(y_{k+s-1})\,d\omega_{\lambda X}(y_{0},\dots,y_{k+s-1})\Bigr\vert
\\&\geq
O_{X,C,d,\e'}(1)^{-1}\Bigl((\e-\mathcal{F}(C)^{-1}-\e')^{k+s}(1+O_{X,d}({\e'}^{1/3}))-O_{X}(\e')\Bigr)
-O_{X}(\mathcal{F}(C)^{-c}+{\e''}^{c}).
\end{split}
\end{equation} 

We now move to the general case where $\lambda_{j}<1$. In this case we can get a lower bound similar to (\ref{40:mmm}).
For all $t\in\Lambda_{\lambda_{j}}$, we have
$$\bold{1}_{E_{t}}(n)=\bold{1}_{E}(t+\lambda_{j}n)=f_{\str}(t+\lambda_{j}n)+f_{\uni}.$$
%
By the pigeonhole principle, there exists $W\subseteq \Lambda_{\lambda_{j}}$ with $\vert W\vert\geq \lambda_{j}^{-d}\e/2$ such that for all $t\in W$, the set $E_{t}:=\lambda_{j}^{-1}(E-t)\cap [0,1]^{d}$ has Lebesgue measure at least $\e/2$. Also for all $t\in W$, $\Vert f_{\uni}(t+\lambda_{j}\cdot)\Vert_{U^{s'}_{\loc,0}(\lambda_{j+1}\lambda_{j}^{-1})}\leq 1/\mathcal{F}(C)$. Since $\Vert f_{\err}\Vert_{L^{2}([0,1]^{d})}\leq \e'$, the set of $t\in \Lambda_{\lambda_{j}}$ with $\Vert f_{\err}(t+\lambda_{j}\cdot)\Vert_{L^{2}([0,1]^{d})}\geq 4\e'/\e$ is of cardinality at most $\lambda_{j}^{-d}\e/4$. So there exists a subset $W'$ of $W$ of  cardinality at least $\lambda_{j}^{-d}\e/4$ such that $\Vert f_{\err}(t+\lambda_{j}\cdot)\Vert_{L^{2}([0,1]^{d})}\leq 4\e'/\e$ for all $t\in W'$. 
 So by (\ref{40:mmm}) deduced in the previous case, for  ${\e''}^{-1}\lambda_{j+1}\leq \lambda\leq \e''\lambda_{j}$, since ${\e''}^{-1}\lambda_{j+1}\lambda_{j}^{-1}\leq \lambda \lambda_{j}^{-1}\leq \e''$, the left hand side of (\ref{40:mmm}) is at least
  \begin{equation}\nonumber
\begin{split}
&\quad \frac{1}{\omega_{\lambda X}(\mathcal{S}_{\lambda X}\cap [0,1]^{d(k+s)})}\sum_{t\in W'}\Bigl\vert\int_{\mathcal{S}_{\lambda X}\cap (t+[\lambda_{j}]^{d})^{k+s}} \bold{1}_{E}(y_{0})\dots \bold{1}_{E}(y_{k+s-1})\,d\omega_{\lambda X}(y_{0},\dots,y_{k+s-1})\Bigr\vert
\\&=\frac{\lambda_{j}^{(k+1)(d-k)}}{\omega_{\lambda X}(\mathcal{S}_{\lambda X}\cap [0,1]^{d(k+s)})}\sum_{t\in W'}\Bigl\vert\int_{\mathcal{S}_{\lambda\lambda_{j}^{-1} X}\cap ([0,1]^{d})^{k+s}} \bold{1}_{E_{t}}(z_{0})\dots \bold{1}_{E_{t}}(z_{k+s-1})\,d\omega_{\lambda\lambda_{j}^{-1} X}(z_{0},\dots,z_{k+s-1})\Bigr\vert
\\&=\alpha\sum_{t\in W'}\Bigl\vert\fint_{\mathcal{S}_{\lambda\lambda_{j}^{-1} X}\cap ([0,1]^{d})^{k+s}} \bold{1}_{E_{t}}(z_{0})\dots \bold{1}_{E_{t}}(z_{k+s-1})\,d\omega_{\lambda\lambda_{j}^{-1} X}(z_{0},\dots,z_{k+s-1})\Bigr\vert
\\&\geq\alpha\vert W'\vert O_{X,C,d,\e'}(1)^{-1}\Bigl(\Bigl((\e/4-O_{s}(\mathcal{F}(C)^{-1})-O(\frac{\e'}{\e}))^{k+s}(1+O_{X,d}(\frac{\e'}{\e})^{1/3})-O_{X}(\frac{\e'}{\e})\Bigr)
\\&\qquad-O_{X}(\mathcal{F}(C)^{-c}+{\e''}^{c})\Bigr), 
\end{split}
\end{equation}   
 where by (\ref{ecov31})
  \begin{equation}\nonumber
\begin{split}
&\quad \alpha \vert W'\vert:=\frac{\lambda_{j}^{k(+1)(d-k)}\vert W'\vert}{\omega_{\lambda X}(\mathcal{S}_{\lambda X}\cap [0,1]^{d(k+s)})\omega_{\lambda\lambda_{j}^{-1} X}(\mathcal{S}_{\lambda\lambda_{j}^{-1} X}\cap [0,1]^{d(k+s)})}=\e'/4+O_{X}(\e'').
\end{split}
\end{equation}  
 %
If we first chose $\e'$ to be sufficiently small depending on $X,d,\e$, then  $\e''$ to be be sufficiently small depending on $X,d,\e,\e'$, and then $\mathcal{F}$ grow sufficiently fast 
depending on $X,d,\e,\e',\e''$ (which forces $C\leq O_{X,d,\e}(1)$),
we will derive a lower bound
$\d(X,d,\e)$. This proves that (\ref{finaleq}) holds for  ${\e''}^{-1}\lambda_{j+1}\leq \lambda\leq \e''\lambda_{j}$. So Theorem \ref{main2s} follows by considering the subsequence $(\lambda_{3j})_{j}$ of $(\lambda_{j})_{j}$.

 \subsection{Proof of Proposition \ref{constructw}}
 
 In this section we prove Proposition \ref{constructw}.
 The proof involves only minor changes to the proof of Proposition 7.1 of \cite{SunD}. This is also the place we make essential use of the joint equidistribution result (Theorem \ref{4:orbitdesc2}).
 
  Let $\tilde{\e},R,\rho_{0},\rho,\d>0$ 	to be chosen later. We will chose $\tilde{\e},R,\rho_{0},\rho,\d$ in a way such that the later parameter in the list below
	$$1, \tilde{\e}, R^{-1}, \rho_{0}, \rho, \d$$
	is sufficiently smaller than the former one, depending only on $X,d,\e'$.

	 For the moment write the quantity $\d:=\d_{X,d,\e'}(C)$ to be chosen later as a function of $C$ (the complexity of $G/\Gamma$).
 		Since $g\circ M_{\lambda_{1}}$is $\mathcal{F}(C)$-partially geometrically irrational on $H$ with respect to $\mathcal{B}$, so does $g\circ M_{\lambda}$. Since $H$ is diagonally rich over $G$, by Theorem \ref{4:orbitdesc2},
			 if $\mathcal{F}$ is a growth function such that 
			$\mathcal{F}(x)>N_{0}(\mathcal{B},x,\d_{X,d,\e'}(x)/2,X)$ (where $N_{0}$ is defined in Theorem \ref{4:orbitdesc2})   and $\lambda\leq \e''\leq \d/2$, then
	 		\begin{enumerate}[(i)]
		\item for all Lipschitz function $F\colon H/\Gamma_{H}\to\C$,
		\begin{equation}\nonumber
		\begin{split}
		&	
		\Bigl\vert\fint_{\mathcal{S}_{\lambda X}\cap [0,1]^{d(k+s)}}F(\hat{g}(x_{0})\Gamma,\dots,\hat{g}(x_{k+s-1})\Gamma)
		 d\omega_{\lambda X}(x_{0},\dots,x_{k+s-1})
		\\&\qquad-\int_{H/\Gamma_{H}} F\,dm_{H/\Gamma_{H}}\Bigr\vert\leq \d\Vert F\Vert_{\Lip(H/\Gamma_{H})};
			\end{split}
		\end{equation}
		\item for all $0\leq j\leq k+s-1$ and Lipschitz function $F\colon (H\times_{j} H)/(\Gamma_{H}\times_{j} \Gamma_{H})\to\C$,
		\begin{equation}\nonumber
		\begin{split}
		& 
		\Bigl\vert\fint_{\mathcal{S}_{\lambda X}\cap [0,1]^{d(2(k+s)-1)}}F(\hat{g}(x_{0})\Gamma,\dots,\hat{g}(x_{2(k+s-1)})\Gamma)
		  d\omega_{\lambda X}(x_{0},\dots,x_{2(k+s-1)})
		\\&\qquad-\int_{(H\times_{j} H)/(\Gamma_{H}\times_{j} \Gamma_{H})} F\,dm_{(H\times_{j} H)/(\Gamma_{H}\times_{j} \Gamma_{H})}\Bigr\vert\leq \d\Vert F\Vert_{\Lip((H\times_{j} H)/(\Gamma_{H}\times_{j} \Gamma_{H}))}.
			\end{split}
		\end{equation}
	\end{enumerate}			 		
	 	
	Let $\{X_{1},\dots,X_{\dim(G)}\}$ be the Mal'cev basis of $G/\Gamma$.
	For $\rho>0$, let $B_{\rho}$ denote the set of elements in $G$ of the form
	$$\exp\Bigl(\sum_{j=1}^{\dim(G)}t_{j}X_{j}\Bigr)$$
	for some $\vert t_{j}\vert\leq \rho^{s-i}$ whenever $1\leq i\leq s-1$ and $j\leq \dim(G)-\dim(G_{i})$.
	 For all $\tilde{\e},\rho>0$, let $\phi_{\rho,\tilde{\e}}\colon G\to \R$ be a non-negative function which is supported on $B_{\rho}$ and equals to 1 on $B_{(1-\tilde{\e})\rho}$. We may further require that the Lipschitz norm of $\phi_{\rho,\tilde{\e}}$ is $O_{C,\tilde{\e},\rho}(1)$ and that $\phi_{\rho',\tilde{\e}}\leq \phi_{\rho,\tilde{\e}}$ pointwise for all $0<\rho'<\rho\leq 1$ and $\tilde{\e}>0$. Let $\Phi_{\rho,\tilde{\e}}\colon (G/\Gamma)^{2}\to\R$ be the function given by
	$$\Phi_{\rho,\tilde{\e}}(x,x'):=\sum_{h\in G\colon hx=x'}\phi_{\rho,\tilde{\e}}(h).$$
	The function $\Phi_{\rho,\tilde{\e}}$ is supported near the diagonal of $(G/\Gamma)^{2}$ and $\Phi_{\rho,\tilde{\e}}(x,x')\neq 0$ only if $x'\in B_{\rho}x$. Moreover, if $x'\in B_{(1-\tilde{\e})\rho}x$, then $\Phi_{\rho,\tilde{\e}}(x,x')=1$.
	By Lemma 6.3 of \cite{GT14}, if $\rho_{0}$ is chosen sufficiently small depending on $C,\tilde{\e},R$, then we have the approximate shift-invariance 
	\begin{equation}\label{4:3e}
	\begin{split}
	\Phi_{(1-3\tilde{\e})\rho,\tilde{\e}}(x,x')\leq \Phi_{\rho,\tilde{\e}}(hx,hx')\leq \Phi_{(1+3\tilde{\e})\rho,\tilde{\e}}(x,x')
	\end{split}
	\end{equation}
	for all $0<\rho<\rho_{0}$, $x,x'\in G/\Gamma$ and $h\in G$ such that $d_{G}(h,id_{G})\leq R$.

	 Let 
%
	 \begin{equation}\nonumber
		\begin{split}
		 	W_{\rho,\tilde{\e}}:=
			\fint_{\mathcal{S}_{\lambda X}\cap [0,1]^{d(k+s)}}\prod_{0\leq i<i'\leq k+s-1}\Phi_{\rho,\tilde{\e}}(\hat{g}(x_{i})\Gamma,\hat{g}(x_{i'})\Gamma)\,d\omega_{\lambda X}(x_{0},\dots,x_{k+s-1})
			\end{split}
		\end{equation}
	 and
	\begin{equation}\nonumber
	\begin{split}
	\omega(x_{0},\dots,x_{k+s-1}):=\omega_{\rho,\tilde{\e}}(x_{0},\dots,x_{k+s-1}):=\frac{1}{W_{\rho,\tilde{\e}}}\prod_{0\leq i<i'\leq k+s-1}\Phi_{\rho,\tilde{\e}}(\hat{g}(x_{i})\Gamma,\hat{g}(x_{i'})\Gamma)
	\end{split}
	\end{equation}
	for some $\rho$ and $\tilde{\e}$  to be chosen later.	
	 By definition, it is clear that 
	 $$\fint_{\mathcal{S}_{\lambda X}\cap [0,1]^{d(k+s)}}\omega\,d\omega_{\lambda X}=1.$$
    So Condition (ii) holds.
	

	If $\omega(x_{0},\dots,x_{k+s-1})>0$ for some $x_{0},\dots,x_{k+s-1}\in [0,1]^{d}$, then for all $0\leq i<i'\leq k+s-1$,
	\begin{equation}\nonumber
	\begin{split}
	&\quad\vert f_{\str}(x_{i})-f_{\str}(x_{i'})\vert
	=\vert F(\hat{g}(x_{i})\Gamma,x_{i})-F(\hat{g}(x_{i'})\Gamma,x_{i'})\vert
	\\&\leq \Vert F\Vert_{\Lip(G/\Gamma\times\R^{d})}\cdot (d_{G/\Gamma}(\hat{g}(x_{i})\Gamma,\hat{g}(x_{i'})\Gamma)+O_{d}(\vert x_{i}-x_{i'}\vert))=O_{C,d}(\rho_{0})<\e'
	\end{split}
	\end{equation}
 	So Condition (iv) is satisfied if we choose $\rho_{0}\ll_{C,d} \e'$.

	Let $\tilde{\Phi}_{\rho,\tilde{\e}}\colon (G/\Gamma)^{k+s}\to\R$ be the function given by
	\begin{equation}\nonumber
	\begin{split}
	\tilde{\Phi}_{\rho,\tilde{\e}}(u_{0},\dots,u_{k+s-1}):=\prod_{0\leq i<i'\leq k+s-1}\Phi_{\rho,\tilde{\e}}(u_{i},u_{i'})
	\end{split}
	\end{equation}	
	Clearly $\Vert\tilde{\Phi}_{\rho,\tilde{\e}}\Vert_{\Lip((G/\Gamma)^{k+s})}=O_{C_{0},C,d,\tilde{\e},\rho}(1)$ and
	$\Vert\tilde{\Phi}_{\rho,\tilde{\e}}\Vert_{\Lip(H/\Gamma_{H})}=O_{C_{0},C,d,\tilde{\e},\rho}(1).$
		Define	$$S_{\rho,\tilde{\e}}:=\int_{H/\Gamma_{H}}\tilde{\Phi}_{\rho,\tilde{\e}}\,dm_{H/\Gamma_{H}}.
		$$				
		
	Then 
		\begin{equation}\label{4:WS}
			\begin{split}
				\vert W_{\rho,\tilde{\e}}-S_{\rho,\tilde{\e}}\vert\leq \d\Vert\tilde{\Phi}_{\rho,\tilde{\e}}\Vert_{\Lip(H/\Gamma_{H})}=O_{X,C,d,\tilde{\e},\rho}(\d+\lambda).
			\end{split}
		\end{equation}

  Since $\tilde{\Phi}_{\rho,\tilde{\e}}$ equals to 1 on a ball of radius $\rho^{O_{C_{0},C,d}(1)}$ centered at the identity and is bounded by 1 throughout. We have that
   	\begin{equation}\label{4:WS2}
   		\begin{split}
   			O_{C_{0},C,d}(\rho^{O_{C_{0},C,d}(1)})\leq S_{\rho,\tilde{\e}}\leq 1.
   		\end{split}
   	\end{equation}	
   Moreover, by the property of $\phi_{\rho,\tilde{\e}}$, we have that $S_{\rho',\tilde{\e}}\leq S_{\rho,\tilde{\e}}$ for all $0<\rho'<\rho<\rho_{0}$.

	  Similar to the claim on page 45 of \cite{SunD}.  If $\rho_{0}$ and $\tilde{\e}$ sufficiently small depending only on $X,C,d,\e'$, then there exists    
 $\rho_{0}>\rho\gg_{X,C,d,\e',\tilde{\e},\rho_{0}} 1\gg_{X,C,d,\e'} 1$ such that
	\begin{equation}\label{4:epe}
	\begin{split}
	(1-\e')S_{\rho,\tilde{\e}}\leq S_{(1-3\tilde{\e})\rho,\tilde{\e}}\leq S_{(1+3\tilde{\e})\rho,\tilde{\e}}\leq (1+\e')S_{\rho,\tilde{\e}}.
	\end{split}
	\end{equation}	
	We remark that  $1\ll_{X,C,d,\e'}\rho\leq O_{X,C,d,\e'}(1)$ since eventually we will pick  $\rho_{0}$ to be dependent only on $X,C,d,\e'$.
		It then follows from (\ref{4:WS}) and (\ref{4:WS2}) that 
	$$W_{\rho,\tilde{\e}}\geq 	O_{X,C,d}(\rho^{O_{X,C,d}(1)})+O_{X,C,d,\tilde{\e},\rho}(\d)\gg_{X,C,d,\e'} 1$$	
	if $\d$ is sufficiently small depending on $X,C,d,\tilde{\e},\rho$.	
		So Condition (i) holds.

	It remains to check Condition (iii). 
	For convenience we only consider the case $i=0$ as the other cases are similar. By Lemma \ref{4:lemgg}, we may assume without loss of generality that $I=\{0,\dots,k\}$ is a generating set of $X$.
	Let $\tilde{\Phi}_{\rho,\tilde{\e}}\times_{0}\tilde{\Phi}_{\rho,\tilde{\e}}\colon (G/\Gamma)^{2k+2s-1}\to\R$ be the function given by
	\begin{equation}\nonumber
		\begin{split}
			\tilde{\Phi}_{\rho,\tilde{\e}}\times_{0}\tilde{\Phi}_{\rho,\tilde{\e}}(u_{0},\dots,u_{2k+2s-2}):=\tilde{\Phi}_{\rho,\tilde{\e}}(u_{0},\dots,u_{k+s-1})\tilde{\Phi}_{\rho,\tilde{\e}}(u_{0},u_{k+s},\dots,u_{2k+2s-2})
		\end{split}
	\end{equation}	
	for all $u_{0},\dots,u_{2k+2s-2}\in G/\Gamma$.
	Clearly
	$\Vert\tilde{\Phi}_{\rho,\tilde{\e}}\times_{0}\tilde{\Phi}_{\rho,\tilde{\e}}\Vert_{\Lip((H\times_{0} H)/(\Gamma_{H}\times_{0}\Gamma_{H}))}=O_{X,C,d,\tilde{\e},\rho}(1).$
	Define
	$$S'_{\rho,\tilde{\e}}:=\int_{(H\times_{0} H)/(\Gamma_{H}\times_{0}\Gamma_{H})}\tilde{\Phi}_{\rho,\tilde{\e}}\times_{0}\tilde{\Phi}_{\rho,\tilde{\e}}\,dm_{(H\times_{0} H)/(\Gamma_{H}\times_{0}\Gamma_{H})}.$$
	 By  (\ref{4:WS}),
	\begin{equation}\label{4:WS3}
		\begin{split}
		&\quad 
		\fint_{\mathcal{S}_{\lambda X\times_{0}\lambda X}\cap [0,1]^{d(2(k+s)-1)}} \omega\times_{0}\omega\,d\omega_{\lambda X\times_{0}\lambda X}
		 =\frac{1}{W_{\rho,\tilde{\e}}^{2}}\fint_{\mathcal{S}_{\lambda X\times_{0}\lambda X}\cap [0,1]^{d(2(k+s)-1)}}\tilde{\Phi}_{\rho,\tilde{\e}}\times_{0}\tilde{\Phi}_{\rho,\tilde{\e}}\,d\omega_{\lambda X\times_{0}\lambda X}
		\\&=\frac{1}{(S_{\rho,\tilde{\e}}+O_{X,C,d,\tilde{\e},\rho}(\d))^{2}}(S'_{\rho,\tilde{\e}}+(\d+O_{X}(\lambda))\Vert\tilde{\Phi}_{\rho,\tilde{\e}}\times_{0}\tilde{\Phi}_{\rho,\tilde{\e}}\Vert_{\Lip((H\times_{0} H)/(\Gamma_{H}\times_{0}\Gamma_{H}))})
		\\&=(S'_{\rho,\tilde{\e}}+O_{X,C,d,\tilde{\e},\rho}(\d))(S_{\rho,\tilde{\e}}+O_{X,C,d,\tilde{\e},\rho}(\d))^{-2}.
		\end{split}
	\end{equation}
 
		For convenience we write $A=o_{c\to\infty;\mathcal{C}}(B)$ if for any $\e>0$, there exists $M>0$ depending only on $\e$ and  the parameters in $\mathcal{C}$ such that $\vert A\vert\leq \e\vert B\vert$ for all $c\geq M$.
If we can show that
	\begin{equation}\label{4:WS4}
		\begin{split}
		(1+O(\e'))(1+o_{R\to\infty;C_{0},C,d}(1))S_{\rho,\tilde{\e}}^{2}=S'_{\rho,\tilde{\e}},
		\end{split}
	\end{equation}
then by choosing first $R$ being sufficiently small depending on $C_{0},C,d,\e,\tilde{\e}$, then $\rho$ being sufficiently small depending on $C_{0},C,d,\e,\tilde{\e},R$, and then $\d$ being sufficiently small depending on $C_{0},C,d,\e,\tilde{\e},R,\rho$, and finally $p$ being sufficiently large depending on $C_{0},C,d,$ $\e,\tilde{\e},\mathcal{F},R,\rho,\d$,
we deduce from (\ref{4:WS2}), (\ref{4:WS3})  and (\ref{4:WS4}) that Condition (iii) holds.

So it suffices to prove (\ref{4:WS4}). The argument is similar to  Claim 6.4 of \cite{GT14}. For $i\in\N$,
Denote $\tilde{H}_{i}:=\{(g_{0},\dots,g_{2k+2s-1})\in H_{i}\times H_{i}\colon g_{0}=g_{k+s}\}$
and let $\tilde{H}:=\tilde{H}_{1}$. Then $(\tilde{H}_{i})_{i\in\N}$ is an $\N$-filtration of $\tilde{H}$.
It is not hard to see that 
there exists a natural $\N$-filtered isomorphism $\psi\colon (H\times_{0} H)/(\Gamma_{H}\times_{0}\Gamma_{H})\to \tilde{H}/(\Gamma^{2(k+s)}\cap\tilde{H})$ induced by 
$$\psi(g_{0},\dots,g_{2k+2s-2}):=(g_{0},\dots,g_{k+s-1},g_{0},g_{k+s},\dots,g_{2k+2s-2})$$
for all $(g_{0},\dots,g_{2k+2s-2})\in H\times_{0} H$.
For the rest of the proof, for convenience all the integrals are assumed to be taken with respect to the Haar measure of space.
Then we may rewrite $S'_{\rho,\tilde{\e}}$ as 
$$S'_{\rho,\tilde{\e}}=\int_{(\x,\x')\in H^{2}/\Gamma_{H}^{2}, x_{0}=x'_{0}}\tilde{\Phi}_{\rho,\tilde{\e}}(\x)\tilde{\Phi}_{\rho,\tilde{\e}}(\x'),$$
where we write $\x=(x_{0},\dots,x_{k+s-1})$ and $\x'=(x'_{0},\dots,x'_{k+s-1})$.
For any $h$ in $B_{R}:=\{h\in G\colon d_{G}(h,id_{G})\leq R\}$, by (\ref{4:3e}),  we have that  
 $$\int_{(\x,\x')\in H^{2}/\Gamma_{H}^{2}, x_{0}=hx'_{0}}\tilde{\Phi}_{(1+3\tilde{\e})\rho,\tilde{\e}}(\x)\tilde{\Phi}_{(1+3\tilde{\e})\rho,\tilde{\e}}(\x')\geq S'_{\rho',\tilde{\e}}.$$ 
Integrating both side over $B_{R}$, we deduce that
$$\int_{(\x,\x')\in H^{2}/\Gamma_{H}^{2}}\alpha(\x,\x')\tilde{\Phi}_{(1+3\tilde{\e})\rho,\tilde{\e}}(\x)\tilde{\Phi}_{(1+3\tilde{\e})\rho,\tilde{\e}}(\x')\geq m_{G}(B_{R})S'_{\rho',\tilde{\e}},$$
where  $\alpha(\x,\x')$ is the number of $h\in B_{R}$ such that $x_{0}\Gamma=hx'_{0}\Gamma$ and $m_{G}$ is the Haar measure of $G$. In other words, $\alpha(\x,\x')$ equals to the cardinality of the set $\Gamma\cap x_{0}^{-1}B_{R}x'_{0}$. Choose any representatives of $x_{0}$ and $x_{0}'$ in some fundamental domain of complexity $O_{C_{0},C,d}(1)$, and use a  volume-packing argument and some simple geometry, one can show that 
$$\alpha(\x,\x')=m_{G}(B_{R})(1+o_{R\to\infty;C_{0},C,d}(1)).$$
Comparing with the above we have
$$(1+o_{R\to\infty;C_{0},C,k,s}(1))S_{(1+3\tilde{\e})\rho,\tilde{\e}}^{2}\geq S'_{\rho,\tilde{\e}}.$$
So by (\ref{4:epe}),
we have that 
$$(1+\e')^{2}(1+o_{R\to\infty;C_{0},C,d}(1))S_{\rho,\tilde{\e}}^{2}\geq S'_{\rho,\tilde{\e}}.$$
This proves one side of (\ref{4:WS4}), and the proof for the other side is similar.
We are done.

\appendix
\section{The calculus of Leray measures}\label{S:A}

\subsection{Basic definitions and properties}
Let $\mF=(f_1,\ldots,f_q):\R^N\to\R^q$ be a polynomial map (which is also identified as a polynomial family $\{f_{1},\ldots,f_{q}\}$ in this paper), with $q\leq N$,
and put
\begin{equation}\nonumber
\mS_\mF:=\{x:\mF(x)=0\},\qquad
\mS_\mF^\mathrm{reg}:=\{x\in \mS_\mF:\rank D\mF(x)=q\}, \qquad \mS_\mF^\mathrm{sing}:=\mS_\mF\backslash \mS_\mF^\mathrm{reg}.
\end{equation}
The regular part is a relatively open, real-analytic submanifold of dimension $N-q$. 
We say that $\mS_\mF$ is the \emph{set of zeros} of $\mF$, $\mS_\mF^\mathrm{reg}$ is the set of \emph{regular points} of $\mF$, and  $\mS_\mF^\mathrm{sing}$ is the set of \emph{singular points} of $\mF$. 

For an ordered set of $q$ coordinate indices $J$, write
\begin{equation}\nonumber
j_{\mF,J}(x)=\det\left(\frac{\partial f_i}{\partial x_j}(x)
\right)_{1\leq i\leq q,\ j\in J}.
\end{equation}
Where this minor is nonzero, the remaining coordinates $x_{J^c}$ locally parametrize $\mS_\mF$. If $\Psi$ is the corresponding local parametrization, the \emph{Leray measure} of $\mF$ (or of $\mathcal{S}_{\mF}$ when there is no confusion on the generating family $\mF$) is defined locally by
\begin{equation}\label{A3}
\int_{\mS_\mF} g\,d\om_\mF
=\int g(\Psi(x_{J^c}))\,
\abs{j_{\mF,J}(\Psi(x_{J^c}))}^{-1}\,dx_{J^c}.
\end{equation}
Equivalently, the Leray measure has the coordinate-independent expression
\begin{equation}\label{eq:coarea-density}
d\om_\mF(x)=\frac{d\HH^{N-q}(x)}{J_\mF(x)},\qquad
J_\mF(x)=\sqrt{\det(D\mF(x)D\mF(x)^{\mathsf T})},\qquad x\in \mS_\mF^\mathrm{reg}.
\end{equation}
Here $\HH^{N-q}$ is Euclidean surface measure and $J_\mF(x)$ is the volume of the parallelepiped spanned by the gradient vectors $\nabla f_i$ of the defining polynomials. We regard $\om_\mF$ as a measure on $\mS_\mF$ by assigning measure zero to its singular part.



We have the following change of variable formula for Leray measures.

\begin{prop}[Changes of variables]\label{eq:ambient-change}
    Let $\mF=(f_1,\ldots,f_q):\R^N\to\R^q$ be a polynomial map  with $q\leq N$, $T\colon\R^{N}\to\R^{N}$ be a linear transformation and $b\in\R^{N}$. Denote $\widetilde\mF(u)=\mF(Tu+b)$. 
    We have that 
    \begin{equation}\nonumber
\int_{\mS_\mF} g(x)\,d\om_\mF(x)
=\abs{\det T}\int_{\mS_{\widetilde\mF}} g(Tu+b)\,d\om_{\widetilde\mF}(u)
\end{equation}
for all $\om_\mF$-measurable function $g$.
\end{prop}

Proposition \ref{eq:ambient-change}
 follow from definition \eqref{A3}, by adjoining the equations as the first $q$ local coordinates. In particular, translations and orthogonal changes of coordinates preserve the measure when the equations are transformed accordingly. We omit the details.


We next derive a homogeneity for Leray measures as a consequence of Proposition \ref{eq:ambient-change}.
Suppose $f_i$ is homogeneous of degree $a_i$, and put $a=\sum_i a_i$.
Let $\mS_{\mF,t}=\{x:\mF(x)-t\}$ with Leray measure $\om_{\mF,t}$. For $\la>0$,
write $\la\circ t=(\la^{a_1}t_1,\ldots,\la^{a_q}t_q)$. Then
$\la \mS_{\mF,t}=S_{\mF,\la\circ t}$. The ambient scaling Jacobian $\la^N$
and equation scaling $\la^a$ give
\begin{equation}\nonumber
d\om_{\mF,\la\circ t}(\la y)=\la^{N-a}\,d\om_{\mF,t}(y).
\end{equation}
Equivalently, for nonnegative or integrable $g$,
\begin{equation}\label{7.18}
\int_{\mS_{\mF,\la\circ t}}g(x)\,d\om_{\mF,\la\circ t}(x)
=\la^{N-a}\int_{\mS_{\mF,t}}g(\la y)\,d\om_{\mF,t}(y).
\end{equation}

Next we need a Fubini's theorem for Leray measures.
Partition the variables as $x=(y,z)$ and the defining equations (after changing the orders of the polynomials) as
\[
\mF(y,z)=(\mF_1(y),\mF_2(y,z)),\qquad
\mF_1:\R^{N_y}\to\R^{q_1},\quad
\mF_2:\R^{N_y+N_z}\to\R^{q_2}.
\]
Write $\mF_{2,y}(z)=\mF_2(y,z)$. 
Let $\Omega$ be the set of $(y,z)\in \mF_{\mS}$ with $\rank(D_{y}\mathcal{F}_{1}(y))=q_{1}$ and $\rank(D_{z}\mathcal{F}_{2}(y,z))=q_{2}$. 
Clearly every such a point is regular for $\mF$.
Choosing nonzero minors of  
the two full-row-rank matrices $D_{y}\mathcal{F}_{1}(y)$ and $D_{z}\mathcal{F}_{2}(y,z)$ with coordinate sets $J_z,J_y$ gives a block triangular full-rank minor, and hence
\begin{equation}\nonumber
\abs{j_{\mF,J_y\cup J_z}(y,z)}
=\abs{j_{\mF_1,J_y}(y)}\,
\abs{j_{\mF_{2,y},J_z}(z)}.
\end{equation}
On the corresponding local charts this yields
\begin{equation}\nonumber
d\om_\mF(y,z)=d\om_{\mF_{2,y}}(z)\,d\om_{\mF_1}(y).
\end{equation}


We say that the partition $x=(y,z)$ is \emph{regular with respect to $\mathcal{F}$} if $\omega_{\mF}(\mS_{\mF}^{\reg}\backslash \Omega)=0$. 
A partition of unity  then provides a version of Fubini's theorem for Leray measures (whose proof is omitted).

\begin{prop}[Disintegration]\label{prop:fubini}
If $x=(y,z)$ is a regular partition with respect to $\mathcal{F}$, then 
for all $\om_\mF$-measurable function $g$,
\begin{equation}\label{A7}
\int_{\mS_{\mF}} g(y,z)\,d\om_\mF(y,z)
=\int_{S_{\mF_1}}
\left(\int_{S_{\mF_{2,y}}}
g(y,z)\,d\om_{\mF_{2,y}}(z)\right)d\om_{\mF_1}(y).
\end{equation}
If the base system is empty ($q_1=0$), write $\mF_y(z)=\mF(y,z)$. Then
\begin{equation}\nonumber
\int_{\mS_{\mF}} g\,d\om_\mF=\int_{\R^{N_y}}\int_{\mS_{\mF_{y}}} g(y,z)\,d\om_{\mF_y}(z)\,dy.
\end{equation}
provided $D_z\mF$ has full row-rank at $\om_\mF$-almost every point.
\end{prop}

 \subsection{A criteria for the Fubini's theorem}
 
 An inconvenience of Proposition \ref{prop:fubini} is that in general there is no easy way to verify the regular partition condition. However, for the special family of polynomials we are interested in in this paper, we have a useful  criteria for regular partitions (which is Proposition \ref{prop:fubini1}).

 We say that a function $F\colon(\R^{d})^{k}\to\R$ is a \emph{$k$-quadratic} (or simply \emph{quadratic} when there is no confusion) function   
if 
\begin{equation}\label{1b:thisisf2}
F(n_{1},\dots,n_{k})=\sum_{1\leq i\leq j\leq k}b_{i,j}n_{i}\cdot n_{j}+u
\end{equation}
for some $b_{i,j}, u\in \R$. 
Denote 
$$v(F):=(b_{k,k},b_{k,k-1},\dots,b_{k,1},b_{k-1,k-1},\dots,b_{k-1,1},\dots,b_{1,1})\in\R^{\binom{k+1}{2}}.$$
and $v_{\geq i}(F):=(b_{k,k},\dots,b_{k,1},\dots,b_{i,i},\dots,b_{1,1})$.

\begin{defn}[$k$-quadratic families]
A \emph{$k$-quadratic family} is a collections of $k$-quadratic functions.
We say that a $k$-quadratic family $\mathcal{F}=\{F_{1},\dots,F_{r}\}$ is \emph{independent} if $v(F_{1}),\dots,v(F_{r})$ are linearly independent, or equivalently, there is no nontrivial linear combination of $F_{1},\dots,F_{r}$ which is a constant function, or equivalently, for all $c_{1},\dots,c_{r}\in\R$, we have
    $$c_{1}v(F_{1})+\dots+c_{r}v(F_{r})=\bold{0}\Rightarrow c_{1}=\dots=c_{r}=0.$$
      \end{defn}

    We remark that the independence of a $k$-quadratic family does not necessarily imply  the regularity of a variable partition. For example, let $\mF=\{n_{2}\cdot n_{2}, n_{1}\cdot n_{1}+n_{2}\cdot n_{2}\}$ be a polynomial in the variables $n_{1},n_{2}\in\R^{d}$. Clearly $\mF$ is an independent  2-quadratic family, and setting $\mathcal{F}_{1}=\{n_{2}\cdot n_{2}\}$ and $\mathcal{F}_{2}=\{n_{1}\cdot n_{1}+n_{2}\cdot n_{2}\}$, we see that $\rank(D_{n_{2}}\mathcal{F}_{1}(n_{2}))=\rank(D_{n_{1}}\mF_{2}(n_{1},n_{2}))=1$ as long as $n_{1},n_{2}\neq \bold{0}$. So the partition $(n_{2},n_{1})$ is regular for $\mF$. However, for the partition $(n_{1},n_{2})$, setting $\mathcal{F}_{1}=\emptyset$ and $\mathcal{F}_{2}=\mF$, we have that $\rank(D_{n_{1}}\mathcal{F}_{1}(n_{1}))=0$ while $\rank(D_{n_{2}}\mF_{2}(n_{1},n_{2}))<2$. So  the partition $(n_{1},n_{2})$ is not regular for $\mF$. Therefore, in order to ensure the regularity of a variable partition, we need to impose a condition stronger than independence.

    \begin{defn}[Admissible partitions]
  Let $1\leq t\leq k-1$ and $\mF_{1}$ be a subset of a $k$-quadratic family  $\mF$. Suppose that $\mF_{1}$ is independent and all the polynomials in $\mF_{1}$ depends only on $x_{1},\dots,x_{t}$. We say that the partition of variables $(y,z)=((x_{1},\dots,x_{t}),(x_{t+1},\dots,x_{k}))$ is \emph{admissible for $\mF$ (with respect to $\mF_{1}$)} if writing $\mF=\mF_{1}\sqcup\{g_{1},\dots,g_{s}\}$, we have that the vectors $v_{\geq t+1}(g_{1}),\dots,v_{\geq t+1}(g_{s})$ are linearly independent.
  \end{defn}
    
It is not hard to see that if a $k$-quadratic family $\mF$ has an admissible partition of variables, then $\mF$ must be independent. It turns out admissibility implies regularity of the partition.

 \begin{prop}[Criteria for regular partition for quadratic families]\label{prop:fubini1}
     Let $1\leq t\leq k-1$ and $\mF_{1}$ be a subset of a $k$-quadratic family  $\mF$. Suppose that $\mF_{1}$ is independent and all the polynomials in $\mF_{1}$ depends only on $x_{1},\dots,x_{t}$. Suppose that $d\gg_{\vert\mF\vert,k}1$. If the partition of variables $(y,z)=((x_{1},\dots,x_{t}),(x_{t+1},\dots,x_{k}))$ is admissible for $\mF$ with respect to $\mF_{1}$, then it is also a regular partition with respect to $\mF$.     In particular, Proposition \ref{prop:fubini}  applies to $\mF$ (where $\mF_{2,y}$ is the family obtained by fixing $y$ in $\mF\backslash \mF_{1}$).
 \end{prop}

 The admissibility of partition of variables for quadratic families is a purely  linear algebra criteria. Therefore Proposition \ref{prop:fubini1} provides us an effective way to check the validity of Proposition \ref{prop:fubini}.
 
 To prove Proposition \ref{prop:fubini1}, we need the following lemma:
 
\begin{lem}[Analytic exceptional sets]\label{lem:analytic-null}
Let $p$ be a real analytic function on $S_\mF^\reg$. Suppose $p$ is not
identically zero on any connected component of $S_\mF^\reg$. Then set of $\{p=0\}$ has
$\om_\mF$-measure zero. 
\end{lem}
\begin{proof}
A nonzero real-analytic function on a connected analytic manifold has a
zero set of surface measure zero. Locally, separate the zeros according
to their finite order of vanishing: each such set lies in the zero set
of some derivative whose gradient is nonzero there, hence in a countable
union of smooth hypersurfaces. If all derivatives vanished at a point,
analyticity and connectedness would force the function to vanish
identically. The positive smooth density in \eqref{eq:coarea-density}
transfers the null-set assertion to $\om_\mF$. 
\end{proof}

\begin{proof}[Proof of Proposition \ref{prop:fubini1}]
Suppose that $\mF_{1}=\{f_{1},\dots,f_{s}\}$ and denote $\mF_{2}=\{g_{1},\dots,g_{r}\}$.
Assume that 
$$f_{\ell}(n_{1},\dots,n_{k})=\sum_{1\leq i\leq j\leq t}b_{\ell,i,j}\d_{i,j}n_{i}\cdot n_{j}+u_{\ell}, g_{\ell}(n_{1},\dots,n_{k})=\sum_{1\leq i\leq j\leq k}b'_{\ell,i,j}\d_{i,j}n_{i}\cdot n_{j}+u'_{\ell}$$
where we write $\d_{i,j}:=1$ if $i\neq j$ and $\d_{i,i}:=1/2$. For convenience write $b_{\ell,j,i}:=b_{\ell,i,j}$ and $b'_{\ell,j,i}:=b'_{\ell,i,j}$ for $j>i$.

   Let $Z$ be the set of $(x_{1},\dots,x_{k})\in (\R^{d})^{k}$ with $x_{1},\dots,x_{k}$ being linearly dependent. Fix any $(y,z)\in\mS_{\mF}^{\reg}\backslash Z$. 

Suppose first that $\sum_{\ell=1}^{s}c_{\ell}D_{y}f_{\ell}(y)=\bold{0}$ for some $c_{\ell}\in\R$. Let $\pi_{\ell}$ be the projection of $(\R^{d})^{t}$ onto the $(\ell-1)d+1$-th to the $\ell d$-th coordinates.  
     Since $\pi_{\ell'}(D_{y}f_{\ell})(y)=\sum_{i=1}^{t}b_{\ell,i,\ell'}x_{i}$, we have
     $$\bold{0}=\sum_{\ell=1}^{s}c_{\ell}\pi_{\ell'}(D_{y}f_{\ell}(y))=\sum_{i=1}^{t}x_{i}(\sum_{\ell=1}^{s}c_{\ell} b_{\ell,i,\ell'})$$
for all $1\leq \ell'\leq t$. Since $x_{1},\dots,x_{k}$ are linearly independent, we have $\sum_{\ell=1}^{s}c_{\ell} b_{\ell,i,\ell'}=0$ for all $1\leq i,\ell'\leq t$. Since $v(f_{1}),\dots,v(f_{s})$ are linearly independent, this implies that $c_{1}=\dots=c_{s}=0$. In other words, we have that $\rank D_{y}\mF_{1}(y)=s$.

Next, suppose that $\sum_{\ell=1}^{r}c_{\ell}D_{z}g_{\ell}(y,z)=\bold{0}$ for some $c_{\ell}\in\R$. 
Let $\pi_{\ell}$ be the projection of $(\R^{d})^{k-t}$ onto the $(\ell-1)d+1$-th to the $\ell d$-th coordinates. 
Since $\pi_{\ell'}(D_{z}g_{\ell})(y,z)=\sum_{i=1}^{k}b'_{\ell,i,t+\ell'}x_{i}$, we have
$$\bold{0}=\sum_{\ell=1}^{r}c_{\ell}\pi_{\ell'}(D_{z}g_{\ell}(y,z))=\sum_{i=1}^{k}x_{i}(\sum_{\ell=1}^{r}c_{\ell}b'_{\ell,i,t+\ell'})$$
for all $1\leq \ell'\leq k-t$. Since $x_{1},\dots,x_{k}$ are linearly independent, we have $\sum_{\ell=1}^{r}c_{\ell}b'_{\ell,i,t+\ell'}=0$
for all $1\leq i\leq k,1\leq \ell'\leq k-t$.
Since the vectors $v_{\geq t+1}(g_{1}),\dots,v_{\geq t+1}(g_{s})$ are linearly independent, this implies that $c_{1}=\dots=c_{s}=0$. In other words, we have that $\rank D_{z}\mF_{2}(y,z)=r$. In particular, we have $(y,z)\in\mS_{\mF}^{\reg}$.

Therefore, to complete the proof, it suffices to show that $\om_{\mF}(\mS_{\mF}\cap Z)=0$.
Note that $Z$ is the set of $(x_{1},\dots,x_{k})$ with $\vert x_{1}\wedge\dots\wedge x_{k}\vert=0$, which is a real analytic function on $\mS_{\mF}^{\reg}$. 
So by Lemma \ref{lem:analytic-null}, it suffices to show that $\vert x_{1}\wedge\dots\wedge x_{k}\vert$ is not constant zero in any neighborhood of  any point in  $\mS_{\mF}^{\reg}$.

Fix any $(x_{1},\dots,x_{k})\in \mS_{\mF}^{\reg}$ and let $A$ be the set of $w\in\R^{d}$ with $(x_{1},\dots,x_{k-1},w)\in \mS_{\mF}$. Then $A$ is non-empty.
 Since $\mF$ is an independent quadratic family, by the knowledge of linear algebra, $A$ is either an affine subspace or a sphere of codimension at most $\vert\mF\vert$. Since $d\gg_{\vert\mF\vert,k} 1$, there exists $w\in A\backslash\sp_{\R}\{x_{1},\dots,x_{k-1}\}$ which is arbitrarily close to $x_{k}$. However, $\vert x_{1}\wedge\dots\wedge x_{k-1}\wedge w\vert\neq 0$, and this also implies that $(x_{1},\dots,x_{k-1},w)\in \mS_{\mF}^{\reg}$ by the previous argument. We are done.
\end{proof}

\subsection{Frequently used examples}\label{s:aabc}

We present some results on the Leray measures of some frequently used families of polynomials.

For $y_{1},\dots,y_{k}\in\R^{d}$, denote $\vert y_{1}\wedge\dots\wedge y_{k}\vert:=\det((y_{i}\cdot y_{j})_{1\leq i\leq j\leq k})^{1/2}$.
We remark that 
\begin{equation}\label{winduc}
\vert y_{1}\wedge \dots\wedge y_{k}\vert=\vert y_{1}\wedge \dots\wedge y_{k-1}\vert\cdot \text{dist}(y_{k},\sp_{\R}\{y_{1},\dots,y_{k-1}\}).
\end{equation}

For $\y=(y_{1},\dots,y_{k})\in\R^{dk}$, let $V_{\y}$ denote the set of zeros of polynomial family $\{y\cdot y_{i}\colon 1\leq i\leq k\}$ in the variable $y\in\R^{d}$ and let $m_{\y}$ denote its Leray measure. The measure $\vert y_{1}\wedge\dots\wedge y_{k}\vert m_{\y}$ is also knowns as the \emph{subspace measure} of $V:=\sp_{\R}\{y_{1},\dots,y_{k}\}^{\perp}$, which maps every unit cube in $V$ to 1 and is independent of the choice of the basis of $V$. 

The following lemma is straightforward:

\begin{lem}\label{lsubspaceleray}
Let $y_{1},\dots,y_{k}\in\R^{d}$ be linearly independent and $b_{1},\dots,b_{k}\in\R$. Let $\mF=\{y\cdot y_{i}-b_{i}\colon 1\leq i\leq k\}$ be a polynomial family in the variable $y\in\R^{d}$
Then 
 for all $R>0$, we have that $\omega_{\mF}(\mathcal{S}_{\mF}\cap B_{d}(R))\ll_{d-k} \vert y_{1}\wedge\dots\wedge y_{k}\vert^{-1}R^{d-k}$.
\end{lem}
\begin{proof}
    Note that $\mathcal{S}_{\mF}$ is a shifted subspace whose intersection with $B_{d}(R)$ is a ball of radius at most $R$ (it could be an empty set). So its subspace measure is at most $O_{d-k}(R^{d-k})$. We are done since the Leray measure and the subspace measure on $\mathcal{S}_{\mF}$ differ only by a factor $\vert y_{1}\wedge\dots\wedge y_{k}\vert^{-1}$.
\end{proof}

 Next we study the intersection of  affine subspaces and spheres. 


\begin{lem}\label{wscc}
    Let $d,k\in\N$ with $d-k\gg 1$, $x_{1},\dots,x_{k}\in\R^{d}$ be linearly independent, and $r,b_{1},\dots,b_{k}\in\R$. Let $\mathcal{F}$ be a polynomial family in the variable $n\in\R^{d}$ given by
    $$\mathcal{F}:=\{n\cdot n-r^{2}, n\cdot x_{i}-b_{i}\colon 1\leq i\leq k\}.$$
Denote $b:=(b_{1},\dots,b_{k})\in\R^{k}$ and $G:=(x_{i}\cdot x_{j})_{1\leq i,j\leq k}.$
 Then 
 $\mathcal{S}_{\mathcal{F}}$ is a sphere of co-dimension $k+1$ of radius $R=(r^{2}-(bG^{-1})\cdot b)^{1/2}_{+}$ and   
 \begin{equation}\label{wfff}
 \omega_{\mathcal{F}}(\mathcal{S}_{\mathcal{F}})=\frac{\pi^{\frac{d-k}{2}}}{\Gamma(\frac{d-k}{2})\sqrt{\det(G)}}R^{d-k-2}.
 \end{equation}
\end{lem}
\begin{proof} 
 By an elementary algebra argument, we may write the set of zeros of the polynomial family $\{n\cdot x_{i}-b_{i}\colon 1\leq i\leq k\}$ in the variable $n\in\R^{d}$  in the form $u+V$, where $V=\sp_{\R}\{x_{1},\dots,x_{k}\}^{\perp}$ and $u$ is a vector in $V^{\perp}$ with $\vert u\vert^{2}=(bG^{-1})\cdot b$. So
      $\mathcal{S}_{\mathcal{F}}$ being the intersection of the sphere of radius $r$ and the set $u+V$ is a sphere of radius $R$. Since $\dim(V)=d-k$, $\mathcal{S}_{\mathcal{F}}$ with respect to the subspace measure restricted to spheres is  $$\omega_{\mathcal{F}}(\mathcal{S}_{\mathcal{F}})=\frac{\pi^{\frac{d-k}{2}}}{\Gamma(\frac{d-k}{2})}R^{d-k-2},$$
      the Leray measure for the set of zeros of the polynomial family $\{n'\cdot n'-R^{2}\}$ in the variable $n'\in\R^{d-k}$. 
So (\ref{wfff}) holds since the Larey measure $\mathcal{F}$ only differs from the subspace measure of $u+V$ by a factor $\vert x_{1}\wedge\dots \wedge x_{k}\vert^{-1}=\det(G)^{-1/2}$.
%
\end{proof}

  Finally, we collect of useful properties for the set of zeros for independent $k$-quadratic families.

\begin{prop}\label{ind0meas}
    Let $d,k\in\N,r\in\N_{0}$  with $d\gg_{k,r} 1$ and $\mF$ be an independent $k$-quadratic family.
    \begin{enumerate}[(i)]
          \item For any $R>0$, we have that $\om_{\mF}(\mS_\mathcal{F}\cap B_{d}(R)^{k})<\infty$.
        \item Let  $V$ be a subspace of $\R^{d}$ of dimension at most $r$ and $Z$ be the set of $(x_{1},\dots,x_{k})\in (\R^{d})^{k}$ with $x_{1},\dots,x_{k}$ being linearly dependent and with $\sp_{\R}\{x_{1},\dots,x_{k}\}\cap V=\{\bold{0}\}$. Then $\omega_{\mF}(\mathcal{S}_{\mF}\cap Z)=0$.
        \item For any $R>0$, we have that $\int_{\mathcal{S}_{\mF}\cap B_{d}(R)^{k}} \vert x_{1}\wedge\dots\wedge x_{k}\vert^{-1}\,d\omega_{\mF}(x_{1},\dots,x_{k})<\infty$.
    \end{enumerate}
\end{prop}

\begin{proof}
There is nothing to prove if $\mathcal{S}_{\mF}$ is empty. So we assume that $\mathcal{S}_{\mF}$ is nonempty.
We first consider the case when $k=1$. In this case 
$\mathcal{S}_{\mF}$ is either $\R^{d}$ or a sphere in $\R^{d}$. 
It is not hard to show that all the 3 statements hold.

Now suppose that Proposition \ref{ind0meas} holds for $k-1$ for some $k\geq 2$. We prove it for $k$. Since $\mF$ is independent, by the knowledge of linear algebra, there exists some $k$-quadratic family $\mF'=\{F_{1},\dots,F_{r}\}$ with $\mS_{\mF'}=\mS_{\mF}$ and $\om_{\mF'}=C_{\mF}\om_{\mF}$ for some $C_{\mF}>0$ such that the matrix $M=\begin{bmatrix}
		v(F_{1})\\
		\dots\\
		 v(F_{r})
		\end{bmatrix}$ is in the reduced row echelon form.  So we may assume without loss of generality that $\mF=\mF'$.
 
Since $M$ is in the reduced row echelon form, there exists $0\leq r'\leq r$ such that  $F_{1},\dots,F_{r'}$ depends non-trivially on $x_{k}$ and $F_{r'+1},\dots,F_{r}$ depends trivially on $x_{k}$. Let $\mathcal{F}_{1}=\{F_{r'+1},\dots,F_{r}\}$ and $\mathcal{F}_{2,x'}=\{F_{1}(x',\cdot),\dots,F_{r'}(x',\cdot)\}$, where  $x'=(x_{1},\dots,x_{k-1})\in (\R^{d})^{k}$. Since $M$ is in the reduced row echelon form, we have that $(x',x_{k})$ is an admissible partition of variables for $\mF$ with respect to $\mathcal{F}_{1}$. So by Proposition \ref{prop:fubini1}, we have that Proposition \ref{prop:fubini} is applicable to the partition of variables $(x',x_{k})$.

Since $M$ is in the reduced row echelon form, it is not hard to see that 
if $x_{1},\dots,x_{k-1}$ are linearly independent, then  $\mathcal{S}_{\mathcal{F}_{2,x'}}$ is an affine subspace  of $\R^{d}$ of dimension at least  $d-k+1$ if $F_{k,1}$ contains a trivial $x_{k}\cdot x_{k}$ term, and $\mathcal{S}_{\mathcal{F}_{2,x'}}$ is a sphere of dimension at least  $d-k+1$ if $F_{k,1}$ contains a non-trivial $x_{k}\cdot x_{k}$ term.
Also by Proposition \ref{prop:fubini},
\begin{equation}\label{wef}
\omega_{\mF}(\mathcal{S}_{\mF}\cap A)=\int_{\mathcal{S}_{\mF_{1}}} \omega_{\mF_{2,x'}}(\mathcal{S}_{\mF_{2,x'}}\cap A_{x_{k}})\,d\omega_{\mF_{1}}(x')
\end{equation}
for all Borel set $A\subseteq \R^{d}$,\footnote{Here we consider only Borel sets instead of all Lebesgue measurable sets to ensure that $\mathcal{S}_{\mF}\cap A$ is $\omega_{\mF}$-measurable.} where $A_{x_{k}}:=\{x_{k}\in \R^{d}\colon (x',x_{k})\in A\}$.

We first prove statement (i). 
Applying Lemma \ref{lsubspaceleray} when 
$F_{k,1}$ contains a trivial $x_{k}\cdot x_{k}$ term
and Lemma \ref{wscc} when $F_{k,1}$ contains a non-trivial $x_{k}\cdot x_{k}$ term (together with some change of variables), we may deduce that $\omega_{\mF_{2,x'}}(\mathcal{S}_{\mF_{2,x'}}\cap B_{d}(R))\ll_{\mF,R}\vert x_{1}\wedge\dots\wedge x_{k-1}\vert^{-1}$. So by (\ref{wef}) and the induction hypothesis,
\begin{equation}\nonumber
\omega_{\mF}(\mathcal{S}_{\mF}\cap B_{d}(R)^{k})\ll_{\mF,R}\int_{\mathcal{S}_{\mF_{1}}} \vert x_{1}\wedge\dots\wedge x_{k-1}\vert^{-1}\,d\omega_{\mF_{1}}(x_{1},\dots,x_{k-1})<\infty.
\end{equation}

Next we prove statement (ii). By induction hypothesis,  $x_{1},\dots,x_{k-1}$ are linearly independent for $\omega_{\mF_{1}}$-a.e. $(x_{1},\dots,$ $x_{k-1})\in \mathcal{S}_{\mF_{1}}$. For such $(x_{1},\dots,x_{k-1})$, the set
  $\{x_{k}\in \R^{d}\colon (x_{1},\dots,x_{k})\in Z\}$ is a subspace of $\R^{d}$ of dimension at most $k+r-1$. So  
we must have that $ \omega_{\mF_{2,x'}}(\mathcal{S}_{\mF_{2,x'}}\cap\{x_{k}\in \R^{d}\colon (x_{1},\dots,x_{k})\in Z\})=0$ 
since $\mathcal{S}_{\mF_{2,x'}}$ has  dimension higher than $k+r-1$. 
 So $\omega_{\mF}(\mathcal{S}_{\mF}\cap Z)=0$ by (\ref{wef}).

Finally we prove statement (iii). 
Note that if $x_{1},\dots,x_{k-1}$ are linearly independent, then $\text{dist}(x_{k},\sp_{\R}\{x_{1},\dots,x_{k-1}\})$ intersect with $\mathcal{S}_{\mF_{2,x'}}$ at at most 1 point. In this case, since $d\gg_{k} 1$, it is not hard to compute that  
$$\int_{\mathcal{S}_{\mF_{2,x'}}\cap B_{d}(R)^{k-1}}\text{dist}(x_{k},\sp_{\R}\{x_{1},\dots,x_{k-1}\})^{-1}\,d\omega_{\mF_{2,x'}}(x_{k})\ll_{\mF,R} 1.$$
So it follows from Proposition \ref{prop:fubini}, (\ref{winduc}) and the induction hypothesis that 
\begin{equation}\nonumber
\begin{split}
&\quad\int_{\mathcal{S}_{\mF}\cap B_{d}(R)^{k}} \vert x_{1}\wedge\dots\wedge x_{k}\vert^{-1}\,d\omega_{\mF_{1}}(x_{1},\dots,x_{k})
\\&=\int_{\mathcal{S}_{\mF_{1}}} \vert x_{1}\wedge\dots\wedge x_{k-1}\vert^{-1}\int_{\mathcal{S}_{\mF_{2,x'}}\cap B_{d}(R)^{k-1}}\text{dist}(x_{k},\sp_{\R}\{x_{1},\dots,x_{k-1}\})^{-1}\,d\omega_{\mF_{2,x'}}(x_{k}) \,d\omega_{\mF_{1}}(x')
\\&\ll_{\mF,R}\int_{\mathcal{S}_{\mF_{1}}} \vert x_{1}\wedge\dots\wedge x_{k-1}\vert^{-1}\,d\omega_{\mF_{1}}(x')\ll_{\mF,R} 1.
\end{split}
\end{equation}
\end{proof}

\section{Proof of the  equidistribution theorem along spheres}\label{1a:s:pp9}

In the section, we provide the proof of Theorem \ref{mained1}. The proof of Theorem \ref{mained1} can be viewed as an extension of the proof Theorem 1.1 of \cite{SunA} to the continuous setting.
  
  \subsection{Some preliminary reductions}\label{1a:s:qse}

  Throughout the proof, all the constants will depend implicitly on $C,\d,d,K$.
       %
   Let $\psi\colon G\to\R^{m}$ denote the Mal'cev coordinate map associated to $\mathcal{X}$.
  Now suppose that the concludes holds under the additional assumption that $g(\bold{0})=id_{G}$, the \emph{identity element} of $G$.
   For the general case, write $g(\bold{0})=\{g(\bold{0})\}[g(\bold{0})]$.  
  Let $g'(n):=\{g(\bold{0})\}^{-1}g(n)g(\bold{0})^{-1}\{g(\bold{0})\}$. Then  $g(n)\Gamma=\{g(\bold{0})\}g'(n)\Gamma$ for all $n\in\R^{d}$.
   Since $\Vert F(\{g(\bold{0})\}\cdot)\Vert_{\Lip}\leq O(1)\Vert F\Vert_{\Lip}$ by Lemma A.5 of \cite{GT12}, if $(g(n)\Gamma)_{n\in \Omega}$ is not $\d$-equidistributed on $G/\Gamma$ with respect to $\sigma$, then $(g'(n)\Gamma)_{n\in \Omega}$ is not $O(\d)$-equidistributed on $G/\Gamma$ with respect to $\sigma$. Since since  $g'(\bold{0})=id_{G}$, by assumption, there exists a nontrivial    horizontal character $\eta$ with $0<\Vert\eta\Vert\ll 1$  and some $c\in\R$ such that  for all $n\in S$,
  $\vert\eta\circ g'(n)-c\vert\ll 1$, and thus $\vert\eta\circ g(n)-c-\eta\circ g(\bold{0})\vert\ll 1$.
   So in the rest of Section \ref{1a:s:pp9}, we assume that $g(\bold{0})=id_{G}$. As a result, we may further assume that $G=G_{0}=G_{1}$.

  Let $(G/\Gamma)_{\N}$ be a nilmanifold with filtration $(G_{i})_{i\in\N}$. Denote $m:=\dim(G)$, $m_{i}:=\dim(G_{i})$, $m_{ab}:=\dim(G)-\dim([G,G])$ (the dimension of the    horizontal torus of $(G/\Gamma)_{\N}$), $m_{\lin}:=m-m_{2}$ (the \emph{linear degree} of $(G/\Gamma)_{\N}$), and $m_{\ast}:=m_{ab}-m_{\lin}$ (the \emph{nonlinear degree} of $(G/\Gamma)_{\N}$).

 \subsection{The case $s=1$}

 We first prove Theorem  \ref{mained1}  for the case $s=1$. 
  By symmetry we may assume without loss of generality that $\Omega=\{(n_{1},\dots,n_{d})\in S\colon 1-K\leq n_{1}\leq 1\}$. We need the following lemma.
 
  \begin{lem}\label{fourie}
      If $d\geq 5$, then for all $a_{1},\dots,a_{d}\in\R$ and $1\leq i\leq d$, we have
      $$\Bigl\vert\int_{\Omega}\exp(a_{1}n_{1}+\dots+a_{d}n_{d})\,d\sigma(n)\Bigr\vert\ll\vert a_{i}\vert^{-1}.$$
 \end{lem}
 \begin{proof}
Composing with a rotation if necessary, it suffices to consider the case when $a_{3}=\dots=a_{d}=0$.
Then
  \begin{equation}\nonumber
 \begin{split}
&\quad\Bigl\vert\int_{\Omega}\exp(a_{1}n_{1}+a_{2}n_{2})\,d\sigma(n)\Bigr\vert
\\&\ll \Bigl\vert\int_{[1-K,1]}\int_{[0,(1-n_{1}^{2})^{1/2}]}\exp(a_{1}n_{1}+a_{2}n_{2})(1-n_{1}^{2}-n_{2}^{2})^{\frac{d-4}{2}}\,dn_{2}\,dn_{1}\Bigr\vert
\\&\leq \int_{[1-K,1]}\Bigl\vert\int_{[0,(1-n_{1}^{2})^{1/2}]}\exp(a_{2}n_{2})(1-n_{1}^{2}-n_{2}^{2})^{\frac{d-4}{2}}\,dn_{2}\Bigr\vert\,dn_{1}.
 \end{split}
 \end{equation} 
 By integration by parts,
   \begin{equation}\nonumber
 \begin{split}
&\quad \int_{[0,(1-n_{1}^{2})^{1/2}]}\exp(a_{2}n_{2})(1-n_{1}^{2}-n_{2}^{2})^{\frac{d-4}{2}}\,dn_{2}
=\frac{1}{2\pi i a_{2}}\int_{[0,(1-n_{1}^{2})^{1/2}]} (1-n_{1}^{2}-n_{2}^{2})^{\frac{d-4}{2}}\,d(\exp(a_{2}n_{2}))
\\&=\frac{1}{2\pi i a_{2}}\Bigl((1-n_{1}^{2}-n_{2}^{2})^{\frac{d-4}{2}}\exp(a_{2}n_{2})\Bigl\vert_{n_{2}=0}^{(1-n_{1}^{2})^{1/2}}-\int_{[0,(1-n_{1}^{2})^{1/2}]} \exp(a_{2}n_{2})\,d((1-n_{1}^{2}-n_{2}^{2})^{\frac{d-4}{2}})\Bigr)
\ll\vert a_{2}\vert^{-1}.
 \end{split}
 \end{equation} 
 Similarly,
 \begin{equation}\nonumber
 \begin{split}
\Bigl\vert\int_{\Omega}\exp(a_{1}n_{1}+a_{2}n_{2})\,d\sigma(n)\Bigr\vert
\leq \int_{[0,1]}\Bigl\vert\int_{[1-K,(1-n_{2}^{2})^{1/2}]}\exp(a_{2}n_{1})(1-n_{1}^{2}-n_{2}^{2})^{\frac{d-4}{2}}\,dn_{1}\Bigr\vert\,dn_{2}
 \end{split}
 \end{equation} 
 and another integration by parts gives that 
   \begin{equation}\nonumber
 \begin{split}
  \int_{[1-K,(1-n_{2}^{2})^{1/2}]}\exp(a_{2}n_{1})(1-n_{1}^{2}-n_{2}^{2})^{\frac{d-4}{2}}\,dn_{1}
\ll\vert a_{1}\vert^{-1}.
 \end{split}
 \end{equation} 
  We are done.
 \end{proof}

 When $s=1$, we have $G/\Gamma=\R^{m}/\T^{m}$. We may write
 $$g(n_{1},\dots,n_{d}):=\alpha_{1}n_{1}+\dots+\alpha_{d}n_{d}+\beta$$
 for some $\alpha_{1},\dots,\alpha_{d},\beta\in\R^{m}$.
 If $(g(n)\Gamma)_{n\in \Omega}$ is not $\d$-equidistributed on $G/\Gamma$ with respect to $\sigma$, then by using Fourier decomposition, there exists $\xi\in\Z^{m}$ with $\Vert\xi\Vert\ll 1$  such that 
 \begin{equation}\nonumber
 \begin{split}
 \Bigl\vert\fint_{\Omega}\exp(\xi\cdot g(n))\,d\sigma(n)-\int_{\T^{m}} \exp(\xi \cdot n)\,d n\Bigr\vert\gg 1.
 \end{split}
 \end{equation}  
 In particular, $\xi$ cannot be $\bold{0}$, and so we have
  \begin{equation}\nonumber
 \begin{split}
\Bigl\vert\int_{\Omega}\exp(a_{1}n_{1}+\dots+a_{d}n_{d})\,d\sigma(n)\Bigr\vert\gg 1,
 \end{split}
 \end{equation}  
 where  $a_{i}:=\alpha_{i}\cdot \xi$. By Lemma \ref{fourie}, we have that $\vert a_{i}\vert\ll 1$ for all $1\leq i\leq d$. We are done since the map $n\mapsto \xi\cdot n$ is a horizontal character on $G/\Gamma$.

 \subsection{Construction of a nilsequence in a joining system}\label{1a:s5.4}
 
 We now assume that $s\geq 2$, and that Theorem  \ref{mained1}  holds for smaller $s$ (and any $m_{\ast}$), and for the same value of $s$ and a smaller value of $m_{\ast}$.  Throughout the proof we following the notations in Appendix  \ref{S:A}.
 If $(g(n)\Gamma)_{n\in \Omega}$ is not $\d$-equidistributed on $G/\Gamma$ with respect to $\sigma$, then by using Fourier decomposition with respect to the vertical torus (see for example Lemma 3.7 of \cite{GT12}), there exist a vertical frequency $\xi\in\Z^{m_{s}}$ with $\Vert\xi\Vert\ll 1$ and a function $F\colon G/\Gamma\to\C$ with $\Vert F\Vert_{\Lip}\leq 1$ and vertical frequency $\xi$\footnote{Meaning that $F(g_{s}x)=\exp(\xi\cdot g_{s})F(x)$ for all $x\in G/\Gamma$ and $g_{s}\in G_{s}$, where we view $g_{s}\in G_{s}$ as an element in the additive group $\R^{m_{s}}$.} such that  
 \begin{equation}\label{1a:e4.1}
 \begin{split}
 \Bigl\vert\fint_{\Omega}F(g(n)\Gamma)\,d\sigma(n)-\int_{G/\Gamma} F\,dm_{G/\Gamma}\Bigr\vert\gg 1.
 \end{split}
 \end{equation}  
 If $\xi=\bold{0}$, then we may invoke the method on pages 504--505 of \cite{GT12} to reduce the problem to the $s-1$ degree case and then use the induction hypothesis to finish the proof. So from now on we assume that $\xi\neq\bold{0}$. 
 
 Since $F$ is of vertical frequency $\xi\neq\bold{0}$, (\ref{1a:e4.1}) implies that 
 \begin{equation}\label{1a:e4.2}
 \begin{split}
 \Bigl\vert\fint_{\Omega}F(g(n)\Gamma)\,d\sigma(n)\Bigr\vert\gg 1.
 \end{split}
 \end{equation}  
 
 Let
 $\mathcal{F}$ be the set of polynomials in $(n,h)$ given by $\mathcal{F}=\{n\cdot n=1, (n+h)\cdot (n+h)=1\}$ and  $\mathcal{F}_{h}$ be the set of polynomials in $n$ given by the same expressions but with $h$ being treated as a constant. Clearly $\mathcal{F}$ is a standard $2$-quadratic family.
 By taking squares on both sides of (\ref{1a:e4.2}) and by Proposition \ref{prop:fubini}, we have that 
 \begin{equation}\label{1a:hhppo}
  \begin{split}
&\quad 
1\ll \Bigl\vert\int_{S}\bold{1}_{\Omega}(n)F(g(n)\Gamma)\,d\sigma(n)\Bigr\vert^{2}
=\int_{\mathcal{S}_{\mathcal{F}}}\bold{1}_{\Omega}(n)\bold{1}_{\Omega}(n+h)F(g(n+h)\Gamma)\overline{F}(g(n)\Gamma)\,d\omega_{\mathcal{F}}(n,h)
\\&=\int_{[-2d,2d]^{d}}\int_{\mathcal{S}_{\mathcal{F}_{h}}}\bold{1}_{\Omega\cap (\Omega-h)}(n)F(g(n+h)\Gamma)\overline{F}(g(n)\Gamma)\,d\omega_{\mathcal{F}_{h}}(n)\,dh,
 \end{split}
 \end{equation} 
  where the involved partitions of variables can be checked easily to be admissible and thus regular by Proposition \ref{prop:fubini1}.
  
 \begin{lem}\label{lemmekfooe0}
    For any $0<\e<\sigma(\Omega)^{2}/2$, there exist $M\gg 1$ and a Lebesgue measurable set $J_{0}\subseteq [-2,2]^{d}$  with $m(J_{0})\gg 1$ such that the following holds:
    \begin{itemize}
        \item we have $\int_{\R^{d}\backslash J_{0}} \omega_{\mathcal{F}_{h}}(\mathcal{S}_{\mathcal{F}_{h}})\,dh<\e;$
        \item for all $h\in J_{0}$, we have $M^{-1}<\vert h\vert<2-M^{-1}$ and  $M^{-1}<\omega_{\mathcal{F}_{h}}(\Omega\cap(\Omega-h))<M$.
    \end{itemize}
 \end{lem}
 \begin{proof}
 By Lemma \ref{wscc},
 \begin{equation}\label{eff}
     \omega_{\mathcal{F}_{h}}(\mathcal{S}_{\mathcal{F}_{h}})=\frac{C_{d}}{\vert h\vert}\Bigl(1-\frac{\vert h\vert^{2}}{4}\Bigr)_{+}^{\frac{d-3}{2}}
 \end{equation}
   for some $C_{d}>0$ depending only on $d$.
 Denote
  $E_{M}:=\{h\in [-2,2]^{d}\colon M^{-1}<\vert h\vert<2-M^{-1}\}$.
 By the Monotone Convergence Theorem,
 we have that 
  $$\lim_{M\to\infty}\int_{E_{M}}\omega_{\mathcal{F}_{h}}(\mathcal{S}_{\mathcal{F}_{h}})\,dh=\int_{[-2d,2d]^{d}}\omega_{\mathcal{F}_{h}}(\mathcal{S}_{\mathcal{F}_{h}})\,dh=\sigma(S)<\infty.$$
  So if $M$ is sufficiently large, then $\int_{\R^{d}\backslash E_{M}} \omega_{\mathcal{F}_{h}}(\mathcal{S}_{\mathcal{F}_{h}})\,dh<\e$.\footnote{Strictly speaking, the quantity $M$ obtained this way is dependent on $\Omega$. However, it is not hard to see that $M$ is in fact only dependent on $\sigma(\Omega)$ since all the caps of the same radius only differ by a rotation.}
  On the other hand, similar to the computation in (\ref{1a:hhppo}), we have
   $$\int_{[-2d,2d]^{d}}\omega_{\mathcal{F}_{h}}(\Omega\cap(\Omega-h))\,dh=\sigma(\Omega)^{2}$$
   and so
      $$\int_{E_{M}}\omega_{\mathcal{F}_{h}}(\Omega\cap(\Omega-h))\,dh\geq\sigma(\Omega)^{2}/2.$$
By  a contrapositive argument, there exists a Lebesgue measurable set $J_{0}\subseteq E_{M}$  with $m(J_{0})\gg 1$ such that $\omega_{\mathcal{F}_{h}}(\Omega\cap(\Omega-h))\gg 1$ for all $h\in J_{0}$. Finally, by  (\ref{eff}),
if $M^{-1}<\vert h\vert$, then $\omega_{\mathcal{F}_{h}}(\Omega\cap(\Omega-h))\leq \omega_{\mathcal{F}_{h}}(\mathcal{S}_{\mathcal{F}_{h}})\ll 1$. We are done by enlarging $M$ appropriately.
   \end{proof}
 
 
 By Lemma \ref{lemmekfooe0} and (\ref{1a:hhppo}), 
 there exist $M\gg 1$ and a Lebesgue measurable set $J_{0}\subseteq [-2,2]^{d}$ with $m(J_{0})\gg 1$ such that $M^{-1}<\vert h\vert<2-M^{-1}$ and $M^{-1}<\omega_{\mathcal{F}_{h}}(\Omega\cap(\Omega-h))<M$ for all $h\in J_{0}$, and that 
     \begin{equation}\label{1a:hhppo02}
  \begin{split}
\int_{J_{0}}\int_{\mathcal{S}_{\mathcal{F}_{h}}}\bold{1}_{\Omega\cap(\Omega-h)}(n)F(g(n+h)\Gamma)\overline{F}(g(n)\Gamma)\,d\omega_{\mathcal{F}_{h}}(n)\,dh\gg 1.
 \end{split}
 \end{equation} 
 It follows from (\ref{1a:hhppo02}) that there exists a Lebesgue measurable set $J_{1}\subseteq J_{0}$ with $m(J_{1})\gg 1$ such that for all $h\in J_{1}$, we have that 
 \begin{equation}\label{1a:e4.3}
 \begin{split}
\Bigl\vert\int_{\Omega\cap(\Omega-h)}F(g(n+h)\Gamma)\overline{F}(g(n)\Gamma)\,d\omega_{\mathcal{F}_{h}}(n)\Bigr\vert
\gg 1.
 \end{split}
 \end{equation} 
 
 Note that $\mathcal{S}_{\mathcal{F}_{h}}$ is the intersection of $\mathcal{S}$ with the affine subspace 
 $U_{h}=u_{h}+V_{h}$, where $u_{h}:=-h/2$ and
 $V_{h}:=\{n\in\R^{d}\colon n\cdot h=0\}$. For $0<\vert h\vert<2$,
   Let $q_{1},\dots,q_{d-1}, \frac{h}{\vert h\vert}$ be an orthonormal basis of $\R^{d}$ and let $L_{h}\colon\R^{d-1}\to V_{h}$
 be the bijective linear map given by
 $$L_{h}(n_{1},\dots,n_{d-1}):=(1-\frac{\vert h\vert^{2}}{4})^{1/2}(n_{1}q_{1}+\dots+n_{d-1}q_{d-1}).$$
 Then 
 $L_{h}(n')+u_{h}\in S\Leftrightarrow n'\in S',$ where $S'$ is the unit sphere in $\R^{d-1}$. Since the Jacobian of the linear map $L_{h}$ is $\approx 1$ when $M^{-1}<\vert h\vert<2-M^{-1}$, it follows from (\ref{1a:e4.3}) that
        \begin{equation}\label{1a:e4.3mmn}
 \begin{split}
 \Bigl\vert\int_{n'\in S'}\bold{1}_{L_{h}^{-1}((\Omega+h/2)\cap(\Omega-h/2))}(n')F(g(L_{h}(n')+h/2)\Gamma)\overline{F}(L_{h}(n')-h/2)\Gamma)\,d\sigma'(n')\Bigr\vert\gg 1 
 \end{split}
 \end{equation} 
 for all $h\in J_{1}$, where $\sigma'$ is the spherical measure on $S'$.   We decompose $g$ as $g=g_{\nlin}g_{\lin}$, where 
 $$g_{\lin}(n_{1},\dots,n_{d}):=g(e_{1})^{n_{1}}\dots g(e_{d})^{n_{d}}$$
 is the \emph{linear component} of $g$ and  
 $$g_{\nlin}(n):=g(n)g_{\lin}(n)^{-1}$$
 is the \emph{nonlinear component} of $g$, where $e_{i}$ is the $i$-th standard unit vector in $\Z^{d}$. 
  Since $g\in\poly(\R^{d}\to G_{\N})$, we have that $g_{\lin},g_{\nlin}\in\poly(\R^{d}\to G_{\N})$ by Corollary B.4 of \cite{GTZ12}. 

 Note that $g_{\nlin}(\bold{0})=g_{\nlin}(e_{1})=\dots=g_{\nlin}(e_{d})=id_{G}$, and $g_{\nlin}$ takes values in $G_{2}$ by the Baker-Campbell-Hausdorff formula. For all $h\in\Z^{d}$, let $g_{h}\colon\R^{d}\to G^{2}$ be the sequence
 \begin{equation}\label{1a:e4.5}
 \begin{split}
g_{h}(n):=
 (\{{g}_{\lin}(h)\}^{-1}{g}(n+h)[{g}_{\lin}(h)]^{-1},{g}(n)),
 \end{split}
 \end{equation}
 and $F_{h}\colon G^{2}/\Gamma^{2}\to\C$ be the function
$$ F_{h}(x,y):=F(\{{g}_{\lin}(h)\}x)\overline{F}(y).
$$
 Then (\ref{1a:e4.3mmn}) implies that 
 \begin{equation}\label{1a:e4.311}
 \begin{split}
 \Bigl\vert\int_{n'\in S'}\bold{1}_{L_{h}^{-1}((\Omega+h/2)\cap(\Omega-h/2))}(n')F_{h}(g_{h}(L_{h}(n')-h/2)\Gamma^{2})\,d\sigma'(n')\Bigr\vert\gg 1
 \end{split}
 \end{equation}
 for all $h\in J_{1}$.
  
 For groups $G$ and $H$ with $H<G$, denote 
 $$G\times_{H}G:=\{(g,h)\in G\times G\colon g^{-1}h\in H\}.$$
 Note that $G\times_{H}G$ is a group as long as $[G,H]\subseteq H$.
 It is not hard to check that
  ${g}_{h}$  takes values in $G^{\square}:=G\times_{G_{2}}G$ for all $h\in\Z^{d}$ (see page 35 of \cite{GT12} for details).
  So (\ref{1a:e4.311}) implies that 
 \begin{equation}\label{1a:e4.6}
 \begin{split}
 \Bigl\vert\int_{n'\in S'}\bold{1}_{L_{h}^{-1}((\Omega+h/2)\cap(\Omega-h/2))}(n')F^{\square}_{h}(g^{\square}_{h}(L_{h}(n')-h/2)\Gamma^{\square})\,d\sigma'(n')\Bigr\vert\gg 1
 \end{split}
 \end{equation} 
 for all $h\in J_{1}$,
 where $F^{\square}_{h}$, $g^{\square}_{h}$ and $\Gamma^{\square}$ are the restrictions of $F_{h},$ ${g}_{h}$ and $\Gamma^{2}$ to $G^{\square}$ respectively. By repeating the argument on page 35 of \cite{GT12}, $F^{\square}_{h}$ is invariant under $G^{\triangle}_{s}:=\{(g_{s},g_{s})\colon g_{s}\in G_{s}\}$. Thus $F^{\square}_{h}$ induces a function $\overline{F_{h}^{\square}}$ on $\overline{G^{\square}}:=G^{\square}/G^{\triangle}_{s}$. By (\ref{1a:e4.6}), we have that 
 \begin{equation}\label{1a:e4.7}
 \begin{split}
 \Bigl\vert\int_{n'\in S'}\bold{1}_{L_{h}^{-1}((\Omega+h/2)\cap(\Omega-h/2))}(n')\overline{F^{\square}_{h}}(\overline{g^{\square}_{h}}(L_{h}(n')-h/2)\overline{\Gamma^{\square}})\,d\sigma'(n')\Bigr\vert\gg 1,
 \end{split}
 \end{equation} 
 where $\overline{\Gamma^{\square}}:=\Gamma^{\square}/(\Gamma^{\square}\cap G_{k}^{\triangle})$ and $\overline{g^{\square}_{h}}$ is the projection of $g^{\square}_{h}$ to $\overline{G^{\square}}$. 
 
 By Proposition 4.2 of \cite{GT14} and Lemma 7.4 of \cite{GT12},
 we have that
 \begin{itemize}
 	\item the groups $G^{\square}$ and $\overline{G^{\square}}$ are connected, simply-connected nilpotent Lie  groups of degree $s-1$ with respect to the filtrations given by $(G^{\square})_{i}:=G_{i}\times_{G_{i+1}}G_{i}$ and $(\overline{G^{\square}})_{i}:=(G_{i}\times_{G_{i+1}}G_{i})/G^{\triangle}_{k}$, respectively;
 	\item there exist  $O(1)$-rational Mal'cev basis $\X^{\square}$ for $G^{\square}/\Gamma^{\square}$, and $\overline{\X^{\square}}$ for $\overline{G^{\square}}/\overline{\Gamma^{\square}}$, adapted to the filtrations $(G^{\square})_{\N}$ and  $(\overline{G^{\square}})_{\N}$, respectively;
 	\item the Mal'cev coordinate map $\psi_{\mathcal{X}^{\square}}(x,x')$ of   $\X^{\square}$ is a polynomial of degree depending only on $d,m$, with rational coefficients of complexity $O(1)$ in the coordinates $\psi(x)$ and $\psi(x')$;
 	\item under the metrics induced by $\X^{\square}$ and $\overline{\X^{\square}}$, we have that $\Vert F^{\square}_{h}\Vert_{\Lip}, \Vert\overline{F^{\square}_{h}}\Vert_{\Lip}\ll 1$;
	\item $g^{\square}_{h}$ belongs to $\poly(\R^{d}\to (G^{\square})_{\N})$ and $\overline{g^{\square}_{h}}$ belongs to $\poly(\R^{d}\to (\overline{G^{\square}})_{\N})$.
 \end{itemize}

 Note that $L_{h}^{-1}((\Omega+h/2)\cap(\Omega-h/2))$ is a cap of $S'$.
 Moreover, since
 $M^{-1}<\vert h\vert<2-M^{-1}$ and $M^{-1}<\omega_{\mathcal{F}_{h}}(\Omega\cap(\Omega-h))<M$, we have that $1\ll \sigma'(L_{h}^{-1}((\Omega+h/2)\cap(\Omega-h/2)))\ll 1$.
By (\ref{1a:e4.7}),  and  the  induction hypothesis, for all $h\in J_{1}$, there exist a    horizontal character $\overline{\eta}_{h}\colon\overline{G^{\square}}\to\R$ with $0<\Vert\overline{\eta}_{h}\Vert\ll 1$ and a constant $a_{h}\in\R$ such that  for all  $n'\in S'$, 
 $$\vert\overline{\eta}_{h}\circ \overline{g^{\square}_{h}}(L_{h}(n')-h/2)-a_{h}\vert\ll 1.$$

 By the pigeonhole principle, there exists a Lebesgue measurable subset $J_{2}$ of $J_{1}$ with $m(J_{2})\gg 1$  such that one can assume that  $\overline{\eta}_{h}$ equals to a same $\overline{\eta}$ for all $h\in J_{2}$.\footnote{\label{mpp}The set $J_{2}$ can be chosen to be measurable even though the map $h\mapsto \overline{\eta}_{h}$ is not necessarily measurable. To see this, for each horizontal character $\overline{\eta}$, let $A_{\overline{\eta}}$ denote that the set of $h\in J_{1}$ with $\vert\overline{\eta}\circ \overline{g^{\square}_{h}}(L_{h}(n')-h/2)-a_{h}\vert\ll 1.$ Then each $A_{\overline{\eta}}$ is measurable and the union of $A_{\overline{\eta}}$ over ${\overline{\eta}}$ of complexity $\gg 1$ covers $J_{1}$. The pigeonhole principle then implies that one of $A_{\overline{\eta}}$ has measure $\gg 1$.} Writing $\eta_{0}\colon G^{\square}\to\R$ to be the    horizontal character $\eta_{0}(x)=\overline{\eta}(\overline{x})$ where $\overline{x}$ is the projection of $x$, we have that $\eta_{0}$ is a   horizontal character with $0<\Vert \eta_{0}\Vert\ll 1$ and that 
 \begin{equation}\nonumber
 \begin{split}
\vert\overline{\eta}_{h}\circ \overline{g^{\square}_{h}}(L_{h}(n')-h/2)-a_{h}\vert\ll 1 \text{ for all $h\in J_{2}, n'\in S'$.}
 \end{split}
 \end{equation} 
 Clearly, this is equivalent of saying that 
  \begin{equation}\label{1a:e4.80m2}
 \begin{split}
\vert\overline{\eta}_{h}\circ \overline{g^{\square}_{h}}(n)-a_{h}\vert\ll 1 \text{ for all $h\in J_{2}, n\in S\cap (S-h)$.}
 \end{split}
 \end{equation}

 Denote $\eta_{1}\colon G\to\R, \eta_{1}(g):=\eta_{0}(g,g)$ and $\eta_{2}\colon G_{2}\to\R, \eta_{2}(g)=\eta_{0}(g,id_{G})$, we have that $\eta_{0}(g',g)=\eta_{1}(g)+\eta_{2}(g'g^{-1})$ for all $(g',g)\in G^{\square}$.
 Similar to Lemma 7.5 of \cite{GT12}, $\eta_{1}$ is a   horizontal character on $G$, and  $\eta_{2}$ is a    horizontal character on $G_{2}$ which annihilates $[G,G_{2}]$. Moreover, $\Vert\eta_{1}\Vert,\Vert\eta_{2}\Vert\ll 1$.

 Similar to the approach on pages 12 and 13 of \cite{GT14}, 
 one can compute that 
 (\ref{1a:e4.80m2}) implies that 
 \begin{equation}\label{1a:force1}
 \begin{split}
  \vert Q(n+h)-Q(n)+P(n)+\beta(h)\cdot n-a_{h}\vert\ll 1
 \end{split}
 \end{equation}
 for all $h\in J_{2}$ and $n\in S\cap (S-h)$,
 where $$P(n):=\eta_{1}({g}(n)), Q(n):=\eta_{2}({g}_{\nlin}(n)),
 \beta(h):=\delta_{h}+h\Lambda,$$
 $$\delta_{h}:=(\eta_{2}([{g}(e_{1}),\{{g}_{\lin}(h)\}]),\dots,\eta_{2}([{g}(e_{d}),\{{g}_{\lin}(h)\}]))\in\R^{d}$$ 
 and $\Lambda=(\l_{i,j})_{1\leq i,j\leq d}$ is the $d\times d$ matrix in $\R$ with $\l_{i,j}=\eta_{2}([{g}(e_{i}),{g}(e_{j})])$ if $i<j$ and  $\l_{i,j}=0$ otherwise.  

  \subsection{Solving polynomial equations}
  
 Our next goal is to solve the polynomial equation (\ref{1a:force1}).
     Taking discrete derivatives in (\ref{1a:force1})) in terms of $n$ for $k$ times, we deduce that
     \begin{equation}\label{1a:force1ewst}
 \begin{split}
\vert\Delta_{h_{k}}\dots \Delta_{h_{1}}(\Delta_{h}Q(n)+P(n))\vert\ll 1
 \end{split}
 \end{equation}
whenever $h\in J_{2}$ and $n+\e_{0}h+\e_{1}h_{1}+\dots+\e_{k}h_{k}\in S$ for all $\e_{0},\dots,\e_{k}\in\{0,1\}$. 
Recall that $B_{d}(c)$ is the ball in $\R^{d}$ of radius $c$ centered at the origin.
 Note that the left hand side of (\ref{1a:force1ewst}) is independent of $n$, and that there exists $c\gg 1$ such that for all pairwise orthogonal $h\in J_{2},h_{1},\dots,h_{k}\in B_{d}(c)$, there exists $n\in\R^{d}$  such that $n+\e_{0}h+\e_{1}h_{1}+\dots+\e_{k}h_{k}\in S$ for all $\e_{0},\dots,\e_{k}\in\{0,1\}$. So (\ref{1a:force1ewst}) holds for all $h\in J_{2}$ and  $h_{1},\dots,h_{k}\in B_{d}(c)$ such that $h,h_{1},\dots,h_{k}$ are pairwise orthogonal.

 Let $\mathcal{S}_{k,\perp}$, $\mathcal{F}_{k,\perp}$ and $\omega_{k,\perp}$ be defined in the same way as the definitions before Proposition \ref{ssd12g}.
 For $h\in\R^{d}\backslash\{\bold{0}\}$, let $\mathcal{F}_{h}$ denote the polynomial family $\mathcal{F}_{h}:=\{h_{i}\cdot h=0, h_{j}\cdot h_{j'}=0\colon 1\leq i\leq k, 1\leq j<j'\leq k\}$ in the variables $(h_{1},\dots,h_{k})$. Let $\mathcal{S}_{\mathcal{F}_{h}}$ denote the set of zeros of $\mathcal{F}_{h}$ with $\omega_{\mathcal{F}_{h}}$ being its Leray measure.
For all $h\in J_{2}$,
it is not hard to compute that $\omega_{\mathcal{F}_{h}}(\mathcal{S}_{\mathcal{F}_{h}}\cap B_{d}(c)^{k})=C_{d,k}\vert h\vert^{-k}\approx 1$ for some $C_{d,k}>0$ depending only on $d,k$.  Let $\tilde{J}$ denote the set of all $(h,h_{1},\dots,h_{k})\in J_{2}\times B_{d}(c)^{k}$ such that $h,h_{1},\dots,h_{k}$ are pairwise orthogonal. Then by Proposition \ref{prop:fubini},
\begin{equation}\nonumber
\begin{split}
&\quad \omega_{k+1,\perp}(\tilde{J})
=\int_{J_{2}} \omega_{\mathcal{F}_{h}}(\mathcal{S}_{\mathcal{F}_{h}}\cap B_{d}(c)^{k})\,dm_{d}(h)
\\&\approx  m_{d}(J_{2})\gg 1
\approx \omega_{k+1,\perp}(\mathcal{S}_{k+1,\perp}\cap ([-2,2]^{d}\times B_{d}(c)^{k})),
\end{split}
\end{equation}
where the involved partitions of variables can be checked easily to be admissible and thus regular by Proposition \ref{prop:fubini1}.
%
%
%
So by Propositions \ref{irraffine} and \ref{irrgeo},\footnote{Since the proof of Proposition \ref{irrgeo} only uses Proposition \ref{irrbox} which is an immediate consequence of \cite{GT12}, this is not a circular argument.} the fact that  (\ref{1a:force1ewst})
 holds for all $(h,h_{1},\dots,h_{k})\in \tilde{J}$ implies that (\ref{1a:force1ewst})
 holds for all pairwise orthogonal $(h,h_{1},\dots,h_{k})\in [-2,2]^{d}\times B_{d}(c)^{k}$.
   
 \begin{prop}\label{pmaineq}
 Let $P,Q\colon \R^{d}\to\R$ be polynomials of degree at most $s$ such that 
   (\ref{1a:force1ewst}) 
   holds for all pairwise orthogonal $(h,h_{1},\dots,h_{k})\in [-2,2]^{d}\times B_{d}(c)^{k}$. Then we may write
   \begin{equation}\label{1a:forcemid}
 	Q=Q_{2}+Q_{1}+Q_{0} \text{ and } P=P_{2}+P_{1}+P_{0},
 	\end{equation}
   where $\deg(Q_{1})\leq \deg(Q), \deg(P_{1})\leq \deg(P)$ are divisible by $(n\cdot n-1)$, $\deg(Q_{2})\leq \deg(Q), \deg(P_{2})\leq \deg(P)$ with all the coefficients bounded by $O(1)$,
 	 and   $\deg(Q_{0})\leq 2,\deg(P_{0})\leq 1$.
 \end{prop}
 \begin{proof}
 There is nothing to prove when $\deg(P)\leq 1$ and $\deg(Q)\leq 2$ since we can simply set $P_{0}=P$ and $Q_{0}=Q$.
     Suppose we have shown that the conclusion of Proposition \ref{pmaineq} holds when $\deg(P)\leq k-1$ and $\deg(Q)\leq k$ for some $k\geq 2$), we show that the conclusion also holds when $\deg(P)\leq k$ and $\deg(Q)\leq k+1$. 
 
 Fix any pairwise orthogonal $(h,h_{1},\dots,h_{k})\in [-1,1]^{d}\times B_{d}(c)^{k}$. Applying (\ref{1a:force1ewst}) to $h$ and $2h$ respectively, and using the fact that $\Delta_{h_{k}}\dots \Delta_{h_{1}}\Delta_{2h}Q=2\Delta_{h_{k}}\dots \Delta_{h_{1}}\Delta_{h}Q$, we have that  
 $ \vert \Delta_{h_{k}}\dots \Delta_{h_{1}}\Delta_{h}Q\vert, \vert\Delta_{h_{k}}\dots \Delta_{h_{1}}P\vert\ll 1$ all pairwise orthogonal $(h,h_{1},\dots,h_{k})\in [-1,1]^{d}\times B_{d}(c)^{k}$.
 By  rescaling, by Proposition \ref{pnears0}, and by adjusting lower degree terms as needed, we may write $P$ and $Q$ as 
 $$P=P'+P_{1}+P_{2} \text{ and } Q=Q'+Q_{1}+Q_{2},$$
   where $\deg(Q_{1})\leq \deg(Q), \deg(P_{1})\leq \deg(P)$ are divisible by $(n\cdot n-1)$, $\deg(Q_{2})\leq \deg(Q), \deg(P_{2})\leq \deg(P)$ with all the coefficients bounded by $\ll 1$,
 	 and   $\deg(Q_{0})\leq \deg(Q)-1,\deg(P_{0})\leq \deg(P)-1$.  
 Clearly if (\ref{1a:force1ewst}) holds for all pairwise orthogonal $(h,h_{1},\dots,h_{k})\in [-2,2]^{d}\times B_{d}(c)^{k}$, then (\ref{1a:force1ewst}) also holds with $Q$ and $P$ replaced by $Q'$ and $P'$. So the conclusion follows from the induction hypothesis.
 \end{proof}

 Let  the decomposition be given by (\ref{1a:forcemid}). 
 We may write
 	\begin{equation}\label{1a:force51}
 	Q_{0}(n)=(n\Xi)\cdot n+v\cdot n+v_{0} \text{ and } P_{0}(n)=u\cdot n+u_{0}
 	\end{equation}
 	for some $v,u\in\R^{d}$, $v_{0},u_{0}\in\R$ and symmetric $d\times d$ matrix $\Xi$.
	Our next step is to derive better descriptions for the lower degree polynomials $Q_{0}$ and $P_{0}$ by substituting (\ref{1a:forcemid}) and (\ref{1a:force51}) back to (\ref{1a:force1}).
 	For all $h\in J_{2}$ and $n\in S\cap (S-h)$, since $Q_{1}(n)=Q_{1}(n+h)=P_{1}(n)=0$, 
 (\ref{1a:force1}) implies that 
 		\begin{equation}\nonumber
 		\begin{split}
 	\vert t_{h}\cdot n-b_{h}\vert\ll 1 \text{ for all $h\in J_{2}$ and $n\in S\cap (S-h)$}
 		\end{split}
 		\end{equation}
 	 for some $b_{h}\in\R$, where
	 \begin{equation}\label{1a:tthh}
 		\begin{split}
 	t_{h}:=2h\Xi+u+\beta(h).
	 		\end{split}
 		\end{equation}
		This is equivalent of saying that 
		\begin{equation}\label{1a:reductiona}
 		\begin{split}
 	\vert t_{h}\cdot (L_{h}(n')-h/2)-b_{h}\vert\ll 1 \text{ for all $h\in J_{2}$ and $n'\in S'$.}
 		\end{split}
 		\end{equation}
	Pick any $n'_{0},\dots,n'_{d-1}\in S'$ with $n'_{1}-n'_{0},\dots,n'_{d-1}-n'_{0}$ being a basis of $\R^{d-1}$. 
	So by (\ref{1a:reductiona}) and linearity, we have that 
	  \begin{equation}\label{1a:sshan}
   \vert t_{h}\cdot L_{h}(e_{i})\vert\ll 1 \text{ for all $1\leq i\leq d-1$.}
   \end{equation}
Note that the range of  $L_{h}$ is the orthogonal complement of $\sp_{\R}\{h\}$.
Since $\vert h\vert$ is $M^{-1}$ away from 0 and 2, for all $h\in J_{2},$ (\ref{1a:sshan}) implies that there exists $c_{h}\in\R$ such that 
	 \begin{equation}\label{1a:force511}
 		\begin{split}
 	\vert t_{h}-c_{h}h\vert\ll 1.
	\end{split}
 	\end{equation}

  \subsection{Completion of the proof}
  
 Since the map $(b,c)\to\eta_{2}([b,c])$ is bilinear, the map $c\to\eta_{2}([g(e_{i}),c])$ is a homomorphism. So there exists $\xi=(\xi_{1},\dots,\xi_{d})\in (\R^{m})^{d}$ such that 
 $$\eta_{2}([g(e_{i}),x])=\xi_{i}\cdot\psi(x) \mod \Z$$
 for all $1\leq i\leq d$ and $x\in G$. 
  Similar to the discussion after (7.15) of \cite{GT12}, all but the first $m_{\lin}$ coefficients of $\xi_{i}$ are non-zero, and $\vert\xi_{i}\vert\ll 1$.
  
 For $1\leq j\leq m$, let $\alpha_{j}\colon G\to\R$ be given by $\alpha_{j}(x):=\eta_{2}([x,\exp(X_{j})])$.
 Note that $\alpha_{j}$ is a   horizontal character,  annihilates $G_{2}$, and $\Vert\alpha_{j}\Vert\ll 1$. If $\alpha_{j}$ is nontrivial for some $1\leq j\leq m$, then for all $n_{1},\dots,n_{d}\in [-1,1]$, we have that
 $$\vert\alpha_{j}\circ g(n_{1},\dots,n_{d})\vert=\vert\alpha_{j}(g(e_{1})^{n_{1}}\dots g(e_{d})^{n_{d}})\vert=\vert\sum_{i=1}^{d}n_{i}\xi_{i}\cdot\psi(X_{j})\vert\ll 1,$$
 and we 
 proves Theorem \ref{mained1}.\footnote{Unlike in the discrete case, in our setting we do not need a property in analogous  to Claim 7.7 of \cite{GT12}, since all we need is that $\vert\xi\vert\ll 1$.}

 Now suppose that all of  $\alpha_{j}$ are trivial. In this case $\eta_{2}$ annihilates $[G,G]$. 
 So we have that $\Lambda$ is the zero matrix and that $\xi$ is the zero vector. Therefore $ \beta(h)=0$. 
  It follows from (\ref{1a:force511}) that
 \begin{equation}\label{1a:reduction2}
 \vert t_{h}-c_{h}h\vert=\vert 2h\Xi+u-c_{h}h\vert\ll 1
 \end{equation}
 for  all $h\in J_{2}$.

Since $m(J_{2})\gg 1$, we may find some $h_{\ell}=(h_{\ell,1},\dots,h_{\ell})\in J_{2}, 0\leq \ell\leq d$ with $h_{1}-h_{0},\dots,h_{d}-h_{0}$ being linearly independent and that $\det((h_{\ell,j}-h_{0,j})_{1\leq \ell,j\leq d})\gg 1$.
If we write $\Xi=(\omega_{i,j})_{1\leq i,j\leq d}$ and $u=(u_{1},\dots,u_{d})$, then 
\begin{equation}\label{fwofwofev}
\begin{split}
\Bigl\vert 2\sum_{j=1}^{d}h_{\ell,j}\omega_{j,i}+u_{i}-c_{h}h_{\ell,i}\Bigr\vert\ll 1
\end{split}
\end{equation}
for all $1\leq i\leq d$ and $1\leq \ell\leq d$. Then
$$\Bigl\vert 2\sum_{j=1}^{d}(h_{\ell,j}-h_{0,j})\omega_{j,i}-c_{h}(h_{\ell,i}-h_{0,i})\Bigr\vert\ll 1$$

Since $\det((h_{\ell,j}-h_{0,j})_{1\leq \ell,j\leq d})\gg 1$, by the knowledge of linear algebra, we have that $\vert\omega_{j,i}\vert\ll 1$ and $\vert 2\omega_{i,i}-c_{h}\vert\ll 1$ for all $1\leq i,j\leq d$. In particular, $\vert\omega_{i,i}-\omega_{1,1}\vert\ll 1$ for all $1\leq i\leq d$. So we may write $2\Xi=rI+B'$, where $r=\omega_{1,1}$ and  $B'$ is a matrix with entries bounded by $O(1)$. 
Substituting this back to (\ref{fwofwofev}), we have that $\vert u\vert\ll 1$.

   It then follows from (\ref{1a:forcemid}) and (\ref{1a:force51}) that
     \begin{equation}\label{1a:reductionssa}
\eta_{2}(g_{\nlin}(n))=Q(n)=Q'_{1}(n)+Q'_{2}(n)+T(n),
 \end{equation}
 where $\deg(Q'_{1})\leq \deg(Q)$ is divisible by $(n\cdot n-1)$, $\deg(Q'_{2})\leq \deg(Q)$ with all the coefficients bounded by $O(1)$, and $\deg(T)\leq 1$.

 If $\eta_{2}$ is trivial, then $Q\equiv 0$    and   $\Xi$ can be taken to be the zero matrix.  It follows from (\ref{1a:reduction2}) that 
 $\vert u-c_{h}h\vert\ll 1$
 for all $h\in J_{2}$. We may pick some linearly independent $h,h'\in J_{2}$  with $\vert h-h'\vert\gg 1$. Then $\vert u-c_{h}h\vert, \vert u-c_{h}h'\vert\ll 1$ implies that $\vert u\vert\ll 1$.
   So it follows from (\ref{1a:forcemid}) that for all $n\in S$ we have
  $$\vert\eta_{1}(g(n))-u_{0}\vert=\vert P(n)-u_{0}\vert=\vert P_{2}(n)+u\cdot n\vert\ll 1.$$
 Since $\eta_{0}(g',g)=\eta_{1}(g)+\eta_{2}(g'g^{-1})$ is nontrivial and $\eta_{2}$ is trivial, we have that  $\eta_{1}$
 is nontrivial. This completes the proof of Theorem \ref{mained1}.
 
  So from now on we assume that $\eta_{2}$ is not trivial.
 If $m_{\ast}=0$, then $\eta_{2}$ vanishes on $G_{2}$ and so it is trivial, a contradiction.  
 We now assume that $m_{\ast}\geq 1$.   Since $\eta_{2}$   annihilates $[G,G]$, we may extend $\eta_{2}$ to a genial   horizontal character $\tilde{\eta}_{2}$ on $G$ in an arbitrary way such that $\tilde{\eta}_{2}\vert_{G_{2}}=\eta_{2}$, and that the complexity of $\tilde{\eta}_{2}$ is comparable to $\eta_{2}$. With a slight abuse of notation, we denote $\tilde{\eta}_{2}$ by $\eta_{2}$ as well and treat $\eta_{2}$ as a genial   horizontal character on $G$. 
 Suppose that $\eta_{2}\colon G\to\R$ is given by $\eta_{2}(x)=\theta\cdot \psi(x)$ for some $\theta=(\theta_{1},\dots,\theta_{m})\in\Z^{m}$ with $\vert \theta\vert\ll 1$.
 Since $\eta_{2}$ annihilates $[G,G]$, we have that $\theta_{i}=0$ for all $i>m_{ab}$.
  
  Denote $G'_{0}=G'_{1}=G$ and $G'_{i}=G_{i}\cap\ker(\eta_{2})$ for $i\geq 2$.  
  By Lemma 7.8 of \cite{GT12}, $G_{\N}'=(G'_{i})_{i\in\N}$ is a filtration of $G$ with degree at most $s$ and nonlinearity degree $m'_{\ast}\leq m_{\ast}-1$. Each $G'_{i}$ is closed, connected and $O(1)$-rational with respect to the Mal'cev basis $\X$ on $G/\Gamma$ adapted to $G_{\N}$. We need a special factorization proposition:
  
  \begin{prop}\label{1a:specialfactorization}
  We may write $g=\e g'\gamma$ for some $O(1)$-smooth $\e\in\poly(\R^{d}\to G_{\N})$, some $g'\in \poly(\R^{d}\to G'_{\N})$, and some   $\gamma\in\poly(\R^{d}\to G_{\N})$ with $\gamma(S)=\{e_{G}\}$. Moreover, for any $T>0$ and any horizontal character $\eta\colon G\to\R$ of complexity at most $T$, we have $\vert\eta\circ\e(n)\vert\ll T$ for all $n\in [-1,1]^{d}$.
  \end{prop}

   We first complete the proof of Theorem \ref{mained1} assuming Proposition \ref{1a:specialfactorization}. 
   Let the notations be the same as Proposition \ref{1a:specialfactorization}. 
    It follows from   (\ref{1a:e4.2}) that
 \begin{equation}\label{fwepfpwfccb}
 \begin{split}
\Bigl\vert\fint_{n\in \Omega}F(\e(n)g'(n)\Gamma)\,d\sigma(n)\Bigr\vert=\Bigl\vert\fint_{n\in \Omega}F(g(n)\Gamma)\,d\sigma(n)\Bigr\vert>\d'
 \end{split}
 \end{equation}
 for some $\d'\gg 1.$
 Since $\e$ is $O(1)$-smooth, there exists $K'\gg 1$ such that for all $n,n'\in \R^{d}$ with $\vert n-n'\vert\leq K$, we have that $\vert F(\e(n')g'(n)\Gamma)-F(\e(n)g'(n)\Gamma)\vert<\d'/4$.
 By the pigeonhole principle (and shrinking $C$ furthermore if necessary), (\ref{fwepfpwfccb}) implies that there exits a cap $\Omega'\subseteq \Omega$ of radius at least $K'$ such that 
  \begin{equation}\nonumber
 \begin{split}
\Bigl\vert\fint_{n\in \Omega'}F(\e(n)g'(n)\Gamma)\,d\sigma(n)\Bigr\vert>\d'/2.
 \end{split}
 \end{equation}
 Then 
   \begin{equation}\label{capppp}
 \begin{split}
\Bigl\vert\fint_{n\in \Omega'}F(\e(n')g'(n)\Gamma)\,d\sigma(n)\Bigr\vert=\Bigl\vert\fint_{n\in \Omega'}\tilde{F}(\tilde{g}(n)\Gamma)\,d\sigma(n)\Bigr\vert>\d'/4,
 \end{split}
 \end{equation}
 where $n'$ is the center of the cap $\Omega'$,
 $\tilde{G}:=[\e(n')]G'[\e(n')]^{-1}$, 
  $\tilde{g}\in\poly(\R^{d}\to \tilde{G}_{\N})$ is given by $\tilde{g}(n):=[\e(n')]g'(n)[\e(n')]^{-1}$ and $\tilde{F}\colon \tilde{G}/\tilde{\Gamma}\to \C$ is given by $\tilde{F}:=F(\{\e(n')\}\cdot)$. Clearly the Lipschitz norm of $\tilde{F}$ is $O(1)$. Since $\e$ is $O(1)$-smooth,
  $\tilde{G}$
   is a nilpotent group having the same dimension as $G'$ and complexity $O(1)$. We may now invoke the induction hypothesis to deduce that there exists a nontrivial   horizontal character $\eta\colon G\to\R$ of complexity at most $\ll 1$ and some $c\in\R$ such that 
  $\vert \eta\circ \tilde{g}(n)-c\vert\ll 1$ for all $n\in S$ (here $\eta$ is a   horizontal character for both $G$ and $G'$ since they are the same group with only different filtrations). Since 
  $$\eta\circ\tilde{g}(n)=\eta([\e(n')])+\eta\circ g'(n)-\eta([\e(n')])=\eta\circ g'(n),$$
  we have that 
  $$\vert \eta\circ g(n)-c\vert\leq \vert \eta\circ g'(n)-c\vert+\vert \eta\circ \e(n)\vert\ll 1$$
  for all $n\in S$.
   This finishes the proof of Theorem \ref{mained1}.
    
    \begin{rem}\label{capcap}
       The deduction from (\ref{1a:e4.2}) to the (\ref{capppp}) requires us to shrink the cap $\Omega$ to a smaller cap $\Omega'$ in order to get rid of the term $\e$. As a result, even if we only want to prove Theorem \ref{mained1} for the special case $\Omega=S$, we need to prove Theorem \ref{mained1}  for all caps in order to make the induction work.
    \end{rem}
 
 So it remains to prove Proposition \ref{1a:specialfactorization}.
  
 \begin{proof}[Proof of Proposition \ref{1a:specialfactorization}]
 	Let $0\leq s'\leq s$ be the largest integer such that at least one of the entries $\theta_{m-m_{s'}+1},\dots,\theta_{m-m_{s'+1}}$ is nonzero (where we denote $m_{0}:=0$).
 Since 
 $\eta_{2}$ is nontrivial, such an $s'$ always exists and $s'\geq 2$. Denote  $m':=m-m_{s'+1}$.
 Then we may write $\theta=(\theta',\bold{0})$ for some $\theta'\in \Z^{m'}$. 
  
  Assume that 
  $$\psi(g(n))=\sum_{i\in\N^{d},0\leq\vert i\vert\leq s}w_{i}\binom{n}{i},$$
  for some $w_{i}\in\{0\}^{m-m_{\vert i\vert}}\times\R^{m_{\vert i\vert}}$. 
 Since $Q(\bold{0})=Q(e_{i})=0$, we may write
 $$\psi(g_{\nlin}(n))=\sum_{m\in\N^{d},2\leq \vert i\vert\leq s}t_{i}\binom{n}{i}$$
 for some $t_{i}\in\{0\}^{m-m_{\vert i\vert}}\times\R^{m_{\vert i\vert}}$. Write $w_{i}=(w'_{i},w''_{i}), t_{i}=(t'_{i},t''_{i})$ for some $t'_{i},w'_{i}\in\R^{m'}$ and $t''_{i},w''_{i}\in\R^{m-m'}$. 
 	Since the first $m-m_{\vert i\vert}$ entries of $t_{i}$ are zero, and the last $m_{s'+1}$ entries of $\theta$ are zero, we have that $\theta\cdot t_{i}=0$ if $\vert i\vert\geq s'+1$. 
	 	By (\ref{1a:reductionssa}),
 $$Q'_{1}(n)+Q'_{2}(n)+T(n)=\eta_{2}(g_{\nlin}(n))=\sum_{i\in\N^{d},2\leq \vert i\vert\leq s}(\theta\cdot t_{i})\binom{n}{i}=\sum_{i\in\N^{d},2\leq \vert i\vert\leq s'}(\theta'\cdot t'_{i})\binom{n}{i}.$$
 In particular, we have that $\deg(Q'_{1}),\deg(Q'_{2})\leq s'$.

 Let $i_{0}$ be any index in $\{m-m_{s'}+1,\dots,m-m_{s'+1}\}$ such that $\theta_{i_{0}}\neq 0$.
  Denote $$\e(n):=\exp(\frac{1}{\theta_{i_{0}}}Q'_{2}(n)X_{i_{0}}), \gamma(n):=\exp(\frac{1}{\theta_{i_{0}}}Q'_{1}(n)X_{i_{0}}) \text{ and } g':=\e g\gamma^{-1}.$$
 Then $g=\e g'\gamma$. 
 Since $\deg(Q'_{1}),\deg(Q'_{2})\leq s'$, it follows from Corollary B.4 of \cite{GTZ12} that $\e,\gamma\in\poly(\R^{d}\to (G_{2})_{\N})$.
Since all the coefficients of $Q'_{2}$ are bounded by $O(1)$, we have that $\e$ is $O(1)$-smooth and that $\vert\eta\circ\e(n)\vert\ll T$ for all $n\in [-1,1]^{d}$ and  horizontal character $\eta\colon G\to\R$ complexity at most $T$. Since $Q'_{1}$ vanishes on $S$, so does $\gamma$. 

It remains to show that $g'$ belongs to $\poly(\R^{d}\to G'_{\N})$.
Note that 
$$g'(n)=\e(n)^{-1}g_{\nlin}(n)\gamma(n)^{-1}\cdot g_{\lin}(n)\cdot [g_{\lin}(n)^{-1},\gamma(n)].$$
Since $g_{\lin}$ only contains linear terms, it belongs to $\poly(\R^{d}\to G'_{\N})$. Since $\eta_{2}$ annihilates $[G,G_{2}]$, the map $n\mapsto [g_{\lin}(n)^{-1},\gamma(n)]$ also belongs to $\poly(\R^{d}\to G'_{\N})$. So it remains to show that the map $\e^{-1}g_{\nlin}\gamma$ belongs to $\poly(\R^{d}\to G'_{\N})$.

It follows from our construction that for all $n,h_{1},h_{2}\in\R^{d}$, we have
 \begin{equation}\label{1a:ddd1}
 \begin{split}
 &\quad
\eta_{2}\circ\Delta_{h_{2}}\Delta_{h_{1}}(\e^{-1}g_{\nlin}\gamma^{-1})(n)
=\Delta_{h_{2}}\Delta_{h_{1}}(\eta_{2}\circ (\e^{-1}g_{\nlin}\gamma^{-1})(n))
\\&=-\Delta_{h_{2}}\Delta_{h_{1}}(\eta_{2}\circ \e(n))+\Delta_{h_{2}}\Delta_{h_{1}}(\eta_{2}\circ g_{\nlin}(n))-\Delta_{h_{2}}\Delta_{h_{1}}(\eta_{2}\circ \gamma(n))
\\&=\Delta_{h_{2}}\Delta_{h_{1}}(T(n))=0.
 \end{split}
 \end{equation}
So $\Delta_{h_{2}}\Delta_{h_{1}}(\e^{-1}g_{\nlin}\gamma^{-1})(n)\in G'_{2}$. This implies that $\e^{-1}g_{\nlin}\gamma$ belongs to $\poly(\R^{d}\to G'_{\N})$ and we are done.
 \end{proof}
 
 \section{irreducible property}\label{s:ggg} 
  
  In this section, we provide some algebraic properties needed in this paper. The results in this section is similar to the ones in Section 9 and Appendix D of \cite{SunA}.

  \subsection{Basic properties for irreducible sets}
  \begin{defn}[Irreducible sets]
      Let $d,s\in\N$, $\d,N>0$,
             $\mathcal{F}$ be a family of polynomials in $\R^{d}$ with $\mathcal{S}_{\mathcal{F}}$ being its set of zeros and $\omega_{\mathcal{F}}$ being its Leray measure.  We say that a compact subset $\Omega\subseteq \mathcal{S}_{\mathcal{F}}$ is  
       \emph{$(\d,N)$-irreducible up to degree $s$}
       if for any polynomial $P\colon \R^{d}\to\R$ of degree at most $s$ with $\omega_{\mathcal{F}}(\{n\in \Omega\colon \vert P(n)\vert<1\})\geq\d\omega_{\mathcal{F}}(\Omega)$, we have that $\vert P(n)\vert\leq N$ for all $n\in \Omega$. 
         \end{defn}

As a consequence of  Theorem \ref{mained1}, we have:
   
    \begin{prop}[Spheres are irreducible]\label{irrsphere}
        Let $\mathcal{F}=\{n\cdot n=1\}$. If $d\gg_{s} 1$, then there exists a growth function $\mathcal{G}=\mathcal{G}_{d,s}$ such that 
    the set $\mathcal{S}_{\mathcal{F}}$ is $(\d,\mathcal{G}(\d^{-1}))$-irreducible up to degree $s$ for all $\d>0$.
    \end{prop}
    \begin{proof}
    Assume that $\omega_{\mathcal{F}}(\{n\in \mathcal{S}_{\mathcal{F}}\colon \vert P(n)\vert<1\})\geq\d\omega_{\mathcal{F}}(\mathcal{S}_{\mathcal{F}})$.
    Let   $F\colon \R/\Z\to [0,1]$ be a smooth cutoff function which is equal to $1$ in $[-C\d,C\d]$ and is equal to $0$ outside $[-2C\d,C\d]$ for some $C>0$ to be chosen later. We can assume that $\Vert F\Vert_{\Lip(\R/\Z)}=O((C\d)^{-1})$ and $\int_{\R/\Z} F\,dm_{\R/\Z}=3C\d$.
    Then
    $$\Vert F\Vert_{\Lip(\R/\Z)}^{-1}\Bigl\vert \fint_{\mathcal{S}_{\mathcal{F}}}F(C\d P(n) \mod 1)\,d\omega_{\mathcal{F}}(n)-\int_{\R/\Z} F\,dm_{\R/\Z}\Bigr\vert\gg C\d \vert \d-3C\d\vert.$$
    So if we pick $C=1/6$, then the sequence $(C\d P(n) \mod 1)_{n\in \mathcal{S}_{\mathcal{F}}}$ is not $\gg \d^{2}$ equidistributed with respect to $\omega_{\mathcal{F}}$. So by Theorem \ref{mained1}, there exists $k\in\Z$ with $0<\vert k\vert\ll_{\d,d,s} 1$ and some $c\in\R$ such that $\vert C\d kP(n)-c\vert\ll_{\d,d,s} 1$   for all $n\in \mathcal{S}_{\mathcal{F}}$. This implies that $\vert P(n)-c'\vert\ll_{\d,d,s} 1$  for some $c'\in\R$ for all $n\in \mathcal{S}_{\mathcal{F}}$. Since $\vert P(n)\vert<1$ for at least one choice of $n\in\mathcal{S}_{\mathcal{F}}$, we deduce that $\vert c'\vert\ll_{\d,d,s} 1$ and thus $\vert P(n)\vert\ll_{\d,d,s} 1$  for all $n\in \mathcal{S}_{\mathcal{F}}$.   Finally, by monotonicity, the implicit upper bound can be made into a function which is increasing in  $\d^{-1}$.
     \end{proof}

Similarly, as a consequence of  Theorem \ref{mainold}, we have:
  
    \begin{prop}[Boxes are irreducible]\label{irrbox}
        Let $\mathcal{F}=\emptyset$ in which case $\mathcal{S}_{\mathcal{F}}=\R^{d}$ and $\omega_{\mathcal{F}}$ is the Lebesgue measure. If $d\gg_{s} 1$, then exists a growth function $\mathcal{G}=\mathcal{G}_{d}$  such that the set $[0,1]^{d}$ is $(\d,\mathcal{G}(\d^{-1}))$-irreducible up to degree $s$ for all $\d>0$.
    \end{prop}
    
    The proof of Proposition \ref{irrbox} is almost identical to that of  Proposition \ref{irrsphere}, expect that we use Theorem \ref{mainold} instead of Theorem \ref{mained1}. So we omit the details.

     \begin{prop}[Products of irreducible sets are irreducible]\label{irrprod}
     Let $s\in\N$.
     For $i=1,2,$  
     let $\mathcal{G}_{i}$ be a growth function, $d_{i}\in\N$, $\mathcal{F}_{i}$ be a polynomial families in $\R^{d_{i}}$, and $\Omega_{i}\subseteq \mathcal{S}_{\mathcal{F}_{i}}$ be compact and $(\d,\mathcal{G}_{i}(\d^{-1}))$-irreducible up to degree $s$ for all $\d>0$. Then  
     the set $\Omega_{1}\times\Omega_{2}$ is $(\d,\mathcal{G}(\d^{-1}))$-irreducible up to degree $s$ for all $\d>0$ for some growth function $\mathcal{G}$ depending only on $\mathcal{G}_{1}$ and $\mathcal{G}_{2}$.
    \end{prop}
    \begin{proof}
        Let $P\colon\R^{d_{1}+d_{2}}\to\R$ be a polynomial of degree at most $s$ and suppose that $$\omega_{\mathcal{F}_{1}}\times \omega_{\mathcal{F}_{2}}(\{(n_{1},n_{2})\in \Omega_{1}\times\Omega_{2}\colon \vert P(n_{1},n_{2})\vert<1\})\geq\d\omega_{\mathcal{F}_{1}}(\Omega_{1})\omega_{\mathcal{F}_{2}}(\Omega_{2}).$$
        By Fubini's Theorem, there exists an $\omega_{\mathcal{F}_{1}}$-measurable set $J\subseteq \Omega_{1}$ with $\omega_{\mathcal{F}_{1}}(J)\geq\d \omega_{\mathcal{F}_{1}}(\Omega_{1})/2$ such that for all $n_{1}\in J$, we have $\omega_{\mathcal{F}_{2}}(\{n_{2}\in\Omega_{2}\colon \vert P(n_{1},n_{2})\vert<1\})\geq\d\omega_{\mathcal{F}_{2}}(\Omega_{2})/2$. Since $\Omega_{2}$ is $(\d/2,\mathcal{G}_{2}(2\d^{-1}))$-irreducible up to degree $s$, we have that $\vert P(n_{1},n_{2})\vert\leq \mathcal{G}_{2}(2\d^{-1})$ for all $(n_{1},n_{2})\in J\times\Omega_{2}$. Since $\Omega_{1}$ is $(\d/2,\mathcal{G}_{1}(2\d^{-1}))$-irreducible up to degree $s$, for all $n_{2}\in\Omega_{2}$, we have that $\vert P(n_{1},n_{2})\vert\leq \mathcal{G}_{1}(2\d^{-1})\mathcal{G}_{2}(2\d^{-1})$ for all $n_{1}\in\Omega_{1}$. 
    \end{proof}

      \begin{prop}[Affine transforms of irreducible sets are irreducible]\label{irraffine}
     Let $d,s\in\N$.
     $\mathcal{G}$ be a growth function,  $\mathcal{F}=\{f_{1},\dots,f_{k}\}$ be a polynomial families in $\R^{d}$, and $\Omega\subseteq \mathcal{S}_{\mathcal{F}}$ be compact and $(\d,\mathcal{G}(\d^{-1}))$-irreducible up to degree $s$ for all $\d>0$. The for any  $b\in\R^{d}$ and bijective linear transformation $L\colon\R^{d}\to\R^{d}$ be a bijective linear transformation, the set $L(\Omega)+v$ is also $(\d,\mathcal{G}(\d^{-1}))$-irreducible up to degree $s$ for all $\d>0$ as a subset of $\mathcal{S}_{\mathcal{F}'}$, where $\mathcal{F}':=\{f(L^{-1}(\cdot-b))\colon f\in \mathcal{F}\}$.
         \end{prop}
  
  The proof of Proposition \ref{irraffine} is straightforward and is left to the interested readers.
  
  \subsection{Irreducibility for sets arising from simplexes}\label{s:odofj}
  Let $\Delta=\{x_{0},x_{1},\dots,x_{k}\}\subseteq\R^{d}$ be a simplex and $I\subseteq \{(i,j)\colon 1\leq i\leq j\leq k\}$. We say that a configuration of the form $(\bold{0},y_{1},\dots,y_{k})\in (\R^{d})^{k+1}$ is \emph{$I$-congruent to $\Delta$} if $y_{i}\cdot y_{j}=(x_{i}-x_{0})\cdot (x_{j}-x_{0})$ for all $(i,j)\in I$.    We use $\mathcal{F}_{\Delta,I}$ to denote the polynomial family 
   $$\mathcal{F}_{\Delta,I}:=\{y_{i}\cdot y_{j}=(x_{i}-x_{0})\cdot (x_{j}-x_{0})\colon (i,j)\in I\}$$
  in the variables $(y_{1},\dots,y_{k})\in \R^{dk}$. To simplify notations, we denote $\mathcal{S}_{\Delta,I}:=\mathcal{S}_{\mathcal{F}_{\Delta,I}}$ to be the set of zeros of $\mathcal{F}_{\Delta,I}$, and denote $\omega_{\Delta,I}:=\omega_{\mathcal{F}_{\Delta,I}}$ to be its Leray measure.
  We say that  $\mathcal{S}_{\Delta,I}$ is \emph{non-trivial} if $\omega_{\Delta,I}(\mathcal{S}_{\Delta,I})\neq 0$.
  
   We say that $1\leq i\leq k$ is an \emph{$I$-free} index if $I$ contains no elements of the form $(i,j)$ or $(j,i)$ for some $1\leq j\leq k$. Note that $\mathcal{S}_{\Delta,I}$ might be unbounded because of the existence of $I$-free indices. For $K>0$, we use $S_{\Delta,I,K}$ to denote the set of $(y_{1},\dots,y_{k})\in \mathcal{S}_{\Delta,I}$ such that $\vert y_{i}\vert\leq K$ for all $I$-free index $i$. Then $S_{\Delta,I,K}$ is a compact set.

Let $\e>0$.
We say that two  simplexes   $\Delta=\{x_{0},x_{1},\dots,x_{k}\}\subseteq\R^{d}$  and $\Delta'=\{x'_{0},x'_{1},\dots,x'_{k}\}\subseteq\R^{d}$ are \emph{$(I,\e)$-close} if $\vert (x_{i}-x_{0})\cdot (x_{j}-x_{0})-(x'_{i}-x'_{0})\cdot (x'_{j}-x'_{0})\vert<\e$ for all $(i,j)\in I$.

\begin{defn}
Let $d,k,s\in\N$.
    We say that $I\subseteq \{(i,j)\colon 1\leq i\leq j\leq k\}$ is \emph{$k$-good for irreducibility} if the following holds: let $d\gg_{k,s} 1$, $\Delta_{0}\subseteq (\R^{d})^{k+1}$  be a simplex with $\mathcal{S}_{\Delta_{0},I}$ being non-trivial. Let $K>0$ be sufficiently large depending on $\Delta_{0}$. Then there exists a growth function $\mathcal{G}$ depending only on $\Delta_{0},K,s$ such that for any $\d>0$, there exists $\e\gg_{\Delta_{0},\d,K,s} 1$ such that for all simplex $\Delta$ which is $(I,\e)$-close to $\Delta_{0}$, the set $S_{\Delta,I,K}$ is $(\d,\mathcal{G}(\d^{-1}))$-irreducible up to degree $s$ with respect to the measure $\omega_{\Delta,I}$.
    \end{defn}

The following is the main irreducible result we need to prove Theorem \ref{mained}:

  \begin{prop}\label{irrmain}
     Let $k\in\N, \ell\in\{1,2\}$ and suppose that $I'\subseteq \{(i,j)\colon 1\leq i\leq j\leq k\}$ is $k$-good for irreducibility. 
                \begin{enumerate}[(i)]
           \item The set $I:=I'\cup \{(i,k+1)\colon 1\leq i\leq k+1\}$ is $(k+1)$-good for irreducible.
      \item     Let $I:=I'\cup \{(i,k+1),(j,k+2)\colon 1\leq i\leq k+1,1\leq j\leq k+2, j\neq k+1\}$.
        Let $d,s\in\N$ with $d\gg_{k,s} 1$,  $\Delta_{0}=\{x_{0},\dots,x_{k+1}\}\subseteq (\R^{d})^{k+2}$ be a  simplex in $\R^{d}$ of dimension $k+1$ with $\mathcal{S}_{\Delta_{0},I}$ being non-empty, $\Delta'_{0}:=\{x_{0},\dots,x_{k}\}$, and $K>0$ be sufficiently large depending on $\Delta_{0}$. 
      Then there exist a growth function $\mathcal{G}$ depending on $\Delta_{0},K,s$ such that for any $\d>0$, there exists $\e\gg_{\Delta_{0},\d,K,s} 1$ such that
      for any simplex $\Delta=\{y_{0},\dots,y_{k},y_{k+1},y_{k+1}\}\subseteq (\R^{d})^{k+2}$  which is $(I,\e)$-close to $\tilde{\Delta}_{0}:=\{x_{0},\dots,x_{k},x_{k+1},x_{k+1}\}$, and any polynomial $P\colon (\R^{d})^{k+2}\to\R$ of degree at most $s$, if $\omega_{\Delta,I}(\{n\in S_{\Delta,I,K}\colon \vert P(n)\vert<1\})\geq\d\omega_{\Delta,I}(S_{\Delta,I,K})$, then $\vert P(n_{1},\dots,n_{k+2})\vert\leq \mathcal{G}(\d^{-1})$ for all $(n_{1},\dots,n_{k+2})\in S_{\Delta,I,K}$ with $\vert n_{k+1}-n_{k+2}\vert\leq \e$.
           \end{enumerate}
  \end{prop}

  As a consequence of Propositions \ref{irrsphere} and \ref{irrmain} (applied for part (i) for the case $I'=\{(i,j)\colon 1\leq i\leq j\leq k\}$ repeatedly),  we have 
  
  \begin{coro}\label{irrsimp}
      For any $k\in\N$, the set $I=\{(i,j)\colon 1\leq i,j\leq k\}$ is $k$-good for irreducibility. In particular,  for any simplex $\Delta\subseteq (\R^{d})^{k}$ with $d\gg_{k,s} 1$, we have that $\mathcal{S}_{\Delta}$ is $(\d,\mathcal{G}(\d^{-1}))$-irreducible up to degree $s$ for all $\d>0$ for some growth function $\mathcal{G}$ depending only on $\Delta$ and $s$.
  \end{coro}

  For part (ii) of  Proposition \ref{irrmain}, it is natural to ask if one can require $\vert P(n)\vert\leq \mathcal{G}(\d^{-1})$ for all $n\in S_{\Delta,I,K}$. However,  Proposition \ref{irrmain} in its current form is good enough for our purpose.

  The rest of the section is devoted to the proof of Proposition \ref{irrmain} (except Proposition \ref{irrgeo} at the end of the section).    The outline of the proof is similar to the one in Theorem D.1 of \cite{SunA}.
 Since the proofs for both parts of Proposition \ref{irrmain} have many similarities, we introduce some notations which allow us to handle the two parts simultaneously.
 
 Fix $\d>0$ and let $\e>0$ to be chosen later.
 Let $\ell\in\{1,2\}$, $I'':=I'\cup\{(i,k+1)\colon i\in\{1,\dots,k+1\}\}$, $I:=I'\cup\{(i,k+\ell')\colon i\in\{1,\dots,k,k+\ell'\}, 1\leq \ell'\leq \ell\}$,  and $\Delta:=\{y_{0},\dots,y_{k},y_{k+1},\dots,y_{k+1}\}\subseteq (\R^{d})^{k+1+\ell}$ which consists of $\ell$ copies of $y_{k+1}$  such that $\tilde{\Delta}:=\{y_{0},\dots,y_{k},y_{k+1}\}$ is $(I'',\e)$-close to $\Delta_{0}$.
 Let  $\Delta'$ be the $k$-dimensional simplex obtained from $\Delta$  by removing the last $\ell$ points (which is also $\tilde{\Delta}$ with the last point removed). Clearly, $\Delta'$ is $(I',\e)$-close to $\Delta'_{0}$.
 Since $I'$ is $k$-good for irreducibility, there exists a growth function $\mathcal{G}_{0}$ such that if $\e$ is sufficiently small depending $\Delta_{0},\d,K,s$, then the set  $S_{\Delta',I',K}$ is $(\d,\mathcal{G}_{0}(\d^{-1}))$-irreducible up to degree $s$ with respect to the measure $\omega_{\Delta',I'}$.
 
 Let $P\colon\R^{d(k+\ell)}\to\R$ be a polynomial of degree at most $s$ with 
  \begin{equation}\label{fda1}
  \omega_{\Delta,I}(\{n\in S_{\Delta,I,K}\colon \vert P(n)\vert<1\})\geq\d\omega_{\Delta,I}(S_{\Delta,I,K}).
  \end{equation}
  
  For part (i) of Proposition \ref{irrmain},
  it suffices to show that $\vert P(n)\vert\ll_{\Delta_{0},\d,K,s} 1$ for all $n\in S_{\Delta,I,K}$ (and the right hand side can be upgraded to the form $\mathcal{G}(\d^{-1})$ for some growth function depending only on $\Delta_{0},K,s$ since we can certainly require the implicit constant to depend monotonically on $\d^{-1}$).
  For part (ii) of Proposition \ref{irrmain}, it suffices to show that $\vert P(n_{1},\dots,n_{k+2})\vert\ll_{\Delta_{0},\d,K,s} 1$ for all $(n_{1},\dots,n_{k+2})\in S_{\Delta,I,K}$ with $\vert n_{k+1}-n_{k+2}\vert\ll_{\Delta_{0},\d,K,s} 1$. 
   In the rest of the proof, all the constants are allowed to dependent implicitly  on $\Delta_{0},\d,K,s$.

  First time readers are advised to force on the case when $\ell=1$. Since the proof for the general case is very similar to the case when $\ell=1$ until we reach (\ref{pppsss2}).

  We decompose the measure $\omega_{\Delta,I}$ as follows. 
  By the definition of $I$, we may assume that $\mathcal{F}_{\Delta,I}$ consists of the following polynomials in the variables $(x_{1},\dots,x_{k+\ell})$:
  \begin{itemize}
      \item $x_{i}\cdot x_{j}=\omega_{i,j}$  for all $(i,j)\in I'$;
      \item $x_{i}\cdot x_{k+\ell'}=\omega_{i,k+1}$ for all $1\leq i\leq k$ and $1\leq\ell'\leq \ell$;
      \item $x_{k+\ell'}\cdot x_{k+\ell'}=\omega_{k,k+1}$ for all $1\leq\ell'\leq \ell$.
  \end{itemize}
  where  $\omega_{i,j}\in\R$ are uniquely determined by $\Delta$. Clearly $\mathcal{F}_{\Delta,I}$ is a standard $(k+\ell)$-quadratic family.
  For $\x=(x_{1},\dots,x_{k})\in(\R^{d})^{k}$, let $\mathcal{F}_{\x}$ denote the polynomial family 
  $$\mathcal{F}_{\x}:=\{x_{k+\ell'}\cdot x_{k+\ell'}=\omega_{k+1,k+1}, x_{i}\cdot x_{k+\ell'}=\omega_{i,k+1}, 1\leq i\leq k, 1\leq\ell'\leq \ell\}$$
  in the variable $(x_{k+1},\dots,x_{k+\ell})$.
  Let $\mathcal{S}_{\mathcal{F}_{\x}}$ be the set of zeros of $\mathcal{F}_{\x}$ and $\omega_{\mathcal{F}_{\x}}$ be its Leray measure.  Denote $\n:=(n_{1},\dots,n_{\ell})\in(\R^{d})^{\ell}$.
  Then $(\x,\n)\in S_{\Delta,I,K}$ if and only if $\x\in S_{\Delta',I',K}$ and $\n\in \mathcal{S}_{\mathcal{F}_{\x}}$ provided that $K$ is sufficiently large depending on $\Delta_{0}$ and $\e$ is sufficiently small depending on $\Delta_{0},K$.
  Moreover, by Proposition \ref{prop:fubini} (where the involved partitions of variables can be checked easily to be admissible and thus regular by Proposition \ref{prop:fubini1}),
   \begin{equation}\label{fda2}
  \begin{split}
      \omega_{\Delta,I}(S_{\Delta,I,K})
      =\int_{S_{\Delta',I',K}}\omega_{\mathcal{F}_{\x}}(\mathcal{S}_{\mathcal{F}_{\x}})\,d\omega_{\Delta',I'}(\x)
  \end{split}
  \end{equation}
    and similarly
   \begin{equation}\label{fda3}
  \begin{split}
      \omega_{\Delta,I}(\{(\x,\n)\in S_{\Delta,I,K}\colon \vert P(\x,\n)\vert<1\})
      =\int_{S_{\Delta',I',K}}\d_{\x}\omega_{\mathcal{F}_{\x}}(\mathcal{S}_{\mathcal{F}_{\x}})\,d\omega_{\Delta',I'}(\x),
  \end{split}
  \end{equation}
where 
$$\d_{\x}:=\omega_{\mathcal{F}_{\x}}(\{\n\in\mathcal{S}_{\mathcal{F}_{\x}}\colon \vert P(\x,\n)\vert<1\})/\omega_{\mathcal{F}_{\x}}(\mathcal{S}_{\mathcal{F}_{\x}})$$
(set $\d_{\x}:=0$ if the denominator is zero). Note (\ref{fda1}) and (\ref{fda3}) implies that 
       \begin{equation}\label{fda33}
  \begin{split}
       \int_{S_{\Delta',I',K}}\d_{\x}\omega_{\mathcal{F}_{\x}}(\mathcal{S}_{\mathcal{F}_{\x}})\,d\omega_{\Delta',I'}(\x)\geq \d\omega_{\Delta,I}(S_{\Delta,I,K}).
  \end{split}
  \end{equation}
  
  For convenience denote $x_{i}=(x_{i,1},\dots,x_{i,d})$ and $n_{\ell'}=(n_{\ell',1},\dots,n_{\ell',d})$. Fix any $\x\in S_{\Delta',I',K}$ with $x_{1},\dots,x_{k}$ being linearly independent and suppose that $D(\x):=\det(x_{i,j})_{1\leq i,j\leq k}$ is nonzero. 
  Denote $n':=(n_{k+1},\dots,n_{d})$ and let $\psi_{\x,i}\colon \R^{d-k}\to\R$ be the map given by
  $$\psi_{\x,i}(n'):=\det\begin{bmatrix}
  x_{1,1} & \dots & x_{1,i-1} & \omega_{1,k+1}-\sum_{j=k+1}^{d}x_{1,j}n_{j} & x_{1,i+1} & \dots & x_{1,k}\\
  \dots & \dots & \dots &  \dots & \dots & \dots & \dots \\
  x_{k,1} & \dots & x_{k,i-1} & \omega_{k,k+1}-\sum_{j=k+1}^{d}x_{k,j}n_{j} & x_{k,i+1} & \dots & x_{k,k}
  \end{bmatrix}$$
  and let $\Psi_{\x}\colon \R^{d-k}\to\R^{d}$ be the map given by
  $$\Psi_{\x}(n'):=(D(\x)^{-1}\psi_{\x,1}(n'),\dots,D(\x)^{-1}\psi_{\x,k}(n'),n'):=n'B_{\x}+b_{\x}$$
  for some $(d-k)\times d$ matrix $B_{\x}$ and $b_{\x}\in\R^{d}$, and let $F_{\x}\colon\R^{d-k}\to\R$ be the map given by
  $$F_{\x}(n'):=\Psi_{\x}(n')\cdot \Psi_{\x}(n')-\omega_{k,k}=(n'B_{\x}+b_{\x})\cdot (n'B_{\x}+b_{\x})-\omega_{k,k}.$$
It is not hard to see that
  $\mathcal{S}_{\mathcal{F}_{\x}}$ is the set of elements of the form $(\Psi_{\x}(n'_{1}),\dots,\Psi_{\x}(n'_{\ell}))$ for some $n'_{1},\dots,n'_{\ell}\in \R^{d-m}$ with $F_{\x}(n'_{\ell'})=0$ for all $1\leq \ell'\leq \ell$. 
  
  We stop for a while to compute $B_{\x}B_{\x}^{T}$. 
  For $1\leq i\leq k<j\leq d$,
  let $c_{i,j}$ denote the determinant of the matrix obtained by replacing the $i$-th column of $(x_{\ell,\ell'})_{1\leq \ell,\ell'\leq k}$ by $(-x_{1,j},\dots,-x_{k,j})^{T}$. 
  Set $W_{\x}:=(c_{i,j})_{k+1\leq j\leq d,1\leq i\leq k}$. Then we have that $B_{\x}=[D(\x)^{-1}W_{\x},I_{(d-k)\times (d-k)}]$. So $B_{\x}B_{\x}^{T}=D(\x)^{-2}W_{\x}W_{\x}^{T}+I$.
  In particular, $B_{\x}B_{\x}^{T}$ is positive definite and has determinant at least 1.
 
  So there exists an invertible low triangular $(d-k)\times (d-k)$ matrix $L_{\x}$ such that $B_{\x}B_{\x}^{T}=L_{\x}L_{\x}^{T}$. Define
   $$v_{\x}:=-b_{\x}B_{\x}^{T}(B_{\x}B_{\x}^{T})^{-1} \text{ and } \lambda_{\x}:=(\omega_{k,k}-\vert b_{\x}(I-B_{\x}^{T}(B_{\x}B_{\x}^{T})^{-1}B_{\x})\vert^{2})_{+}^{1/2}.$$
   Let $\phi_{\x}\colon \R^{d-k}\to \R^{d-k}$ denote the map given by
  $\phi_{\x}(n'):=n' L_{\x}^{-1}+v_{\x}$.
  Then we have that $F_{\x}\circ \phi_{\x}(n')=n'\cdot n'-\lambda_{\x}^{2}$.
  So if $\lambda_{\x}>0$, then $\mathcal{S}_{\mathcal{F}_{\x}}$ is the set of elements of the form
  $(\Psi_{\x}\circ\phi_{\x}(\lambda_{\x}n'_{1}),\dots,\Psi_{\x}\circ\phi_{\x}(\lambda_{\x}n'_{\ell}))$  for some $n'_{\ell'}\cdot n'_{\ell'}=1$ for $1\leq \ell'\leq \ell$.
 %

\begin{lem}\label{llj}
If $\e$ is sufficiently small depending on $\Delta_{0},\d,K,s$, then 
   there exists some $\omega_{\Delta',I'}$-measurable set $J\subseteq S_{\Delta',I',K}$ with $\omega_{\Delta',I'}(J)\gg \omega_{\Delta',I'}(S_{\Delta',I',K})$, such that for all $\x\in J$, we have that $\omega_{\mathcal{F}_{\x}}(\mathcal{S}_{\mathcal{F}_{\x}})\gg 1$,
   $\lambda_{\x}\gg 1$,
    $x_{1},\dots,x_{k}$ are linearly independent, and $\d_{\x}\gg 1$.  
\end{lem}
\begin{proof}
Since we will work with multiple simplexes, we denote $\mathcal{F}_{\Delta',\x},\lambda_{\Delta,x}, \omega_{\Delta,i,j}$ instead of
$\mathcal{F}_{\x},\lambda_{x}, \omega_{i,j}$ to emphasize the dependence of these objects on the simplex $\Delta$.
	 Let $G(\x):=(x_{i}\cdot x_{j})_{1\leq i,j\leq k}$ and 
     $b_{\Delta}:=(\omega_{\Delta,1,k+1},\dots,\omega_{\Delta,k,k+1})$ (here $\omega_{\Delta,i,j}$ is the $\omega_{i,j}$ coming from $\Delta$).
    By Lemma \ref{wscc},  when $x_{1},\dots,x_{k}$ are linear independent, $\mathcal{S}_{\mathcal{F}_{\Delta',\x}}$ is the product of $\ell$ spheres whose radius is $r_{\Delta,\x}:=(\omega_{\Delta,k+1,k+1}-(b_{\Delta} G(\x)^{-1})\cdot b_{\Delta})_{+}^{1/2}$, and that
     \begin{equation}\label{pefjfw2}
     \omega_{\mathcal{F}_{\Delta',\x}}(\mathcal{S}_{\mathcal{F}_{\Delta',\x}})=\Bigl(\frac{\pi^{\frac{d-k}{2}}}{\Gamma(\frac{d-k}{2})\sqrt{\det(G(\x))}}r_{\Delta,\x}^{\frac{d-k-2}{2}}\Bigr)^{\ell}.
     \end{equation}

We first consider the case when $\Delta=\Delta_{0}$.
    Let $J_{R}$ denote the set of $\x\in S_{\Delta_{0}',I',K}$ such that $R^{-1}\leq\omega_{\mathcal{F}_{\Delta_{0}',\x}}(\mathcal{S}_{\mathcal{F}_{\Delta_{0}',\x}})\leq R$ and $\lambda_{\Delta_{0},\x}\geq R^{-1}$.
      By (\ref{pefjfw2}),  $\omega_{\mathcal{F}_{\Delta_{0}',\x}}(\mathcal{S}_{\mathcal{F}_{\Delta_{0}',\x}})=\infty\Leftrightarrow \det(G(\x))=0\Leftrightarrow x_{1},\dots,x_{k}$ are linearly dependent.  By Proposition \ref{ind0meas} (ii) (clearly $\mathcal{F}_{\Delta_{0}',\x}$ is an independent quadratic family), such $\x$ has zero $\omega_{\Delta_{0}',I'}$-measure. 
      On the other hand, it is not hard to see that $\lambda_{\Delta_{0},\x}=0$ implies that $\omega_{\mathcal{F}_{\Delta_{0}',\x}}(\mathcal{S}_{\mathcal{F}_{\Delta_{0}',\x}})=0$.
      Therefore,
      $$\int_{\lambda_{\Delta_{0},\x}=0 \text{ or } G(\x)=0}\omega_{\mathcal{F}_{\Delta_{0}',\x}}(\mathcal{S}_{\mathcal{F}_{\Delta_{0}',\x}})\,d\omega_{\Delta_{0}',I'}(\x)=0.$$
      So it follows from (\ref{fda2}) that
    \begin{equation}\nonumber
  \begin{split}
     \infty>\omega_{\Delta_{0},I}(S_{\Delta_{0},I,K})
      =\lim_{R\to\infty}\int_{J_{R}}\omega_{\mathcal{F}_{\Delta_{0}',\x}}(\mathcal{S}_{\mathcal{F}_{\Delta_{0}',\x}})\,d\omega_{\Delta_{0}',I'}(\x).
  \end{split}
  \end{equation}
So there exists $R>0$ depending on $\Delta_{0},\d, K$ such that 
  \begin{equation}\label{fad8}
  \begin{split}
   &\quad \int_{J_{R}}\omega_{\mathcal{F}_{\Delta_{0}',\x}}(\mathcal{S}_{\mathcal{F}_{\Delta_{0}',\x}})\,d\omega_{\Delta_{0}',I'}(\x)\geq (1-\frac{\d}{4})\omega_{\Delta_{0},I}(S_{\Delta_{0},I,K})
   \\&= (1-\frac{\d}{4})\int_{S_{\Delta_{0}',I',K}}\omega_{\mathcal{F}_{\Delta_{0}',\x}}(\mathcal{S}_{\mathcal{F}_{\Delta_{0}',\x}})\,d\omega_{\Delta_{0}',I'}(\x).
  \end{split}
  \end{equation}

Let $\mathcal{B}_{\e}$ denote the set of all $\tilde{\Delta}$ which is $(I',\e)$-close to  $\Delta_{0}$. Then  $S_{\Delta',I',K}$ is supported on a common compact set $B\subseteq (\R^{d})^{k}$ for all $\tilde{\Delta}\in \mathcal{B}_{1}$. So 
the maps \begin{equation}\label{pefjfw3}
     (\tilde{\Delta},\x)\mapsto \Bigl(\frac{\pi^{\frac{d-k}{2}}}{\Gamma(\frac{d-k}{2})\sqrt{\det(G(\x))}}r_{\Delta,\x}^{\frac{d-k-2}{2}}\Bigr)^{\ell} \text{ and } (\tilde{\Delta},\x)\mapsto \lambda_{\Delta,\x}
     \end{equation}
is continuous on $\mathcal{B}_{1}\times B$ and is uniformly continuous on the set $\{(\tilde{\Delta},\x)\in \mathcal{B}_{1}\times B, \det(G(\x))\geq r\}$ for all $r>0$.
For $\tilde{\Delta}\in \mathcal{B}_{\e}$ (including the case $\Delta=\Delta_{0}$), and let $J_{\Delta',R}$ be the set of $\x'\in S_{\Delta',I',K}$ such that $\vert \x'-\x\vert<\e$ for some $\x\in J_{2R}$. Then by (\ref{pefjfw2}) and the uniform continuity of the maps in (\ref{pefjfw3}), if $\e$ is sufficiently small depending on $\Delta_{0},\d,K,s$, then 
$R^{-1}\leq\omega_{\mathcal{F}_{\Delta',\x}}(\mathcal{S}_{\mathcal{F}_{\Delta',\x}})\leq R$ and $\lambda_{\Delta',\x}>R^{-1}$ for all $\x\in J_{\Delta',R}$.
In particular, $J_{\Delta'_{0},R}\supseteq J_{R}$.
So by (\ref{fad8}) and continuity, if $\e$ is sufficiently small depending on $\Delta_{0},\d,K,s$, then by (\ref{fda2}),
 $$\int_{J_{\Delta',R}}\omega_{\mathcal{F}_{\Delta',\x}}(\mathcal{S}_{\mathcal{F}_{\Delta',\x}})\,d\omega_{\Delta',I'}(\x)\geq (1-\d/2)\omega_{\Delta,I}(S_{\Delta,I,K})$$
and so
 \begin{equation}\label{fda34}
  \begin{split}
   \int_{S_{\Delta',I',K}\backslash J_{\Delta',R}}\omega_{\mathcal{F}_{\Delta',\x}}(\mathcal{S}_{\mathcal{F}_{\Delta',\x}})\,d\omega_{\Delta',I'}(\x)\leq \frac{\d}{2}\omega_{\Delta,I}(S_{\Delta,I,K}).
  \end{split}
  \end{equation}
Then 
  \begin{equation}\nonumber
  \begin{split}
     &\quad  \int_{J_{\Delta',R}}\d_{\x}\,d\omega_{\Delta',I'}(\x)
     \geq R^{-1}\int_{J_{\Delta',R}}\d_{\x}\omega_{\mathcal{F}_{\Delta',\x}}(\mathcal{S}_{\mathcal{F}_{\Delta',\x}})\,d\omega_{\Delta',I'}(\x)
     \\&\geq R^{-1}\Bigl(\d \omega_{\Delta,I}(S_{\Delta,I,K})-\int_{S_{\Delta',I',K}\backslash J_{\Delta',R}}\d_{\x}\omega_{\mathcal{F}_{\Delta',\x}}(\mathcal{S}_{\mathcal{F}_{\Delta',\x}})\,d\omega_{\Delta',I'}(\x)\Bigr)
     \\&\geq \frac{\d}{2R}\omega_{\Delta,I}(S_{\Delta,I,K})
      = \frac{\d}{2R}\int_{S_{\Delta',I',K}}\omega_{\mathcal{F}_{\Delta',\x}}(\mathcal{S}_{\mathcal{F}_{\Delta',\x}})\,d\omega_{\Delta',I'}(\x)
      \\&\geq  \int_{S_{\Delta',I',K}}\frac{\d}{2R^{2}}\,d\omega_{\Delta',I'}(\x),
  \end{split}
  \end{equation}
  where the second and third inequalities follow  from (\ref{fda33}) and (\ref{fda34}) respectively.
 So there exists a $\omega_{\Delta',I'}$-measurable subset $J$ of $J_{\Delta',R}$ with $\omega_{\Delta',I'}(J)\geq \frac{\d}{4R^{2}}\omega_{\Delta',I'}(S_{\Delta',I',K})$ such that $\d_{\x}\geq \frac{\d}{4R^{2}}$ for all $\x\in J$. 
Since $J$ is a subset of $J_{\Delta',R}$, we have that $\omega_{\mathcal{F}_{\Delta',\x}}(\mathcal{S}_{\mathcal{F}_{\Delta',\x}})\geq R^{-1}>0$.
Finally we may require $x_{1},\dots,x_{k}$ to be linearly independent for all $\x\in J$ by removing a set with zero $\omega_{\Delta',I'}$-measure
thanks to Proposition \ref{ind0meas} (ii). 
\end{proof}

  Let  $A_{\x,i}$ denote the upper left $i\times i$ sub matrix of $B_{\x}B_{\x}^{T}$ and let $E_{i}(\x):=\det(A_{\x,i})$. Let $$\mathcal{A}_{q}:=\{D(\x)^{j_{0}}E_{1}(\x)^{j_{1}/2}\dots E_{d-k}(\x)^{j_{d-k}/2}\colon j_{0},\dots,j_{d-k}\in\N_{0}, j_{0}+\dots+j_{d-k}\leq q\}$$ denote a family of functions in $\x$. We say that a function $g\colon(\R^{d})^{k}\to\R$ is a \emph{$q$-rational function of degree $s$} if $g(\x)=\lambda_{\x}^{q'}g_{1}(\x)/g_{2}(\x)$ for all $\x\in (\R^{d})^{k}$ with $g_{2}(\x)\neq 0$ for some $0\leq q'\leq q$, some polynomial $g_{1}$ of degree $s$ and some $g_{2}\in \mathcal{A}_{q}$.
  
   We take a closer look at $L_{\x}$.       
   Let $L_{\x,i}$ denote the upper left $i\times i$ sub matrix of $L_{\x}$. Since $L_{\x}$ is lower triangular, we have that $A_{\x,i}=L_{\x,i}L_{\x,i}^{T}$ for all $1\leq i\leq d-k$. From this it is not hard to show by induction that there exists $q=O(1)\in\N$ such that 
   all the entries of $L_{\x}$ as functions of $\x$ are $\mathcal{A}_{q}$-rational functions of degree $O(1)$, and moreover by considering the determinants of $A_{\x,i}=L_{\x,i}L_{\x,i}^{T}$ the $(i,i)$-th entry of $L_{\x}$ is $\sqrt{\frac{E_{i}(\x)}{E_{i-1}(\x)}}$ (where $E_{0}:=1$). Enlarging $q$ is necessary, we have that all the   entries of $L_{\x}^{-1}$ as functions of $\x$ are $\mathcal{A}_{q}$-rational functions of degree $O(1)$, with the inverse of the upper left entry of $L_{\x}^{-1}$  as a function of $\x$ is also $\mathcal{A}_{q}$-rational function. 
   
   On the other hand, it is not hard to see that all the entries of $B_{\x}, b_{\x},v_{\x}$ and the number $\lambda_{\x}$ 
   are  $\mathcal{A}_{q}$-rational function of degree $O(1)$ in the variable $\x$. Therefore,
   all the coefficients of the polynomial $\n'\mapsto P(\x,\Psi_{\x}\circ\phi_{\x}(\n'))$ as functions in $\x$ are $\mathcal{A}_{q}$-rational, where we write $\n':=(n'_{1},\dots,n'_{\ell})\in \R^{(d-k)\ell}$ and use $\Psi_{\x}\circ\phi_{\x}(\n')$ to denote $(\Psi_{\x}\circ\phi_{\x}(n'_{1}),\dots,\Psi_{\x}\circ\phi_{\x}(n'_{\ell}))$.
   %
  Let $n_{\ell'}'':=(n_{\ell',k+2},\dots,n_{\ell',d})$.
  By the long division algorithm (and again  enlarging $q$ if necessary), for all $\x$ with $x_{1},\dots,x_{k}$ being linearly independent and $\lambda_{\x}>0$, we may write
  \begin{equation}\label{gldv0}
  P(\x,\Psi_{\x}\circ\phi_{\x}(\n')):=\sum_{\ell'=1}^{\ell}(n_{\ell'}'\cdot n_{\ell'}'-\lambda_{\x}^{2})R_{\ell',2,\x}(n')+n_{\ell',k+1}R_{\ell',1,\x}(n_{\ell'}'')+R_{\ell',0,\x}(n_{\ell'}'')
  \end{equation}
  for some polynomials $R_{\ell',i,\x}$ of degree at most $O(1)$ with all coefficients as functions in $\x$ being $\mathcal{A}_{q}$-rational. 
  We may also assume without loss of generality that $R_{2,0,\x}(\bold{0})=0$ if $\ell=2$ since we may replace $R_{1,0,\x}, R_{2,0,\x}$ by $R_{1,0,\x}+R_{2,0,\x}(\bold{0}), R_{2,0,\x}-R_{2,0,\x}(\bold{0})$.   Then (\ref{gldv0}) implies that
   \begin{equation}\label{gldv}
  P(\x,\Psi_{\x}\circ\phi_{\x}(\lambda_{\x}\n')):=\sum_{\ell'=1}^{\ell}(n_{\ell'}'\cdot n_{\ell'}'-1)\lambda_{\x}^{2}R_{\ell',2,\x}(\lambda_{\x}n')+\lambda_{\x}n_{\ell',k+1}R_{\ell',1,\x}(\lambda_{\x}n_{\ell'}'')+R_{\ell',0,\x}(\lambda_{\x}n_{\ell'}'').
  \end{equation}
  
  %
  
   Let $\mathcal{S}$ denote the unit sphere in $\R^{d-k}$ with the spherical measure $\sigma$, and let the set $J$ be given by Lemma \ref{llj}.
 Then for all $\x\in J$, since $\lambda_{\x}\gg 1$,
  $$1\ll\d_{\x}=\frac{\omega_{\mathcal{F}_{\x}}(\{\n\in\mathcal{S}_{\mathcal{F}_{\x}}\colon \vert P(\x,\n)\vert<1\})}{\omega_{\mathcal{F}_{\x}}(\mathcal{S}_{\mathcal{F}_{\x}})}=\frac{\sigma(\{\n'\in\mathcal{S}^{\ell}\colon \vert P(\x,\Psi_{\x}\circ\phi_{\x}(\lambda_{\x}\n'))\vert<1\})}{\sigma(\mathcal{S})^{\ell}}.$$
  So by Propositions \ref{irrsphere} and \ref{irrprod},
  $\vert P(\x,\Psi_{\x}\circ\phi_{\x}(\lambda_{\x}\n'))\vert\ll 1$
  for all  $\n'\in \mathcal{S}^{\ell}$. 
  Then (\ref{gldv}) implies that  
   $\vert \sum_{\ell'=1}^{\ell}\lambda_{\x}n_{\ell',m+1}R_{\ell',1,\x}(\lambda_{\x}n_{\ell'}'')+R_{\ell',0,\x}(\lambda_{\x}n_{\ell'}'')\vert\ll 1$
  for all $\x\in J$ and  $\n'\in \mathcal{S}^{\ell}$. 
  Assume that 
  $$n_{\ell',k+1}R_{\ell',1,\x}(n'')+R_{\ell',0,\x}(n_{\ell'}''):=\sum_{\alpha=(\alpha_{k+1},\dots,\alpha_{d})\in\N_{0}^{d-k},\alpha_{k+1}\leq 1,\vert \alpha\vert\leq s} C_{\ell',\alpha}(\x){n'_{\ell'}}^{\alpha}$$
   for some $\mathcal{A}_{q}$-rational functions $C_{\ell',\alpha}(\x)$.
   
   \begin{lem}\label{smallcoe}
   We have that $\vert \lambda_{\x}^{\vert\alpha\vert}C_{\ell',\alpha}(\x)\vert\ll 1$     for all $\x\in J$.
   \end{lem}
   \begin{proof}
       It suffices to show that for any $d,s\in\N$, any polynomials $P_{1},P_{2}\colon\R^{d}\to\R$ of degree at most $s$ which is at most linear in the first coordinate. If $\vert P_{1}(n)+P_{2}(n')\vert\leq 1$ for all $n\cdot n=n'\cdot n'=1$, and if  $P_{2}(\bold{0})=0$ (recall that $R_{2,0,\x}(\bold{0})=0$ if $\ell=2$), then all the coefficients of $P_{1}$ and $P_{2}$ are bounded by $O_{d,s}(1)$. 
   
   Fix any $n'$ with $n'\cdot n'=1$, we deduce that there exists a constant $c\in\R$ such that $\vert P_{2}(n)-c\vert\leq 1$ for all $n\cdot n=1$. As a consequence of Proposition \ref{pnears0} and the long division algorithm, we may write
   $$P_{2}(n)=(n\cdot n-1)R(n)+E(n)+c$$
   for some polynomial $R$ of degree at most $s-2$ and some polynomial $E$ of degree at most $s$ with all of its coefficients bounded by $O_{d,s}(1)$.
   By the long division algorithm, we may also require $E$ to depend at most linear in the first coordinate, i.e.
   $$E(n_{1},\dots,n_{d})=n_{1}E'(n_{2},\dots,n_{d})+E''(n_{2},\dots,n_{d})$$
   for some polynomials $E$ and $E''$ of degree at most $s$ with all of their coefficients bounded by $O_{d,s}(1)$.
   On the other hand, by assumption,
   $$P_{2}(n_{1},\dots,n_{d})=n_{1}P_{2}'(n_{2},\dots,n_{d})+P_{2}''(n_{2},\dots,n_{d})$$
   for some polynomials $P_{2}'$ and $P_{2}''$ of degree at most $s$.
    So 
    $$(n\cdot n-1)R(n)=n_{1}Q'(n_{2},\dots,n_{d})+Q''(n_{2},\dots,n_{d}),$$
   where $Q':=P_{2}'-E'$ and $Q'':=P_{2}''-c-E''$. If $R\not\equiv 0$, then the $n_{1}$-degree on the left hand side is at least 2 while the $n_{1}$-degree on the right hand side is at most 1, a contradiction. So we must have that $R=Q'=Q''\equiv 0$. In other words, all the coefficients of $P_{2}-c$ are bounded by $O_{d,s}(1)$. 
   Since $P_{2}(\bold{0})=0$, we have that all the coefficients of $P_{2}$ are bounded by $O_{d,s}(1)$.
   
   Then for  any $n'\cdot n'=1$, we have $\vert P_{2}(n')\vert\leq O_{d,s}(1)$. So by assumption, $\vert P_{1}(n)\vert\leq \vert P_{2}(n')\vert+1\leq O_{d,s}(1)$ for all $n\cdot n=1$. A similar argument (for the case $c=0$) yields that 
   all the coefficients of $P_{1}$ are bounded by $O_{d,s}(1)$.
   \end{proof}

   By the construction of $J$, for all $\x\in J$, the vectors $x_{1},\dots,x_{k}$ are linearly dependent. So it follows from the Cauchy-Bonnet formula that 
   $D(\x),E_{1}(\x),\dots,E_{d-k}(\x)$ are nonzero. On the other hand, $\lambda_{\x}\gg 1$ by the construction of $J$. Therefore, for all $\x\in J$,    
   %
  we may write  $C_{\ell',\alpha}(\x):=\lambda_{\x}^{q_{\ell',\alpha}}Q_{\ell',\alpha}(\x)/Q'_{\ell',\alpha}(\x)$ for some $0\leq q_{\ell',\alpha}\leq q$, some  polynomial $Q_{\ell',\alpha}$ of degree $O(1)$ and some $Q'_{\ell',\alpha}\in\mathcal{A}_{q}$. 
   By compactness,   for all $\x\in S_{\Delta',I',K}$, we have that $\vert\x\vert\ll 1$ and that  all the entries of $B_{\x}$ are bounded by $O(1)$. Therefore, $\vert F(\x)\vert\ll 1$ for all $F\in\mathcal{A}_{q}$ and $\x\in S_{\Delta',I',K}$. So by Lemma \ref{smallcoe}, 
   $$\vert Q_{\ell',\alpha}(\x)\vert=\Bigl\vert \frac{C_{\ell',\alpha}(\x)Q'_{\ell',\alpha}(\x)}{\lambda_{\x}^{q_{\ell',\alpha}}}\Bigr\vert\ll \vert\lambda_{\x}^{-(q_{\ell',\alpha}+\vert\alpha\vert)}Q'_{\ell',\alpha}(\x)\vert\ll 1$$ for all $\x\in J$.
    Since $S_{\Delta',I',K}$ is $(\d',\mathcal{G}_{0}(\d'))$-irreducible up to degree $s$ for all $\d'>0$, we have that $\vert Q_{\ell',\alpha}(\x)\vert\ll  1$ for all $\x\in S_{\Delta',I',K}$. Let $H(\x):=\min\{F(\x)\colon F\in\mathcal{A}_{q}\}$.
      Then for all $\x\in S_{\Delta',I',K}$ with 
      $H(\x)\neq 0$ and for all $\n'\in \mathcal{S}^{\ell}$, it follows from (\ref{gldv}) that
       \begin{equation}\label{dapjnf}
      \begin{split}
     &\quad  \vert H(\x)P(\x,\Psi_{\x}\circ\phi_{\x}(\lambda_{\x}\n'))\vert
      =\vert H(\x)\vert\cdot\Bigl\vert \sum_{\ell'=1}^{\ell}\lambda_{\x}n_{\ell',k+1}R_{\ell',1,\x}(\lambda_{\x}n_{\ell'}'')+R_{\ell',0,\x}(\lambda_{\x}n_{\ell'}'')\Bigr\vert
      \\&=\vert H(\x)\vert\cdot\Bigl\vert\sum_{\ell'=1}^{\ell}\sum_{\alpha=(\alpha_{k+1},\dots,\alpha_{d})\in\N_{0}^{d-k},\alpha_{k+1}\leq 1,\vert \alpha\vert\leq s} \lambda_{\x}^{q_{\ell',\alpha}+\vert\alpha\vert}\frac{Q_{\ell',\alpha}(\x)}{Q'_{\ell',\alpha}(\x)}{n_{\ell'}'}^{\alpha}\Bigr\vert
      \ll 1,
      \end{split}
      \end{equation}
     where we used the trivial upper bound $\omega_{k+1,k+1}^{1/2}$ for $\lambda_{\x}$. 
     It is clear that (\ref{dapjnf}) also holds when $H(\x)=0$. Therefore, we have that
       $\vert H(\x)P(\x,\n)\vert\ll 1$ for all $(\x,\n)\in S_{\Delta,I,K}$.
      
      By a similar argument, we may also show that for any permutations $\sigma\colon\{1,\dots,k\}\to\{1,\dots,k\}$ and $\theta\colon\{1,\dots,d\}\to\{1,\dots,d\}$, we have  
      \begin{equation}\label{pppsss}
      \text{ $\vert H(\x_{\sigma,\theta})P(\x,\n)\vert\ll 1$ for all $(\x,\n)\in S_{\Delta,I,K}$,}
      \end{equation}
      where $\x_{\sigma,\theta}:=(x'_{\sigma(1)},\dots,x'_{\sigma(k)})$ and $x'_{\sigma(i)}:=(x_{\sigma(i),\theta(1)},\dots,x_{\sigma(i),\theta(d)})$ for $1\leq i\leq k$.

       The next step is to show that 
       $\vert P(\x,\n)\vert$ is small by applying (\ref{pppsss}) for  some appropriate $\sigma$ and $\theta$.
      Fix $\x\in S_{\Delta',I',K}$ and denote $G(\x):=(x_{i}\cdot x_{j})_{1\leq i,j\leq k}$. By the Cauchy-Bonnet formula, there exists $I_{0}\subseteq \{1,\dots,d\}$ with $\vert I_{0}\vert=k$ such that the determinant of the matrix $(x_{i,j})_{1\leq i\leq k, j\in I_{0}}$    
      is $\gg \det (G(\x))^{O(1)}$. By the flexibility of (\ref{pppsss}) under the permutation $\theta$, we may assume without loss of generality that $I_{0}=\{1,\dots,k\}$. Then we have that $\vert D(\x)\vert\gg \det (G(\x))^{O(1)}$.

     \begin{lem}\label{fewoofc}
         Let $d,m\in\N$, $A$ be a $m\times d$ matrix. For $1\leq i\leq m$, let $A_{i}$ denote the $(m-1)\times d$ matrix obtained by removing the $i$-th row  from $A$. Then
         $$\sum_{i=1}^{m}\det(A_{i}A_{i}^{T})\gg \det(AA^{T})^{\frac{2(d-1)}{d}}.$$
     \end{lem}
     \begin{proof}
             Denote $\lambda_{1},\dots,\lambda_{m}$ to be the eigenvalues of $AA^{T}$ (which are non-negative since $AA^{T}$ is positive definite), then
         $$\det(tI-AA^{T})=(t-\lambda_{1})\dots (t-\lambda_{m}).$$
         Comparing the linear terms on both sides, we have that
         $$\sum_{i=1}^{m}\det(A_{i}A_{i}^{T})=\sum_{i=1}^{m}\prod_{1\leq j\leq m, j\neq i}\lambda_{j},$$
         the right hand side of which is $\gg_{m}(\lambda_{1}\dots\lambda_{m})^{\frac{m-1}{m}}=\det(AA^{T})^{\frac{2(d-1)}{d}}$. 
     \end{proof}
    
    Recall that $\det(B_{\x}B_{\x}^{T})\geq 1$. 
        For non-empty $I_{0}\subseteq \{1,\dots,k\}$, let $B_{\x,I_{0}}$ denote the $\vert I_{0}\vert\times d$ matrix obtained by taking the $i$-th row from $B_{\x}$ for all $i\in I_{0}$. By repeatedly applying 
    Lemma  \ref{fewoofc}, we may find a sequence $\{1,\dots,d-k\}=I_{d-k}\supseteq I_{d-k-1}\supseteq\dots\supseteq I_{1}$ with $\vert I_{i}\vert=i$ such that $\det(B_{\x,I_{i}}B_{\x,I_{i}}^{T})\gg 1$ for all $1\leq i\leq d-k$. By the flexibility of (\ref{pppsss}) under permutation $\sigma$, we may assume without loss of generality that $I_{i}=\{1,\dots,i\}$ for all $1\leq i\leq d-k$. Then $\vert E_{i}(\x)\vert\gg 1$ for all $1\leq i\leq d-k$.
    
    In conclusion, we have that $H(\x_{\sigma,\theta})\gg \det(G(\x))^{t}$ for some $\sigma$ and $\theta$ and $t=O(1)$.
    Now by (\ref{pppsss}), we have that  
      \begin{equation}\label{pppsss2}
      \text{ $\det(G(\x))^{t}\cdot\vert P(\x,\n)\vert\ll 1$ for all $(\x,\n)\in S_{\Delta,I,K}$.}
      \end{equation}
     
      Our final step is to remove the dependent on $\det(G(\x))^{t}$ on the left hand side of (\ref{pppsss2}). To achieve this, we apply another decomposing of $\omega_{\Delta,I}$.
     
     Note that if we switch the order of the variables $(\x,\n)$ to $(\n,\x)$, then $\mF_{\Delta,I}$ is still a standard $(k+\ell)$-quadratic family. 
           Let $\mathcal{F}':=\{n\cdot n=\omega_{k+1,k+1}\}$ be a polynomial family in the variable $n\in\R^{d}$. For each $(n_{1},\dots,n_{\ell'})\in\R^{d\ell'}, 1\leq \ell'\leq \ell$, let $\mathcal{F}'_{(n_{1},\dots,n_{\ell'})}$ denote the polynomial family in the variables $(x_{1},\dots,x_{k})$ consisting of the following functions:
           \begin{itemize}
               \item $x_{i}\cdot x_{j}=\omega_{i,j}$ for $(i,j)\in I'$;
               \item $x_{i}\cdot n_{\ell''}=\omega_{i,k+1}$ for $1\leq i\leq k$ and $1\leq \ell''\leq \ell'$.
           \end{itemize}
           Let $\mathcal{S}_{\mathcal{F}'}$ denote the set of zeros of $\mathcal{F}'$ and let $\omega_{\mathcal{F}'}$  denote its Leray measure. Define $\mathcal{S}_{\mathcal{F}'_{\n}}$  and $\omega_{\mathcal{F}'_{\n}}$ similarly.  
     Then by Proposition \ref{prop:fubini} (where the involved new partitions of variables can be checked easily to be admissible and thus regular by Proposition \ref{prop:fubini1}),
     $$\int_{S_{\Delta,I,K}} F\,d\omega_{\Delta,I}=C_{0}\int_{\mathcal{S}_{\mathcal{F}'}^{\ell}}\int_{S_{\mathcal{F}'_{\n},K}}F(\x,\n)\,d\omega_{\mathcal{F}'_{\n}}(\x)\,d\omega_{\mathcal{F}'}^{\ell}(\n)$$
     for all bounded  measure function $F$ for some constant $C_{0}>0$ depending only on $k$ and $I'$, where $S_{\mathcal{F}'_{\n},K}$ is the set of $(x_{1},\dots,x_{k})\in\mathcal{S}_{\mathcal{F}'_{n}}$ such that $\vert x_{i}\vert\leq K$ for all $1\leq i\leq k$ which is $I$-free. 
          
     We record some translation invariance property.
      Note that $\mathcal{S}_{\mathcal{F}'}$ is the sphere of radius $\omega_{k+1,k+1}^{1/2}$ centered at the origin.
    So for any $(n_{1},\dots,n_{\ell}),$ $(n'_{1},\dots,n'_{\ell})\in \mathcal{S}_{\mathcal{F}'}$, there exists a rotation $U\colon\R^{d}\to\R^{d}$ with $U(n_{1})=n'_{1}$. On the other hand, for  any $(x_{1},\dots,x_{k+\ell})\in \mathcal{S}_{\Delta,I}$ and rotation $U\colon\R^{d}\to\R^{d}$, let 
    $\tilde{U}(x_{1},\dots,x_{k+\ell}):=(U(x_{1}),\dots,U(x_{k+\ell}))$. It is clear that $\tilde{U}(S_{\Delta,I,K})=S_{\Delta,I,K}$.
   
      
      When $\ell=1$, we first fix
      $n:=(0,\dots,0,\omega_{k+1,k+1}^{1/2})\in \mathcal{S}_{\mathcal{F}'}$.
     Let $y_{i}\in\R^{d-1}$ denote the first $d-1$ coordinates $x_{i}$ for $1\leq i\leq k$, and denote $\y:=(y_{1},\dots,y_{k})$.  Then $\x\in S_{\mathcal{F}'_{n},K}$ if and only if the following holds:
     \begin{itemize}
     	\item $x_{i,d}=\omega_{i,k+1}\omega_{k+1,k+1}^{-1/2}$ for all $1\leq i\leq k$;\footnote{Note that $\vert x_{i,d}\vert\leq K$ provided that $K$ is sufficiently large depending on $\Delta_{0}$ and if  $\e$ is sufficiently small depending on $\Delta_{0}$ and $K$.}
         \item $y_{i}\cdot y_{j}=\omega_{i,j}-\omega_{i,k+1}\omega_{j,k+1}\omega_{k+1,k+1}^{-1}$ for all $(i,j)\in I'$; 
         \item $\vert y_{i}\vert\leq K-\omega_{i,k+1}^{2}\omega_{k+1,k+1}^{-1}$ for all $I$-free variable $1\leq i\leq k$.
     \end{itemize}
     
     
        When $\ell=2$, 
        we first fix $n_{1},n_{2}\in\mathcal{S}_{\mathcal{F}'}$ of the form 
        $n_{1}:=(0,\dots,0,\omega_{k+1,k+1}^{1/2})$, $n_{2}:=(0,\dots,0,\omega_{k+1,k+1}^{1/2}\sin\theta,\omega_{k+1,k+1}^{1/2}\cos\theta)$ for some $\theta\in [-C,C]$ and for all $\x\in S_{\mathcal{F}'_{\n},K}$.
               Let $y_{i}\in\R^{d-1}$ denote the first $d-2$ coordinates $x_{i}$ for $1\leq i\leq k$, and denote $\y:=(y_{1},\dots,y_{k})$.  Then $\x\in S_{\mathcal{F}'_{n},K}$ if and only if the following holds:
     \begin{itemize}
     	\item $x_{i,d-1}=\omega_{i,k+1}\omega_{k+1,k+1}^{-1/2} \tan\frac{\theta}{2}, x_{i,d}=\omega_{i,k+1}\omega_{k+1,k+1}^{-1/2}$ for all $1\leq i\leq k$;\footnote{Note that $\vert x_{i,d-1}\vert, \vert x_{i,d}\vert\leq K$ provided that $K$ is sufficiently large depending on $\Delta_{0}$ and if  $\e, C$ are sufficiently small depending on $\Delta_{0}$ and $K$.}
         \item $y_{i}\cdot y_{j}=\omega_{i,j}-(\cos\frac{\theta}{2})^{-2}\omega_{i,k+1}\omega_{j,k+1}\omega_{k+1,k+1}^{-1}$ for all $(i,j)\in I'$; 
         \item $\vert y_{i}\vert\leq K-(\cos\frac{\theta}{2})^{-2}\omega_{i,k+1}^{2}\omega_{k+1,k+1}^{-1}$ for all $I$-free variable $1\leq i\leq k$.
     \end{itemize}
     

     In both cases, $\x\in S_{\mathcal{F}'_{n},K}$ if $x_{i,d+1-\ell},\dots,x_{i,d}, 1\leq i\leq k$ are some fixed constants and $\y$ belongs to $S_{\Delta'',I',K/2}$ for some $k$-dimensional simplex $\Delta''$ in $\R^{d-\ell}$  which depends continuously on $\Delta$ and $\theta$.
     Let $\phi\colon (\R^{d-\ell})^{k}\to (\R^{d})^{k}$ be the map given by
     $$\phi(y_{1},\dots,y_{k}):=(y_{1},x_{1,d+1-\ell},\dots,x_{1,d},\dots,y_{k},x_{k,d+1-\ell},\dots,x_{k,d})$$
     with $x_{i,d+1-\ell},\dots,x_{i,d}$ be the constants described above. 
     It then follows from  (\ref{pppsss2}) that $\vert P(\phi(\y),\n)\vert\ll \det(G(\phi(\y)))^{-t}\leq \det(G(\y))^{-t}$ for all $\y\in S_{\Delta'',I',K/2}$, where the last inequality follows from the Cauchy-Bonnet formula.  Since $\Delta''$ depends continuously on $\Delta$ (and on $\theta$ if $\ell=2$).  
     By Proposition \ref{ind0meas} (ii), the set of $\y\in S_{\Delta_{0}'',I',K/2}$ with $\det(G(\y))=0$ (i.e. with $y_{1},\dots,y_{k}$ being linearly independent) has zero $\omega_{\Delta_{0}'',I'}$-measure. By the monotone convergence theorem, there exists $\e'\gg 1$ such that the set $\y\in S_{\Delta_{0}'',I',K/2}$ with $\det(G(\y))>\e'$ has $\omega_{\Delta_{0}'',I'}$-measure $\gg 1$. By continuity (and shrink $\e'$ if necessary), we may assume that 
     the set 
       $$J:=\{\y\in S_{\Delta'',I',K/2}\colon \vert\det(G(\y))\vert>\e'\},$$
       satisfies $\omega_{\Delta'',I'}(J)\gg \omega_{\mathcal{F}'_{n}}(S_{\Delta'',I',K/2})$ provided that $\e$ and $C$ are sufficiently small depending on $\Delta_{0},\d,K,s$. 
       Then $\vert P(\phi(\y),\n)\vert\ll \det(G(\phi(\y)))^{-t}\ll 1$ for all $\y\in J$. 
       Applying the assumption that $I'$ is $k$-good for irreducibility to the set $S_{\Delta'',I',K}$ and the map $P(\phi(\cdot),n)$, if $\e$ is sufficiently small depending on $\Delta_{0},\d,K,s$, then $\vert P(\phi(\y),\n)\vert\ll 1$ for all $\y\in S_{\Delta'',I',K/2}$ and thus $\vert P(\x,\n)\vert\ll 1$ for all $\x\in \mathcal{S}_{\mathcal{F}'_{\n}}$.
       
         In the case $\ell=1$,
     by rotation invariance, we have $\vert P(\x,\n)\vert\ll 1$ for any $\n\in\mathcal{S}_{\mathcal{F}'}$  not just for the special case   $n_{1}=(0,\dots,0,$ $\omega_{k+1,k+1}^{1/2})$.
        So the $\vert P(\x,\n)\vert\ll 1$ for all $(\x,\n)\in S_{\Delta,I,K/2}$ and thus for all $(\x,\n)\in S_{\Delta,I,K}$ by interpolation on the $I$-free indices. This completes the proof of part (i) of Theorem \ref{irrmain}.
    
     In the case $\ell=2$,
     by rotation invariance, we have $\vert P(\x,\n)\vert\ll 1$ for any $\n\in\mathcal{S}_{\mathcal{F}'}$ with $\vert n_{1}-n_{2}\vert\ll 1$ not just for the special case   $n_{1}=(0,\dots,0,\omega_{k+1,k+1}^{1/2})$, $n_{2}=(0,\dots,0,\omega_{k+1,k+1}^{1/2}\sin\theta,$ $\omega_{k+1,k+1}^{1/2}\cos\theta)$.
        So the $\vert P(\x,\n)\vert\ll 1$ for all $(\x,\n)\in S_{\Delta,I,K/2}$ with $\vert n_{1}-n_{2}\vert\ll 1$. This completes the proof of part (ii) of Theorem \ref{irrmain} since the requirement $(\x,\n)\in S_{\Delta,I,K/2}$ can be released to $(\x,\n)\in S_{\Delta,I,K}$ by interpolation on the $I$-free indices.

        \

We end this section with the irreducible property for the geometric measure.

  \begin{prop}\label{irrgeo}
       Let $d,k,s\in\N$ with $d\gg_{k,s} 1$. 
       Let $\mathcal{F}_{k,\perp}:=\{n_{i}\cdot n_{j}=0\colon 1\leq i<j\leq k\}$ be a polynomial family in the variables $(n_{1},\dots,n_{k})\in(\R^{d})^{k}$.  
       Let $\mathcal{S}_{k,\perp}$ be the set of zeros of $\mathcal{F}_{k,\perp}$ and $\omega_{k,\perp}$ be its Leray measure. Let $S_{k,\perp,1}:=\mathcal{S}_{k,\perp}\cap B_{d}(1)^{k}$.
       There exists a growth function $\mathcal{G}=\mathcal{G}_{d}$  such that the set $S_{k,\perp,1}$ is $(\d,\mathcal{G}(\d^{-1}))$-irreducible up to degree $s$ for all $\d>0$ with respect to $\omega_{k,\perp}$.
  \end{prop}
  
   \begin{proof}
The proof of Proposition \ref{irrgeo} is similar to that of Proposition \ref{irrmain}.
When $k=1$, the conclusion follows from Proposition \ref{irrbox}. Now we assume that  
 there exists a growth function $\mathcal{G}=\mathcal{G}_{d}$  such that the set $S_{k,\perp,1}$ is $(\d,\mathcal{G}(\d^{-1}))$-irreducible up to degree $s$ for all $\d>0$ with respect to $\omega_{k,\perp}$. 
We show that for any $\d>0$ and any polynomial  $P\colon\R^{d(k+1)}\to\R$  of degree at most $s$ with 
  \begin{equation}\label{fda1h}
  \omega_{k+1,\perp}(\{n\in S_{k+1,\perp,1}\colon \vert P(n)\vert<1\})\geq\d\omega_{k+1,\perp}(S_{k+1,\perp,1}),
  \end{equation}
we have that $\vert P(n)\vert\ll_{\d,s} 1$ for all $n\in S_{k+1,\perp,1}$.

  In the rest of the proof, all constants are allowed to depend implicitly on $\d,d,s$.
  For $\x=(x_{1},\dots,x_{k})\in\R^{dk}$, let $\mathcal{F}_{\x}$ denote the polynomial family 
  $$\mathcal{F}_{\x}:=\{x_{i}\cdot x_{k+1}=0, 1\leq i\leq k\}$$
  in the variable $x_{k+1}$.
  Let $\mathcal{S}_{\mathcal{F}_{\x}}$ be the set of zeros of $\mathcal{F}_{\x}$ and $\omega_{\mathcal{F}_{\x}}$ be its Leray measure. 
   Let $S_{\mathcal{F}_{\x},1}:=\mathcal{S}_{\mathcal{F}_{\x}}\cap B_{d}(1)$.
  Then $(\x,n)\in S_{k+1,\perp,1}$ if and only if $\x\in S_{k+1,\perp,1}$ and $n\in S_{\mathcal{F}_{\x},1}$.  Moreover, it follows from Proposition \ref{prop:fubini} (where the involved partitions of variables can be checked easily to be admissible and thus regular by Proposition \ref{prop:fubini1})  that
   \begin{equation}\label{fda2h}
  \begin{split}
      \omega_{k+1,\perp}(S_{k+1,\perp,1})
      =\int_{S_{k,\perp,1}}\omega_{\mathcal{F}_{\x}}(S_{\mathcal{F}_{\x},1})\,d\omega_{k,\perp}(\x)
  \end{split}
  \end{equation}
    and similarly
   \begin{equation}\label{fda3h}
  \begin{split}
      \omega_{k+1,\perp}(\{(\x,n)\in S_{k,\perp,1}\colon \vert P(\x,n)\vert<1\})
      =\int_{S_{k,\perp,1}}\d_{\x}\omega_{\mathcal{F}_{\x}}(S_{\mathcal{F}_{\x},1})\,d\omega_{k,\perp}(\x),
  \end{split}
  \end{equation}
where  
$$\d_{\x}:=\omega_{\mathcal{F}_{\x}}(\{\n\in S_{\mathcal{F}_{\x},1}\colon \vert P(\x,n)\vert<1\})/\omega_{\mathcal{F}_{\x}}(S_{\mathcal{F}_{\x},1})$$
(set $\d_{\x}:=0$ if the denominator is zero).  By (\ref{fda1h}) and (\ref{fda3h}), we have
 \begin{equation}\label{fda33h}
  \begin{split}
     \int_{S_{k,\perp,1}}\d_{\x}\omega_{\mathcal{F}_{\x}}(S_{\mathcal{F}_{\x},1})\,d\omega_{k,\perp}(\x)\geq \d\omega_{k+1,\perp}(S_{k+1,\perp,1}).
  \end{split}
  \end{equation}


  For convenience denote $x_{i}=(x_{i,1},\dots,x_{i,d})$ and $n=(n_{1},\dots,n_{d})$. Fix any $\x\in S_{k,\perp,1}$ with $x_{1},\dots,x_{k}$ being linearly independent and suppose that $D(\x):=\det(x_{i,j})_{1\leq i,j\leq k}$ is nonzero. 
  Denote $n':=(n_{k+1},\dots,n_{d})$ and let $\psi_{\x,i}\colon \R^{d-k}\to\R$ be the map given by
  $$\psi_{\x,i}(n'):=\det\begin{bmatrix}
  x_{1,1} & \dots & x_{1,i-1} & -\sum_{j=k+1}^{d}x_{1,j}n_{j} & x_{1,i+1} & \dots & x_{1,k}\\
  \dots & \dots & \dots &  \dots & \dots & \dots & \dots \\
  x_{k,1} & \dots & x_{k,i-1} & -\sum_{j=k+1}^{d}x_{k,j}n_{j} & x_{k,i+1} & \dots & x_{k,k}
  \end{bmatrix}$$
  and let $\Psi_{\x}\colon \R^{d-k}\to\R^{d}$ be the map given by
  $$\Psi_{\x}(n'):=(D(\x)^{-1}\psi_{\x,1}(n'),\dots,D(\x)^{-1}\psi_{\x,k}(n'),n'):=n'B_{\x}$$
  for some $(d-k)\times d$ matrix $B_{\x}$.     Then $x_{i}\cdot n=0$ for all $1\leq i\leq k$ if and only if 
  $n_{i}=D(\x)^{-1}\psi_{\x,i}(n')$ for all $1\leq i\leq k$, where we write $n':=(n_{k+1},\dots,n_{d})$.
  So $\mathcal{S}_{\mathcal{F}_{\x}}$ is the set of elements of the form $\Psi_{\x}(n')$ for some $n'\in \R^{d-m}$ and $S_{\mathcal{F}_{\x},1}=\Psi_{\x}(\R^{d-m})\cap B_{d}(1)$.

 Similar to the proof of Proposition \ref{irrmain}, $B_{\x}B_{\x}^{T}$ is positive definite and has determinant at least 1. It is also clear that $B_{\x}B_{\x}^{T}$ has determinant at most $D(\x)^{-c}$ for some $c\in\N$ depending only on $k$. Enlarging $c$ if necessary, we have that  the smallest eigenvalue of $B_{\x}B_{\x}^{T}$ is at least 1 and the largest eigenvalue of $B_{\x}B_{\x}^{T}$ is at most $D(\x)^{-c}$. Again enlarging $c$ if necessary, we have that 
  $B_{d-k}(D(\x)^{c})\subseteq\Psi_{\x}^{-1}(B_{d}(1))\subseteq B_{d-k}(1)$.

\begin{lem}\label{lljh}
There exists some $\omega_{k,\perp}$-measurable $J\subseteq S_{k,\perp,1}$ with $\omega_{k,\perp}(J)\gg \omega_{k,\perp}(S_{k,\perp,1})$ such that for all $\x\in J$, we have that $x_{1},\dots,x_{k}$ are linearly independent, $\vert D(\x)\vert\gg 1$, and $\d_{\x}\gg 1$.  
\end{lem}

\begin{proof}[Sketch of the proof]
Since one can show that $D$ is not constant zero on $S_{k,\perp,1}$, it follows from the induction hypothesis that the
   set of $\x\in S_{k,\perp,1}$  for $D(\x)=0$ has  zero $\omega_{k,\perp}$-measure. Also by (\ref{fda2h}), the set of $\x\in S_{k,\perp,1}$  for which $\omega_{\mathcal{F}_{\x}}(S_{\mathcal{F}_{\x,1}})=\infty$ has zero $\omega_{k,\perp}$-measure. 
    In conclusion, we have that
      \begin{equation}\label{fspkpf}
  \begin{split}
\int_{\omega_{\mathcal{F}_{\x}}(S_{\mathcal{F}_{\x,1}})=0 \text{ or } 1 \text{ or } D(\x)=0}\omega_{\mathcal{F}_{\x}}(S_{\mathcal{F}_{\x,1}})\,d\omega_{\Delta_{0}',I'}(\x)=0.
  \end{split}
  \end{equation}
  From (\ref{fda33h}) and (\ref{fspkpf}), one can complete the proof of Lemma \ref{lljh} by using a simplified version of the proof of   Lemma \ref{llj}. We leave the details to the interested readers.
  \end{proof}

   We say that a function $g\colon(\R^{d})^{k}\to\R$ is a \emph{$q$-rational function of degree $s$} if $g(\x)=g_{1}(\x)/D(\x)^{q}$ for all $\x\in (\R^{d})^{k}$ with $D(\x)\neq 0$ for some  polynomial $g_{1}$ of degree $s$.
  It is not hard to see that all the entries of $B_{\x}$ 
   are  $q$-rational function of degree $O(1)$ in the variable $\x$. Therefore,
   all the coefficients of the polynomial $n'\mapsto P(\x,\Psi_{\x}(n'))$ as functions in $\x$ are $q$-rational.
      
 Let the set $J$ be given by Lemma \ref{lljh}.  
 Then for all $\x\in J$, we have
  $$1\ll\d_{\x}=\frac{\omega_{\mathcal{F}_{\x}}(\{n\in S_{\mathcal{F}_{\x},1}\colon \vert P(\x,n)\vert<1\})}{\omega_{\mathcal{F}_{\x}}(S_{\mathcal{F}_{\x},1})}=\frac{m_{d-k}(\{n'\in \Psi_{\x}^{-1}(B_{d}(1))\colon \vert P(\x,\Psi_{\x}(n'))\vert<1\})}{m_{d-k}(\Psi_{\x}^{-1}(B_{d}(1)))}.$$
  Since $\Psi_{\x}^{-1}(B_{d}(1))$ is an ellipsoid,
  Under a suitable determinant-1 linear transformation $\phi\colon \R^{d}\to\R^{d}$, we have that $\phi\circ \Psi_{\x}^{-1}(B_{d}(1))$ is a ball, which is contained in a box of size comparable to $\phi\circ \Psi_{\x}^{-1}(B_{d}(1))$ (the complexity of $\phi$ does not matter). So by Propositions \ref{irrbox} and \ref{irraffine}, we have that $\vert P(\x,\Psi_{\x}\circ\phi(z))\vert\ll 1$ for all $z\in \phi\circ \Psi_{\x}^{-1}(B_{d}(1))$, or equivalently, 
  $\vert P(\x,\Psi_{\x}(n'))\vert\ll 1$
  for all  $n'\in \Psi_{\x}^{-1}(B_{d}(1))$. 
  Since $B_{d-k}(D(\x)^{c})\subseteq\Psi_{\x}^{-1}(B_{d}(1))$, by polynomial interpolation, we deduce that  $\vert P(\x,\Psi_{\x}(n'))\vert\ll D(\x)^{-c'}$
  for all  $\vert n'\vert\leq 1$ for some $c'$ depending only on $k$ and $s$.
  
  Assume that 
  $$P(\x,\Psi_{\x}(n')):=\sum_{\alpha=(\alpha_{k+1},\dots,\alpha_{d})\in\N_{0}^{d-k},\vert \alpha\vert\leq s} C_{\alpha}(\x){n'_{\ell'}}^{\alpha}$$
   for some $q$-rational functions $C_{\alpha}(\x)$. Then $\vert D(\x)^{c'}C_{\alpha}(\x)\vert\ll 1$     for all $\x\in J$.    
   By the construction of $J$, for all $\x\in J$, the vectors $x_{1},\dots,x_{k}$ are linearly dependent. So it follows from the Cauchy-Bonnet formula that 
   $D(\x)$ is nonzero.   Therefore, for all $\x\in J$,   
  we may write  $C_{\alpha}(\x):=Q_{\alpha}(\x)/D(\x)^{q}$ for  some  polynomial $Q_{\alpha}$ of degree $O(1)$. 
   By compactness and the construction of $J$, we have $\vert D(\x)\vert\approx 1$ for all $\x\in J$. So   
   $$\vert Q_{\alpha}(\x)\vert=\vert D(\x)^{q}C_{\alpha}(\x)\vert\ll \vert D(\x)^{q-c'}\vert\approx 1$$
   for all $\x\in J$.
    Since $S_{k,\perp,1}$ is $(\d',\mathcal{G}_{0}(\d'))$-irreducible up to degree $s$ for all $\d'>0$, we have that $\vert Q_{\alpha}(\x)\vert\ll  1$ for all $\x\in S_{k,\perp,1}$.
      So for all $\x\in S_{k,\perp,1}$ with $D(\x)\neq 0$ and for all $n'\in\Psi_{\x}^{-1}(B_{d}(1))\subseteq B_{d-k}(1)$,  we have that $\vert D(\x)^{q}P(\x,\Psi_{\x}(n'))\vert
      \ll 1.$ Since the same conclusion holds obviously when $D(\x)=0$, we have that 
      $\vert D(\x)^{q}P(\x,n)\vert\ll 1$ for all $(\x,n)\in S_{k+1,\perp,1}$.
      
      By a similar argument, we may also show that for any permutations $\theta\colon\{1,\dots,d\}\to\{1,\dots,d\}$, we have   $\vert D(\x_{\theta})^{q}P(\x,n)\vert\ll 1$ for all $(\x,n)\in S_{k+1,\perp,1}$,
      where $\x_{\theta}:=(x'_{1},\dots,x'_{k})$ and $x'_{i}:=(x_{i,\theta(1)},\dots,x_{i,\theta(d)})$ for $1\leq i\leq k$.
      Fix $\x\in S_{k,\perp,1}$ and denote $G(\x):=(x_{i}\cdot x_{j})_{1\leq i,j\leq k}$. By the Cauchy-Bonnet formula, there exists $I_{0}\subseteq \{1,\dots,d\}$ with $\vert I_{0}\vert=k$ such       that the determinant of the matrix $(x_{i,j})_{1\leq i\leq k, j\in I_{0}}$    
      is $\gg \det (G(\x))^{O(1)}$. By choosing an appropriate permutation $\theta$, we may assume without loss of generality that $I_{0}=\{1,\dots,k\}$. Then we have that $\vert D(\x)\vert\gg \det (G(\x))^{O(1)}$. Therefore we have that
      \begin{equation}\label{pppsss2h}
      \text{ $\det(G(\x))^{O(1)}\cdot\vert P(\x,n)\vert\ll 1$ for all $(\x,n)\in S_{k,\perp,1}$.}
      \end{equation}
     
      Our final step is to remove the term $\det(G(\x))^{O(1)}$ on the left hand side of (\ref{pppsss2h}). 
     For each $n\in\R^{d}\backslash\{\bold{0}\}$, let $V_{n}$  the $d-1$ dimensional subspace of $\R^{d}$  which is orthogonal to $n$. It is clear that $(\x,n)\in S_{k,\perp,1}$ if and only if $x_{1},\dots,x_{k}$ are pairwise orthogonal and belongs to $V_{n}\cap B_{d}(1)$, which is a unit ball in the $d-1$ dimensional subspace $V_{n}$. Let $Z$ be the set of $\x$ with $G(\x)=0$ (i.e. with $x_{1},\dots,x_{k}$ being linearly dependent). It is clear that the $\mu_{n}(V_{n}\cap Z)=0$ where $\mu_{n}$ is the subspace measure of $V_{n}$ (recall Section \ref{sec:subspace-rectangle} for the definition). So by the monotone convergence theorem, there exists a subset $J_{n}\subseteq V_{n}$ with $\mu_{n}(J_{n})\gg \mu_{n}(V_{n}\cap B)$ such that $\det(G(\x))\gg 1$ for all $\x\in J_{n}$.\footnote{Here the implicit constants can be made independent of $n$ since all the $V_{n}$ only differ by a rotation, and we are taking the subspace measure $\mu_{n}$ instead of the Leray measure.}
     Then (\ref{pppsss2h}) implies that $\vert P(\x,n)\vert\ll 1$ for all $n\in\R^{d}\backslash\{\bold{0}\}$ and $\x\in J_{n}$.
    By the induction hypothesis and a change of variables, we have that $\vert P(\x,n)\vert\ll 1$ for all $n\in\R^{d}\backslash\{\bold{0}\}$ and $\x\in V_{n}\cap B_{d}(1)$, or equivalently, for all $(\x,n)\in S_{k,\perp,1}$ with $n\neq \bold{0}$.
     Finally, by the symmetry of the measure $\omega_{k+1,\perp}$, we may deduce that $\vert P(x_{1},\dots,x_{k})\vert\ll 1$ for all $(x_{1},\dots,x_{k})\in S_{k,\perp,1}\backslash\{\bold{0}\}$.
      Finally, fix any $(x_{1},\dots,x_{k})\in S_{k,\perp,1}\backslash\{\bold{0}\}$, since $(tx_{1},\dots,tx_{k})\in S_{k,\perp,1}\backslash\{\bold{0}\}$ for all $0<t\leq 1$, we have
      $$\vert P(\bold{0},\dots,\bold{0})\vert=\lim_{t\to 0_{+}}\vert P(tx_{1},\dots,tx_{k})\vert\ll 1.$$
      This completes the proof of Proposition \ref{irrgeo}.
 \end{proof}

	   \section{Equidistribution over simplexes}\label{s:eos}

This section is devoted to the proof of Theorem \ref{mained}. 
The outline of the proof is similar to the one in Theorem E.1 of \cite{SunA}.
Assume that $\mathcal{S}_{\Delta}$ is the set of zeros of the polynomial family 
$\{n_{i}\cdot n_{j}=\omega_{i,j}\colon 1\leq i,j\leq k_{1}\}$ in the variables $(n_{1},\dots,n_{k_{1}})$, and that $\mathcal{S}_{\Delta'}$ is the set of zeros of the polynomial family 
$\{n_{i}\cdot n_{j}=\omega_{i,j}\colon k_{1}+1\leq i,j\leq k_{2}\}$ in the variables $(n_{k_{1}+1},\dots,n_{k_{1}+k_{2}})$.


 When $k=1$, then Theorem \ref{mained} is a consequence Theorem \ref{mained1}. 
 So now we assume that $k\geq 2$.
 Denote $K:=\R^{d}$ when $k\leq k_{1}+k_{2}$ and $K:=[0,1]^{d}$ when $k=k_{1}+k_{2}+1$. Then we may write $\Omega$ as $\mathcal{S}_{\mathcal{F}}\cap ((\R^{d})^{k-1}\times K)$, where $\mathcal{S}_{\mathcal{F}}$ is the set of zeros of some polynomial family $\mathcal{F}$ in the variables $(n_{1},\dots,n_{k})$ whose Leray measure is denoted by $\omega$. Depending on the value of $k$, $\mathcal{F}$ takes one of the following forms:
\begin{itemize}
    \item when $k\leq k_{1}$,  
    $\mathcal{F}=\{n_{i}\cdot n_{j}=\omega_{i,j}\colon 1\leq i,j\leq k\};$
     \item when $k_{1}+1\leq k\leq k_{1}+k_{2}$,  
    $\mathcal{F}=\{n_{i}\cdot n_{j}=\omega_{i,j}\colon 1\leq i,j\leq k_{1} \text{ or } k_{1}+1\leq i,j\leq k\};$
     \item when $k=k_{1}+k_{2}+1$,  
    $\mathcal{F}=\{n_{i}\cdot n_{j}=\omega_{i,j}\colon 1\leq i,j\leq k_{1} \text{ or } k_{1}+1\leq i,j\leq k_{2}\}.$
\end{itemize}
Clearly $\mF$ is an independent quadratic family.
We remark that although the proof of Theorem \ref{mained} has to be divided into the above three cases, the proofs of all the three cases are almost the same.

Fix any $\d>0$. Let $G/\Gamma$ be an $s$-step nilmanifold  of complexity at most $C$ and 
	$g\in \poly((\R^{d})^{k}\to G_{\N})$  be  such that $(g(n)\Gamma)_{n\in \Omega}$ is not $\d$-equidistributed on $G/\Gamma$ with respect to $\omega$.  	
	 Then there exists a  function $F\colon G/\Gamma\to\C$ of Lipschitz norm 1 with $\int_{G/\Gamma} F\,dm_{G/\Gamma}=0$ such that 
	 \begin{equation}\label{fofwpfc}
	    \Bigl\vert \int_{\Omega}F(g(n)\Gamma)\,d\omega(n)\Bigr\vert>\d.
	 \end{equation}
In the rest of the proof, all the constants are allowed to depend implicitly on $C,\d,d,s,c_{\Delta},c_{\Delta'}$.	
	
	\textbf{Step 1: decomposing $\Omega$ using different linear transformations.}
		Denote $k_{0}:=0$ when $1\leq k\leq k_{1}$, $k_{0}:=k_{1}$ when $k_{1}+1\leq k\leq k_{1}+k_{2}$, and $k_{0}:=k_{1}+k_{2}$ when $k=k_{1}+k_{2}+1$.
		 For all $v\in \R^{k-1}$, let
		$\phi_{v}\colon(\R^{d})^{k}\to (\R^{d})^{k}$ denote the bijective linear transformation such that for all $x_{1},\dots,x_{k-1},n\in\R^{d}$, writing $\x=(x_{1},\dots,x_{k-1})$, we have
		$$\phi_{v}(\x,n):=(a_{1}(x_{1}+n),\dots,a_{k_{0}}(x_{k_{0}}+n),x_{k_{0}+1}+a_{k_{0}+1}n,\dots,x_{k-1}+a_{k-1}n,n).$$

    For convenience denote 	$v=(a_{1},\dots,a_{k-1})\in \R^{k-1}$ and $\x=(x_{1},\dots,x_{k-1})$. 
We define some polynomial family $\mathcal{F}_{v}$ in the variable $\x\in\R^{d(k-1)}$ and some polynomial family $\mathcal{F}_{v,\x}$ in the variable $n\in\R^{d}$ in the following way:
\begin{itemize}
    \item when $1\leq k\leq k_{1}$, set
	  $$\mathcal{F}_{v}:=\{x_{i}\cdot x_{j}=\omega_{i,j}+a_{i}a_{j}\omega_{k,k}-a_{i}\omega_{j,k}-a_{j}\omega_{i,k}\colon 1\leq i,j\leq k-1\},$$
	$$\mathcal{F}_{v,\x}:=\{n\cdot n=\omega_{k,k}, n\cdot x_{i}=\omega_{i,k}-a_{i}\omega_{k,k}\colon 1\leq i\leq k-1\};$$
    \item when $k_{1}+1\leq k\leq k_{1}+k_{2}$, set
	\begin{equation}\nonumber
	\begin{split}
	&\mathcal{F}_{v}:=\{x_{i}\cdot x_{j}=\omega_{i,j}+a_{i}a_{j}\omega_{k,k}-a_{i}\omega_{j,k}-a_{j}\omega_{i,k}\colon k_{1}+1\leq i,j\leq k-1\} \cup
	\\&\{\vert x_{i}-x_{j}\vert^{2}=a_{i}^{-2}\omega_{i,i}+a_{j}^{-2}\omega_{j,j}-2a_{i}^{-1}a_{j}^{-1}\omega_{i,j}\colon 1\leq i<j\leq k_{1}\},
	\end{split}
	\end{equation}
	\begin{equation}\nonumber
	\begin{split}
	&\mathcal{F}_{v,\x}:=\{n\cdot n=\omega_{k,k}, n\cdot x_{i}=\omega_{i,k}-a_{i}\omega_{k,k}\colon k_{1}+1\leq i\leq k-1\}
	\\&\cup\{n\cdot x_{i}=\frac{1}{2}(a_{i}^{-2}\omega_{i,i}-\omega_{k,k}-x_{i}\cdot x_{i})\colon 1\leq i\leq k_{1}\};
	\end{split}
	\end{equation}
    \item when $k=k_{1}+k_{2}+1$, set 
	\begin{equation}\nonumber
	\begin{split}
	&\mathcal{F}_{v}:=\{\vert x_{i}-x_{j}\vert^{2}=a_{i}^{-2}\omega_{i,i}+a_{j}^{-2}\omega_{j,j}-2a_{i}^{-1}a_{j}^{-1}\omega_{i,j}\colon 1\leq i<j\leq k_{1} \text{ or } k_{1}+1\leq i<j\leq k_{1}+k_{2}\},
	\end{split}
	\end{equation}
	\begin{equation}\nonumber
	\begin{split}
	\mathcal{F}_{v,\x}:=\{\vert n+x_{1}\vert^{2}=a_{1}^{-2}\omega_{1,1}, (n+x_{1})\cdot (x_{i}-x_{1})=a_{1}^{-1}a_{i}^{-1}\omega_{1,i}-a_{1}^{2}\omega_{1,1}\colon 2\leq i\leq k_{1}+k_{2}\}.
	\end{split}
	\end{equation}
\end{itemize}

Let $\mathcal{S}_{\mathcal{F}_{v}}$ denote the set of zeros of $\mathcal{F}_{v}$ and $\mathcal{S}_{\mathcal{F}_{v,\x}}$ denote the set of zeros of $\mathcal{F}_{v,\x}$. Clearly $\mathcal{F}_{v_{0}}$ is an independent quadratic family.
  The following lemma can be computed directly (whose details are left to the interested readers):
\begin{lem}\label{kabc}
   We have that $(\x,n)\in\phi_{v}^{-1}(\Omega)$ if and only if $\x\in \mathcal{S}_{\mathcal{F}_{v}}$ and $n\in\mathcal{S}_{\mathcal{F}_{v,\x}}\cap K$.
\end{lem}

 Let $v_{0}=(1,\dots,1,0,\dots,0)\in \R^{k-1}$ whose first $k_{0}$ coordinates are 1 and all other vectors are 0. 
 Let $N>0$ be a sufficiently small depending only on $C,\d,d,s,c_{\Delta},c_{\Delta'}$ to be chosen later, and let $T$ be the set of $v\in\R^{k-1}$ with $\vert v-v_{0}\vert\leq N$.

 \begin{lem}\label{lleeb}
 There exists $\e\gg 1$ such that for all $v\in\R^{k-1}$ with $\vert v-v_{0}\vert\leq \e$, we have that 
 $\mathcal{S}_{\mathcal{F}_{v,\x}}\cap K=\emptyset$
 for all $\x\in \mathcal{S}_{\mathcal{F}_{v}}\backslash [-\e^{-1},\e^{-1}]^{d(k-1)}$. In particular, we have that $\phi_{v}^{-1}(\Omega)=\phi_{v}^{-1}(\mathcal{S}_{\mathcal{F}})\cap [-\e^{-1},\e^{-1}]^{dk}.$
 \end{lem}
 \begin{proof}
   We start with the case when $k\leq k_{1}+k_{2}$.
     Note that for $1\leq i\leq k_{0}$, if 
$$\vert a_{i}^{-2}\omega_{i,i}-\omega_{k,k}-x_{i}\cdot x_{i}\vert> 2\omega_{k,k}^{1/2}\vert x_{i}\vert\geq 2\vert n\cdot x\vert,$$  
      then $\mathcal{F}_{v,\x}$ has no solution. For $k_{0}+1\leq i\leq k-1$, if $$\vert x_{i}\vert^{2}>\omega_{i,i}-2a_{i}\omega_{i,k}+a_{i}^{2}\omega_{k,k},$$
      then $\x$ does not belong to $\mathcal{S}_{\mathcal{F}_{v}}$. So the claim follows. Now we assume that $k=k_{1}+k_{2}+1$. Since $\vert n\vert\leq \sqrt{d}$ for $n\in [0,1]^{d}$, we have that $\vert n+x_{1}\vert^{2}>a_{1}^{-2}\omega_{1,1}$ if $\vert x_{1}\vert\gg 1$. So $\mathcal{F}_{v,\x}$ has no solution in $[0,1]^{d}$ and thus 
      $\mathcal{S}_{\mathcal{F}_{v,\x}}\cap [0,1]^{d}=\emptyset$.
      By symmetry we also have 
      $\mathcal{S}_{\mathcal{F}_{v,\x}}\cap [0,1]^{d}=\emptyset$ if $\vert x_{i}\vert\gg 1$ for any $1\leq i\leq k-1$.
      This completes the proof.
 \end{proof}

 For all $v\in T$,
  let $\mathcal{S}_{\mathcal{F}_{v,\x}}$ denote the set of zeros of $\mathcal{F}_{v,\x}$ and $\omega_{\mathcal{F}_{v,\x}}$ denotes its Leray measure.
  By Proposition \ref{prop:fubini} (where the involved partitions of variables can be checked easily to be admissible and thus regular by Proposition \ref{prop:fubini1}), 
 		\begin{equation}\label{fkqpwep}
	\begin{split}
	    &\quad\int_{\Omega}F(g(n)\Gamma)\,d\omega(n)
	    =C_{v}\cdot \int_{\phi_{v}^{-1}(\Omega)}F(g(\phi_{v}(n))\Gamma)\,d(\phi^{-1}_{v})_{\ast}\omega(n)
	 \\& =C_{v}\cdot\int_{\mathcal{S}_{\mathcal{F}_{v}}}\int_{\mathcal{S}_{\mathcal{F}_{v,\x}}\cap K}F(g(\phi_{v}(\x,n))\Gamma)\,d\omega_{\mathcal{F}_{v,\x}}(n) \,d\omega_{\mathcal{F}_{v}}(\x),
	\end{split}
	\end{equation}
	where
	$C_{v}:=(a_{1}\dots a_{k_{0}})^{d}.$	
	%
Similarly,
\begin{equation}\label{fkqpwep9}
	\begin{split}
	  1\approx\omega(\Omega)=C_{v}\int_{\mathcal{S}_{\mathcal{F}_{v}}} \omega_{\mathcal{F}_{v,\x}}(\mathcal{S}_{\mathcal{F}_{v,\x}}\cap K) \,d\omega_{\mathcal{F}_{v}}(\x).
	\end{split}
	\end{equation}


   It is clear that for   $\x\in\mathcal{F}_{v}$ with $x_{1},\dots,x_{k-1}$ being linear independent, the set $\mathcal{S}_{\mathcal{F}_{v,\x}}$ (if non-empty) is a sphere of co-dimension $k$ when $k\leq k_{1}+k_{2}$ and of co-dimension $k-1$ when $k=k_{1}+k_{2}+1$. 
Next we compute the measure of this sphere. To do so we need to introduce some notations.

If $k\leq k_{1}+k_{2}$, then
we denote
$b_{v,\x,i}:=\frac{1}{2}(a_{i}^{-2}\omega_{i,i}-\omega_{k,k}-x_{i}\cdot x_{i})$ for $1\leq i\leq k_{0}$ and $b_{v,\x,i}:=\omega_{i,k}-a_{i}\omega_{k,k}$ for $k_{0}+1\leq i\leq k-1$.
	 Then $\mathcal{F}_{v,\x}=\{n\cdot n=\omega_{k,k},n\cdot x_{i}=b_{v,\x,i}, 1\leq i\leq k-1\}$. Let $G_{v,\x}=(x_{i}\cdot x_{j})_{1\leq i,j\leq k-1}$ and 
     $b_{v,\x}=(b_{v,\x,1},\dots,b_{v,\x,k-1}).$
    By Lemma \ref{wscc}, when $x_{1},\dots,x_{k-1}$ are linear independent, the radius of $\mathcal{S}_{\mathcal{F}_{v,\x}}$ is $r_{v,\x}:=(\omega_{k,k}-(b_{v,\x} G_{v,\x}^{-1})\cdot b_{v,\x})_{+}^{1/2}$ and that
     \begin{equation}\label{pefjfw}
     \omega_{\mathcal{F}_{v,\x}}(\mathcal{S}_{\mathcal{F}_{v,\x}})=\frac{\pi^{\frac{d-k+1}{2}}}{\Gamma(\frac{d-k+1}{2})\sqrt{\det(G_{v,\x})}}r_{v,\x}^{d-k-1}.
     \end{equation}

If $k=k_{1}+k_{2}+1$, then
we denote
$b_{v,\x,i}:=a_{1}^{-1}a_{i}^{-1}\omega_{1,i}-a_{1}^{2}\omega_{1,1}$ for $2\leq i\leq k-1$.
	 Then $\mathcal{F}_{v,\x}=\{\vert n+x_{1}\vert^{2}=\omega_{k,k},(n+x_{1})\cdot (x_{i}-x_{1})=b_{v,\x,i}, 2\leq i\leq k-1\}$. Let $G_{v,\x}=((x_{i}-x_{1})\cdot (x_{j}-x_{1}))_{2\leq i,j\leq k-1}$ and 
     $b_{v,\x}=(b_{v,\x,2},\dots,b_{v,\x,k-1}).$
  One can compute that when $x_{1},\dots,x_{k-1}$ are linear independent, the radius of $\mathcal{S}_{\mathcal{F}_{v,\x}}$ is $r_{v,\x}:=(a_{1}^{-2}\omega_{1,1}-(b_{v,\x} G_{v,\x}^{-1})\cdot b_{v,\x})_{+}^{1/2}$
  and
   \begin{equation}\label{pefjfw002}
     \omega_{\mathcal{F}_{v,\x}}(\mathcal{S}_{\mathcal{F}_{v,\x}})=\frac{\pi^{\frac{d-k+2}{2}}}{\Gamma(\frac{d-k+2}{2})\sqrt{\det(G_{v,\x})}}r_{v,\x}^{d-k}.
     \end{equation}


	   \begin{lem}\label{lemmekfooe}
    There exists $\e\gg 1$ and $1<M\ll 1$ 
   (independent of the choice of $v$) such that for every $v\in \R^{k-1}$ with $\vert v-v_{0}\vert<\e$, there exists a $\omega_{\mathcal{F}_{v}}$-measurable bounded set $J_{v}\subseteq \mathcal{S}_{\mathcal{F}_{v}}$  with $\omega_{\mathcal{F}_{v}}(J_{v})\approx 1$ such that the following holds:
    \begin{itemize}
        \item we have $C_{v}\int_{\mathcal{S}_{\mathcal{F}_{v}}\backslash J_{v}} \omega_{\mathcal{F}_{v,\x}}(\mathcal{S}_{\mathcal{F}_{v,\x}}\cap K) \,d\omega_{\mathcal{F}_{v}}(\x)<\d/2;$
        \item for all $\x\in J_{v}$, $x_{1},\dots,x_{k-1}$ are linearly independent, and we have $M^{-1}<\det(G_{v,\x})\ll 1$ and $M^{-1}<r_{v,\x}\ll 1$. In particular, it follows from (\ref{pefjfw}) and (\ref{pefjfw002}) that $1\ll_{M}\omega_{\mathcal{F}_{v,\x}}(\mathcal{S}_{\mathcal{F}_{v,\x}})\ll 1$.
    \end{itemize}
 \end{lem}
 \begin{proof} 
Let $\e\gg 1$ be given by Lemma \ref{lleeb}.
   Let $E_{v_{0},M}$ denote the set of $\x\in \mathcal{S}_{\mathcal{F}_{v_{0}}}\cap [-\e^{-1},\e^{-1}]^{d(k-1)}$ such that $\det(G_{v_{0},\x})>M^{-1}$ and $r_{v,\x}>M^{-1}$. Set $E_{v_{0}}:=\cup_{M=1}^{\infty}E_{v_{0},M}$ and $E'_{v_{0}}:=(\mathcal{S}_{\mathcal{F}_{v_{0}}}\cap [-\e^{-1},\e^{-1}]^{d(k-1)})\backslash E_{v_{0}}$.
   Then $\x\in E'_{v_{0}}$ only if $\det(G_{v_{0},\x})=0$ or $r_{v,\x}=0$. If $r_{v,\x}=0$ but $\det(G_{v_{0},\x})\neq 0$, then $\omega_{\mathcal{F}_{v,\x}}(\mathcal{S}_{\mathcal{F}_{v,\x}}\cap K)=0$ by (\ref{pefjfw}) and (\ref{pefjfw002}). On the other hand, $\det(G_{v_{0},\x})=0$ only if $x_{1},\dots,x_{k-1}$ are linearly dependent. 
  So
  the set of $\x\in \mathcal{S}_{\mathcal{F}_{v_{0}}}\cap [-\e^{-1},\e^{-1}]^{d(k-1)}$ with $\det(G_{v_{0},\x})=0$ has zero $\omega_{\mathcal{F}_{v_{0}}}$ measure by Proposition \ref{ind0meas} (ii). 
   Therefore, we have that
   $$\int_{E'_{v_{0}}}\omega_{\mathcal{F}_{v,\x}}(\mathcal{S}_{\mathcal{F}_{v,\x}}\cap K)\,d\omega_{\mathcal{F}_{v}}(\x)=0.$$
   So it follows from (\ref{fkqpwep9}) that
    \begin{equation}\nonumber
    \begin{split}
    &1\approx \int_{\mathcal{S}_{\mathcal{F}_{v_{0}}}} \omega_{\mathcal{F}_{v_{0},\x}}(\mathcal{S}_{\mathcal{F}_{v_{0},\x}}\cap K) \,d\omega_{\mathcal{F}_{v_{0}}}(\x)
    =\int_{\mathcal{S}_{\mathcal{F}_{v_{0}}}\cap [-\e^{-1},\e^{-1}]^{d(k-1)}} \omega_{\mathcal{F}_{v_{0},\x}}(\mathcal{S}_{\mathcal{F}_{v_{0},\x}}\cap K) \,d\omega_{\mathcal{F}_{v_{0}}}(\x)
    \\&=\int_{E_{v_{0}}} \omega_{\mathcal{F}_{v_{0},\x}}(\mathcal{S}_{\mathcal{F}_{v_{0},\x}}\cap K) \,d\omega_{\mathcal{F}_{v_{0}}}(\x)+\int_{E'_{v_{0}}} \omega_{\mathcal{F}_{v_{0},\x}}(\mathcal{S}_{\mathcal{F}_{v_{0},\x}}\cap K) \,d\omega_{\mathcal{F}_{v_{0}}}(\x)
    \\&=\int_{E_{v_{0}}} \omega_{\mathcal{F}_{v_{0},\x}}(\mathcal{S}_{\mathcal{F}_{v_{0},\x}}\cap K) \,d\omega_{\mathcal{F}_{v_{0}}}(\x).
    \end{split}
    \end{equation}
   So by the monotone convergence theorem, there exists $M\gg 1$ such that 
   \begin{equation}\label{fwkfwpcc1}
   \begin{split}
   \int_{\mathcal{S}_{\mathcal{F}_{v_{0}}}\backslash E_{v_{0},2M}} \omega_{\mathcal{F}_{v_{0},\x}}(\mathcal{S}_{\mathcal{F}_{v_{0},\x}}\cap K) \,d\omega_{\mathcal{F}_{v_{0}}}(\x)<\d/4.
   \end{split}
   \end{equation}

   Since the maps $(v,\x)\mapsto \det(G_{v,\x})$ and $(v,\x)\mapsto r_{v,\x}$ are continuous and thus uniformly continuous in $(v_{0}+[-\e,\e]^{k-1})\times [-\e^{-1},\e^{-1}]^{d(k-1)}$, there exists $1\ll_{\e,M}\e'<\e$ such that for all $v\in\R^{k-1}$ and $\x,\x'\in [-\e^{-1},\e^{-1}]^{d(k-1)}$ with $\vert v-v_{0}\vert,\vert \x-\x'\vert\leq \e'$, we have that $\vert\det(G_{v_{0},\x})-\det(G_{v,\x'})\vert, \vert r_{v_{0},\x}-r_{v,\x'}\vert<(2M)^{-1}$. 
   
   For $v\in\R^{k-1}$ with $\vert v-v_{0}\vert\leq \e'$ (including $v=v_{0}$), let $J_{v}$ denote the set of $\x'\in \mathcal{S}_{\mathcal{F}_{v}}\cap [-\e^{-1},\e^{-1}]^{d(k-1)}$ such that $\vert \x-\x'\vert\leq \e'$ for some $\x\in E_{v_{0},2M}$. By the construction above, for all $\x\in J_{v}$, we have $\det(G_{v,\x}),r_{v,\x}>M^{-1}$. 
   Since $J_{v}\subseteq  [-\e^{-1},\e^{-1}]^{d(k-1)}$, it is also clear that $\det(G_{v,\x})\ll 1$. 
   Moreover, $r_{v,\x}\ll 1$ since $(b_{v,\x} G_{v,\x}^{-1})\cdot b_{v,\x}\geq 0$. 
 By (\ref{fkqpwep9}),
    \begin{equation}\nonumber
    \begin{split}
    & \quad  
    \omega(\Omega)=C_{v}\int_{\mathcal{S}_{\mathcal{F}_{v}}} \omega_{\mathcal{F}_{v,\x}}(\mathcal{S}_{\mathcal{F}_{v,\x}}\cap K) \,d\omega_{\mathcal{F}_{v}}(\x)
    \\&=C_{v}\int_{J_{v}} \omega_{\mathcal{F}_{v,\x}}(\mathcal{S}_{\mathcal{F}_{v,\x}}\cap K) \,d\omega_{\mathcal{F}_{v}}(\x)+C_{v}\int_{\mathcal{S}_{\mathcal{F}_{v,\x}}\backslash J_{v}} \omega_{\mathcal{F}_{v,\x}}(\mathcal{S}_{\mathcal{F}_{v,\x}}\cap K) \,d\omega_{\mathcal{F}_{v}}(\x).
    \end{split}
    \end{equation}
    So
    \begin{equation}\label{fwkfwpcc2}
    \begin{split}
    & \quad  
   C_{v_{0}} \int_{J_{v_{0}}} \omega_{\mathcal{F}_{v_{0},\x}}(\mathcal{S}_{\mathcal{F}_{v_{0},\x}}\cap K) \,d\omega_{\mathcal{F}_{v_{0}}}(\x)+C_{v_{0}}\int_{\mathcal{S}_{\mathcal{F}_{v_{0},\x}}\backslash J_{v_{0}}} \omega_{\mathcal{F}_{v_{0},\x}}(\mathcal{S}_{\mathcal{F}_{v_{0},\x}}\cap K) \,d\omega_{\mathcal{F}_{v_{0}}}(\x)
    \\&=C_{v}\int_{J_{v}} \omega_{\mathcal{F}_{v,\x}}(\mathcal{S}_{\mathcal{F}_{v,\x}}\cap K) \,d\omega_{\mathcal{F}_{v}}(\x)+C_{v}\int_{\mathcal{S}_{\mathcal{F}_{v,\x}}\backslash J_{v}} \omega_{\mathcal{F}_{v,\x}}(\mathcal{S}_{\mathcal{F}_{v,\x}}\cap K) \,d\omega_{\mathcal{F}_{v}}(\x).
    \end{split}
    \end{equation}
             
    Clearly $\omega_{\mathcal{F}_{v_{0}}}(J_{v_{0}})\approx 1$ by the construction of $J_{v_{0}}$.
   Since the maps $v\mapsto C_{v}$, $v\mapsto \omega_{\mathcal{F}_{v}}(J_{v})$ and $v\mapsto C_{v}\int_{J_{v}} \omega_{\mathcal{F}_{v,\x}}(\mathcal{S}_{\mathcal{F}_{v,\x}}\cap K) \,d\omega_{\mathcal{F}_{v}}(\x)$ are continuous at $v_{0}$, if $\vert v-v_{0}\vert\ll_{\e'} 1$, then $\omega_{\mathcal{F}_{v}}(J_{v})\approx 1$, and (\ref{fwkfwpcc1}) (note that $E_{v_{0},2M}\subseteq J_{v_{0}}$) and (\ref{fwkfwpcc2}) imply that 
   \begin{equation}\nonumber
   \begin{split}
   C_{v}\int_{\mathcal{S}_{\mathcal{F}_{v}}\backslash J_{v}} \omega_{\mathcal{F}_{v,\x}}(\mathcal{S}_{\mathcal{F}_{v,\x}}\cap K) \,d\omega_{\mathcal{F}_{v}}(\x)<\d/2.
   \end{split}
   \end{equation}
    By Proposition \ref{ind0meas} (ii), we may remove all the $\x\in J_{v}$ with $x_{1},\dots,x_{k-1}$ being linearly independent and we are done.
 \end{proof}

	Let $N$ be sufficiently small depending on the $\e$ given by Lemma \ref{lemmekfooe}. For each $v\in T$,
	let $J_{v}$ be given by Lemma \ref{lemmekfooe}. Then it follows from  (\ref{fofwpfc}) and (\ref{fkqpwep}) that

		\begin{equation}\nonumber
	\begin{split}
	  \Bigl\vert\int_{J_{v}}\int_{\mathcal{S}_{\mathcal{F}_{v,\x}}\cap K}F(g(\phi_{v}(\x,n))\Gamma)\,d\omega_{\mathcal{F}_{v,\x}}(n) \,d\omega_{\mathcal{F}_{v}}(\x)\Bigr\vert\geq \d/2C_{v}\gg 1
	\end{split}
	\end{equation}
	provided $N<1$.
	For all $\x\in J_{v}$, since $\det(G_{v,\x}), r_{v,\x}, \omega_{\mathcal{F}_{v,\x}}(\mathcal{S}_{\mathcal{F}_{v,\x}}\cap K)\approx 1$, by a contrapositive argument, there exist a $\omega_{\mathcal{F}_{v}}$-measurable subset $U_{v}$ of $J_{v}$ with $\omega_{\mathcal{F}_{v}}(U_{v})\approx 1$  such that
	for all $\x\in U_{v}$, 
	\begin{equation}\nonumber
	\begin{split}
	     \Bigl\vert\fint_{\mathcal{S}_{\mathcal{F}_{v,\x}}\cap K}F(g(\phi_{v}(\x,n))\Gamma)\,d\omega_{\mathcal{F}_{v,\x}}(n)\Bigr\vert\approx\Bigl\vert\int_{\mathcal{S}_{\mathcal{F}_{v,\x}}\cap K}F(g(\phi_{v}(\x,n))\Gamma)\,d\omega_{\mathcal{F}_{v,\x}}(n)\Bigr\vert\gg 1.
	\end{split}
	\end{equation}
	So
	$(g(\phi_{v}(\x,n))\Gamma)_{n\in \mathcal{S}_{\mathcal{F}_{v,\x}}}$
	is not $\gg 1$-equidistributed on $G/\Gamma$ with respect to $\omega_{\mathcal{F}_{v,\x}}$.  
	 So by change of variable and Theorem \ref{mained1}, for all $v\in T$ and $\x\in U_{v}$, there  there exists a nontrivial   horizontal character $0<\Vert \eta_{v,\x}\Vert\ll 1$  and some $c_{v,\x}\in\R$ 
	such that 
	$\vert\eta_{v,\x}\circ g\circ\phi_{v}(\x,n)-c_{v,\x}\vert\ll 1$
	for all $n\in \mathcal{S}_{\mathcal{F}_{v,\x}}$. Passing to a measurable subset of $U_{v}$ if necessary, we may assume that exists a nontrivial   horizontal character $0<\Vert \eta_{v}\Vert\ll 1$ (independent of $\x$)  and some $c_{v,\x}\in\R$ 
	such that 
	$\vert\eta_{v}\circ g\circ\phi_{v}(\x,n)-c_{v,\x}\vert\ll 1$ for all $\x\in U_{v}$ and $n\in \mathcal{S}_{\mathcal{F}_{v,\x}}$.\footnote{The argument here is similar to Footnote \ref{mpp}.} In other words, 
	\begin{equation}\label{vvgg}
	\text{$\vert\eta_{v}\circ g\circ\phi_{v}(\x,n)-\eta_{v}\circ g\circ\phi_{v}(\x,n')\vert\ll 1$ for all $\x\in U_{v}$ and $n,n'\in \mathcal{S}_{\mathcal{F}_{v,\x}}$.  }
	\end{equation}


	  \begin{prop}\label{daio}
     If $N$ is a sufficiently small depending only on $C,\d,d,s,c_{\Delta},c_{\Delta'}$, then 
     $\vert\eta_{v}\circ g\circ\phi_{v}(\x,n)-\eta_{v}\circ g\circ\phi_{v}(\x,n')\vert\ll 1$  whenever $(\x,n),(\x,n')\in \phi_{v}^{-1}(\Omega)$ for all $v\in T$.
 \end{prop}
 \begin{proof}
We first define some change of variables.
\begin{itemize}
    \item When $1\leq k\leq k_{1}$, define $\phi(x_{1},\dots,x_{k-1},n):=(x_{1},\dots,x_{k-1},n)$ and $\tilde{\phi}(x_{1},\dots,x_{k-1},n,n'):=(x_{1},\dots,x_{k-1},n,n')$.
     \item When $k_{1}+1\leq k\leq k_{1}+k_{2}$, define $\phi(x_{1},\dots,x_{k-1},n):=(x_{1},x_{2}-x_{1},\dots,x_{k-1}-x_{1},n)$ and $\tilde{\phi}(x_{1},\dots,x_{k-1},n,n'):=(x_{1},x_{2}-x_{1},\dots,x_{k-1}-x_{1},n,n')$.
     \item When $k=k_{1}+k_{2}+1$, define $\phi(x_{1},\dots,x_{k-1},n):=(x_{1},x_{2}-x_{1},\dots,x_{k_{1}}-x_{1},x_{k_{1}+1},x_{k_{1}+2}-x_{k_{1}+1},\dots,x_{k_{2}}-x_{k_{1}+1},n+x_{1})$ and $\tilde{\phi}(x_{1},\dots,x_{k-1},n,n'):=(x_{1},x_{2}-x_{1},\dots,x_{k_{1}}-x_{1},x_{k_{1}+1},x_{k_{1}+2}-x_{k_{1}+1},\dots,x_{k_{2}}-x_{k_{1}+1},n+x_{1},n'+x_{1})$.
\end{itemize}

 In all the cases, following the notation  in Section \ref{s:odofj} and by making use of Lemma \ref{kabc}, we have that under the determinant-1 change of variable $\phi$, the set  $\mathcal{S}_{\mathcal{F}_{v}}$ becomes $\mathcal{S}_{\Delta_{v}}=\mathcal{S}_{\Delta_{v},I}$ for some simplex $\Delta_{v}$, where
\begin{itemize}
    \item when $1\leq k\leq k_{1}$, $I:=\{(i,j)\colon 1\leq i\leq j\leq k-1\}$ with no $I$-free indices;
     \item when $k_{1}+1\leq k\leq k_{1}+k_{2}$,   $I:=\{(i,j)\colon 2\leq i\leq j\leq k_{1}\}\cup\{(i,j)\colon k_{1}+1\leq i\leq j\leq k-1\}$ with $1$ being the unique $I$-free index;
     \item when $k=k_{1}+k_{2}+1$, $I:=\{(i,j)\colon 2\leq i\leq j\leq k_{1}\}\cup\{(i,j)\colon k_{1}+2\leq i\leq j\leq k_{1}+k_{2}\}$ with $1$ and $k_{1}+1$ being the only $I$-free indices.
\end{itemize}
In all the cases, it follows from Propositions \ref{irrbox}, \ref{irrprod} and Corollary \ref{irrsimp} that $I$ is  $(k-1)$-good for irreducible.

   Let $\tilde{\mathcal{S}}_{v}$ denote the set of zeros of the polynomial family $\{f\circ\phi_{v}(\x,n),f\circ\phi_{v}(\x,n')\colon f\in \mathcal{F}\}$ in the variables $(\x,n,n')\in\R^{d(k+1)}$ and let $\tilde{\omega}_{v}$ be its Leray measure (note that $\tilde{\mathcal{S}}_{v}$ is the set of $(\x,n,n')$ with $(\x,n),(\x,n')\in\phi_{v}^{-1}(\mathcal{S}_{\mathcal{F}})$).
   Note that under the change of variable $\tilde{\phi}$, $\tilde{\mathcal{S}}_{v}$ is of the form $\mathcal{S}_{\tilde{\Delta}_{v},\tilde{I}}$ for some simplex $\tilde{\Delta}_{v}$ with $\tilde{I}=I\cup\{(i,j)\colon 1\leq i\leq k-1,k\leq j\leq k+1\}\cup \{(k,k),(k+1,k+1)\}$. 
 More, it is clear that we can chose  $\tilde{\Delta}_{v}$ so that it depends continuously on $v$ near $v_{0}$.

   Let $\tilde{J}_{v}$ denote the set of $(\x,n,n')\in\tilde{\mathcal{S}}_{v}$ with $\x\in U_{v}$. 
   Then $\tilde{\phi}^{-1}(\tilde{J}_{v})$ is contained in the set of $(\x,n,n')$ with $(\x,n),(\x,n')\in\phi^{-1}(\phi_{v}^{-1}(\Omega))$ which by Lemma \ref{lemmekfooe} is contained in 
	$$\tilde{\phi}^{-1}(\tilde{\mathcal{S}}_{v}\cap [-\e^{-1},\e^{-1}]^{d(k+1)})\subseteq \mathcal{S}_{\tilde{\Delta}_{v},\tilde{I}}\cap [-2\e^{-1},2\e^{-1}]^{d(k+1)}\subseteq \mathcal{S}_{\tilde{\Delta}_{v},\tilde{I},2d(k+1)\e^{-1}}$$
	provided that $\e$ is sufficiently small (independent of $v$).
   By Proposition \ref{prop:fubini} (where the involved partitions of variables can be checked easily to be admissible and thus regular by Proposition \ref{prop:fubini1}),
	\begin{equation}\nonumber
	\tilde{\omega}_{v}(\tilde{J}_{v})=\int_{U_{v}}\omega_{\mathcal{F}_{v,\x}}(\mathcal{S}_{\mathcal{F}_{v,\x}})^{2}\,d\omega_{\mathcal{F}_{v}}(\x)\gg \omega_{\mathcal{F}_{v}}(U_{v})\gg 1\gg \tilde{\omega}_{v}(\mathcal{S}_{\tilde{\Delta}_{v},\tilde{I},2d(k+1)\e^{-1}}).
	\end{equation}
	Finally, note that (\ref{vvgg}) implies that 
	\begin{equation}\label{vvgg2}
	\text{$\vert\eta_{v}\circ g\circ\phi_{v}\circ\phi(\x,n)-\eta_{v}\circ g\circ\phi_{v}\circ\phi(\x,n')\vert\ll 1$ for all $(\x,n,n')\in \tilde{\phi}^{-1}(\tilde{J}_{v})$.  }
	\end{equation}
	%
 %
 %
 %
We may apply Propositions \ref{irraffine} and \ref{irrmain} (ii) to conclude that  if $\vert v-v_{0}\vert\ll 1$, then  (\ref{vvgg2}) implies that
$$\vert\eta_{v}\circ g\circ\phi_{v}(\x,n)-\eta_{v}\circ g\circ\phi_{v}(\x,n')\vert\ll 1$$
for all $(\x,n),(\x,n')\in \phi_{v}^{-1}(\Omega)$ with $\vert n-n'\vert\ll 1$ (here all the implicit constants are independent of $v$). 

By Lemma \ref{kabc}, for each $\x\in\mathcal{S}_{\mathcal{F}_{v}}$, the set $\mathcal{S}_{\mathcal{F}_{v,\x}}$ is a sphere of radius $O(1)$. So   for all $(\x,n),(\x,n')\in \phi_{v}^{-1}(\Omega)$,  there exist $R=O(1)$ and a chain $n_{0}=n,n_{1},\dots,n_{R}=n'$ in $\mathcal{S}_{\mathcal{F}_{v,\x}}$ such that $\vert n_{i}-n_{i-1}\vert\ll 1$ for all $1\leq i\leq R$. So
$$\vert\eta_{v}\circ g\circ\phi_{v}(\x,n)-\eta_{v}\circ g\circ\phi_{v}(\x,n')\vert\leq \sum_{i=1}^{R}\vert\eta_{v}\circ g\circ\phi_{v}(\x,n_{i})-\eta_{v}\circ g\circ\phi_{v}(\x,n_{i-1})\vert\ll 1.$$
  We are done.    
 \end{proof}
	
	Since $m_{k-1}(T)\gg N^{k-1}$, by   the pigeonhole principle, there exists Lebesgue measurable $T'\subseteq T$ with $m_{k-1}(T')\gg N^{k-1}$ such that all the $\eta_{v}$ equals to the same $\eta$ for all $v\in T'$.\footnote{The argument here is similar to Footnote \ref{mpp}.} Then Proposition \ref{daio} implies that
	\begin{equation}\label{irrrpe0}
	\vert\eta\circ g\circ\phi_{v}(\x,n)-\eta\circ g\circ\phi_{v}(\x,n)\vert\ll 1 \text{ whenever  $v\in T'$ and $(\x,n),(\x,n')\in \phi_{v}^{-1}(\Omega)$. }
	\end{equation}

 	For $v=(a_{1},\dots,a_{k-1})\in\R^{k-1}$ and $n\in\R^{d}$,
	denote $v\otimes n:=(a_{1}n,\dots,a_{k-1}n)\in(\R^{d})^{k-1}$. Let $\phi'_{v}\colon (\R^{d})^{k}\to (\R^{d})^{k}$ be the linear map given by
	$$\phi'_{v}(\x,n):=(\x+v\otimes n,n)=\phi_{v}(a_{1}^{-1}x_{1},\dots,a_{k_{0}}^{-1}x_{k_{0}},x_{k_{0}+1},\dots,x_{k-1},n).$$
	Then (\ref{irrrpe0}) implies that 
	\begin{equation}\label{irrrpe}
	\vert\eta\circ g\circ\phi'_{v}(\x,n)-\eta\circ g\circ\phi'_{v}(\x,n)\vert\ll 1 \text{ whenever  $v\in T'$ and $(\x,n),(\x,n')\in {\phi'_{v}}^{-1}(\Omega)$. }
	\end{equation}

	\textbf{Step 2: deriving an invariance property for $\eta\circ g$.}
		Our next step is
	  to show that $\eta\circ g$ does not vary too much on $\Omega$. 
	Clearly there exist $v_{1},\dots,v_{k}\in T'$ such that the determinant of the $k\times k$ matrix whose row vectors are $(1,v_{1}),\dots,(1,v_{k})\in\R^{k}$ is $\gg 1$. In particular, $(1,v_{1}),\dots,(1,v_{k})$ is a basis of $\R^{k}$.  
	We transform $\Omega$ by the bijective linear transformation $\psi\colon (\R^{d})^{k}\to(\R^{d})^{k}$ given by
	$$\psi(n_{1},\dots,n_{k}):=(v_{1}\otimes n_{1}+\dots+v_{k}\otimes n_{k},n_{1}+\dots+n_{k}),$$
	and temporarily work with the function $\eta\circ g\circ \psi$.
	Our next step is to combine the information we get for $\eta\circ g$ from the linear transformations $\phi'_{v_{1}},\dots,\phi'_{v_{k}}$. 
		For all $1\leq i\leq k$, 
		Let $\psi_{i}\colon (\R^{d})^{k}\to(\R^{d})^{k}$ be the bijective linear transformation given by
		$$\psi_{i}(n_{1},\dots,n_{k}):=\Bigl(\sum_{j=1}^{k}(v_{j}-v_{i})\otimes n_{j},n_{1}+\dots+n_{k}\Bigr).$$

	For 
	$y=(y_{1},\dots,y_{k})\in \psi^{-1}_{i}(\Omega)$ and $(\x,n)\in\Omega$, we have that  $y=\psi_{i}(\x,n)$ if and only if $n=y_{1}+\dots+y_{k}$ and $\x=\sum_{j=1}^{k}(v_{j}-v_{i})\otimes y_{j}$. So
	\begin{equation}\label{1b:sios}
		\begin{split}
		&\quad \eta\circ g\circ\psi(y_{1},\dots,y_{k})
		=\eta\circ g(v_{1}\otimes y_{1}+\dots+v_{k}\otimes y_{k},y_{1}+\dots+y_{k})
		\\&=\eta\circ g(\x+v_{i}\otimes n,n)
		=\eta\circ g\circ\phi'_{v_{i}}(\x,n).
		\end{split}
		\end{equation}	 
		
		For convenience denote $\y:=(y_{1},\dots,y_{i-1},y_{i},y_{i+1},\dots,y_{k})$, $\y':=(y_{1},\dots,y_{i-1},y'_{i},y_{i+1},\dots,$ $y_{k})$ and $\tilde{\y}:=(y_{1},\dots,y_{i-1},y_{i},y'_{i},y_{i+1},\dots,y_{k})$, where $y_{i}\in\R^{d}$.
		Let $\Omega'_{i}\subseteq (\R^{d})^{k+1}$ denote the set of $\tilde{\y}\in (\R^{d})^{k+1}$ such that $\y,\y'\in  \psi^{-1}(\Omega)$. 
		Pick any $\tilde{\y}\in \Omega'_{i}$.  Assume that $\y=\psi_{i}(\x,n)$ and $\y'=\psi_{i}(\x',n')$, for some $(\x,n),(\x',n')\in\Omega$.
		Then $\x=\x'=\sum_{1\leq j\leq k, j\neq i}(v_{j}-v_{i})\otimes y_{j}$. 
		By (\ref{irrrpe}), we have that $$\vert\eta\circ g\circ \phi_{v_{i}}(\x,n)-\eta\circ g\circ \phi_{v_{i}}(\x,n')\vert\ll 1.$$
		So it follows from
	 (\ref{1b:sios}) that 
		$\vert \eta\circ g\circ\psi(\y)-\eta\circ g\circ\psi(\y')\vert\ll 1$
 for all $\tilde{\y}\in \Omega'_{i}$.
  By the definition of $\Omega'_{i}$, we have that  
  \begin{equation}\label{1b:fff}
 \vert \eta\circ g(y_{1},\dots,y_{i-1},y_{i},y_{i+1},\dots,y_{k})-\eta\circ g(y_{1},\dots,y_{i-1},y'_{i},y_{i+1},\dots,y_{k})\vert\ll 1
  \end{equation}
	for all $1\leq i\leq k$ and $(y_{1},\dots,y_{k}),(y_{1},\dots,y_{i-1},y'_{i},y_{i+1},\dots,y_{k})\in \Omega$.

	\textbf{Step 3: completing the proof.}
	We need the following:	
	 
	\begin{lem}\label{changevv}
	Let $\Delta\subseteq \R^{d}$ be a non-degenerate simplex of dimension $k$.
		There exists $c>0$ depending only on $\Delta$ such that 
		for any $(m_{1},\dots,m_{k}),(n_{1},\dots,n_{k})\in\mathcal{S}_{\Delta}$ with $\sp_{\R}\{m_{1},\dots,m_{k}\}\cap \sp_{\R}\{n_{1},\dots,n_{k}\}=\{\bold{0}\}$ and 
		$\vert m_{i}-n_{i}\vert\leq c$ for all $1\leq i\leq k$,
		there exists
		$(z_{1},\dots,z_{k})\in \mathcal{S}_{\Delta}$  such that $$\text{$(z_{1},\dots,z_{i},m_{i+1},\dots,m_{k}),(z_{1},\dots,z_{i},n_{i+1},\dots,n_{k})\in \mathcal{S}_{\Delta}$ for all $0\leq i\leq k$.}$$
		\end{lem}
	
	We first complete the proof of 	Theorem \ref{mained} assuming Lemma \ref{changevv}. 
			Fix   $(m_{1},\dots,m_{k})$ and $(n_{1},\dots,n_{k})\in\Omega$ with $\sp_{\R}\{m_{1},\dots,m_{k}\}\cap \sp_{\R}\{n_{1},\dots,n_{k}\}=\{\bold{0}\}$ and  $\vert m_{i}-n_{i}\vert\ll 1$ for all $1\leq i\leq k$. Applying Lemma \ref{changevv} to the first $\min\{dk,dk_{1}\}$ coordinates of $\Omega$, then to the next 	$\min\{d(k-k_{1})_{+},d(k_{2}-k_{1})_{+}\}$ coordinates of $\Omega$, and finally taking an arbitrary $z_{k_{1}+k_{2}+1}$ in $[0,1]^{d}$ (if $k=k_{1}+k_{2}+1$), we obtain some $(z_{1},\dots,z_{k})\in \Omega$  such that  $(z_{1},\dots,z_{i},m_{i+1},\dots,m_{k}),(z_{1},\dots,z_{i},n_{i+1},\dots,n_{k})\in \mathcal{S}_{\Delta}$ for all $0\leq i\leq k$.		
		By (\ref{1b:fff}),
		\begin{equation}\nonumber
		\begin{split}
		&\quad \eta\circ g(m_{1},\dots,m_{k})=\eta\circ g(z_{1},m_{2},\dots,m_{k})+O(1)=\dots=\eta\circ g(z_{1},\dots,z_{k})+O(1)
		\\&=\eta\circ g(z_{1},\dots,z_{k-1},n_{k})+O(1)=\dots=\eta\circ g(n_{1},\dots,n_{k})+O(1).
		\end{split}
		\end{equation}	
		For general $(m_{1},\dots,m_{k}),(n_{1},\dots,n_{k})\in\Omega$ with $\vert m_{i}-n_{i}\vert\leq c/2$ for all $1\leq i\leq k$,
		 it follows from Proposition \ref{ind0meas} (ii) that  there exists $(z_{1},\dots,z_{k})\in\Omega$ such that $\sp_{\R}\{m_{1},\dots,m_{k},n_{1},\dots,m_{k}\}\cap \sp_{\R}\{z_{1},\dots,z_{k}\}=\{\bold{0}\}$ and that $\vert m_{i}-z_{i}\vert\leq  c/2$ (and thus $\vert n_{i}-z_{i}\vert\leq  c$) for all $1\leq i\leq k$. So by the previous case,
		$$\eta\circ g(m_{1},\dots,m_{k})=\eta\circ g(z_{1},\dots,z_{k})+O(1)=\eta\circ g(n_{1},\dots,n_{k})+O(1).$$
		For general $m,n\in \Omega$, 
		since $\Omega$ is compact, we may cover $\Omega$ by $O(1)$ open balls of radius $c/2$. So
		there exists a chain $m=m_{0},m_{1},\dots,m_{J}=n\in \Omega$ for some $J\ll 1$ such that $\vert m_{i}-m_{i+1}\vert\leq c/2$ for all $0\leq i\leq J-1$. So by the previous case and triangle inequality, 
		we have that $\vert\eta\circ g(m)-\eta\circ g(n)\vert\ll 1$. This completes the proof of Theorem \ref{mained}.
		
		So it remains to prove Lemma \ref{changevv}.
		
		\begin{proof}[Proof of Lemma \ref{changevv}]
		Suppose we have chosen $z_{1},\dots,z_{i-1}$ for some $1\leq i\leq k$ such that  for all $0\leq i'\leq i-1$, we have that
		 $z_{1},\dots,z_{i'},m_{i'+2},\dots,m_{k},n_{i'+2},\dots,n_{k}$ are linearly independent and that
		\begin{equation}\nonumber
	(z_{1},\dots,z_{i'},m_{i'+1},\dots,m_{k}),(z_{1},\dots,z_{i'},n_{i'+1},\dots,n_{k})\in \mathcal{S}_{\Delta}
	\end{equation}
		(there is nothing to prove when $i=1$).
		We show that there exists $z_{i}\in\R^{d}$ such that $z_{1},\dots,z_{i},m_{i+2},\dots,m_{k},n_{i+2},\dots,n_{k}$ are linearly independent and that
		$$(z_{1},\dots,z_{i},m_{i+1},\dots,m_{k}),(z_{1},\dots,z_{i},n_{i+1},\dots,n_{k})\in \mathcal{S}_{\Delta}.$$
		If so, then by setting $i=k$, we recover the Lemma \ref{changevv}.

		Assume without loss of generality that $\Delta=\{x_{0}=\bold{0},x_{1},\dots,x_{k}\}$ with $x_{i}\cdot x_{j}=\omega_{i,j}$ for $1\leq i,j\leq k$. Let $V$ denote the $\R$-span of $z_{1},\dots,z_{i-1},m_{i+2},\dots,m_{k},n_{i+2},\dots,n_{k}$. Since $(z_{1},\dots,z_{i-1},m_{i},\dots,m_{k}),(z_{1},\dots,z_{i-1},n_{i},\dots,n_{k})\in \mathcal{S}_{\Delta}$, it suffices to show that $(W\cap W')\backslash V\neq\emptyset$, where $W$ is the set of   	$z_{i}\in \R^{d}$ such that $z_{i}\cdot z_{i}=\omega_{i,i}$, $z_{i}\cdot z_{j}=\omega_{i,j}$ for $1\leq j\leq i-1$ and $z_{i}\cdot m_{j}=\omega_{i,j}$ for $i+1\leq j\leq k$, and $W'$ is the set of   	$z_{i}\in \R^{d}$ such that $z_{i}\cdot z_{i}=\omega_{i,i}$, $z_{i}\cdot z_{j}=\omega_{i,j}$ for $1\leq j\leq i-1$ and $z_{i}\cdot n_{j}=\omega_{i,j}$ for $i+1\leq j\leq k$.
		
		We record some rotation invariance properties for $\mathcal{S}_{\Delta}$.
	Note that for any rotation $U\colon\R^{d}\to \R^{d}$, we have that $(y_{1},\dots,y_{k})\in \mathcal{S}_{\Delta}$ if and only if $(U(y_{1}),\dots,U(y_{k}))\in \mathcal{S}_{\Delta}$. On the other hand, for any $(y_{1},\dots,y_{k}),(y'_{1},\dots,y'_{k})\in \mathcal{S}_{\Delta}$, since $(\bold{0},y_{1},\dots,y_{k})$ is congruent to $(\bold{0},y'_{1},\dots,y'_{k})$, there exists a rotation $U\colon\R^{d}\to \R^{d}$ such that $y_{i}'=U(y_{i})$ for all $1\leq i\leq k$.
		
	Since $(z_{1},\dots,z_{i-1},m_{i},\dots,m_{k})\in \mathcal{S}_{\Delta}$, 	there exist $v\in \R^{d}$ and $r>0$  such that $W$ is the set of vectors of the form $v+z\in \R^{d}$ for some $z\perp v$ with $\vert z\vert=r$. Since $(z_{1},\dots,z_{i-1},n_{i},\dots,n_{k})\in \mathcal{S}_{\Delta}$, by rotation invariance, for any $\e>0$, there exists $c>0$ depending only on $\Delta$ and $\e$ such that if $\vert m_{i}-n_{i}\vert\leq c$ for all $1\leq i\leq k$, then there exists a rotation $U$	 with $\Vert U-I\Vert\leq \e$ such that $W'=U(W)$.
	
	Since $W$ congruent to a sphere which depends only on $\Delta$ whose co-dimension is $k$, if $\e$ is sufficiently small depending on $\Delta$, then $W\cap W'=W\cap U(W)\neq\emptyset$  
    and a dimension comparison gives that $(W\cap W')\backslash V\neq\emptyset$. We are done by choosing $c$ to be sufficiently small depending only on $\Delta$ and $\e$ and thus only on $\Delta$.
	 \end{proof}

\end{document}